\documentclass[11pt,leqno]{article}
\usepackage{amsmath,amssymb,amsthm,mathrsfs,mathptmx}
\usepackage[T1,OT1]{fontenc}
\DeclareTextSymbolDefault{\guillemetleft}{T1}
\DeclareTextSymbolDefault{\guillemetright}{T1}
\usepackage{tikz-cd}
\usepackage[letterpaper,margin=1.25in]{geometry}
\usepackage[hidelinks,pagebackref]{hyperref}
\usepackage{xcolor}
\usepackage[colorinlistoftodos]{todonotes}
\usepackage{enumitem}
\usepackage{etoolbox}
\setlist{noitemsep,topsep=1pt}

\newcommand{\A}{\mathbb A}
\newcommand{\aone}{{\mathbb A}^1}
\newcommand{\Gm}[1][]{\mathbb{G}_m\ifstrempty{#1}{}{^{#1}}}
\newcommand{\Z}{\mathbb Z}
\newcommand{\KMW}{\mathbf K^{\mathrm{MW}}}
\newcommand{\KM}{\mathbf K^{\mathrm M}}
\newcommand{\I}{\mathbf I}
\newcommand{\FA}{\mathbf F_{\A^1}}
\newcommand{\LieA}{\mathcal L^{\aone}}
\newcommand{\FNis}{F_{\Nis}}
\newcommand{\piaone}{\boldsymbol\pi_1^{\A^1}}
\DeclareMathOperator{\Nis}{Nis}
\DeclareMathOperator{\Spec}{Spec}

\DeclareMathOperator{\im}{im}
\newtheorem{theorem}{Theorem}[section]
\newtheorem{introtheorem}{Theorem}

\newtheorem{proposition}[theorem]{Proposition}
\newtheorem{lemma}[theorem]{Lemma}
\newtheorem{corollary}[theorem]{Corollary}
\theoremstyle{definition}
\newtheorem{definition}[theorem]{Definition}
\newtheorem{question}[theorem]{Question}
\newtheorem{introdefinition}[introtheorem]{Definition}
\newtheorem{introquestion}[introtheorem]{Question}
\theoremstyle{remark}
\newtheorem{remark}[theorem]{Remark}
\newtheorem{example}[theorem]{Example}
\newtheorem{introremark}[introtheorem]{Remark}
\newtheorem{introexample}[introtheorem]{Example}
\numberwithin{equation}{section}
\newcommand{\longtwoheadrightarrow}{\mathrel{\relbar\joinrel\twoheadrightarrow}}
\newcommand{\longhookrightarrow}{\mathrel{\lhook\joinrel\longrightarrow}}
\makeatletter
\newcommand{\longarrowlabel}[1]{%
  \begingroup
  \setbox\z@\hbox{$\m@th\scriptstyle#1$}%
  \ifdim\wd\z@<1.8em
    \hbox to 1.8em{\hfil\box\z@\hfil}%
  \else\box\z@\fi
  \endgroup}
\newcommand{\longxrightarrow}[2][]{\xrightarrow[#1]{\longarrowlabel{#2}}}
\makeatother
\title{\vspace{-3em}{\bf The first nonvanishing homotopy of motivic spheres: \\ {\Large nonabelian cases via combinatorial group theory}}}
\author{Aravind Asok\thanks{Asok was partially supported by the Defense Advanced Research Projects Agency (DARPA) under cooperative agreement HR0011262E030 (\emph{Field Testing AI on Open Math Problems}). The content of this paper does not necessarily reflect the position or the policy of the U.S. Government, and no official endorsement should be inferred. Approved for public release; distribution is unlimited.}}
\date{December 28, 2026}
\begin{document}
\maketitle
\begin{abstract}
Fabien Morel observed that the first nonvanishing $\aone$-homotopy sheaf of $\Sigma\Gm[\wedge n]$ is, essentially by definition, the free strongly $\aone$-invariant sheaf of groups $\FA(n)$ on $\Gm[\wedge n]$, and described it explicitly for $n=1,2$.  Over an arbitrary field, we give explicit presentations of $\FA(n)$ for all $n$: the generators are symbols indexed by tuples of units, and the presentation is a nonabelian variant of Milnor--Witt K-theory.

As for $n=1,2$, the sheaf $\FA(n)$ is $\aone$-nilpotent: of class exactly two for even $n\geq4$ and exactly three for odd $n\geq3$.  We identify the graded pieces of its lower central series as explicit quotients of the Lie powers of $\KMW_n$; in characteristic two and for $n\geq3$ the quotient maps are isomorphisms, an analogue of the Magnus--Witt theorem.  For odd $n\geq3$, the third term is $\KM_{3n}/3$.  As an application, we describe pointed maps between the spheres $\Sigma\Gm[\wedge n]$: unlike for higher suspensions, an endomorphism is not in general determined by its degree, and for odd $n$ the endomorphisms need not form a ring under composition.
\end{abstract}

\noindent\hfill
\begin{minipage}{0.8\textwidth}
\footnotesize \ldots it is only out of consideration for the reader, who is always keeping an eye out for places to pause, for caesuras and new beginnings, that I have divided into several chapters what in my own conscientious authorial opinion can really lay no claim to such segmentation.

\hfill---Thomas Mann, \emph{Doctor Faustus} \cite[p.~120]{Man97}
\end{minipage}

\begingroup
\footnotesize
\setlength{\parskip}{0pt}
\makeatletter
\patchcmd{\l@section}{\addvspace{1.0em \@plus\p@}}{\addvspace{0pt}}{}
  {\PackageWarning{toc-spacing}{Could not remove section-entry spacing}}
\makeatother
\tableofcontents
\endgroup
\newpage
\section{Introduction}
\begingroup
\let\theorem\introtheorem
\let\endtheorem\endintrotheorem
\let\definition\introdefinition
\let\enddefinition\endintrodefinition
\let\question\introquestion
\let\endquestion\endintroquestion
\let\remark\introremark
\let\endremark\endintroremark
\let\example\introexample
\let\endexample\endintroexample

Bruce Chandler and Wilhelm Magnus begin their history of combinatorial group theory by describing the subject as the study of groups given by presentations.\footnote{The historical remarks in this introduction, and in footnotes throughout the paper, make no claim to be history in the sense that Ivor Grattan-Guinness distinguishes from heritage \cite{GG04}.  They are ordered by a perceived logical relation to the questions considered here, and their purpose is generative: to suggest connections a reader might pursue, not to explain how anyone actually came to think what they did.} They take as their point of departure Walther Dyck's {\em Gruppentheoretische Studien} \cite{Dyc82}.  Dyck begins with the free group on the proposed generators and asks which words in these generators represent the identity.  One source of these considerations was the study of Fuchsian groups.  Indeed, Dyck gives a geometric description of his free group by means of a tessellation of the disc \cite[pp.~5--7]{CM82}.\footnote{Chandler and Magnus write: ``Combinatorial group theory may be characterized as the theory of groups which are given by generators and defining relations or, as we would say today, by a presentation'' \cite[p.~3]{CM82}.  Dyck speaks of ``der denkbar allgemeinsten Gruppe'' \cite[p.~2]{Dyc82}.  In discussing the word problem for free groups (cf.~\cite{Deh11}), Chandler and Magnus observe that ``there is indeed, as observed by Dehn in his lectures, no logical distinction between the concept of a free group and of that of a group given by any presentation'' \cite[p.~10]{CM82}.}  

The connection between combinatorial group theory and topology, apparent almost from the inception of the subject, found one of its most fruitful expressions in the theory of covering spaces.  If a discrete group acts freely and properly discontinuously on a space, the quotient map is a covering.  The now standard topological proof of the Nielsen--Schreier theorem that every subgroup of a free group is free provides a telling example: realize the free group as the fundamental group of a wedge of circles, observe that the universal cover of the wedge is a tree and that any subgroup acts by covering transformations.  Since the subgroup is identified as the fundamental group of the quotient graph, it is free.\footnote{There are several proofs of this fact: Jakob Nielsen gave a purely algebraic proof \cite{Nie21} of the fact that a finitely generated subgroup of a free group is again free; see \cite{Sch27} for Otto Schreier's version.  On this point, Chandler and Magnus observe \cite[p. 84]{CM82}: ``DEHN, in a conversation with MAGNUS, mentioned that he had derived this result geometrically long ago, basing his proof on the fact that a connected subgraph of a tree (which is the graph of a free group) is again a tree.  However, NIELSEN'S paper certainly contains the first algebraic proof of this theorem, and also a very important algorithm.''  For the role of covering spaces in the Reidemeister--Schreier method and the use of the coset graph in one of Schreier's two proofs, see \cite[pp.~95--97]{CM82}.  Here, Chandler and Magnus write: ``Topological interpretations of group-theoretical structures can provide new tools for proving group-theoretical theorems, and they may supply intuitive guidance for discovering or formulating them. The graph of a group was the first fruitful topological interpretation discovered.''} 

Relations also entered into this topological picture essentially from the outset.  Consider the familiar presentation of the fundamental group of a closed orientable surface of genus $g\geq 1$ as the quotient of the free group on $2g$ generators by the single relation given by the $g$-fold product of commutators.  Revisiting this analysis in his {\em Lectures on surface topology}, Max Dehn returns to tessellations of the plane.  Translates of the fundamental polygon tile the universal cover, and words representing the identity trace out closed edge paths in the tiling.\footnote{In the fifth supplement to his {\em Analysis situs}, Henri Poincar\'e \cite[\S3]{Poi04} writes the relation additively, distinguishing carefully between homotopy, where the order of the summands matters, and homology, where it does not.  He adds, ``Cette \'equivalence suffit pour d\'efinir le groupe fondamental.''  In their encyclopedia article, Dehn and Poul Heegaard \cite[Part~C.I, pp.~205--207, especially p.~206]{DH07} allow the surface to have boundary.  See \cite[p.~60]{Deh87} for the {\em Lectures on surface topology}.  As usual, the plane is Euclidean for $g=1$ and hyperbolic for $g>1$; see also \cite[Chapter~I, \S5]{Deh11}.  In \cite{Deh12} Dehn uses the surface relation to decide whether two closed curves are freely homotopic.}  In 1928, Dehn proposed the proof of the {\em Freiheitssatz}---that certain subgroups of one-relator groups are free---as a thesis problem to his student Magnus \cite[p.~114]{CM82}, \cite{Mag30}.  In view of the Seifert--van Kampen theorem, giving a presentation of a group is tantamount to exhibiting it as the fundamental group of a $2$-dimensional cell complex.\footnote{See \cite[Satz~1, pp.~33--34]{Sei31} for the case of two subcomplexes with connected intersection and \cite{vK33} for Egbert van Kampen's more general gluing construction (cf.~\cite[pp.~238--243]{Gra92}).  The modern formulation in terms of colimits can be found in the work of Richard Crowell \cite[p.~43 and Theorem~3.1]{Cro59} who credits Ralph Fox with the formulation in these terms (they use direct limits for what we now call colimits).}  

In the situation of surfaces, the defining relation disappears in the passage from the fundamental group to homology.  More generally, the Hurewicz map $\pi_1(X)\longrightarrow H_1(X,\Z)$ of a pointed, path-connected space exhibits $H_1(X,\Z)$ as the abelianization of $\pi_1(X)$.  Heinz Hopf \cite[p.~257 and \S2]{Hop42} further interrogated the Hurewicz theorem, observing that while the fundamental group determines the first homology group of a complex, it sees only a portion of the second homology, namely the cokernel of the (higher) Hurewicz map $\pi_2(X) \to H_2(X,\Z)$ (the quotient of the second Betti group by the subgroup of ``spherical classes''). In J.~H.~C.~Whitehead's work on nuclei and crossed modules from around the same time, relations among relations also enter into the description of the second homotopy group.\footnote{Already in {\em Analysis situs}, Poincar\'e \cite[\S13]{Poi95} makes the generators commute to compute the first Betti number.  Herbert Seifert and William Threlfall \cite[\S48, Theorem~III]{ST34} explicitly identify first homology with the abelianized fundamental group, a result Witold Hurewicz takes as known for polyhedra \cite[p.~521]{Hur35}.  In modern terminology, if $X$ is a connected CW complex with fundamental group $G$, the classifying map of the universal cover identifies the cokernel of $\pi_2(X)\longrightarrow H_2(X,\Z)$ with $H_2(G,\Z)$.  Given a presentation $G=F/R$ with $F$ free, Hopf's formula gives $H_2(G,\Z)\cong (R\cap [F,F])/[F,R]$.  In the surface example, the relator that disappeared upon abelianization thus reappears as a generator of $H_2(G,\Z)\cong\Z$.  See \cite[pp.~422--425]{JHC41R}, \cite{JHC41N}, \cite[\S16]{JHC49II}.  Allowing cells of higher dimension, Whitehead \cite{JHC49R} showed that one can prescribe the fundamental group and all the higher homotopy groups as modules over it.}

Daniel Kan's combinatorial approach to homotopy theory brings the higher homotopy groups into the picture. To a reduced simplicial set $X$ he associates a model $GX$ of its loop space, free in each simplicial degree.  The abelianization map $GX\longrightarrow (GX)^{\mathrm{ab}}$ then induces the Hurewicz homomorphisms in all degrees \cite[Theorem~16.1]{Kan58}.  For suspensions, the role of free groups is particularly transparent.  Indeed, Kan's construction generalizes an earlier one of John Milnor \cite[\S22]{Kan58}: given a pointed simplicial set $K$, form the free group on the simplices of $K$ in each degree, setting the base point equal to the identity; the resulting simplicial group $FK$ models $\Omega\Sigma K$ \cite{Mil72}.  Taking $K$ to be the simplicial circle, we are thus led from the study of the homotopy groups of $S^2$ back to questions about words in free groups.\footnote{See \cite[\S17]{Kan58} and \cite[Theorems~2a and 2b]{KanHur58} for the resulting group-theoretic formulation of the Hurewicz theorem.  Taking commutator subgroups instead, Kan \cite[Theorems~4.3 and 5.3]{Kan60} recovers Whitehead's exact sequence \cite{JHC50} for simply connected spaces.  In his {\em Simplicial objects in algebraic topology}, J.~Peter May \cite[Remark~26.8]{May67} observes that Kan's construction allows one, in principle, to compute the homotopy groups of any reduced simplicial set by purely group-theoretic means.  What gives Edward Curtis's {\em Simplicial homotopy theory} its distinctive flavor is the systematic development of this sort of ``simplicial group theory'', from the use of Schreier's method to the study of the lower central series of the loop group \cite[pp.~108--109 and \S\S4, 7--8]{Cur71}.  The relationship between combinatorial group theory and homotopy theory is, of course, reciprocal.  See Fred Cohen \cite{Coh95} and Jelena Grbi\'c and Jie Wu \cite{GW06} for the role of commutator identities in homotopy theory, and Cohen and Wu \cite{CW04,CW11} for the connection with pure braid groups.  Amusingly, Wu's description of the homotopy groups of spheres in terms of free groups \cite{Wu01,Wu10} (cf.~\cite{EM10}, \cite[(1.2)]{BM23}) allows Laurent Bartholdi and Roman Mikhailov \cite{BM23} to use torsion in these homotopy groups to settle a longstanding question about dimension subgroups, to which we return below.}

\subsubsection*{Freeness and (motivic) homotopy}
These constructions and their associated links take on a new life when introduced in a slightly different context.  To this end, fix a field $k$, and write $\mathrm{Sm}_k$ for the category of smooth $k$-schemes, which we view as a site equipped with the Nisnevich topology.  The $\infty$-category of {\em motivic spaces} is the full subcategory of presheaves of spaces spanned by those satisfying Nisnevich excision and $\aone$-invariance; the inclusion of motivic spaces in presheaves of spaces has a left adjoint typically denoted $\mathrm{L}_{\mathrm{mot}}$.\footnote{Fabien Morel and Vladimir Voevodsky originally constructed the $\aone$-homotopy category by localizing the category of simplicial Nisnevich sheaves \cite[\S3, Definition~2.1]{MV99}.  For much of what follows, the use of the language of $\infty$-categories is simply a convenience.  For the description of motivic spaces given here see, e.g., Marc Hoyois \cite[Proposition~C.5(4) and p.~3649]{Hoy14}.}

The word ``sheaf'' will mean (discrete) Nisnevich sheaf on $\mathrm{Sm}_k$ throughout.  A presheaf of sets $\mathscr{F}$ on $\mathrm{Sm}_k$ is $\aone$-invariant if for every $U \in \mathrm{Sm}_k$ the pullback map $\mathscr{F}(U) \to \mathscr{F}(U \times \aone)$ is bijective.  Morel's foundational results \cite[Theorems~1.9 and 1.16]{Mor12} in $\aone$-algebraic topology give the following constraints on homotopy sheaves.
\begin{itemize}
	\item The $\aone$-fundamental sheaf of groups of a pointed motivic space $(\mathscr{X},x)$ is {\em strongly} $\aone$-invariant, i.e., its cohomology presheaves in degrees $0$ and $1$ are $\aone$-invariant.
	\item If a sheaf of abelian groups is strongly $\aone$-invariant (and $k$ is additionally perfect), then it is automatically {\em strictly $\aone$-invariant}, i.e., cohomology presheaves of such a sheaf are $\aone$-invariant in all degrees $\geq 0$.
\end{itemize}
In conjunction with \cite[\S2, Corollary~3.22]{MV99} (the unstable $0$-connectivity theorem), these results formally imply the unstable $\aone$-connectivity theorems asserting that the motivic localization of a Nisnevich locally $n$-connective space remains $n$-connective (see \cite[\S 2.2]{AWW17} for a development of this perspective, in line with Morel's description \cite{MStable} of the stable connectivity theorem).

A sheaf of groups $\mathbf{G}$ is strongly $\aone$-invariant precisely when its classifying space $B\mathbf{G}$ is $\aone$-local.\footnote{Morel states this equivalence in \cite[Remark~1.8(2)]{Mor12}.  There is a small point about basepoints in deducing $\aone$-locality of $B\mathbf{G}$ from strong $\aone$-invariance of $\mathbf{G}$.  Indeed, invariance of $H^1(-,\mathbf{G})$ accounts for the components of $B\mathbf{G}(U)$, while invariance of $H^0(-,\mathbf{G})$ directly accounts for the fundamental group only at the trivial torsor.  At an arbitrary $\mathbf{G}$-torsor one must check invariance of its group of automorphisms, which one can do Nisnevich locally by trivializing the torsor.  This argument was known to a number of people.  The first written account we know of is due to Junnosuke Koizumi \cite[Theorem~3.7]{Koi22}.  See also Tom Bachmann \cite[Lemma~1.5(1)]{Bac24}.}  For such a sheaf $\mathbf{G}$, every Nisnevich locally trivial $\mathbf{G}$-torsor can be viewed as a covering in motivic homotopy theory \cite[Lemma~7.5(1) and Theorem~7.8]{Mor12}.  Thus, strongly \(\mathbb A^1\)-invariant sheaves of groups play a role in motivic homotopy theory analogous to that played by discrete groups in ordinary homotopy theory.  Bearing that analogy in mind, might one be able to describe such sheaves in terms of generators and relations?  As in the classical situation, we are first confronted with the notion of freeness.  

The unstable connectivity theorems suggest a first setting in which to investigate this question.  Indeed, these results imply that if $\mathscr{S}$ is a pointed sheaf, then $\Sigma \mathscr{S}$ is a connected motivic space, and a straightforward adjunction argument shows that $\piaone(\Sigma \mathscr{S})$ is free among strongly $\aone$-invariant sheaves of groups admitting a (pointed) map from $\mathscr{S}$ \cite[Remark~7.11 and Lemma~7.23]{Mor12}.  Morel took a first step in this setting with his computation of the first nonvanishing $\aone$-homotopy sheaves of motivic spheres, which also reveals one of the most striking features of motivic homotopy theory: the seemingly organic appearance of the theory of quadratic forms.  

Morel framed this initial appearance of quadratic forms in terms of endomorphisms of spheres, i.e., what we now call the motivic Brouwer degree (see, e.g., his 2006 ICM address for one presentation \cite{Mor06}).  Recall that one modern framing of the ordinary topological Brouwer degree is that it provides an identification $\pi_n(S^n) \cong \Z$, $n \geq 1$.  The homotopy group on the left is automatically abelian for $n > 1$, whereas for $n = 1$ it is ``exceptionally'' abelian since $S^1$ has the structure of an $H$-space; in both cases the abelianness follows from the Eckmann--Hilton argument.  The Brouwer degree thus provides an interpretation of the first nonvanishing homotopy group.

Consider now the motivic spheres $\Sigma^r \Gm[\wedge n] =: S^{r+n,n}$ for $r,n\geq1$.  These spheres are $(r-1)$-connected in the sense of $\aone$-homotopy theory, and the analogue of the theory of the Brouwer degree amounts to a description of the first nonvanishing $\aone$-homotopy sheaf.  Morel provided such a description in ``most'' cases.  For $r>1$, the sheaf $\boldsymbol\pi_r^{\A^1}(\Sigma^r \Gm[\wedge n])$ is the free strictly $\aone$-invariant sheaf of abelian groups on $\Gm[\wedge n]$.  Morel gave a presentation of this sheaf by generators and relations and dubbed it the Milnor--Witt $K$-theory sheaf $\KMW_n$, explicitly invoking ideas from the theory of quadratic (or symmetric bilinear) forms.  Taking $r=1$ we are led, as above, to the central object of this paper: the free strongly $\aone$-invariant sheaf of groups
\[
\FA(n) :=\piaone(\Sigma\Gm[\wedge n]).
\]
Our aim in this paper is to describe or ``compute'' this sheaf; in order to do this, it is imperative to investigate on exactly what terms an answer will be judged suitable.

\subsubsection*{Presentation}
Morel also described $\FA(n)$ explicitly for $n = 1$ and $2$ \cite[Theorems~7.20 and 7.29]{Mor12} (we avoid the degenerate $n = 0$ case for the moment).  For $n = 1$ it is a {\em nonabelian} sheaf of groups, whereas, exceptionally, it is abelian for $n = 2$.  To situate our results, and to fix notation for later use, we recall Morel's presentation of Milnor--Witt $K$-theory over fields \cite[Definition 3.1]{Mor12}.  It is convenient to treat all degrees at once. 

\begin{definition}[Milnor--Witt $K$-theory]\label{def:mw-ring}
If $K$ is a field, then $K^{\mathrm{MW}}_*(K)$ is the $\mathbb{Z}$-graded associative ring generated by symbols $[u]$ of degree $1$, for $u\in K^\times$, and an element $\eta$ of degree $-1$, subject to the following relations.
\begin{enumerate}[noitemsep,topsep=1pt]
	\item (Centrality of $\eta$) $\eta [u] = [u] \eta$, $u \in K^{\times}$;
	\item (Steinberg relation) $[u][1-u] = 0$, $u \in K^{\times} \setminus \{1\}$;
	\item (Multiplication relation) $[uv] = [u] + [v] + \eta[u][v]$, $u,v \in K^{\times}$; and
	\item (Hyperbolic relation) if $\rho=[-1]\in K^{\mathrm{MW}}_1(K)$ and $\mathfrak{h} = \eta \rho + 2$, then $\eta \mathfrak{h} = 0$.\footnote{As regards this presentation, Morel writes ``[t]his object was introduced in a complicated way by the author, until the above very simple and natural description was found in collaboration with Mike Hopkins'' \cite[p. 8]{Mor12}.}
\end{enumerate}  
\end{definition}

We now take a further step by giving presentations of $\FA(n)$.  Even over a field $K/k$, one has to ask whether the elements indexed by $n$-tuples of units of $K$ generate $\FA(n)(K)$ and what relations strong $\aone$-invariance forces on them.  To motivate the choice of generators and relations, let us revisit the two cases treated by Morel.  For geometric reasons, it is easier to begin with the case $n = 2$.  The map $\mathrm{SL}_2 \to {\mathbb A}^2 \setminus 0 \simeq \Sigma(\Gm[\wedge 2])$ induced by projection onto the first column is a motivic equivalence.  One can also see directly that $\mathrm{SL}_2$ is $\aone$-chain connected over local rings: for any local ring $R$, in particular for any essentially smooth henselian local ring, the group $\mathrm{SL}_2(R)$ is generated by elementary matrices.\footnote{That elementary matrices (transvections) generate the special linear group over a field is, of course, well known.  Analogous questions over more general rings were already of interest in the early 1960s.  See, for example, Wilhelm Klingenberg's discussion of linear groups over local rings \cite[p.~295]{Kli60}.  After stabilization, this bit of linear algebra over a commutative local ring $R$ gives the isomorphism $\det\colon K_1(R)\xrightarrow{\sim}R^\times$ (see Hyman Bass's {\em $K$-theory and stable algebra} \cite[Proposition~5.1(a) and p.~37]{Bas64}).}  Since $\mathrm{SL}_2$ is an $H$-space, the Eckmann--Hilton argument in conjunction with Morel's results above allows us to conclude that $\FA(2)$ is abelian and coincides with $\KMW_2$.  

All the relations in Morel's presentation of Milnor--Witt $K$-theory arise from concrete geometric constructions and must, for that very reason, have counterparts even in the nonabelian setting.  We know of no convenient reference for these geometric arguments taken together and, since we have aimed to keep dependencies visible, we collect them here.  Recall, for example, that the Hopf map $\eta:\A^2\setminus0\to\mathbb P^1$ is (up to sign) obtained by applying the Hopf construction to the multiplication map $\mu:\Gm\times\Gm\to\Gm$, i.e., by passing to homotopy pushouts of the rows of the diagram
\[
\begin{tikzcd}
\Gm \arrow[d] & \Gm\times\Gm \arrow[l,"p_1"'] \arrow[r,"p_2"] \arrow[d,"\mu"] & \Gm \arrow[d]\\
\ast & \Gm \arrow[l] \arrow[r] & \ast;
\end{tikzcd}
\]
the homotopy pushout of the top row is the join $\Gm*\Gm\simeq\A^2\setminus0$, and that of the bottom row is $\Sigma\Gm\simeq\mathbb P^1$.\footnote{Over $\mathbb C$, restricting $(x,y)\mapsto[x:y]$ to the unit sphere gives, of course, Hopf's original map \cite[\S5, p.~655, (4)]{Hop31}.  The description in terms of multiplication on the circle is closer to Hopf's subsequent construction \cite[pp.~432--433, 436--438]{Hop35}.  Given a map $S^r\times S^r\to S^r$, he views $S^{2r+1}$ as the union of $S^r\times D^{r+1}$ and $D^{r+1}\times S^r$ along $S^r\times S^r$ and extends the map over each piece into the corresponding hemisphere of $S^{r+1}$.  In modern terminology, his decomposition of $S^{2r+1}$ exhibits it as the join $S^r*S^r$.  Compare G.~W.~Whitehead \cite[pp.~202--203, 208]{Whi50}.}

The multiplication relation comes from the wedge sum decomposition of $\Gm\times\Gm$ after a suspension: the suspension of $\mu$ factors as
\[
\begin{tikzcd}
\Sigma(\Gm\times\Gm) \arrow[r,"\Sigma\mu"] \arrow[d,"\sim"'] & \Sigma\Gm\\
\Sigma\Gm\vee\Sigma\Gm\vee\Sigma(\Gm\wedge\Gm) \arrow[ur,"{(1,\,1,\,\eta)}"'] &
\end{tikzcd}
\]
where the vertical map is the splitting of a product after one suspension.  On passing to first $\aone$-homology and evaluating on sections, we recover the multiplication relation $[uv]=[u]+[v]+\eta[u][v]$.  In this presentation, the hyperbolic relation arises from compatibility of the map exchanging the two factors of $\Gm$ in the join model above and the Hopf map.  The Steinberg relation has a similar geometric explanation, which we recall in Section~\ref{sec:geometry}.

To treat the $n = 1$ case, observe that there is an $\aone$-fiber sequence of the form
\[
{\mathbb P}^1 \longrightarrow B\Gm \longrightarrow B\mathrm{SL}_2
\]
where the first map classifies the Hopf bundle $\mathscr{O}(-1)$, and the second map is induced by the standard inclusion $\Gm$ in $\mathrm{SL}_2$ sending $t \mapsto \mathrm{diag}(t,t^{-1})$.  Since $\mathrm{SL}_2$ is an $\aone$-connected $H$-space, one concludes that $B\mathrm{SL}_2$ is $\aone$-simply connected.  We deduce that $\boldsymbol\pi_2^{\A^1}(B\mathrm{SL}_2) \cong \piaone(\Omega B\mathrm{SL}_2) \cong \piaone(\mathrm{SL}_2) \cong \KMW_2$ as well.

Since ${\mathbb P}^1 \simeq \Sigma \Gm$, we know $\FA(1)=\piaone(\mathbb P^1)$ and the long exact sequence in homotopy then yields a central extension of the form:
\[
1 \longrightarrow \KMW_2 \longrightarrow \FA(1) \longrightarrow \Gm \longrightarrow 1.
\] 
Morel describes this central extension explicitly \cite[Theorem~7.29 and Remark~7.30]{Mor12}.  His description depends on a choice of set-theoretic splitting $x\colon \Gm \longrightarrow \FA(1)$.  We describe a natural choice over fields.  If $K/k$ is any extension field and $u \in K^{\times}$, then $u$ can be viewed as a pointed map $S^0 \to \Gm$ that sends the nonbase point to the unit $u$, and we write $x(u)$ for the suspension of this map.  These elements generate $\FA(1)(K)$.  Note that $x(1) = 1$, but $x(uv)$ need not equal $x(u)x(v)$.  As is standard in the analysis of central extensions, the failure of multiplicativity as measured by the expression $x(u)x(v)x(uv)^{-1}$ is central, and gives rise to the factor set that classifies the extension.\footnote{The construction goes back at least to Otto H\"older's investigations of groups of small order \cite[(15)]{Hol93}.  Issai Schur encountered factor sets in his study of projective representations \cite{Sch04}, and the terminology {\em Faktorensystem} appears to be due to him \cite[p.~8]{Sch19}.  Schreier \cite[pp.~165--168]{Sch26} gave a systematic treatment of the extension problem.  In view of our interest in presentations, it is worth reading Reinhold Baer's explanation of how one is led to factor sets by insisting on a unique representative for each coset \cite[p.~389]{Bae34}.  Alan Turing subsequently simplified Baer's treatment of the general extension problem by extending his analysis in the case of abelian kernels to arbitrary kernels, explicitly bringing into play identities among relations \cite[Theorem~2]{Tur38}.}  In the situation at hand, it is even described in terms of Milnor--Witt $K$-theory: the factor set is a map $\Gm \times \Gm \to \KMW_2$ and this morphism is precisely the symbol map.

In higher degrees, we may proceed in an analogous fashion.  If $n \geq 1$, $K/k$ is an extension field and $u_1,\ldots,u_n \in K^{\times}$, then the tuple $(u_1,\ldots,u_n)$ determines a pointed map $S^0 \to \Gm[\wedge n]$, and suspending this map yields an element of $\FA(n)(K)$ that we denote by $x(u_1,\ldots,u_n)$, extending the notation for $n=1$; we call these the \emph{universal symbols}.  If some $u_i = 1$, then the map in question is the constant map to the base point, so $x(u_1,\ldots,u_n) = 1$.  That every element of $\FA(n)(K)$ can be written as a product of universal symbols and their inverses is already part of what we have to prove.

Since the multiplication and Steinberg relations come from geometry, they impose relations in $\FA(n)$ as well.  As above, the Hopf construction describes the failure of multiplicativity, extending the factor set construction above, while the Steinberg construction gives a relation at $(a,1-a)$.  That said, in conjunction with strong $\aone$-invariance, these conditions alone could still permit relations of unbounded complexity, but over fields no further relations beyond the two-variable relations described below are needed.  The source of the relations is the following observation: since $\FA(2)$ is the free strongly $\aone$-invariant sheaf of groups on $\Gm[\wedge 2]$, any pointed map $\Gm \wedge \Gm \to \FA(n)$ extends uniquely to a homomorphism $\KMW_2 = \FA(2) \to \FA(n)$.  The abelianness of $\FA(2)$ imposes significant restrictions, which we now describe. 

The pointed maps $\Gm\wedge\Gm\to\FA(n)$ that we use are given by words in the universal symbols whose entries are monomials in two variables.  Only such two-variable words enter the presentation, but words in more variables will be useful later, so we define them in general.

\begin{definition}[Pointed words and multiplication defects]\label{def:pointed-word}
Suppose $n,m\geq1$ and $R$ is a reduced commutative ring, and let $z_1,\ldots,z_m$ be commuting indeterminates.  
\begin{enumerate}[noitemsep,topsep=1pt]
\item A \emph{word in $m$ variables} is a formal product
\[
 W(z_1,\ldots,z_m)=\prod_{j=1}^{N}
 x\left(c_{j1}\prod_{\ell=1}^{m}z_\ell^{a_{j1\ell}},\ldots,
         c_{jn}\prod_{\ell=1}^{m}z_\ell^{a_{jn\ell}}\right)^{\sigma_j},
\]
where $N\geq0$ and the coefficients $c_{ji}\in R^\times$, exponents $a_{ji\ell}\in\Z$ and signs $\sigma_j\in\{1,-1\}$ are arbitrary; the empty product is the identity.  Substituting units of $R$ for the variables gives an element of the free group on the symbols $x(u_1,\ldots,u_n)$.  
\item The word $W$ is \emph{pointed} if setting any one variable equal to $1$ reduces it to the identity using only cancellation and the relation $x(\ldots,1,\ldots)=1$.
\item If $w$ is a function of one or more units with values in a group, its \emph{multiplication defect} is the function
\[
 (a,b,\mathbf v)\longmapsto w(ab,\mathbf v)\,w(a,\mathbf v)^{-1}w(b,\mathbf v)^{-1},
\]
formed in the first variable with the remaining variables $\mathbf v$ fixed.\footnote{For the purposes of normalization, note that for a function $w$ of one variable, the multiplication defect is $c(b,a)^{-1}$, where $c(a,b)=w(a)w(b)w(ab)^{-1}$ is the factor set considered above.}  
\item If $W$ is a word in $m$ variables, we set $W_0=W$ and let $W_{r+1}$ be the multiplication defect of $W_r$, i.e.,
\[
 W_{r+1}(a,b,\mathbf v)
 =W_r(ab,\mathbf v)W_r(a,\mathbf v)^{-1}W_r(b,\mathbf v)^{-1},
 \qquad r\geq0,\quad |\mathbf v|=m+r-1.
\]
Thus $W_r$ is a function of $m+r$ units, which we call the $r$th \emph{successive multiplication defect} of $W$.
\end{enumerate}
\end{definition}

Suppose now that $W(s,t)$ is a pointed word in two variables.  Evaluating $W$ on units defines a pointed map $\Gm\wedge\Gm\to\FA(n)$, so over a field $K$ we obtain a homomorphism
\[
\begin{aligned}
 {}[a][b]&\longmapsto W(a,b)\\
 \phi_W\colon\KMW_2(K)&\longrightarrow\FA(n)(K).
\end{aligned}
\]
As a group, $\KMW_2(K)$ is generated by the elements $\eta^r[a_1]\cdots[a_{r+2}]$ with $r\geq0$, and the multiplication relation $[ab]=[a]+[b]+\eta[a][b]$ forces
\[
 \phi_W\bigl(\eta^r[a_1]\cdots[a_{r+2}]\bigr)=W_r(a_1,\ldots,a_{r+2}).
\]
Thus $\phi_W$ is determined by the successive multiplication defects of $W$.  Since $\KMW_2(K)$ is abelian, the values of $W$ commute with one another.  The Steinberg relation, the multiplication relation and the hyperbolic relation $\eta(\eta\rho+2)=0$ of Milnor--Witt $K$-theory, read through this formula, give the remaining relations in the following definition.  In other words, over a field the presented group is the largest quotient of the free group on the symbols in which every such assignment extends to a homomorphism from $\KMW_2(K)$ (see Lemma~\ref{lem:homogeneous-presentation}).  The images of different $\phi_W$ need not commute, and in this sense the presentation can be thought of as a ``slightly'' nonabelian version of the presentation of Milnor--Witt $K$-theory.

\begin{definition}[The presentation]\label{def:intro-presentation}
Suppose $n\geq1$ and $R$ is a reduced commutative ring.  We define $P_n(R)$ to be the quotient of the free group on symbols $x(u_1,\ldots,u_n)$, with $u_i\in R^\times$, by the relations $x(u_1,\ldots,u_n)=1$ when some $u_i=1$, together with the following relations, imposed for every pointed two-variable word $W$ (see Definition~\ref{def:pointed-word}) and every $r\geq0$.  Here $\mathbf u$ and $\mathbf v$ denote ordered tuples of units, possibly empty; since $W_r$ is evaluated on arbitrary ordered tuples, each identity is imposed in every position.
\begin{enumerate}
\item (Commutation relation) $[W(a,b),W(c,d)]=1$ for all units $a,b,c,d$;
\item (Steinberg relation) $W_r(\mathbf u,a,1-a,\mathbf v)=1$ for all units $a$ such that $1-a\in R^\times$ and all $\mathbf u,\mathbf v$ with $|\mathbf u|+|\mathbf v|=r$;
\item (Multiplication relation) $W_r(\mathbf u,ab,\mathbf v)
 =W_r(\mathbf u,a,\mathbf v)W_r(\mathbf u,b,\mathbf v) W_{r+1}(\mathbf u,a,b,\mathbf v)$ for all units $a,b$ and all $\mathbf u,\mathbf v$ with $|\mathbf u|+|\mathbf v|=r+1$;
\item (Hyperbolic relation) $W_{r+2}(\mathbf u,-1,\mathbf v)
 W_{r+1}(\mathbf u,\mathbf v)^2=1$ for all $\mathbf u,\mathbf v$ with $|\mathbf u|+|\mathbf v|=r+3$.
\end{enumerate}
We also put $P_0(R)=\Z$, the free group on the empty tuple.
\end{definition}

\begin{remark}\label{rem:intro-short-presentation}
Over a field of arbitrary characteristic one can dispense with the successive multiplication defects altogether.  We keep the generators and basepoint relations of Definition~\ref{def:intro-presentation} and impose, for every pointed word $W$ in two variables, just the relations
\[
 [W(a,b),W(c,d)]=1,\qquad W(a,1-a)=1,\qquad
 W(b,a)=W(-1,b)W(-a,b)^{-1}
\]
for all units $a,b,c,d$, where we require $1-a$ to be a unit in the second relation.  If we retain the successive multiplication defects, we can still omit the hyperbolic relation over fields.  Both assertions also hold over essentially smooth local rings, henselian or not, whose residue fields have more than two elements (see Proposition~\ref{prop:short-presentation}).

There is a further reason for considering \emph{all} pointed words in two variables.  They describe precisely the pointed maps from $\Gm\wedge\Gm$ to the free Nisnevich sheaf of groups on $\Gm[\wedge n]$.  Requiring each such word to factor through the presentation in degree two leads to a description of $P_n$ as a colimit (see Remark~\ref{rem:colimit}).

The longer presentation nevertheless has its uses.  Besides making the parallel with Milnor--Witt $K$-theory apparent, Definition~\ref{def:intro-presentation} lends itself to arguments by induction on the number of multiplication defects, as we will see repeatedly.  Moreover, the presentations can differ over rings before sheafification, although over a field $k\ne\mathbb F_2$ their Zariski and Nisnevich sheafifications agree (see Proposition~\ref{prop:short-presentation} and Example~\ref{ex:short-presentation-rings}).  For a different description of $\FA(n)$, see \cite[Theorem~B]{Du26b}.
\end{remark}

\begin{example}
To see the relations at work, take $n=1$ and $W(s,t)=x(s)x(t)x(st)^{-1}$, which is a pointed word.  Then $W_0(a,b)=x(a)x(b)x(ab)^{-1}$ is the factor set of the section $u\mapsto x(u)$, as in the discussion of $\FA(1)$ above.  Relation~(1) says that the values of this factor set commute with one another, and relation~(2) with $r=0$ says that $x(a)x(1-a)=x(a(1-a))$ whenever $a$ and $1-a$ are units.  Relation~(3) with $r=0$ and $\mathbf u=(c)$ reads $W(c,ab)=W(c,a)W(c,b)W_1(c,a,b)$.  Expanding $W_1(c,a,b)=W(ca,b)W(c,b)^{-1}W(a,b)^{-1}$ and using~(1), we obtain the cocycle identity
\[
 W(c,ab)\,W(a,b)=W(c,a)\,W(ca,b).
\]
Over fields, the relations of Definition~\ref{def:intro-presentation} already present $\FA(1)$ (see Proposition~\ref{prop:degree-one-field-presentation}).
\end{example}

Applying a ring homomorphism to the entries of a symbol preserves the defining relations, so $R\mapsto P_n(R)$ is functorial.  The defining relations hold in $\FA(n)$, indeed in every strongly $\aone$-invariant sheaf of groups receiving a pointed map from $\Gm[\wedge n]$ (see Proposition~\ref{prop:formal-canonical-comparison}).  Sending each generator to the corresponding universal symbol therefore defines a homomorphism $P_n(K)\to\FA(n)(K)$ for every extension field $K/k$; these homomorphisms are induced by a canonical comparison map of sheaves.  Our first main result asserts that, away from characteristic $2$, every relation among the universal symbols over a finitely generated extension of $k$ is a consequence of the relations in Definition~\ref{def:intro-presentation}.

\begin{theorem}[see Theorem~\ref{thm:formal-completeness}, Propositions~\ref{prop:arbitrary-field},~\ref{prop:low-degree-sheaf-comparison} and Theorem~\ref{thm:zariski-comparison}]
\label{thm:intro-presentation}
If $k$ is a field of characteristic different from $2$ and $n\geq1$, then the functor $R\mapsto P_n(R)$ of Definition~\ref{def:intro-presentation}, restricted to smooth affine $k$-schemes, induces isomorphisms
\begin{enumerate}[noitemsep,topsep=1pt]
	\item $a_{\Nis}P_n\longxrightarrow{\ \sim\ }\FA(n)$, and
	\item if $k$ is furthermore infinite, $a_{\mathrm{Zar}}P_n\longxrightarrow{\ \sim\ }\FA(n)$.
\end{enumerate}
\end{theorem}

In characteristic $2$, the equality $-1=1$ reduces the hyperbolic relation in Definition~\ref{def:intro-presentation} to
\[
 W_{r+1}(\mathbf u,\mathbf v)^2=1
 \qquad(r\geq0,\quad |\mathbf u|+|\mathbf v|=r+3).
\]
We modify the presentation over smooth rings by imposing the relations that hold after passing to their fraction fields.  This is designed to force the following property: we say that a sheaf $G$ is \emph{generically injective} if $G(U)\to G(k(U))$ is injective for every smooth integral $U$, where $G(k(U))$ is the colimit over the nonempty open subsets of $U$.

\begin{definition}[Characteristic two]\label{def:intro-characteristic-two}
Suppose $k$ is a field of characteristic $2$ and $n\geq1$.  For a smooth integral $k$-algebra $R$, define
\[
 \overline P_n(R)=P_n(R)/\ker\bigl(P_n(R)\longrightarrow
                          P_n(\operatorname{Frac}R)\bigr).
\]
Thus $\overline P_n(R)$ imposes, in addition, every relation that holds after passage to the fraction field.\footnote{A careful reader might reasonably surmise that this description is not particularly transparent.  We identify two words in the generators of $P_n(R)$ if we can pass from one to the other using the relations of Definition~\ref{def:intro-presentation}, allowing nonzero elements of the fraction field in the intermediate steps.  At least when $k$ is finite, we can thus enumerate the additional relations by running through all such finite calculations.  This tells us little, however, about how many of these relations we actually need to impose for a given ring $R$.  Even for fixed $n\geq2$, there is no uniform bound as $R$ varies (see Remark~\ref{rem:char-two-unbounded-relations}).}  For a general smooth $k$-algebra $R$, write $R=\prod_iR_i$, where the $\operatorname{Spec}R_i$ are the connected components of $\operatorname{Spec}R$, and set $\overline P_n(R)=\prod_i\overline P_n(R_i)$.  In degree zero, put $\overline P_0=P_0$.
\end{definition}

Since a field is its own fraction field, this modification leaves field-valued sections unchanged, i.e., $\overline P_n(K)=P_n(K)$ for every field extension $K/k$.

\begin{theorem}[see Theorem~\ref{thm:char-two-strong-comparison}, Propositions~\ref{prop:arbitrary-field} and~\ref{prop:low-degree-sheaf-comparison} and Theorem~\ref{thm:zariski-comparison}]
\label{thm:intro-characteristic-two}
If $k$ is a field of characteristic $2$ and $n\geq1$, then the canonical comparison maps on smooth affine $k$-schemes induce isomorphisms
\begin{enumerate}[noitemsep,topsep=1pt]
	\item $a_{\Nis}\overline P_n\longxrightarrow{\ \sim\ }\FA(n)$, and
	\item if $k$ is furthermore infinite, $a_{\mathrm{Zar}}P_n\longxrightarrow{\ \sim\ }\FA(n)$; in particular, the additional relations defining $\overline P_n$ already hold Zariski locally.
\end{enumerate}
\end{theorem}

\begin{remark}
\label{rem:intro-char-two-local}
The additional relations cannot be omitted in general.  If $k=\mathbb F_2$ and $n\geq2$, then $a_{\Nis}P_n$ fails Gersten injectivity, i.e., injectivity of sections over a local ring into sections over its fraction field.  Indeed, over the henselization of $\mathbb F_2[t]$ at $(t)$, there is a nontrivial section that becomes trivial over the fraction field (see Proposition~\ref{prop:char-two-formal-counterexample}); in particular, $a_{\Nis}P_n$ is not generically injective.  This distinction between field and local-ring presentations also occurs for symmetric Grothendieck--Witt groups: the usual field relations need not suffice over local rings with residue field $\mathbb F_2$ \cite[Theorem 1.3 and Proposition 4.1]{RS24}.
\end{remark}

\subsubsection*{Structure}
In his study of groups of prime-power order, Philip Hall proposed to study a group by means of the relations among its characteristic subgroups.  Of particular interest here is the lower central series.  Given generators of a group, one obtains generators of its successive quotients by taking iterated commutators.  What relations do these satisfy, even when the group one started with was free?\footnote{\interlinepenalty=10000\relax ``We have been guided by the idea that the structure of a group should be exhibited as far as possible by the inter-relations of its characteristic subgroups'' \cite[pp.~29--30]{Hal34}.  Hall introduces the term ``lower central series'' on p.~30.  Chandler and Magnus \cite[pp.~142--143]{CM82} trace the subgroups themselves to William Benjamin Fite \cite{Fit06}.  Hall refers to \cite[p.~166, Theorem~VII]{Bur11} for the characterization of finite groups in which the series terminates.  For the question posed in the text, Hall bounded the number of generators of the successive quotients \cite[(2.83)]{Hal34} and showed that iterated commutators induce multilinear maps on them \cite[Theorem~2.84]{Hal34}; for a free group, Ernst Witt computed their ranks exactly \cite[S\"atze~3 and 4]{Wit37}.}

For a group $G$, we use the standard notation for the lower central series: put $\Gamma_1G=G$ and $\Gamma_{r+1}G=[G,\Gamma_rG]$.  Since $[\Gamma_iG,\Gamma_jG]\subset\Gamma_{i+j}G$, taking commutators induces bilinear pairings
\[
\operatorname{gr}_iG\times\operatorname{gr}_jG\longrightarrow\operatorname{gr}_{i+j}G,
\qquad \operatorname{gr}_rG=\Gamma_rG/\Gamma_{r+1}G.
\]
By the definition of the commutator, the induced pairing is alternating, and the Hall--Witt identity (see \eqref{eq:commutator-identities}) gives the Jacobi identity, so that $\operatorname{gr}_*G$ acquires the structure of a Lie ring \cite[Th\'eor\`eme~2.1]{Laz54}.  By the very definition of $\Gamma_{r+1}G$, this Lie ring is generated by $\operatorname{gr}_1G=G^{\mathrm{ab}}$.

For an abelian group $A$, write $\mathcal L_*(A)$ for the free Lie ring on $A$, graded by bracket length; its bracket is alternating in the ordinary sense, independently of the degrees.  Its degree $r$ summand $\mathcal L_r(A)$ is the $r$th Lie power of $A$.  Thus $\mathcal L_1(A)=A$ and $\mathcal L_2(A)=\bigwedge^2 A$.  The universal property of the free Lie ring on $G^{\mathrm{ab}}$ now yields epimorphisms
\[
 \mathcal L_r(G^{\mathrm{ab}})\longtwoheadrightarrow\operatorname{gr}_rG
\]
sending a bracket of length $r$ to the class of the corresponding iterated commutator of any lifts.  The Magnus--Witt theorem asserts that these maps are isomorphisms if $G$ is free \cite{Mag37,Wit37}.\footnote{Magnus credits Otto Gr\"un \cite{Gru36} with an earlier proof of his Satz~III \cite[p.~105]{Mag37}.  According to H.~Weber's review in the \emph{Zentralblatt}, Gr\"un represents a free group on $n$ generators by integral unitriangular matrices of size $n+1$, twists these representations by automorphisms of the free group modulo the $(n+1)$st term of its lower central series, and shows that a sum of sufficiently many of them is, up to isomorphism, the representation on the quotient by Magnus's $(n+1)$st dimension subgroup; it follows that the dimension subgroups of a free group coincide with the terms of its lower central series.  Gr\"un's paper appeared in the first volume of \emph{Deutsche Mathematik}, the journal founded in 1936 by Ludwig Bieberbach and Theodor Vahlen to promote a racialized ``German mathematics''; few libraries outside Germany held it, and copies remain hard to find.  Gr\"un himself, a self-taught mathematician who published his first paper at $46$, declined to join the Nazi party, and Magnus had checked his first group-theoretic papers before publication \cite{Roq05}.  Witt writes ``Angeregt wurde diese Arbeit durch einen Vortrag von Magnus auf der Mathematikertagung in Bad Salzbrunn (September 1936)'' \cite[p.~152]{Wit37}.  See \cite[pp.~149--150]{CM82} for the gap in Magnus's argument and Witt's proof, and \cite[Theorem~3]{Bir37} for Garrett Birkhoff's contemporaneous treatment of free Lie algebras.}  See also \cite[\S4, Theorem~4.1]{Hal50} for the description in terms of basic commutators and \cite[\S7, (7.4) and Theorem~7.5]{Cur71} for the functorial formulation.

One way to understand the Magnus--Witt theorem is to ask how much of the lower central series of a group can be recovered from its group ring.\footnote{By way of a modern gloss on this question, Bartholdi and Mikhailov describe the fundamental problem of combinatorial group theory as \cite[pp.~822--823]{BM23}: ``Given a group $G$ presented as a quotient of a free group, what can be said of quotients of $G$ itself?''  They single out ``those quotients produced by universal constructions'' and, in particular, the maximal nilpotent quotients.  The language is evidently retrospective since the language of universal properties appears only after the work of Hall, Magnus and Witt.  For example, Saunders Mac~Lane \cite[Chapter~III, Notes, p.~78]{Mac98} credits Pierre Samuel \cite[\S1]{Sam48} with the general formulation of the notion of a universal arrow in 1948, observing that many examples were already familiar.}  Consider the canonical inclusion $G\lhook\joinrel\longrightarrow\Z[G]^\times$ and write $I$ for the kernel of the augmentation $\Z[G]\to\Z$ sending every $g\in G$ to $1$.  The {\em dimension subgroups} are defined by
\[
 D_r(G)=\ker\big(G\longrightarrow(\Z[G]/I^r)^\times\big)
       =\{g\in G\mid g-1\in I^r\}.
\]
The identity
\[
 [g,h]-1=\big((g-1)(h-1)-(h-1)(g-1)\big)g^{-1}h^{-1}
\]
shows that $[D_i(G),D_j(G)]\subset D_{i+j}(G)$ and thus $\Gamma_rG\subset D_r(G)$.  Consequently, inclusion followed by $g\mapsto g-1$ gives homomorphisms of graded Lie rings
\[
 \operatorname{gr}_*G\longrightarrow
 \bigoplus_{r\geq1}D_r(G)/D_{r+1}(G)
 \lhook\joinrel\longrightarrow
 \operatorname{gr}_I\Z[G]:=\bigoplus_{r\geq0}I^r/I^{r+1},
\]
where the bracket on the right is the commutator in the associated graded ring.

The map $g\mapsto g-1$ identifies $G^{\mathrm{ab}}$ with $I/I^2$ (the inverse is induced by $\sum n_g g\mapsto\sum n_g\bar g$ on $I$).  Thus multiplication gives an epimorphism from the tensor algebra $T_*(G^{\mathrm{ab}})$ onto $\operatorname{gr}_I\Z[G]$.  For a free group $F$ on generators $x_i$, Magnus's expansion in noncommuting indeterminates \cite[pp.~262--263]{Mag35} gives an inverse on associated graded rings.\footnote{Chandler and Magnus \cite[pp.~145--147]{CM82} recount that, in reviewing Hall's paper for the {\em Zentralblatt}, Magnus was particularly struck by Hall's formula for collecting $(uv)^m$.  To show that the exponent of a commutator of weight $w$ could be taken to be an integer-valued polynomial in $m$ of degree at most $w$, Hall kept track of when each commutator arose and which others preceded it \cite[Theorem~3.1, pp.~63--73]{Hal34}.  Magnus viewed the formula as an approximation with a remainder term.  Expanding about the identity disposes of inverses by the geometric series.  If $uv$ has expansion $1+Z$, the analogous degree bound for the coefficients of monomials in $(1+Z)^m$ follows immediately from the binomial theorem.  After recalling Kenjiro Shoda's use of ideals and quotient rings to study automorphisms of finite abelian groups \cite{Sho28}, Magnus expressed the hope that the comparison of filtrations would simplify the deduction of some of Hall's results \cite[pp.~259--260]{Mag35}.  He later observed that his proof of the comparison itself used some of Hall's arguments and was ``keineswegs k\"urzer'' (by no means shorter), but that he nevertheless expected the comparison to be useful \cite[p.~113]{Mag37}.}  Indeed, if we set
\[
 x_i\longmapsto 1+X_i,\qquad x_i^{-1}\longmapsto 1-X_i+X_i^2-\cdots,
\]
then the term of degree $r$ in the expansion of $(x_{i_1}-1)\cdots(x_{i_r}-1)$ is $X_{i_1}\cdots X_{i_r}$.  Thus the composite
\[
 \mathcal L_*(F^{\mathrm{ab}})\longtwoheadrightarrow\operatorname{gr}_*F
 \longrightarrow\operatorname{gr}_I\Z[F]\cong T_*(F^{\mathrm{ab}})
\]
is the usual inclusion of the free Lie ring in the tensor algebra \cite[Satz~2 and \S5]{Wit37}.  In particular, the first arrow is an isomorphism and the second is injective.  Indeed, the kernel in degree $r$ of the second arrow is $(\Gamma_rF\cap D_{r+1}(F))/\Gamma_{r+1}F$.  Starting with $D_1(F)=F$, we obtain $D_r(F)=\Gamma_rF$ by induction \cite[Satz~III]{Mag37}, \cite[Satz~11]{Wit37}.\footnote{The comparison of these two filtrations is of some historical interest.  Already Magnus \cite[pp.~260, 265--266]{Mag35} speaks of {\em Dimensionsgruppen} and conjectures the equality for free groups.  For a quotient of a free group he takes the images of these subgroups \cite[p.~269]{Mag35}.  Of the conjecture that $D_r(G)=\Gamma_rG$ for arbitrary groups, Ted Hurley \cite[p.~294]{Hur02} writes, ``It has a tempestuous history and is notorious for the number of published incorrect proofs.''  Paul Cohn \cite[Theorems~6 and 7, pp.~306--308]{Coh52} claimed injectivity of the comparison with the group ring for all groups (cf.~\cite[p.~824]{BM23}).  Eliyahu Rips \cite{Rip72} exhibited a group of class three with $D_4(G)\ne1$.  Bartholdi and Mikhailov relate a variant of Rips's example to $\pi_4(S^2)=\Z/2$ \cite[\S\S1.3 and 9.1]{BM23}.  In fact, they show that every abelian group of bounded exponent embeds in some $D_r(G)/\Gamma_rG$ \cite[Theorem~A]{BM23}.}

These constructions make sense also in the combinatorial homotopy theory of Kan, so let us return to Kan's loop group $GX$ of a reduced simplicial set $X$.  We may apply the Magnus--Witt theorem in each simplicial degree of $GX$.  If $X$ is simply connected, filtering $GX$ by its lower central series gives Curtis's convergent spectral sequence\footnote{See \cite[\S18]{Kan58} for the freeness of Kan's construction, \cite{Cur63,Cur65} and \cite[Theorems~3.16, 7.2, 7.3 and 7.5]{Cur71}.  The fact that the connectivity of $\Gamma_r GX$ tends to infinity with $r$ accounts for convergence.}
\[
E^1_{r,q}=\pi_q\bigl(\mathcal L_r((GX)^{\mathrm{ab}})\bigr)
\Longrightarrow \pi_{q+1}(X).
\]
The groups on the first page depend only on the homology of $X$.\footnote{For example, if $X$ is a Moore space $M(A,m)$, $m\geq2$, the first page consists of the derived functors of the Lie powers in the sense of Albrecht Dold and Dieter Puppe \cite{DP61}, evaluated on $A$ placed in degree $m-1$.  Lawrence Breen and Mikhailov exploit precisely this observation to compute homotopy groups of Moore spaces and, in particular, of spheres \cite[\S11.1, especially (11-5)]{BM11}.  Derived functors of nonadditive functors had already appeared in quite classical computations.  The functors $\Omega$ and $R$ encountered by Samuel Eilenberg and Mac~Lane \cite{EM54} in computing the integral homology of Eilenberg--Mac~Lane spaces are the first left derived functors of the exterior and divided squares, respectively.  As Breen and Mikhailov point out \cite[p.~327 and \S2]{BM11}, higher analogues occur in the apparently unpublished Chicago theses of two of Mac~Lane's students, Ross Hamsher \cite{Ham73} and Gerald Decker \cite{Dec74}.  The cubic analogues of $\Omega$ and $R$, for example, reappear in Breen and Mikhailov's computation of the derived functors of the third Lie power \cite[Theorem~8.2]{BM11}.}

As Kan observed, a single commutator in his loop group yields a generator of $\pi_3(S^2)$: if $\sigma$ generates $(GS^2)_1$, then the class of $[s_1\sigma,s_0\sigma]$ generates $\pi_3(S^2)\cong\Z$ \cite[\S21, pp.~308--310]{Kan58} (cf.~\cite[Example~4.13]{Cur71}).  Curtis's spectral sequence \cite{Cur63,Cur65} provides a systematic way of studying the higher homotopy groups of $S^2$ by keeping track of the lengths of iterated commutators.  A variant of this construction led to the $\lambda$-algebra and, eventually, to Curtis and Mark Mahowald's calculations of the homotopy groups of $S^3$ at the prime $2$ \cite{CM89}.  Of course, the Hopf fibration identifies $\pi_i(S^3)$ with $\pi_i(S^2)$ for $i\geq3$.\footnote{David Rector \cite[\S2]{Rec66} filtered Kan's loop group by its lower $p$-central series.  Aldridge Bousfield, Curtis, Kan, Daniel Quillen, Rector and James Schlesinger \cite[\S\S2.2--2.6]{BCKQRS66} introduced the $\lambda$-algebra at the prime $2$ as the first page, with its differential, of the reindexed stable spectral sequence for the sphere spectrum.  For $S^n$, the corresponding unstable calculation gives a subcomplex $\Lambda(n)$ \cite[Theorems~7.11 and 7.12]{Cur71}.  Curtis, Paul Goerss, Mahowald and R.~James Milgram \cite[\S\S2 and 4]{CGMM87} used these subcomplexes to compute the unstable Adams $E_2$-terms for spheres.}  Morel analyzed a motivic analogue of Curtis's construction, leading to a preliminary study of the total $\aone$-derived functors of the Lie powers.\footnote{For a reduced, simply connected $\aone$-local space, Morel applies $\aone$-localization to the successive nilpotent quotients of Kan's loop group.  The Lie powers enter in the description of the successive fibers of the resulting tower \cite[\S\S3.1--3.2, especially (3.2) and Theorem~3.6]{Mor11}.}

Unfortunately, the hypothesis of simple connectivity already fails for the spheres $\Sigma\Gm[\wedge n]$, $n\geq1$, since their loop spaces have a nontrivial sheaf of connected components, namely $\FA(n)$. Nevertheless, Morel's computations, in conjunction with the intuition afforded by topological comparison (that is, complex realization, under which the spheres $\Sigma\Gm[\wedge n]$ become $S^{n+1}$), suggest that the combinatorial group theory described above might still serve to organize our analysis. Indeed, since $\FA(1)$ is a nonabelian central extension of $\Gm$ by $\KMW_2$, while $\FA(2)$ is abelian, these two ``free'' sheaves of groups are nilpotent of classes $2$ and $1$, respectively. Is there any reason to expect that the lower central series of $\FA(n)$ might terminate for $n\geq3$?

Consider the analogous question in classical homotopy theory.  Milnor's simplicial group model of $\Omega S^{n+1}$ is free in each degree \cite{Mil72}.  To ask how long iterated commutators can persist up to homotopy is to ask about homotopy nilpotency in the sense of Israel Berstein and Tudor Ganea \cite{BG61}.  For a loop space $Y$, the nilpotency class $\operatorname{nil}Y$ is the least $c\geq0$, if one exists, for which the $(c+1)$-fold iterated commutator map $Y^{c+1}\to Y$ is null-homotopic \cite[Definition~1.7]{BG61}.  For a loop space $\Omega X$, the nilpotency class is bounded below by the length of the longest nonvanishing iterated Whitehead product in $\pi_*(X)$ \cite[Theorem 4.6]{BG61} and, if $X$ is a simply connected CW complex, above by the number of its nonvanishing homotopy groups \cite[Corollary 4.12]{BG61}.  For spheres, Victor Snaith showed that
\[
 \operatorname{nil}\Omega S^{2m+1}\leq2\quad(m\geq0),\qquad
 \operatorname{nil}\Omega S^{2m}\leq3\quad(m\geq1),
\]
that $\operatorname{nil}\Omega S^q=1$ if and only if $q=1$, $3$ or $7$, and that $\operatorname{nil}\Omega S^2=2$ \cite[Corollary 2.4]{Sna76}; the bound for even spheres was previously known to Michael Barratt, Berstein and Ganea (see the introduction to \cite{Sna76}).

Thus the values of $\operatorname{nil}\Omega S^2$ and $\operatorname{nil}\Omega S^3$ agree precisely with the nilpotence classes of $\FA(1)$ and $\FA(2)$, respectively.  To see why this comparison might be useful, observe that a null-homotopy of an iterated commutator map gives a commutator identity on passing to connected components.  For $n\geq1$ this observation is vacuous for $\Omega S^{n+1}$, which is connected.  For $\Omega\Sigma\Gm[\wedge n]$, however, such a null-homotopy would already impose a relation in $\FA(n)$.  We therefore ask whether one can see directly from our presentations that $\FA(n)$ is nilpotent and, if so, how often its nilpotence class agrees with $\operatorname{nil}\Omega S^{n+1}$.

To describe the lower central series, we begin with the $\aone$-Hurewicz map.\footnote{For a pointed $\aone$-connected space $X$ over a perfect field, Morel \cite[Theorem~6.35 and Remark~6.36]{Mor12} characterizes the Hurewicz map in degree one as the universal morphism from $\piaone(X)$ to a strictly $\aone$-invariant sheaf of abelian groups.}  For $n\geq2$ we write
\[
\begin{aligned}
 x(u_1,\ldots,u_n)&\longmapsto[u_1]\cdots[u_n]\\
 h\colon\FA(n)&\longrightarrow\mathbf H_1^{\aone}(\Sigma\Gm[\wedge n])\cong\KMW_n.
\end{aligned}
\]
Over a perfect field the identification of the target follows from suspension and the universal property of Milnor--Witt $K$-theory \cite[Theorems~3.37 and 6.40]{Mor12}.  The general case follows by base change from the prime field.  Under $h$, the multiplication defects of the universal symbols account for the multiples of $\eta$.  Indeed, if $\mathbf u=(u_1,\ldots,u_{n-1})$, then
\[
 h\bigl(x(ab,\mathbf u)x(a,\mathbf u)^{-1}x(b,\mathbf u)^{-1}\bigr)=\eta[a][b][u_1]\cdots[u_{n-1}].
\]
Since this defect is trivial whenever any of its $n+1$ arguments is $1$, it even defines a section of the $(n+1)$-fold contraction of $\FA(n)$ whose image under the contracted Hurewicz map is $\eta\in K_{-1}^{\mathrm{MW}}(k)$ (see Section~\ref{sec:contractions}).  Thus the universal symbols and their multiplication defects account for all of $\KMW_n$, and we will show that $h$ identifies the ordinary abelianization of $\FA(n)$ with $\KMW_n$.\footnote{That the Hurewicz map should be an epimorphism of Nisnevich sheaves is by no means obvious, though in the case at hand we can check surjectivity directly.  In joint work with Bachmann and Hopkins on the Whitehead theorem, we established surjectivity assuming that $\piaone(X)$ is very strongly $\aone$-invariant \cite[Definition~2.6, Lemma~4.1 and Remark~4.2]{ABH24}.  The kernel, i.e., the $\aone$-commutator subsheaf, was again strongly $\aone$-invariant, but we did not know whether it was very strongly $\aone$-invariant.  For precisely this reason we restricted our definition of the $\aone$-lower central series to locally nilpotent sheaves of groups \cite[Construction~4.9 and Definition~4.10]{ABH24}.  Thor Wittich \cite[Theorem~2.3 and Corollary~2.4]{Wit26} and Peng Du \cite[Theorem~3.5]{Du26} have recently proved surjectivity over any perfect field.  Du also shows that over such a field every strongly $\aone$-invariant sheaf of groups is very strongly $\aone$-invariant and extends the construction of the $\aone$-lower central series to all strongly $\aone$-invariant sheaves of groups \cite[Theorem~4.5 and Proposition~4.12]{Du26}.  It was the lack of such a construction {\em a priori} that led us to study the ordinary lower central series of the groups given by our presentations.}

In fact, we will show that all the terms of the ordinary lower central series of $\FA(n)$ are strongly $\aone$-invariant and the successive quotients are strictly $\aone$-invariant.  Consequently, the $\aone$-lower central series and the ordinary lower central series coincide in this case.  What remains is to describe the successive quotients, and for guidance we return to the Magnus--Witt theorem.  We ask what part of this theorem survives for $\FA(n)$, in other words, which relations among commutators modulo those of higher weight are accounted for by the relations in the abelianization and the Lie identities.  To formulate the comparison for sheaves, let $\mathbf{A}$ be a strictly $\aone$-invariant sheaf of abelian groups.  Write $\LieA_r(\mathbf{A})$ for the universal strictly $\aone$-invariant sheaf receiving a homomorphism from the Nisnevich sheaf associated with $U\mapsto\mathcal L_r(\mathbf{A}(U))$.  Thus $\LieA_1(\mathbf{A})=\mathbf{A}$ and $\LieA_2(\mathbf{A})$ is the strictly $\aone$-invariant exterior square of $\mathbf{A}$.

\begin{remark}\label{rem:lie-power-comparison}
In degree zero, Morel's construction admits a natural comparison map
\[
 \boldsymbol\pi_0^{\aone}(\mathcal L_r(\mathbf{A}))\longrightarrow\LieA_r(\mathbf{A}).
\]
This map, however, typically fails to be an isomorphism.  For example, if $\mathbf{A}=\KMW_n$ with $n\geq1$, it has nontrivial kernel for every $r\geq2$ (see Proposition~\ref{prop:lie-power-comparison}).
\end{remark}

Thus we are led to consider the Lie powers of Milnor--Witt $K$-theory.\footnote{It is amusing that we should encounter here two of Witt's interests.  His papers on quadratic forms \cite{Wit37quad} and Lie rings \cite{Wit37} appeared in successive volumes of {\em Crelle's Journal} in 1937.}  Iterated commutators give comparison maps
\begin{equation}\label{eq:intro-lie-comparison}
 \LieA_r(\KMW_n)\longtwoheadrightarrow\operatorname{gr}_r\FA(n)
 \qquad (r\geq1).
\end{equation}
In degree one this is the inverse of the isomorphism induced by $h$.  In degree two, two universal symbols with the same last $n-2$ entries commute.  For $n=2$ the comparison map therefore kills the entire Lie square.  In characteristic two and for $n\geq3$, however, we recover the precise analogue of the Magnus--Witt theorem.

Our main structural results show that the lower central series of $\FA(n)$ does terminate.  Although $\FA(n)$ is free among strongly $\aone$-invariant sheaves of groups, it is nilpotent for every $n\geq1$.  Before stating the results, we fix some terminology.  Recall that a strongly $\aone$-invariant sheaf of groups is called $\aone$-nilpotent if it admits a finite central series whose successive quotients are strictly $\aone$-invariant sheaves of abelian groups.  We write $\I^m$ for the unramified sheaf associated with the $m$th power of the fundamental ideal of the Witt ring; multiplication by $\eta$ identifies it with the kernel of the projection $\KMW_{m-1}\to\KM_{m-1}$ from Milnor--Witt to Milnor $K$-theory (see the conventions at the end of this introduction).  In odd degrees, commutators can also be detected by Milnor--Witt $K$-theory itself.  Indeed, the sheaf $\KMW_n\times\KMW_{2n}$ with multiplication $(a,u)(b,v)=(a+b,u+v+ab)$ is a central extension of $\KMW_n$ by $\KMW_{2n}$, and sending $x(u_1,\ldots,u_n)$ to $([u_1]\cdots[u_n],0)$ defines a homomorphism from $\FA(n)$ to this extension.  If $n$ is odd, the commutator of $(a,0)$ and $(b,0)$ is $(0,ab-ba)=(0,\mathfrak h\,ab)$, so this homomorphism induces an epimorphism $\kappa_n$ from $\operatorname{gr}_2\FA(n)$ onto the image $\mathfrak h\KMW_{2n}$ of multiplication by $\mathfrak h$, which projection identifies with $2\KM_{2n}$ (see Proposition~\ref{prop:odd-commutator-kernel}).

\begin{theorem}[Even degrees]\label{thm:intro-central-series-even}
If $k$ is a field and $n\geq2$ is even, then the following hold.
\begin{enumerate}
\item The Hurewicz map induces an isomorphism $\operatorname{gr}_1\FA(n)\cong\KMW_n$.  For $n=2$ the map $h$ itself is an isomorphism.  For $n\geq4$ the sheaf $\FA(n)$ is $\aone$-nilpotent of class exactly two (see Theorem~\ref{thm:comparison} and Corollary~\ref{cor:witt-nonvanishing}).

\item The comparison \eqref{eq:intro-lie-comparison} is an isomorphism for $r\ne2$, and $\LieA_r(\KMW_n)=0$ for $r\geq3$.  If $k$ has characteristic two and $n\geq4$, then \eqref{eq:intro-lie-comparison} is an isomorphism in every degree (see Corollary~\ref{cor:char-two-magnus-witt}).

\item The commutator subgroup-sheaf is central, strictly $\aone$-invariant and killed by two (see Theorem~\ref{thm:commutator-subgroup}(1)).  The commutator of two universal symbols induces an isomorphism
\[
 \frac{\KMW_{2n}}{2\KMW_{2n}+\rho^{n-2}\KMW_{n+2}}
 \longxrightarrow{\ \sim\ }\operatorname{gr}_2\FA(n)=\Gamma_2\FA(n)
\]
(see Theorem~\ref{thm:second-quotient} for $n\geq4$ and Example~\ref{ex:lie-square-n-two} for $n=2$).  
\item In characteristic two and for $n\geq4$ the map of the previous point induces an isomorphism (see Theorem~\ref{thm:second-quotient})
\[
 \I^{2n}\cong\KMW_{2n}/2\longxrightarrow{\ \sim\ }\Gamma_2\FA(n).
\]
\end{enumerate}
\end{theorem}

\begin{theorem}[Odd degrees]\label{thm:intro-central-series-odd}
If $k$ is a field and $n\geq3$ is odd, then the following hold.
\begin{enumerate}
\item The Hurewicz map induces an isomorphism $\operatorname{gr}_1\FA(n)\cong\KMW_n$.  The sheaf $\FA(n)$ is $\aone$-nilpotent of class exactly three.  Its commutator subgroup-sheaf is abelian and strictly $\aone$-invariant, and all the lower central quotients of $\FA(n)$ are strictly $\aone$-invariant (see Theorems~\ref{thm:comparison}, \ref{thm:commutator-subgroup}(1) and~\ref{thm:triple-isomorphism} and Corollary~\ref{cor:realization-sharpness}).

\item The comparison \eqref{eq:intro-lie-comparison} is an isomorphism for $r\ne2$, and $\LieA_r(\KMW_n)=0$ for $r\geq4$.  If $k$ has characteristic two, then \eqref{eq:intro-lie-comparison} is an isomorphism in every degree (see Corollary~\ref{cor:char-two-magnus-witt}).

\item The right-nested commutator of the three consecutive $n$-tuples in a pure Milnor--Witt symbol induces an isomorphism
\[
 \KM_{3n}/3\longxrightarrow{\ \sim\ }\operatorname{gr}_3\FA(n)=\Gamma_3\FA(n).
\]
The resulting identification $\LieA_3(\KMW_n)\cong\KM_{3n}/3$ sends $[x,[y,z]]$ to $\bar x\,\bar y\,\bar z$, where bars denote projection to Milnor $K$-theory modulo three (see Theorem~\ref{thm:triple-isomorphism} and Proposition~\ref{cor:triple-milnor-factorization}).

\item The commutator of two universal symbols induces an isomorphism
\[
 \frac{\KMW_{2n}}{\eta\rho\,\KMW_{2n}+\rho^{n-2}\KMW_{n+2}}
 \longxrightarrow{\ \sim\ }\operatorname{gr}_2\FA(n)
\]
(see Theorem~\ref{thm:second-quotient}).  Under this identification the epimorphism $\kappa_n$ onto $\mathfrak h\KMW_{2n}\cong2\KM_{2n}$ is induced by multiplication by $\mathfrak h$.  Its kernel is nonzero and killed by two.  The Whitehead square gives a canonical section of $\Gamma_2\FA(n)\to\operatorname{gr}_2\FA(n)$ under which this kernel lifts to a central subsheaf of $\FA(n)$ (see Propositions~\ref{prop:odd-commutator-kernel} and~\ref{prop:odd-whitehead-image}, Corollaries~\ref{cor:central-witt} and~\ref{cor:witt-nonvanishing}).

For $n=3$ this specializes to the following calculation (see Corollary~\ref{thm:p-three}).
\[
 \KMW_6/\rho\KMW_5\longxrightarrow{\ \sim\ }\operatorname{gr}_2\FA(3),
 \qquad \ker(\kappa_3)\cong\I^7/2\I^6.
\]
\item In characteristic two, for every odd $n\geq3$ we have $\KMW_{2n}\cong\operatorname{gr}_2\FA(n)$ and $\ker(\kappa_n)\cong\I^{2n+1}$ (see Theorem~\ref{thm:second-quotient}).
\end{enumerate}
\end{theorem}

Taking into account Morel's computations for $n=1$ and $2$, the nilpotence class of $\FA(n)$ agrees with $\operatorname{nil}\Omega S^{n+1}$ for every $n\geq1$ except $n=6$ (see Remark~\ref{rem:intro-second-quotient}).  In this sense, the classical homotopy nilpotency of loop spaces of spheres is reflected on the sheaf of connected components of $\Omega\Sigma\Gm[\wedge n]$.  However, nilpotence arises in quite a different way.  The classical bounds for $\operatorname{nil}\Omega S^{n+1}$ are homotopy-theoretic: Snaith's argument combines the James splitting with the vanishing of certain iterated Whitehead products \cite{Sna76}.  Our bounds, by contrast, have no homotopy-theoretic input beyond the two-variable relations, and in particular the abelianness of $\FA(2)$.  These relations show that certain permutations of the entries of a pointed word do not change its value, and commutator calculus with these coordinate symmetries already bounds the nilpotence class of the presented groups over every field (see Section~\ref{sec:whitehead-central}).  The bounds are a priori, in the sense that they are established before we know that the presented sheaf is strongly $\aone$-invariant, and they are indispensable for the rest of the argument: Gersten injectivity, $\aone$-invariance and strong $\aone$-invariance are all established one lower central quotient at a time, which is possible only because the lower central series is known in advance to be finite (see the outline of the proof below).

\begin{remark}\label{rem:intro-second-quotient}
The second lower central quotient admits an explicit description.  Part of it is the motivic counterpart of the classical Whitehead square $[\iota_{n+1},\iota_{n+1}]$, with matching torsion.\footnote{The order of the Whitehead square $[\iota_m,\iota_m]\in\pi_{2m-1}(S^m)$ has a long history.  By the EHP sequence, it generates the kernel of the suspension $\pi_{2m-1}(S^m)\to\pi_{2m}(S^{m+1})$ (see \cite{Tod62}).  If $m$ is even, its Hopf invariant is $\pm2$ \cite{Whi50}, so it has infinite order.  If $m$ is odd, graded commutativity of the Whitehead product gives $2[\iota_m,\iota_m]=0$, and $[\iota_m,\iota_m]=0$ precisely when $S^m$ is an $H$-space.  Since the vanishing of $[\iota_{m},\iota_{m}]$ is also equivalent to the existence of an element of Hopf invariant one in $\pi_{2m+1}(S^{m+1})$, J.~Frank Adams's theorem shows that the Whitehead square vanishes only for $m=1,3,7$ \cite{Ada60}, and so has order exactly two for all other odd $m$.  The finer question of divisibility leads to the Kervaire invariant problem.  For $m=2^{j+1}-1$, Barratt, John Jones and Mahowald showed that $[\iota_m,\iota_m]$ is divisible by two if and only if there is an element $\theta_j\in\pi^s_{2^{j+1}-2}$ of Kervaire invariant one and order two \cite{BJM87}.  By the work of Michael Hill, Michael Hopkins and Douglas Ravenel, no element of Kervaire invariant one exists for $j\geq7$ \cite{HHR16}, while Weinan Lin, Guozhen Wang and Zhouli Xu have recently established the existence of $\theta_6$ \cite{LWX24}.  At the prime three, the analogous role is played by the triple Whitehead product $[\iota_m,[\iota_m,\iota_m]]$ for even $m$, whose divisibility by three is discussed in Section~\ref{sec:third-term}.}  If $n$ is even, then $S^{n+1}$ is an odd-dimensional sphere, its Whitehead square has order at most two, and $\Gamma_2\FA(n)$ is killed by two.  If $n$ is odd, then the Whitehead square on the even-dimensional sphere $S^{n+1}$ has infinite order and Hopf invariant $\pm2$; correspondingly, the composite of the commutator epimorphism with $\kappa_n$ is multiplication by $\mathfrak h$, which has rank two, and after inverting two the second quotient is identified with $\mathfrak h\KMW_{2n}$.  Powers of the fundamental ideal of the Witt ring also enter the description of the second quotient.  Indeed, in characteristic two, $\Gamma_2\FA(n)\cong\I^{2n}$ for even $n\geq4$ and $\ker(\kappa_n)\cong\I^{2n+1}$ for odd $n\geq3$, while $\ker(\kappa_3)\cong\I^7/2\I^6$ over every field.  This quadratic part need not vanish even when the classical Whitehead square does.  For $n=6$, the classical Whitehead square $[\iota_7,\iota_7]$ vanishes since $S^7$ is an $H$-space (see Remark~\ref{rem:realization-n-six}).  Nevertheless, $\FA(6)$ is nonabelian over every field (see also \cite[Theorem~2.5]{Du26b}); motivically, $n=6$ is not exceptional.  After one contraction, a commutator of two universal symbols can be detected by a $(2n-1)$-fold, here eleven-fold, Pfister form (see Proposition~\ref{prop:contracted-witt-projection}).
\end{remark}

\begin{remark}
That the comparison \eqref{eq:intro-lie-comparison} is an isomorphism in degree three for odd $n\geq3$ is not obvious.  One might a priori expect additional relations in degree two to give rise to further relations in degree three by bracketing with elements of degree one.  However, the kernel of the comparison in degree two is annihilated by $2$ (see Theorem~\ref{thm:commutator-subgroup}(2)), while the third Lie power is annihilated by $3$, so all such brackets vanish.  The point of the injectivity assertion in Theorem~\ref{thm:intro-central-series-odd} is that there are no independent relations in degree three either.  Thus the kernel of the comparison of graded Lie rings is central and concentrated in degree two.
\end{remark}

\begin{remark}\label{rem:tensor-comparison}
As we did above for a free group, one can try to recover the relations among commutators in $\FA(n)$ by computing in the tensor algebra of its abelianization.  Morel suggested this comparison to us.  To see the connection with the group ring, suppose for simplicity that $k$ is perfect.  The $\aone$-group ring of a sheaf of groups $G$ is $\Z_{\aone}[G]:=\mathbf H_0^{\aone}(G)$, with multiplication induced by that of $G$.  Its underlying abelian sheaf is the free strictly $\aone$-invariant sheaf on the underlying sheaf of sets of $G$ \cite[Lemma~3.3]{Aso13}, and we have a canonical homomorphism
\[
 G\longrightarrow\Z_{\aone}[G]^\times.
\]
For $G=\FA(n)$, $n\geq2$, we have already encountered the Magnus substitution truncated in degree two.  Indeed, in the tensor algebra of $\KMW_n$ modulo terms of degree at least three, the units $1+a+u$, with $a$ of degree one and $u$ of degree two, multiply according to the rule $(a,u)(b,v)=(a+b,u+v+ab)$ used above.  Sending $x(\mathbf u)$ to $1+[u_1]\cdots[u_n]$ therefore gives a homomorphism to these units, hence a ring homomorphism from $\Z_{\aone}[\FA(n)]$ to the truncated tensor algebra.

For $r\geq1$, multiplication identifies $(\KMW_n)^{\otimes r}$ with $\KMW_{rn}$ in strictly $\aone$-invariant sheaves (see the proof of Proposition~\ref{cor:triple-milnor-factorization}).  Thus in the tensor algebra the commutator of two elements $x,y$ of degree one is
\[
 xy-yx=(1-\epsilon^{n^2})xy=
 \begin{cases}
  0 & n\text{ even},\\
  \mathfrak h xy & n\text{ odd}.
 \end{cases}
\]
Since $\epsilon^2=1$, $\epsilon^{n^2}=\epsilon^n$; we keep the exponent $n^2$ because it records the sign incurred by exchanging two blocks of $n$ entries.  Every triple commutator of such elements vanishes, since elements of tensor degree two commute with those of degree one.

For $n=1$ this calculation recovers precisely the commutator subgroup-sheaf of $\FA(1)$ (see Corollary~\ref{cor:degree-one-commutators}), and $\FA(2)$ is abelian.  For $n\geq3$ the tensor algebra imposes additional relations.  By Theorems~\ref{thm:intro-central-series-even} and~\ref{thm:intro-central-series-odd} the map taking brackets to commutators in the tensor algebra factors as
\[
 \LieA_r(\KMW_n)\longtwoheadrightarrow\operatorname{gr}_r\FA(n)
 \longrightarrow\KMW_{rn}.
\]
For even $n$ the second arrow kills the entire second lower central quotient.  For odd $n$ it kills $\ker(\kappa_n)$ in the second quotient and all of $\KM_{3n}/3$ in the third.  In characteristic two this happens even though \eqref{eq:intro-lie-comparison} is an isomorphism in every degree.

For odd $n\geq3$ we thus obtain a central extension of graded Lie rings
\[
 0\longrightarrow\ker(\kappa_n)\oplus\KM_{3n}/3
 \longrightarrow\operatorname{gr}_*\FA(n)
 \longrightarrow\KMW_n\oplus 2\KM_{2n}\longrightarrow0,
\]
where the quotient is the Lie subring generated by $\KMW_n$ in its tensor algebra.  Its only nonzero bracket is $[x,y]=\mathfrak h xy$ for $x,y$ of degree one, viewed in $2\KM_{2n}\cong\mathfrak h\KMW_{2n}$.  The extension is central, since the bracket of $\KMW_n$ with $\ker(\kappa_n)$ is killed by two and takes values in $\KM_{3n}/3$, so it vanishes.  On dividing out by $\ker(\kappa_n)$, the bracket of elements of degrees one and two is given by
\[
 {[x,u]}=\tfrac12\,\bar x\,\bar u\in\KM_{3n}/3,\qquad
 x\in\KMW_n,\quad u\in 2\KM_{2n},
\]
where bars denote reduction to Milnor $K$-theory modulo three.  To see this, observe that if $u$ is the image of $[y,z]$, then $\bar u=2\bar y\,\bar z$, while $[x,[y,z]]=\bar x\,\bar y\,\bar z$ by Theorem~\ref{thm:intro-central-series-odd}(3).  In particular, the extension does not split, since all triple brackets vanish in the quotient but not in $\operatorname{gr}_*\FA(n)$.
\end{remark}

\subsubsection*{The third term and the norm residue isomorphism}
The norm residue isomorphism plays a striking role in the identification $\Gamma_3\FA(n)\cong\KM_{3n}/3$ for odd $n\geq3$ (see also \cite[Theorem~A]{Du26b}).  This identification has two halves of a very different nature.  The epimorphism $\KM_{3n}/3\to\Gamma_3\FA(n)$ is formal: by the universal property of Milnor--Witt $K$-theory, the Jacobi identity and skew-symmetry force $\LieA_3(\KMW_n)\cong\KM_{3n}/3$, and the third Lie power surjects onto the third lower central quotient.  Injectivity is another matter entirely.  It asserts that, for every finitely generated extension $F/k$, every nonzero element of $\KM_{3n}(F)/3$ gives a nontrivial product of triple commutators of universal symbols in $\FA(n)(F)$.  To prove this, we must detect every nonzero element of $\KM_{3n}(F)/3$ by an invariant of $\FA(n)$, and the only invariants of Milnor $K$-theory modulo three with this property that we know are provided by theorems of Bloch--Kato type.

This is how we proceed, in every characteristic.  If $F$ has characteristic three, a group of nilpotence class three built from differential forms receives a homomorphism from the presented group, and the composite of the triple commutator with this homomorphism is twice the differential symbol $\KM_{3n}(F)/3\to\Omega^{3n}_F$, which is injective by the Bloch--Gabber--Kato theorem \cite[Theorem~2.1]{BK86} (see Section~\ref{sec:characteristic-three}).  If $F$ has characteristic different from three, continuous \'etale realization sends the triple commutator of an element $x$ to the Galois symbol of $x$ multiplied by the triple Whitehead product.  The norm residue isomorphism of Voevodsky and Markus Rost \cite{Voe11,Ros02} shows that the Galois symbol is injective, and it also controls the classes that could kill this product on passage to homotopy fixed points (see Section~\ref{sec:third-term}).  Thus, in every characteristic, triple commutators in $\FA(n)$ are detected by the relevant mod-$3$ incarnation of the Bloch--Kato conjecture, the Voevodsky--Rost theorem away from three and the Bloch--Gabber--Kato theorem at three.  We do not know whether injectivity of $\KM_{3n}/3\to\Gamma_3\FA(n)$ can be established without these theorems.

The identification of $\Gamma_3\FA(n)$ also brings together two rather different phenomena.  On the one hand, the triple commutator is the motivic counterpart of the triple Whitehead product $[\iota,[\iota,\iota]]$ on an even-dimensional sphere, and this product is nonzero of order exactly $3$ because there are no elements of mod-$3$ Hopf invariant one beyond the first.  On the other hand, over a field $F$ of characteristic different from three, the norm residue isomorphism identifies $\KM_{3n}(F)/3$ with $H^{3n}(F,\mu_3^{\otimes 3n})$.  To a nonzero pure symbol of length $3n$ Rost associates a norm variety, which is a $\nu_{3n-1}$-variety.  Thus, while the order of the triple Whitehead product is independent of $n$, the cohomological degree in which we detect triple commutators over $F$ grows with $n$.  This has a rather concrete consequence for groups of sections.  If such a field $F$ has $\operatorname{cd}_3F<3n$, for example a number field, then $\Gamma_3\FA(n)(F)=0$, so the group $\FA(n)(F)$ has nilpotence class at most two, even though the sheaf $\FA(n)$ has class exactly three.

\subsubsection*{Endomorphisms of motivic spheres}
We can now return to the Brouwer degree.  For $r\geq2$, Morel's computation shows that the degree is the whole answer: pointed endomorphisms of $\Sigma^r\Gm[\wedge n]$ are classified by $GW(k)$.  For $r = 1$, this is not true in general.  The kernel of the degree map is the $n$-fold contraction of the commutator subgroup-sheaf evaluated at $k$.  Thus the calculations of Theorems~\ref{thm:intro-central-series-even} and~\ref{thm:intro-central-series-odd} give the following description.

\begin{theorem}[Endomorphisms of motivic spheres; see Theorem~\ref{thm:maps-between-spheres}]\label{thm:intro-endomorphisms}
If $k$ is a field and $n\geq3$, then, with the group law coming from suspension of the source, there is a canonical decomposition
\[
\begin{aligned}
 &[\Sigma\Gm[\wedge n],\Sigma\Gm[\wedge n]]_{\aone,*}\\
 &\qquad\cong GW(k)\oplus
 \begin{cases}
 \displaystyle\frac{K^{\mathrm{MW}}_n(k)}{2K^{\mathrm{MW}}_n(k)+\rho^{n-2}K^{\mathrm{MW}}_2(k)}&n\text{ even},\\[1.2em]
 \displaystyle\frac{K^{\mathrm{MW}}_n(k)}{\eta\rho K^{\mathrm{MW}}_n(k)+\rho^{n-2}K^{\mathrm{MW}}_2(k)}\oplus K^{\mathrm M}_{2n}(k)/3&n\text{ odd}.
 \end{cases}
\end{aligned}
\]
Projection to $GW(k)$ is the degree of the suspension.  The Whitehead square contributes the displayed quotient of $K^{\mathrm{MW}}_n(k)$ and, for odd $n$, the triple Whitehead product contributes $K^{\mathrm M}_{2n}(k)/3$.
\end{theorem}

We prove this in Section~\ref{sec:contractions}, where we describe more generally the pointed maps $\Sigma\Gm[\wedge q]\to\Sigma\Gm[\wedge n]$ for all $q\geq1$ (see Theorem~\ref{thm:maps-between-spheres} and Corollary~\ref{cor:small-contractions}; compare \cite[Theorem~4.9]{Du26b}).  For $n=3$, since $\eta\rho K^{\mathrm{MW}}_3(k)\subset\rho K^{\mathrm{MW}}_2(k)$, the theorem reads
\[
 [\Sigma\Gm[\wedge 3],\Sigma\Gm[\wedge 3]]_{\aone,*}\cong GW(k)\oplus\frac{K^{\mathrm{MW}}_3(k)}{\rho K^{\mathrm{MW}}_2(k)}\oplus K^{\mathrm M}_6(k)/3,
\]
so all three lower central quotients of $\FA(3)$ appear in the endomorphisms of a single motivic sphere.

Theorem~\ref{thm:intro-endomorphisms} describes only the additive structure, and composition is more subtle.  Postcomposition is additive for the group law coming from suspension of the source, but the other distributive law can fail.  This is a classical feature of composition products in homotopy theory, but here it is visible already among self-maps of a single sphere.  For even $n$ the pointed endomorphisms of $\Sigma\Gm[\wedge n]$ form a ring, namely a split square-zero extension of $GW(k)$ that need not be commutative.  For odd $n$ they form only a near-ring, which is a ring precisely when the summand contributed by the Whitehead square is killed by two; this fails, for example, over $\mathbb C(t_1,\ldots,t_n)$ (see Proposition~\ref{prop:composition-endomorphisms}).

Composition also leads back to the central extensions with which we began.  For odd $n\geq3$, the pointed self-equivalences of $\Sigma\Gm[\wedge n]$ of Brouwer degree $1\in GW(k)$ form a group, and this group is a central extension of the summand contributed by the Whitehead square by the summand $K^{\mathrm M}_{2n}(k)/3$ contributed by the triple Whitehead product.  Its factor set is multiplication in Milnor $K$-theory modulo three, which has the same shape as the cocycle $ab$ of the truncated Magnus substitution defining $\kappa_n$, and its commutator subgroup is precisely $K^{\mathrm M}_{2n}(k)/3=(\Gamma_3\FA(n))_{-n}(k)$ (see Corollary~\ref{cor:degree-one-equivalences}).  Thus, although the endomorphisms form an abelian group under addition (see Theorem~\ref{thm:intro-endomorphisms}), part of the nonabelian structure of $\FA(n)$ lost on contraction reappears under composition: the third lower central subgroup returns as a group of commutators.  Over $\mathbb C(t_1,\ldots,t_{2n})$, for instance, the group of degree-one self-equivalences is nonabelian.

\subsubsection*{Outline of the proof}
Before describing the argument, we point out that it has a rather different flavor from Morel's treatment of the cases $n=1$ and $n=2$, where geometry does most of the work: as recalled above, $\FA(2)$ is abelian because $\A^2\setminus0\simeq\mathrm{SL}_2$ is an $H$-group, and $\FA(1)=\piaone(\mathbb P^1)$ is analyzed through an explicit $\aone$-covering.  For $n\geq3$, we saw no compelling reason to believe that a comparably useful geometric model should exist.  Indeed, it had been conjectured that $\Sigma\Gm[\wedge n]$ does not even have the motivic homotopy type of a smooth scheme \cite[Conjecture 2.3.3]{ADF17}.  This belief, now known to be false (see Question~\ref{qu:intro-smooth-model} and footnote~\ref{fn:questions-status}), was important for the form of the proof.  Without a model to work with, we use commutator calculus and collection of words to show that the relations obtained from geometry suffice.  Indeed, once the sheaf defined by the presentation is strongly $\aone$-invariant, the universal property gives an inverse to the comparison map.

\smallskip\noindent\emph{Nilpotence over fields.}  Starting from the two-variable relations explained above, we first work over a perfect field of characteristic different from $2$.  The relations show that permuting the entries of a pointed word evenly, or replacing all but one occurrence of a repeated entry by $-1$, does not change its value.  These coordinate symmetries kill sufficiently long commutators of finitely many symbols, and the Jacobi identity in the associated graded Lie ring then makes the resulting nilpotence bounds uniform, giving $\Gamma_3P_n(F)=1$ for even $n$ and $\Gamma_4P_n(F)=1$ for odd $n$ over a field $F$ (see Section~\ref{sec:whitehead-central}).

\smallskip\noindent\emph{From fields to sheaves.}  We next attack the globalization problem, i.e., the passage from sections over fields to sheaves.  The argument giving the nilpotence bounds for $P_n$ over fields when $n\geq2$ applies also to henselizations of local rings of smooth schemes over such a field.  Over these rings we again obtain epimorphisms from the corresponding groups of Milnor--Witt symbols onto the lower central quotients (see Lemma~\ref{lem:formal-local-presentation}).  We then establish Gersten injectivity, i.e., injectivity of sections over henselian local rings into sections over their fraction fields, one lower central quotient at a time, which suffices because the lower central series is finite, and we analyze sections over the affine line by induction on the degrees of the polynomials appearing in a word, where the bounds over fields guarantee that the collection of words terminates.  Together, these yield $\aone$-invariance after Nisnevich sheafification.

When the residue field is finite, the local analysis starts with the identification of ordinary Milnor $K_2$ with Quillen $K_2$ for commutative local rings in which $2$ is invertible, a consequence of Manfred Kolster's presentation \cite[Corollary 3.3]{Kol85}.  Using this comparison, we prove that ordinary Milnor $K$-theory agrees with Moritz Kerz's improved Milnor $K$-theory for henselian local rings of odd prime characteristic with finite residue field, without any bound on the size of the residue field; see Appendix~\ref{sec:local-milnor}.

\smallskip\noindent\emph{Strong invariance and generation.}  We then descend through the (finite) lower central series to prove strong invariance.  Suppose the next term of the lower central series is already known to be strongly $\aone$-invariant (we begin with the trivial final term).  The current term inherits $\aone$-invariance.  A torsor argument, comparing lifts of a section of the quotient over $U\times\aone$ with lifts of its restriction to $U$, shows that the quotient is $\aone$-invariant as well.

It remains to show that this quotient, which is a sheaf of abelian groups, is strictly $\aone$-invariant, and here Milnor--Witt $K$-theory enters.  Viewed as a function of its $ni$ entries, the right-nested commutator $[x(\mathbf u_1),[x(\mathbf u_2),[\ldots,x(\mathbf u_i)]\cdots]]$ of $i$ universal symbols satisfies, over fields, the defining relations of Milnor--Witt $K$-theory, with its successive multiplication defects playing the role of multiplication by $\eta$.  Since the quotient is $\aone$-invariant, its sections over a smooth integral scheme are determined by their restrictions to the generic point.  Thus the factorization over fields gives an epimorphism of sheaves from $\KMW_{ni}$ onto the $i$th lower central quotient (see Proposition~\ref{prop:formal-comparison-criterion}).  The quotient is therefore both $\aone$-invariant and a quotient of a strictly $\aone$-invariant sheaf, and such a quotient is again strictly $\aone$-invariant \cite[Proposition 2.8]{ABH24}.  Closure under extensions then shows that the current term is strongly $\aone$-invariant, which completes the induction.

In fact, this argument applies to any $\aone$-invariant quotient of $a_{\Nis}P_n$, in particular to the subgroup sheaf of $\FA(n)$ generated by the universal symbols.  Once we know that this subgroup sheaf is strongly $\aone$-invariant, the universal property of $\FA(n)$ forces it to be all of $\FA(n)$.  Applying the same argument to $a_{\Nis}P_n$ itself gives an inverse to the comparison map.  Thus the universal symbols generate and every relation among them is a consequence of the presentation.

\smallskip\noindent\emph{Characteristics two and three.}  Characteristics $2$ and $3$ require additional arguments.  In characteristic $2$, the field relations simplify because $-1=1$, but $a_{\Nis}P_n$, without the fraction-field quotient, need not be generically injective; passing to the quotient by the relations that vanish over fraction fields supplies the missing local relations.  The uniform nilpotence bounds are unchanged.  In characteristic $3$ and for $n$ odd, the third term of the lower central series is killed by $3$, and controlling it requires a separate argument for Gersten injectivity; here, logarithmic differentials detect this subgroup.

\smallskip\noindent\emph{Lie powers.}  Having established the Nisnevich presentations, we turn to the structure of the groups so presented.  The classical Magnus--Witt theorem suggests that we first compute the Lie powers of $\KMW_n$ and then ask what additional relations are imposed on passing to the successive quotients of the lower central series of $\FA(n)$.  These two problems turn out to be of very different difficulty.  By the universal property of Milnor--Witt $K$-theory, an $r$-linear map $(\KMW_n)^r\to \mathbf{M}$ with $\mathbf{M}$ strictly $\aone$-invariant factors uniquely through the product $(\KMW_n)^r\to\KMW_{rn}$.  Thus, to compute the Lie powers, we need only determine what relations the Lie identities impose on products.  For example, cyclically permuting the last three entries of a right-nested bracket leaves the corresponding product unchanged, so the Jacobi identity implies that $3$ annihilates every Lie power of degree at least three.  Using skew-symmetry as well, one checks that the only nonzero Lie power in these degrees occurs for $n$ odd and $r=3$, in which case multiplication induces an isomorphism $\LieA_3(\KMW_n)\cong\KM_{3n}/3$.

\smallskip\noindent\emph{The second graded piece.}  In degree two, the five-term exact sequence in $\aone$-homology associated with the Hurewicz map, together with the Hopf epimorphism, yields an exact sequence
\[
 \widetilde{\mathbf H}_1^{\aone}(\Gm[\wedge n])
 \longrightarrow\LieA_2(\KMW_n)
 \longrightarrow\operatorname{gr}_2\FA(n)\longrightarrow0.
\]
By the abelianness of $\FA(2)$, two universal symbols with the same last $n-2$ entries commute.  We show that the corresponding elements of the Lie square generate the entire image of the first map.  Thus all the additional relations in degree two come from the case $n=2$.

To see which commutators survive, we need homomorphisms out of $\operatorname{gr}_2\FA(n)$ that can be evaluated on commutators of universal symbols, and we construct them from central extensions.  These extensions are modeled on the Magnus substitution recalled above: $\kappa_n$ comes from the units of the tensor algebra of $\KMW_n$ modulo terms of degree at least three, which multiply according to the $2$-cocycle $(a,b)\mapsto ab$.  In characteristic two, a derivation $d:A\to M$ of a commutative $\mathbb F_2$-algebra $A$ defines a $2$-cocycle $(a,b)\mapsto b\,da$ in place of $ab$, and hence a central extension of $A$ by $M$.  The Witt ring of a field $F$ of characteristic two embeds in $F\otimes_{F^2}F$, and for the universal derivation of this algebra the resulting extension recovers the image of a Milnor--Witt symbol in the Witt ring from the corresponding commutator.  Since $\rho=0$ in characteristic two, the relations just described already hold in the Lie square, and these calculations show that the comparison is injective in degree two for every $n\geq3$.

For odd $n$ in any characteristic, $\kappa_n$ plays a similar role, but it only recovers the product multiplied by $\mathfrak h$, and so loses the image in the Witt ring.  Over an arbitrary field, a variant of the derivation construction recovers the image in the Witt ring modulo two after one contraction (see Proposition~\ref{prop:contracted-witt-projection}).  This suffices to show that $\FA(n)$ is nonabelian for even $n\geq4$ and that the kernel of $\kappa_n$ is nonzero for odd $n$ (see Corollary~\ref{cor:witt-nonvanishing}).  The complete description of the second graded piece, without contraction, comes from a different argument, which we now describe.

It remains to explain why the commutativity of symbols with the same last $n-2$ entries accounts for \emph{all} the additional relations in degree two.  A calculation with the bar complex of a central extension allows us to pass to $\aone$-homology with coefficients modulo two in the source while retaining all the two-torsion in the target (see Corollary~\ref{cor:delta-mod-two}).  The point is that, in characteristic different from two, the first $\aone$-homology of $\Gm[\wedge n]$ with these coefficients is itself generated over fields by the images of the first $\aone$-homology of $\Gm[\wedge 2]$ under the maps appending $n-2$ fixed units (Theorem~\ref{thm:weight-two-generation}).  On each of these families the pairing defining the central extension vanishes, precisely because we have imposed the relation in question.  Naturality of the bar construction then gives the result for every $n\geq3$ at once (Theorem~\ref{thm:second-quotient}).

To prove this generation assertion, we use the $\mathbb P^1$-suspension theorem of \cite{ABH26} to interpret appending units as multiplication by Milnor--Witt symbols in the first stable stem.  Two more instances of the Hopf construction enter here, applied to multiplication on $\mathrm{SL}_2$ and on the simplicial circle.  We use the computation of \cite{AF15} for $\A^3\setminus0$ and the effective homotopy $t$-structure of \cite{Bac17} to account for the contribution of these two maps in all weights.  What remains is a question about generation in Milnor--Witt motivic cohomology.  Rather amusingly, this last question reduces to the description of the annihilators of $\langle1,1\rangle$ and $\langle1,1\rangle^{\otimes2}$ in the Witt ring and its associated graded, respectively.

\smallskip\noindent\emph{The third term.}  For odd $n\geq3$, it remains to show that no further relations are imposed on passing from $\KM_{3n}/3$ to $\Gamma_3\FA(n)$.  In characteristic three we have already seen this in the course of proving the Nisnevich presentation, using the Bloch--Gabber--Kato theorem.  In all other characteristics, complex or \'etale realization detects a nonzero triple commutator since the triple Whitehead product $[\iota_{n+1},[\iota_{n+1},\iota_{n+1}]]$ has order exactly three \cite{Liu62}.  To detect every nonzero sum of symbols over a field, however, we must retain the Galois action in continuous \'etale realization and pass to homotopy fixed points.  When $n\equiv5\pmod6$ the triple Whitehead product may itself be divisible by three.  We deduce from the odd-primary Hopf invariant one problem that it is not divisible by nine (see Proposition~\ref{prop:whitehead-divisibility} and Remark~\ref{rem:triple-inputs}), and we then use Galois cohomology modulo nine together with a transfer in a short range of the Postnikov tower.  In particular, this completes the proof of the characteristic-two analogue of the Magnus--Witt theorem stated above.

\smallskip\noindent\emph{Zariski presentations.}  There is a slightly curious feature of the argument.  We use the Nisnevich presentation to compute the successive quotients of the lower central series of $\FA(n)$ and then use these computations to improve the presentation itself.  Indeed, over an infinite field we can now compare these quotients with those of $P_n(R)$ for $R$ the local ring of a smooth scheme, without passing to its henselization.  Thus the Zariski assertions of Theorems~\ref{thm:intro-presentation} and~\ref{thm:intro-characteristic-two} follow only at the end of Section~\ref{sec:third-term} (see Theorem~\ref{thm:zariski-comparison}).\footnote{Part of the brevity of Bachmann's account of Morel's arguments seems to us attributable to working directly Nisnevich locally \cite[\S2.2 and Lemmas~4.16--4.17]{Bac24}.  Morel's axiomatics allow him to prove exactness Zariski locally and then compare Zariski and Nisnevich cohomology \cite[Theorem~2.27 and Lemma~2.29]{Mor12}.}

\smallskip\noindent\emph{What the arguments use.}  Any mathematical work reflects the biases and limitations of its author, and this one is no different.  We attempt here to make explicit the priorities that shaped it by keeping dependencies visible.  The relations of the presentation are derived geometrically and the nilpotence bounds are proved from them, and we have generally preferred arguments built from the presentation to appeals to results elsewhere in the literature.  We have also aimed for statements uniform in the base field, characteristic two included.  These choices have costs: the paper is long, and we have not recorded every consequence of the structure we describe.  Other routes, drawing on other parts of the literature, reach overlapping results by other means (see, e.g., \cite{Du26b}).  With that said, the prerequisites are not uniform.  The Nisnevich presentation requires unstable motivic homotopy theory, the by now long tradition of results in algebraic $K$-theory surrounding Gersten resolutions and the Milnor $K$-theory of local rings, and classical combinatorial group theory \cite{MKS66}.  In characteristic two we also use Kazuya Kato's description of Milnor $K$-theory modulo two, as developed by Jasmin Omanovi\'c, and in characteristic three the Bloch--Gabber--Kato theorem.  The structural results require considerably more, including computations in stable motivic homotopy theory, the Bloch--Kato conjecture and the Milnor conjecture on quadratic forms.

Even among the structural results, the upper bounds for the nilpotence class, the identification of the abelianization with $\KMW_n$ (including surjectivity of the Hurewicz map, which we check directly) and the epimorphisms onto the lower central quotients require little beyond the presentation.  Besides commutator calculus, we use Morel's theory of strongly $\aone$-invariant sheaves and the facts about Milnor--Witt and Milnor $K$-theory recalled in the conventions below and in Appendix~\ref{sec:local-milnor}.

The remaining structural results use the deeper inputs.  The Milnor conjecture on quadratic forms enters through Morel's description of the Milnor--Witt $K$-theory of a field as a fiber product \cite{Mor04}, which relies, through \cite[Th\'eor\`eme 2.1]{Mor04}, on the work of Dmitri Orlov, Alexander Vishik and Voevodsky \cite{OVV07}, who deduced the Milnor conjecture from the norm residue isomorphism at the prime two \cite{Voe03}.  We use this description for the commutator subgroup-sheaf and for the second and third graded pieces.  Away from characteristic two, the computation of the second graded piece for $n\geq3$ also uses the $\mathbb P^1$-suspension theorem of \cite{ABH26}, whose proof relies in turn on the norm residue isomorphism, the calculation of \cite{AF15} for $\A^3\setminus0$, Bachmann's description of Milnor--Witt motivic cohomology \cite{Bac17}, and the description of annihilators of Pfister forms \cite[Theorem~41.3]{EKM08}, which again rests on the work of Orlov, Vishik and Voevodsky.  Away from characteristic three, the identification of the third graded piece uses the norm residue isomorphism at the prime three, continuous \'etale realization and the odd-primary Hopf invariant one problem (see Section~\ref{sec:third-term}).  Morel's subsequent approach to the Milnor conjecture \cite{Mor05} shifts the focus to the unramified and strictly $\aone$-invariant sheaves that play a central role here.

\smallskip\noindent\emph{Organization of the paper.}  Section~\ref{sec:geometry} verifies the defining relations in $\FA(n)$ and constructs the comparison map.  Section~\ref{sec:whitehead-central} establishes the nilpotence bounds over fields.  We use these bounds in Section~\ref{sec:formal-completeness}, together with the affine-line calculation of Section~\ref{sec:specialization-affine-line} and the comparisons for Milnor $K$-theory of local rings proved in Appendix~\ref{sec:local-milnor}, to prove the Nisnevich comparison in Theorem~\ref{thm:intro-presentation}(1), except for odd $n\geq3$ in characteristic three.  Section~\ref{sec:characteristic-two} explains the modification of the presentation in characteristic two and proves Theorem~\ref{thm:intro-characteristic-two}(1).  Proposition~\ref{prop:low-degree-sheaf-comparison} treats degree one in both cases.  In Section~\ref{sec:characteristic-three} we complete the proof of the Nisnevich comparison in characteristic three.  The key point is that we can compute $\Gamma_3P_n(F)$ over fields before identifying the sheaf presented by $P_n$ with $\FA(n)$, and use this computation to establish Gersten injectivity.

For Theorems~\ref{thm:intro-central-series-even} and~\ref{thm:intro-central-series-odd}, we pass from the nilpotence bounds over fields to statements about sheaves in Theorems~\ref{thm:comparison} and~\ref{thm:char-two-strong-comparison}.  Section~\ref{sec:kernel} compares the successive quotients of the lower central series with the Lie powers of $\KMW_n$ (see Proposition~\ref{cor:triple-milnor-factorization} and Corollary~\ref{cor:second-homology-BKMW}).  Section~\ref{sec:witt-commutators} proves the lower bound in even degrees and computes the second graded piece for $n\geq3$ (Theorem~\ref{thm:second-quotient} and Corollary~\ref{thm:p-three}).

Away from characteristic three, Section~\ref{sec:realization} establishes the lower bound in odd degrees and Section~\ref{sec:third-term} completes the computation of the third lower central subgroup (see Theorem~\ref{thm:triple-isomorphism}).  Finally, Section~\ref{sec:contractions} describes pointed maps between the spheres $\Sigma\Gm[\wedge n]$, including the endomorphisms, their composition and the group of self-equivalences of degree one (Theorem~\ref{thm:intro-endomorphisms}, Proposition~\ref{prop:composition-endomorphisms} and Corollary~\ref{cor:degree-one-equivalences}) and the complete calculation for target $\Sigma\Gm[\wedge 3]$ (Theorem~\ref{thm:maps-between-spheres} and Corollary~\ref{cor:small-contractions}).  The arguments are carried out over a perfect base field, and Proposition~\ref{prop:arbitrary-field} extends the calculations of the Lie powers and the lower central series to arbitrary fields by base change from the prime field.

At the end of Section~\ref{sec:witt-commutators} we also explain how, away from characteristic two, exterior powers of symmetric bilinear forms give a quadratic refinement of multiplication on $\I^n$, analogous to the one obtained by squaring in characteristic two, and how it describes the homomorphism in Corollary~\ref{cor:delta-mod-two} after passing to the Witt ring modulo two.  Appendix~\ref{app:discovery} records how the presentation was found, and Appendix~\ref{app:essay} is an essay reflecting on the value of producing a paper such as this one in the current environment, and on what underlies such valuations.

\subsubsection*{Questions}
A recurring question in this paper is which cases are exceptional.  For $n=1,2$, geometry does most of the work, and for $n\geq3$ we had no geometric model to replace it; the argument is instead uniform in $n$, with a systematic dichotomy according to parity.  Characteristics two and three require separate treatment, but in each a different systematic structure takes over: in characteristic two, logarithmic differentials and symmetric bilinear forms; in characteristic three, a group built from differential forms with a cubic correction, detected through the differential symbol of Bloch--Gabber--Kato.  Conversely, some cases that are exceptional topologically are not exceptional motivically: under complex realization $n=6$ corresponds to the $H$-space $S^7$, yet $\FA(6)$ behaves like $\FA(n)$ for every other even $n\geq4$ (see Remark~\ref{rem:realization-n-six}).

The computations above answer one collection of questions, but raise a series of others.\footnote{\label{fn:questions-status}The questions below, and the remarks around them, are stated as they stood when the computations of this paper were completed, and we have left them that way.  The situation has since changed, above all for Question~\ref{qu:intro-smooth-model}.  Ongoing work establishes that, contrary to \cite[Conjecture 2.3.3]{ADF17}, $\Sigma\Gm[\wedge n]$ does have the motivic homotopy type of a smooth affine scheme, and that the geometry of the varieties that arise is of interest in its own right.  The symmetries of these varieties also seem to provide a geometric reason, of the kind whose absence is noted in the next sentence, for a positive answer to Questions~\ref{qu:intro-nilpotence} and~\ref{qu:intro-homotopy-nilpotent}.}  The ``elephant in the room'' is that our arguments provide no {\em a priori} geometric or ``conceptual'' reason for the answers to take the form they do; they provide only, in a sense, a collection of linked consistency checks.  One might hope to find such a reason in the homotopy type of $\Sigma\Gm[\wedge n]$ itself, and the nilpotence results above suggest the following question.

\begin{question}\label{qu:intro-nilpotence}
If $k$ is a field and $n\geq3$, is $\Sigma\Gm[\wedge n]$ $\A^1$-nilpotent?
\end{question}

Such a nilpotence assertion requires that, for each $i\geq2$, the action of $\FA(n)$ on $\boldsymbol\pi_i^{\A^1}(\Sigma\Gm[\wedge n])$ admit a finite filtration by stable subsheaves with strictly $\aone$-invariant quotients on which the action is trivial \cite[Definition 3.3.1]{AFH22}.  For $n=1$ and $n=2$, the geometric models recalled above show that the answer is affirmative \cite[Theorem 3.4.8, Remark 4.3.12, and Example 3.4.1]{AFH22}.  For $n\geq3$, we have few techniques for studying these actions (see, however, \cite[Theorem~7.1]{Du26b}).  Of course, failure of $\aone$-nilpotence could be detected on a single homotopy sheaf, but it seems unlikely that one would establish $\aone$-nilpotence by considering one homotopy sheaf at a time.  It is thus natural to ask about the loop space itself.

\begin{question}\label{qu:intro-homotopy-nilpotent}
If $k$ is a field and $n\geq1$, is $\Omega\Sigma\Gm[\wedge n]$ homotopy nilpotent, and if so, does its nilpotency class agree, for $n\ne6$, with $\operatorname{nil}\Omega S^{n+1}$?
\end{question}
For $n=6$, agreement is ruled out already on passing to the sheaf of connected components, by Remark~\ref{rem:intro-second-quotient}.  An affirmative answer to this homotopy nilpotence question would essentially answer Question~\ref{qu:intro-nilpotence} as well.  Indeed, choose local representatives of $g_1,\ldots,g_{r-1}\in\FA(n)$ in the first $r-1$ variables of the right-nested commutator and represent a higher homotopy class $a$ of the identity component in the last.  Since $[g,a]$ represents $g\cdot a-a$, the resulting class is $(g_1-1)\cdots(g_{r-1}-1)a$.  A null-homotopy of the commutator map would thus bound the lengths of the filtrations on all the higher homotopy sheaves at once.  It would remain to check strict $\aone$-invariance of the successive quotients.  Snaith's argument for spheres combines the James splitting of $\Sigma\Omega\Sigma X$ \cite[Proposition 2.1]{Sna76} with the vanishing of certain iterated Whitehead products \cite[Lemma 2.3]{Sna76}.  Here one has to take some care.  The infinite James splitting of Kirsten Wickelgren and Ben Williams \cite[Theorem 1.5]{WW19} and Sanath Devalapurkar and Peter Haine \cite[Corollary 4.24]{DH21} over a perfect field assumes that $X$ is $\aone$-connected, whereas $\Gm[\wedge n]$ is not.

\begin{question}\label{qu:intro-smooth-model}
If $k$ is a field and $n\geq3$, does $\Sigma\Gm[\wedge n]$ have the motivic homotopy type of a smooth $k$-scheme?
\end{question}

\begin{remark}
This question is the case of $S^1_s\wedge\Gm[\wedge n]$ in \cite[Conjecture 2.3.3]{ADF17}, which predicts a negative answer.  At present, we have essentially no techniques for approaching such questions.  The obstruction of \cite[Proposition 2.3.1]{ADF17}, which uses motivic cohomology, concerns the range $i>j$ for $S_s^i\wedge\Gm[\wedge j]$, and there is a good reason that such an approach cannot work in our situation.  Indeed, consider the smooth scheme $X=(\A^2\setminus0)\times\Gm[\times (n-2)]$.  Repeatedly applying the splitting $\Sigma(Y\times Z)\simeq\Sigma Y\vee\Sigma Z\vee\Sigma(Y\wedge Z)$ shows that \[ \Sigma^2\Gm[\wedge n] \simeq\Sigma\bigl((\A^2\setminus0)\wedge\Gm[\wedge (n-2)]\bigr) \] is a wedge summand of $\Sigma X$.  Therefore, no vanishing statement for a reduced cohomology theory on smooth schemes that is compatible with suspension and retracts can exclude this sphere.  On the other hand, the nonabelian fundamental sheaf of $\Sigma\Gm[\wedge n]$ provides unstable information with which one might approach the question.  It is therefore natural to ask what restrictions smoothness imposes on the homotopy sheaves themselves.
\end{remark}

\begin{question}\label{qu:intro-smooth-restrictions}
If $X$ is an $\aone$-connected smooth scheme, then what kind of restrictions are imposed on the structure of the $\aone$-homotopy sheaves of $X$?
\end{question}

Let us return finally to the question of describing strongly $\aone$-invariant sheaves of groups by generators and relations.  In studying the $\aone$-fundamental sheaf of groups of the blow-up of an $\aone$-connected smooth proper threefold along a smooth curve, for example, one is led to consider families of generators parametrized by the curve itself.  Already for $\FA(n)$ there is some ambiguity as to what one might mean by finiteness.  A homomorphism from $\FA(n)$ to a strongly $\aone$-invariant sheaf of groups $\mathbf{G}$ is specified by a single section of $\mathbf{G}$ over $\Gm[\times n]$ restricting to the identity whenever any coordinate is $1$.  On the other hand, our presentations of the groups of sections over fields involve, in general, infinitely many generators and relations.

\begin{question}\label{qu:intro-finiteness}
Is it possible to give a reasonable classification of compact strongly $\aone$-invariant sheaves of groups?
\end{question}

\begin{remark}\label{rem:intro-compactness}
The question deliberately leaves the meaning of ``compact'' ambiguous, and the possible interpretations spawn questions of different flavors.  One interpretation is that the underlying motivic space $\Omega_s B\mathbf{G}\simeq \mathbf{G}$ is compact, but one might also ask that $\mathbf{G}$ be compact in the category of strongly $\aone$-invariant sheaves of groups.  That these distinctions matter is already apparent for discrete groups.  Compactness of the underlying space amounts to finiteness, while compactness in the category of groups amounts to finite presentability.  As regards compactness in the category of strongly $\aone$-invariant sheaves of groups, note that for every $n\geq1$, $\FA(n)$ is compact.  Indeed, filtered colimits in this category are computed sectionwise.  Every Nisnevich cover of a smooth scheme admits a finite subcover, so the sheaf condition is preserved under filtered colimits, and both the cocycles describing torsors and the changes of trivialization relating them descend to a common stage.  Thus $H^0_{\Nis}$ and $H^1_{\Nis}$ commute with filtered colimits, so the colimit is strongly $\aone$-invariant.  The assertion now follows from the description of homomorphisms out of $\FA(n)$ above, since filtered colimits commute with finite limits.  The situation is quite different for the underlying motivic spaces, none of which is compact.  Indeed, for $n\geq2$, $\KM_n$ is the filtered union of the subsheaves of sets consisting locally of sums of at most $r$ symbols.  Each is $\aone$-invariant, so compactness would force the epimorphism $\FA(n)\to\KM_n$ to factor through one of them.  But over $F=k(t_{ij}\mid 1\leq i\leq m,\,1\leq j\leq n)$ the sum $\sum_{i=1}^m\{t_{i1},\ldots,t_{in}\}$ requires $m$ symbols.  Indeed, contracting its logarithmic differential with $n-1$ derivations in all possible ways gives one-forms spanning $\Omega^1_{F/k}$, of dimension $mn$, whereas for a sum of $r$ symbols they span a space of dimension at most $rn$.  For $n=1$, the section $x$ makes $\KMW_2\cong\FA(2)$ a retract of $\FA(1)$ in the category of pointed sheaves.

On the other hand, already over an algebraically closed field of characteristic zero one finds rather varied examples of groups whose underlying motivic spaces are compact.  Besides $\Gm$, one has abelian varieties, which are in fact strictly $\aone$-invariant and even birational.  Indeed, if $A$ is an abelian variety and $U$ is smooth and integral, then $A(U)=A(k(U))$ by Andr\'e Weil's extension theorem.  Since $A$ is $\aone$-rigid, strict $\aone$-invariance follows by the argument of \cite[Lemma~2.4 and Example~2.6]{AH11}.  For $q\in k^\times$ of infinite order, consider the $1$-motive $[\Z\xrightarrow{1\mapsto q}\Gm]$ in the sense of Pierre Deligne \cite[Definition~10.1.2]{Del74}.  Since the higher Nisnevich cohomology groups of the constant sheaf $\Z$ on smooth schemes vanish \cite[Proposition~2.3.3 and \S5.1]{KS17}, the exact sequence $0\to\Z\to\Gm\to\Gm/q^{\Z}\to 0$ of Nisnevich sheaves shows that $\Gm/q^{\Z}$ is strictly $\aone$-invariant.  Since the action is free, this quotient is the homotopy coequalizer of the identity and multiplication by $q$ on $\Gm$, whence compact.  Yet it cannot be represented by a smooth group scheme since $q^{\Z}$ is Zariski dense in $\Gm$.  Letting $\Z/2$ act by inversion gives a nonabelian example $(\Gm/q^{\Z})\rtimes\Z/2$.  Its underlying space is a disjoint union of two copies of $\Gm/q^{\Z}$.  Since every Nisnevich $\Z/2$-torsor on a smooth scheme $U$ is trivial, torsors under the semidirect product on $U$ are classified by $H^1_{\mathrm{Nis}}(U,\Gm/q^{\Z})$ modulo the action of $(\Z/2)(U)$, whence strong $\aone$-invariance.
\end{remark}

\subsubsection*{Notation/Conventions}
For convenience, we collect here the notation used throughout the paper, together with references to the places where it is introduced.  Notation that is not introduced elsewhere is defined here.

\smallskip\noindent\emph{Groups and Lie rings.}
\begin{itemize}
\item Our commutator convention is $[g,h]=ghg^{-1}h^{-1}$, and we write ${}^xy=xyx^{-1}$.  The right-nested commutator of $g_1,\ldots,g_r$ is $[g_1,[g_2,[\ldots,[g_{r-1},g_r]\cdots]]]$ (or $g_1$ if $r=1$); it lies in $\Gamma_rG$.\footnote{Hall's conventions are opposite to ours: he writes $(x,y)=x^{-1}y^{-1}xy$ and calls the left-normed commutators $(x_1,\ldots,x_r)=((x_1,\ldots,x_{r-1}),x_r)$ {\em simple commutators} \cite{Hal34}.  Modulo $\Gamma_{r+1}G$, these differ from our right-nested commutators only by a sign and a reordering of the entries.  We use right-nested commutators because they match the iterated Whitehead products of Section~\ref{sec:realization}.}  The standard commutator identities \cite[\S5.1]{Rob96}, \cite[Chapter 5]{MKS66} take the following form in our convention:
\begin{equation}\label{eq:commutator-identities}
 [xy,z]={}^x[y,z]\,[x,z],\qquad
 [x,yz]=[x,y]\,{}^y[x,z],\qquad
 [[x,y],{}^yz]\,[[y,z],{}^zx]\,[[z,x],{}^xy]=1.
\end{equation}
The first two make commutator pairings biadditive on central quotients, and the third is the Hall--Witt identity.\footnote{The attribution of the last identity is slightly complicated.  Witt gives a less symmetric identity \cite[\S4, (18)]{Wit37}.  Chandler and Magnus \cite[p.~145]{CM82} attribute the symmetric form to an unpublished observation of Hall.  Michel Lazard \cite[pp.~101, 107]{Laz54} describes the identity as ``la remarquable identité \guillemetleft~jacobienne~\guillemetright'', attributes it to Hall and remarks that it was communicated to him by L\'eo Kaloujnine.}
\item $\Gamma_rG$ and $\operatorname{gr}_rG=\Gamma_rG/\Gamma_{r+1}G$ denote the lower central series of a group $G$ and its graded pieces;\footnote{Chandler and Magnus remark that ``the notation $\gamma_p$ is now (1980) the most widely accepted one'' \cite[p.~143]{CM82}.  In homotopy theory, by contrast, $\Gamma$ is frequently used, with lower indices by Curtis \cite{Cur71} and upper indices by Peter Hilton, Guido Mislin and Joseph Roitberg \cite{HMR75}.  Their upper indices follow the convention that decreasing filtrations carry upper indices; we use lower indices to match the grading of the Lie powers $\mathcal L_r$.  Which notation counts as standard evidently depends on the literature with which one is most familiar.} $\operatorname{gr}_*G$ is a Lie ring generated by $\operatorname{gr}_1G=G^{\mathrm{ab}}$ (see the discussion preceding Remark~\ref{rem:lie-power-comparison}).
\item $\mathcal L_r(A)$ is the $r$th Lie power of an abelian group $A$, i.e., the degree $r$ summand of the free Lie ring on $A$, graded by bracket length; for a strictly $\aone$-invariant sheaf $\mathbf{A}$, $\LieA_r(\mathbf{A})$ is its strictly $\aone$-invariant counterpart (see the discussion preceding Remark~\ref{rem:lie-power-comparison} and the subsection ``Lie powers of Milnor--Witt $K$-theory'' in Section~\ref{sec:kernel}).
\item For a strictly $\aone$-invariant abelian sheaf $\mathbf{A}$, let $\mathbf{A}^{\otimes r}$ be the universal strictly $\aone$-invariant sheaf receiving an $r$-linear map from $\mathbf{A}^r$.  The tensor algebra of $\mathbf{A}$ is $\bigoplus_{r\geq0}\mathbf{A}^{\otimes r}$.  For $n,r\geq1$, multiplication identifies $(\KMW_n)^{\otimes r}$ with $\KMW_{rn}$ (see Remark~\ref{rem:tensor-comparison} and the proof of Proposition~\ref{cor:triple-milnor-factorization}).
\item For a pointed sheaf of sets $X$, we write $\FNis(X)$ for the free Nisnevich sheaf of groups on $X$, i.e., the sheafification of the free group on its sections modulo the base point.  We write $a_{\Nis}$ and $a_{\mathrm{Zar}}$ for Nisnevich and Zariski sheafification, respectively.  Quotients and abelianizations of sheaves of groups are taken in the category of Nisnevich sheaves: in particular, $G^{\mathrm{ab}}$ is the sheafification of $U\mapsto G(U)^{\mathrm{ab}}$.
\end{itemize}

\smallskip\noindent\emph{Motivic homotopy theory.}
\begin{itemize}
\item $\mathrm{Sm}_k$, the Nisnevich topology, motivic spaces, and strongly and strictly $\aone$-invariant sheaves are as in the subsection ``Freeness and (motivic) homotopy'' above; we reserve boldface for strongly and strictly $\aone$-invariant sheaves, e.g., $\mathbf{G}$, $\mathbf{M}$ or $\KMW_n$; $\aone$-nilpotence is recalled in the paragraph preceding Theorem~\ref{thm:intro-central-series-even}.
\item We extend sheaves on $\mathrm{Sm}_k$ to essentially smooth $k$-schemes in the usual way by continuity.  Thus, if $X$ is a cofiltered limit of smooth $k$-schemes $X_i$ with affine transition morphisms, the sections of a sheaf over $X$ are the filtered colimit of its sections over the $X_i$.  A local ring is \emph{essentially smooth} over $k$ if it is the local ring of a smooth $k$-scheme at a point or the henselization of such a ring.  Exactness of sequences of Zariski (resp.\ Nisnevich) sheaves of groups can be checked on the local rings (resp.\ henselian local rings) of smooth $k$-schemes.
\item $S^{p,q}=S^{p-q}_s\wedge\Gm[\wedge q]$, so that $\Sigma^r\Gm[\wedge n]=S^{r+n,n}$, $\Sigma^{p,q}$ denotes smashing with $S^{p,q}$, and $\Omega^{p,q}$ denotes its right adjoint.  We write $\Gm[\wedge n]$ and $\Gm[\times r]$ for the $n$-fold smash power and the $r$-fold product of $\Gm$.
\item We write $\mathrm{L}_{\mathrm{mot}}$ for motivic localization, the left adjoint of the inclusion of motivic spaces in presheaves of spaces on $\mathrm{Sm}_k$ (see the subsection ``Freeness and (motivic) homotopy'' above).  A presheaf of spaces is \emph{$\aone$-local} if it is a motivic space, and a map is a \emph{motivic equivalence} if $\mathrm{L}_{\mathrm{mot}}$ carries it to an equivalence.  For a pointed presheaf of spaces or of spectra $\mathscr X$, we write $\boldsymbol\pi_i(\mathscr X)$ for the Nisnevich sheaf associated with $U\mapsto\pi_i(\mathscr X(U))$.
\item We write $L_{\aone}^{\mathrm{ab}}$ for $\aone$-localization of complexes of Nisnevich sheaves of abelian groups, i.e., the left adjoint of the inclusion of the complexes whose Nisnevich hypercohomology is $\aone$-invariant.
\item $\boldsymbol\pi_i^{\aone}(\mathscr X)=\boldsymbol\pi_i(\mathrm{L}_{\mathrm{mot}}\mathscr X)$ and $\mathbf H_i^{\aone}(\mathscr X)$ denote the $\aone$-homotopy and $\aone$-homology sheaves of a space $\mathscr X$; the latter is the $i$th homology sheaf of $L_{\aone}^{\mathrm{ab}}$ applied to the free abelian complex on $\mathscr X$ \cite[Definition~6.29]{Mor12}.  We write $\widetilde{\mathbf H}_i^{\aone}$ for reduced $\aone$-homology; we suppress integral coefficients and indicate other coefficients, e.g., $\widetilde{\mathbf H}_1^{\aone}(\mathscr X;\mathbb F_2)$.  We write $[\mathscr X,\mathscr Y]_{\aone,*}$ for pointed $\aone$-homotopy classes of maps.
\item For a motivic spectrum $B$, $\boldsymbol\pi_{a,b}B$ is the Nisnevich sheaf associated with $U\mapsto[S^{a,b}\wedge\Sigma^\infty U_+,B]$.  Thus, over a field $F$, motivic cohomology is $H^{p,q}(F)=\boldsymbol\pi_{-p,-q}H(F)$ for the representing spectrum $H$.
\item For a motivic spectrum $B$, we write $\omega^\infty B$ for the underlying motivic $S^1$-spectrum, i.e., the image of $B$ under the right adjoint of $\Gm$-stabilization from motivic $S^1$-spectra to motivic spectra.  This functor is exact, being a right adjoint between stable $\infty$-categories \cite[Proposition~1.1.4.1]{Lur17}, and its homotopy sheaves are $\boldsymbol\pi_j(\omega^\infty B)=\boldsymbol\pi_{j,0}B$.
\item If $M$ is a sheaf of groups, its contraction $M_{-1}$ is the sheaf $U\mapsto\ker\bigl(M(U\times\Gm)\to M(U)\bigr)$, where the map is evaluation at $1$, and $M_{-q}$ denotes the $q$-fold contraction.  Contraction is exact on strongly $\aone$-invariant sheaves \cite[Lemma~7.33]{Mor12}, and $(\KMW_m)_{-1}\cong\KMW_{m-1}$.  If $\mathscr X$ is $\aone$-connected, Morel's contraction theorem identifies $\boldsymbol\pi_1^{\aone}(\Omega_{\Gm}^q\mathscr X)$ with $(\boldsymbol\pi_1^{\aone}\mathscr X)_{-q}$ \cite[Theorem~6.13]{Mor12} (see Section~\ref{sec:contractions}).
\item A sheaf satisfies Gersten injectivity if its sections over a local ring of a smooth scheme inject into its sections over the fraction field (see Remark~\ref{rem:intro-char-two-local}); generic injectivity is defined in the paragraph preceding Definition~\ref{def:intro-characteristic-two}.
\end{itemize}

\smallskip\noindent\emph{Milnor--Witt $K$-theory and quadratic forms.}
\begin{itemize}
\item $K^{\mathrm{MW}}_*(F)$, $\eta$, $\rho=[-1]$ and $\mathfrak h=\eta\rho+2$ are as in Morel's presentation recalled before Definition~\ref{def:intro-presentation}.  We also write $\langle u\rangle=1+\eta[u]$ and $\epsilon=-\langle-1\rangle=-1-\eta\rho\in\KMW_0$.
\item $\KMW_m$ denotes Morel's unramified Milnor--Witt $K$-theory sheaf \cite[Chapter 3]{Mor12}, as opposed to the groups $K^{\mathrm{MW}}_m(F)$: its sections over a smooth integral scheme $X$ are the elements of $K^{\mathrm{MW}}_m(k(X))$ that are unramified at every point of codimension one.  It is not defined as the Nisnevich sheafification of the naive presheaf $R\mapsto K^{\mathrm{MW}}_m(R)$ given by symbols and relations; that the canonical map from the latter is an epimorphism is a theorem (see Lemmas~\ref{lem:units} and~\ref{lem:char-two-local-units} and Proposition~\ref{prop:arbitrary-field}).
\item $\KM_m=\KMW_m/\eta\KMW_{m+1}$ is unramified Milnor $K$-theory, and $\I^m$ is the unramified sheaf associated with the $m$th power of the fundamental ideal of the Witt ring (see the paragraph preceding Theorem~\ref{thm:intro-central-series-even}).  These sheaves fit into the fundamental exact sequence
\[
 0\longrightarrow\I^{m+1}\longrightarrow\KMW_m\longrightarrow\KM_m\longrightarrow0,
\]
where the first map is induced by multiplication by $\eta$.  Over fields this is \cite[Corollaire 5.4]{Mor04} in characteristic different from $2$ (see also \cite[Theorem 3.8]{GSZ16}), and \cite{Kat82,Oma15,Car23} in characteristic $2$; see \cite[Corollary 2.3.10]{Deg23} for a uniform treatment.  Since all three sheaves are unramified, the sheaf statement follows from the field statement together with generation of $\KM_m$ by unit symbols.  Facts about Milnor $K$-theory of local rings that we use, including Kerz's improved Milnor $K$-theory and its comparison with ordinary Milnor $K$-theory, are collected in Appendix~\ref{sec:local-milnor}.
\item $GW(F)$ and $W(F)$ are the Grothendieck--Witt and Witt rings of symmetric bilinear forms over a field $F$, and $I(F)$ is the fundamental ideal of $W(F)$; $\mathbf{GW}$ denotes the unramified Grothendieck--Witt sheaf, so that $\mathbf{GW}=\KMW_0$.  We write $\langle\!\langle a_1,\ldots,a_m\rangle\!\rangle$ for the bilinear Pfister form $\langle1,-a_1\rangle\otimes\cdots\otimes\langle1,-a_m\rangle$ as in \cite{EKM08}; it generates $I^m(F)$ as $a_1,\ldots,a_m$ vary.  We set $I^m(F)=W(F)$ for $m\leq0$.  See \cite[Chapters~I and~III]{MH73} for the general theory and \cite[Chapter~I]{EKM08} for symmetric bilinear forms in characteristic $2$.
\item $K^{\mathrm W}_*(F)=K^{\mathrm{MW}}_*(F)/(\mathfrak h)$ is Witt $K$-theory.  Its degree-$m$ group is identified with $I^m(F)$ for every $m\in\Z$, with multiplication by $\eta$ corresponding to the inclusion $I^{m+1}(F)\subset I^m(F)$ (see \cite[Remark 3.12]{Mor12} in characteristic different from $2$ and Proposition~\ref{prop:char-two-witt-comparison} in characteristic $2$).  Since $\mathfrak h\equiv2$ modulo $\eta$, the defining relations give $K^{\mathrm W}_*(F)/(\eta)=K^{\mathrm M}_*(F)/2$, and under this identification the map $K^{\mathrm M}_m(F)/2\to I^m(F)/I^{m+1}(F)$ is the isomorphism of the Milnor conjecture \cite{OVV07}, \cite{Kat82}.  Together with $K^{\mathrm{MW}}_*(F)/(\eta)=K^{\mathrm M}_*(F)$, this yields the fiber product description of $K^{\mathrm{MW}}_m(F)$ as $K^{\mathrm M}_m(F)\times_{I^m(F)/I^{m+1}(F)}I^m(F)$, which is equivalent to the fundamental exact sequence above.  In characteristic $2$ we also use the corresponding sheaf $\mathbf K^{\mathrm W}_m$, which is identified with $\I^m$ (see Section~\ref{sec:characteristic-two}).
\item If $A$ is an abelian sheaf, we write $A[1/2]:=A\otimes_{\Z}\Z[1/2]$.
\end{itemize}

\smallskip\noindent\emph{Objects of this paper.}
\begin{itemize}
\item $\FA(n)=\piaone(\Sigma\Gm[\wedge n])$ and the universal symbols $x(u_1,\ldots,u_n)$ are introduced in the subsection ``Presentation'' above; for $n=1$ the universal symbol $x\colon\Gm\to\FA(1)$ is a set-theoretic section of $\FA(1)\to\Gm$.
\item Pointed words and their successive multiplication defects $W_r$ are defined in Definition~\ref{def:pointed-word}, the presented groups $P_n(R)$ in Definition~\ref{def:intro-presentation}, and $\overline P_n(R)$ in Definition~\ref{def:intro-characteristic-two}.
\item $h:\FA(n)\to\KMW_n$ is the $\aone$-Hurewicz map (see the discussion preceding Remark~\ref{rem:lie-power-comparison}).
\item $p_n$ is the commutator epimorphism of Proposition~\ref{prop:refined-commutators}, $\kappa_n$ the homomorphism of the paragraph preceding Theorem~\ref{thm:intro-central-series-even} (see also Proposition~\ref{prop:odd-commutator-kernel}), and $\delta_n$ the map from $\aone$-homology in Proposition~\ref{prop:commutator-kernel-homology}.  For odd $n$, $c_n:\KM_{3n}/3\twoheadrightarrow\Gamma_3\FA(n)$ is the triple-commutator epimorphism (see Proposition~\ref{cor:triple-milnor-factorization} and the beginning of Section~\ref{sec:third-term}), and $w_n:\KMW_{2n}\to\Gamma_2\FA(n)$ is the lift of the commutator pairing constructed in Section~\ref{sec:contractions}.
\item Abusing notation, $\iota$ denotes the identity map of a sphere, indexed when necessary by its dimension or by its bidegree: $\iota_{n+1,n}$ is the identity of $\Sigma\Gm[\wedge n]=S^{n+1,n}$ and $\iota_{n+1}$ that of the topological sphere $S^{n+1}$.  We write $\omega_n=[\iota_{n+1},[\iota_{n+1},\iota_{n+1}]]$ for the triple Whitehead product of the classical sphere (see Section~\ref{sec:third-term}).
\end{itemize}

\endgroup

\subsubsection*{Acknowledgments}
My interest in the questions considered here was reignited by conversations with Matthias Wendt and Thor Wittich, and it is part of a broader investigation of $\aone$-fundamental sheaves of groups of smooth varieties originating in my work with Fabien Morel on smooth projective surfaces.  The results presented here and the way they are described, especially the discussion of Lie powers, owe much to conversations with Morel.  I thank Jean Fasel for many discussions over the years, especially about the homotopy sheaves of punctured affine spaces.  The shape of Appendix~\ref{app:essay} owes much to conversations with Mike Hopkins and Akshay Venkatesh.  I also thank Fr\'ed\'eric D\'eglise, Shane Kelly, Greta Panova, Kyler Siegel and Jesse Wolfson for numerous discussions about LLM use in mathematics.

While this paper was being completed, Peng Du posted a preprint \cite{Du26b} whose results overlap substantially with those here, obtained by different methods, including a motivic Hopf invariant one theorem \cite{BCQ25} and motivic reduced power operations.  Du also determines which contractions are abelian \cite[Theorems~4.1 and~5.13]{Du26b} and studies the action on $\pi_2$.  More precise references to Du's results appear in the main body of the text, next to the results here that they most closely resemble.

\section{Geometric generators, relations, and the comparison map}\label{sec:geometry} In this section, we explain why the relations of Definition~\ref{def:intro-presentation} hold in $\FA(n)$, construct the resulting canonical comparison map $a_{\Nis}P_n\to\FA(n)$ (see Proposition~\ref{prop:formal-canonical-comparison}), and then use the relations to organize the generators in low degrees.

Throughout, we use reduced simplicial suspension.  The Hopf construction describes multiplication defects, and the Steinberg construction gives the relation at $(a,1-a)$.  To understand the hyperbolic relation we will compare the effects of interchanging the two coordinates of $\A^2\setminus0$ and of multiplying the first coordinate by $-1$.  Rather surprisingly, the same calculation explains why taking successive multiplication defects in the first variable gives the multiplication relation in \emph{every} variable.  We then identify these defects in Milnor--Witt $K$-theory.  Finally, in degree one, we fix the normalization of the factor set and check that the comparison map is an isomorphism over fields (see Proposition~\ref{prop:degree-one-field-presentation}), and we close by explaining why generation by universal symbols is not formal.

\subsubsection*{The multiplication relation and the Hopf map}
Write $x\colon\Gm\to\piaone(\mathbb P^1)$ for the map adjoint to $\Sigma\Gm\simeq\mathbb P^1$.  The Hopf formula of \cite[Lemma 7.25, Corollary 7.28, and Theorem 7.29(1)]{Mor12} describes the effect of the geometric Hopf map on generators.  We include a proof because we need an explicit normalization: the order of the three factors in \eqref{eq:ordered-hopf} matters.  For maps with commuting values, precomposition gives precisely the multiplication defect of Definition~\ref{def:pointed-word}.

To state the formula, we fix coordinates on the join.  The coordinate cover of the punctured plane gives the homotopy pushout
\[
\begin{tikzcd}
\Gm\times\Gm \arrow[r]\arrow[d] & \Gm\times\A^1 \arrow[d]\\
\A^1\times\Gm \arrow[r] & \A^2\setminus0.
\end{tikzcd}
\]
Contracting the affine coordinates identifies this with the join $\Gm*\Gm$, the homotopy pushout of the two projections from $\Gm\times\Gm$.  We use the double mapping cylinder model
\[
 \Gm*\Gm=\bigl(\Gm\sqcup(\Gm\times\Gm\times\Delta^1)\sqcup\Gm\bigr)/\sim,
\]
in which $(a,b,0)$ is identified with the point $a$ of the first copy of $\Gm$ and $(a,b,1)$ with the point $b$ of the second.  In the punctured plane the two copies of $\Gm$ are the punctured axes, onto which the pieces $\Gm\times\A^1$ and $\A^1\times\Gm$ contract: the point $a$ of the first copy is $(a,0)$ and the point $b$ of the second is $(0,b)$.  For units $a$ and $b$, write $\gamma(a,b)$ for the interval $\{(a,b)\}\times\Delta^1$, oriented from the point $a$ of the first copy to the point $b$ of the second.  In the punctured plane it corresponds to the path from $(a,0)$ through $(a,b)$ to $(0,b)$ along the two coordinate segments.  The intervals $\gamma(a,1)$ and $\gamma(1,b)$ form two cones joined along $\gamma(1,1)$, and their union is contractible; collapsing it identifies the join with $\Sigma(\Gm\wedge\Gm)$.  With basepoint the point $1$ of the first copy, the generator of $\piaone(\Sigma\Gm[\wedge 2])$ indexed by $(a,b)$ is therefore represented before collapse, in traversal order, by
\[
 \gamma(1,1)\,\gamma(a,1)^{-1}\,\gamma(a,b)\,\gamma(1,b)^{-1}.
\]

\begin{proposition}\label{prop:hopf-formula}
In these join coordinates, the map $\eta_{\mathrm{geom}}:\A^2\setminus0\to\mathbb P^1$, $(x,y)\mapsto[x:y]$, sends the generator indexed by $(a,b)$ to
\begin{equation}\label{eq:geometric-hopf}
x(a^{-1})^{-1}x(a^{-1}b)x(b)^{-1}.
\end{equation}
Consequently, precomposing its expression on $\Sigma\Gm[\wedge 2]$ with inversion in the first coordinate gives a map $\widehat\eta:\Sigma\Gm[\wedge 2]\to\Sigma\Gm$ whose formula is
\begin{equation}\label{eq:ordered-hopf}
x(a)^{-1}x(ab)x(b)^{-1}.
\end{equation}
\end{proposition}
\begin{proof}
The two standard charts of $\mathbb P^1$ identify its suspension coordinate on their intersection with $y/x$, so the image of $\gamma(a,b)$ is $x(a^{-1}b)$.  Applying this to the four intervals in the loop above gives \eqref{eq:geometric-hopf}, since $x(1)=1$; replacing $a$ by $a^{-1}$ gives \eqref{eq:ordered-hopf} on the cylinder models of these homotopy pushouts.
\end{proof}

For $m\geq1$, smashing the normalized map $\widehat\eta$ with the identity of the remaining $m-1$ factors gives maps
\begin{equation}\label{eq:hopf-operations}
\widehat\eta_m:\Sigma\Gm[\wedge (m+1)] \longrightarrow\Sigma\Gm[\wedge m].
\end{equation}
If $\mathbf{G}$ is a strongly $\A^1$-invariant sheaf of groups, then $B\mathbf{G}$ is $\aone$-local and $\mathbf{G}\simeq\Omega B\mathbf{G}$, so a pointed map $w:\Gm[\wedge m]\to \mathbf{G}$ is adjoint to a map $\bar w:\Sigma\Gm[\wedge m]\to B\mathbf{G}$.  The maps $\widehat\eta_m$ express multiplication defects homotopically.

\begin{corollary}\label{cor:hopf-defect}
If $\mathbf{G}$ is a strongly $\A^1$-invariant sheaf of groups and $w:\Gm[\wedge m]\to \mathbf{G}$ is a pointed map, then the pointed map adjoint to $\bar w\circ\widehat\eta_m$ is
\begin{equation}\label{eq:hopf-defect}
\begin{aligned}
 (a,b,\mathbf u)&\longmapsto w(a,\mathbf u)^{-1}w(ab,\mathbf u)w(b,\mathbf u)^{-1}\\
 \Gm[\wedge (m+1)]&\longrightarrow\mathbf{G},
\end{aligned}
\end{equation}
where $\mathbf u=(u_1,\ldots,u_{m-1})$ is a tuple of units.  Write $[\mathbf u]=[u_1]\cdots[u_{m-1}]$.  If the values of $w$ commute, this is the multiplication defect of $w$ in its first entry; on Milnor--Witt symbols, it is $\eta[a][b][\mathbf u]$.
\end{corollary}
\begin{proof}
Under the adjunction, composition of loops becomes multiplication in $\mathbf{G}$, so the first assertion follows by smashing \eqref{eq:ordered-hopf} with the remaining coordinates and applying $w$.  On Milnor--Witt symbols, the multiplication relation gives
\[
 [ab][\mathbf u]-[a][\mathbf u]-[b][\mathbf u] =\eta[a][b][\mathbf u].
\]
\end{proof}

\subsubsection*{The pointed Steinberg relation}
The Steinberg relation in Milnor--Witt $K$-theory likewise comes from a geometric null-homotopy.\footnote{Steinberg was led to this relation in his study of central extensions of Chevalley groups, in particular over finite fields \cite[p.~121]{Ste62}.  If $K$ is an infinite field, Matsumoto \cite[Theorem~5.10 and Corollary~5.11]{Mat69} gave a presentation of the kernel of the universal central extension of $\mathrm{Sp}_{2n}(K)$, a result due to Moore \cite[Theorem~9.2]{Moo68} for $\mathrm{Sp}_2=\mathrm{SL}_2$.  One of the relations on the generators $c(u,v)$ is $c(u,v)=c(u,(1-u)v)$ for $u\ne 1$.  Taking $v=1$ gives $c(u,1-u)=c(u,1)=1$.  That the group so presented is precisely $K^{\mathrm{MW}}_2(K)$ is hardly evident from these relations.  See Hutchinson and Tao \cite[Theorem~2.5 and Corollary~2.6]{HT08}.}  We follow the argument of Hoyois \cite{Hoy18}.\footnote{The original argument of Hu and Kriz \cite{HK01} already involves a single suspension.  The subtlety here concerns the disjoint basepoint, as observed by Druzhinin \cite{Dru21}, who proved the stable relation.  Retaining the disjoint basepoint is precisely what allows us to substitute an individual unit $a$ for which $1-a$ is also a unit.}

\begin{theorem}\label{thm:steinberg-geometric}
The suspension of the pointed map
\[
\begin{aligned}
 a&\longmapsto(a,1-a)\\
 \mathrm{st}\colon(\A^1\setminus\{0,1\})_+&\longrightarrow\Gm[\wedge 2]
\end{aligned}
\]
is $\A^1$-null-homotopic.
\end{theorem}
\begin{proof}
We proceed in two steps: we first identify $\Sigma B$ with $\Sigma\Gm[\wedge 2]$ for a suitable open subset $B$ of a blow-up of $\A^2$, and then null-homotope the Steinberg map into $B$.  Blow up $(0,1),(1,0)$ in $\A^2$ and remove the strict transforms of the axes, obtaining $B$.  It is the union of two open subschemes meeting in $\Gm[\times 2]$: the first is the chart $D(1+xt)\subset\A^2_{x,t}$, where $y=1+xt$, and the second is obtained by interchanging the coordinates.  In the source of the top map below, the coordinates are the original $(x,y)$, and the attached line $y=1$ has strict transform $t=0$.  All the pushouts in the next display are pushouts of sheaves along monomorphisms, hence also homotopy pushouts.  The square
\[
\begin{tikzcd}
\Gm[\times 2]\sqcup_{\Gm\times1}(\A^1\times1) \arrow[r]\arrow[d] & D(1+xt) \arrow[d]\\
(\Gm\times\A^1)\sqcup_{\Gm\times1}(\A^1\times1) \arrow[r] & \A^2_{x,t}
\end{tikzcd}
\]
is a homotopy pushout.  Indeed, $\A^2_{x,t}$ is the union of $D(1+xt)$ and $\{x\ne0\}$, and their intersection is $\Gm[\times 2]$ in $(x,y)$-coordinates; adjoining the line $t=0$, already contained in $D(1+xt)$, gives the displayed square.  Both entries in the bottom row contract to the chosen point $(x,y)=(1,1)$: on the left, contract $y$ to $1$ on the first piece, fixing the attached line, and then contract that line to $x=1$.  The cofiber sequences therefore identify the cofibers of the vertical maps with the suspensions of the entries in the top row, and the displayed pushout identifies these two cofibers.  Thus the top map becomes an equivalence after suspension, and interchanging the coordinates gives the same conclusion for the second chart.  Gluing these equivalences along $\Sigma\Gm[\times 2]$ gives
\[
 \Sigma\Gm[\wedge 2]\simeq \Sigma\bigl(\Gm[\times 2]\cup(\A^1\times1)\cup(1\times\A^1)\bigr)\longxrightarrow{\ \sim\ }\Sigma B,
\]
where the two affine lines are attached along the unit axes of $\Gm[\times 2]$; contracting them gives the first equivalence.

We now null-homotope the composite Steinberg map into $B$. The strict transform of $x+y=1$ is an affine line, which contains the image of the Steinberg map. Contract this line to its point over $(0,1)$. In the first chart, that point is $(x,t)=(0,-1)$. Move along the exceptional affine line $x=0$ to $(0,0)$, and then along the strict transform $t=0$ of $y=1$ to $(1,0)$, which maps to $(x,y)=(1,1)$. These three affine-line homotopies keep the disjoint basepoint fixed at $(1,1)$. They give a pointed null-homotopy after concatenation in the homotopy category. Suspending and using the displayed equivalence proves the assertion.
\end{proof}

\subsubsection*{Degrees zero and two}
For definiteness we work over a perfect field of characteristic different from $2$ in the rest of this section; Proposition~\ref{prop:arbitrary-field} gives the reduction to perfect fields.  The arguments apply without change in characteristic $2$, where they are used in Section~\ref{sec:characteristic-two} and Proposition~\ref{prop:low-degree-sheaf-comparison}.  In degrees zero and two, the sheaves $\FA(n)$ are abelian for elementary reasons, and we begin by recording them.  We use the convention $\Gm[\wedge 0]=S^0$.

\begin{lemma}\label{lem:degrees-zero-two}
There are identifications $\FA(0)=\underline{\Z}$ and
\begin{equation}\label{eq:degree-two-start}
\FA(2)=\KMW_2.
\end{equation}
In particular, every pointed map $W:\Gm[\wedge 2]\to \mathbf{G}$ to a strongly $\A^1$-invariant sheaf of groups extends uniquely to a homomorphism $\Phi:\KMW_2\to \mathbf{G}$, and its values commute.
\end{lemma}

\begin{proof}
In degree zero, $\FA(0)=\piaone(S_s^1)$.  The constant sheaf $\underline{\Z}=\KM_0$ is strictly $\A^1$-invariant, so its classifying space $S^1_s$ is $\A^1$-local, and therefore $\FA(0)=\underline{\Z}$.  Correspondingly, $P_0(R)=\Z$ has one generator and no relation, and $a_{\Nis}P_0=\underline{\Z}=\FA(0)$; the rule that a symbol vanishes when one of its entries is $1$ has no application to the empty tuple.

In degree two, the first-column map $\mathrm{SL}_2\to\A^2\setminus0$ is a Zariski locally trivial affine-line bundle, and the standard sphere equivalence gives $\Sigma\Gm[\wedge 2]\simeq\A^2\setminus0\simeq\mathrm{SL}_2$. Since the fundamental sheaf of an $H$-group is abelian, we see $\FA(2)$ is abelian and strongly $\A^1$-invariant, hence strictly $\A^1$-invariant \cite[Corollary 5.45]{Mor12}.  Its free strongly invariant universal property therefore identifies it with the free strictly invariant sheaf on $\Gm[\wedge 2]$, which is $\KMW_2$ by \cite[Theorem 3.37]{Mor12}.  The last assertion is the universal property of $\FA(2)$, combined with this identification.
\end{proof}

We will frequently fix all but two of the entries of a pointed map $\Gm[\wedge m]\to\mathbf{G}$ at units on a smooth scheme $U$.  To apply Lemma~\ref{lem:degrees-zero-two} to the resulting family, observe that the sheaf $V\mapsto\mathbf{G}(U\times V)$ is again strongly $\aone$-invariant.  Indeed, it is the fundamental sheaf of the $\aone$-local mapping space $\underline{\operatorname{Map}}(U,B\mathbf{G})$ pointed by the constant map, as one sees by taking loops \cite[Theorem~6.1]{Mor12}.  By adjunction we may apply the lemma with this sheaf as target.  Evaluating at two units on $U$ and pulling back along the diagonal $U\to U\times U$ gives the desired identities in $\mathbf{G}(U)$.

\subsubsection*{The interchange of factors and the hyperbolic relation}
Let us now interchange the two factors of $\Gm[\wedge 2]$.  In the join description of $\A^2\setminus0$, interchanging the two coordinates also reverses the suspension coordinate.  On the other hand, the permutation matrix differs from $\operatorname{diag}(-1,1)$ by a product of elementary matrices.  Comparing the two descriptions gives the following identity among universal symbols, which under the identification $\FA(2)=\KMW_2$ is Morel's graded commutativity \cite[Lemma~3.7]{Mor12} in degree two.

\begin{lemma}\label{lem:swap-epsilon}
In $\FA(2)$ the universal symbols satisfy
\[
 x(b,a)^{-1}=x(-a,b)\,x(-1,b)^{-1}.
\]
Equivalently, under the identification $\FA(2)=\KMW_2$ of Lemma~\ref{lem:degrees-zero-two}, the suspension of the interchange of the two factors of $\Gm[\wedge 2]$ acts on $\KMW_2$ by multiplication by $\epsilon=-\langle-1\rangle$, i.e., $[b][a]=\epsilon[a][b]$.
\end{lemma}
\begin{proof}
We work in the join coordinates on $\A^2\setminus0$ fixed before Proposition~\ref{prop:hopf-formula}, in which $x(a,b)$ is represented by the loop
\[
 \gamma(1,1)\,\gamma(a,1)^{-1}\,\gamma(a,b)\,\gamma(1,b)^{-1}.
\]
We compute the effect on universal symbols of the interchange of coordinates and of $\operatorname{diag}(-1,1)$, acting on column vectors, and then show that the two maps are $\aone$-homotopic.  Since $\FA(2)$ is abelian by Lemma~\ref{lem:degrees-zero-two}, changing the base point along a path does not affect the induced endomorphism of $\FA(2)$.  For the same reason, freely $\aone$-homotopic self-maps of $\A^2\setminus0$ induce the same endomorphism: the induced endomorphisms differ by conjugation by the track of the base point.

\emph{Step 1: the interchange of coordinates.}  The map $(x,y)\mapsto(y,x)$ exchanges the two pieces $\Gm\times\A^1$ and $\A^1\times\Gm$ of the homotopy pushout, and sends the point $a$ of the first copy to the point $a$ of the second.  It therefore carries $\gamma(a,b)$ to $\gamma(b,a)$ traversed backwards, and carries the loop representing $x(a,b)$ to the loop
\[
 \gamma(1,1)^{-1}\,\gamma(1,a)\,\gamma(b,a)^{-1}\,\gamma(b,1)
\]
based at the point $1$ of the second copy.  Conjugating by $\gamma(1,1)$ returns it to the base point and gives $\gamma(1,a)\gamma(b,a)^{-1}\gamma(b,1)\gamma(1,1)^{-1}$, which represents $x(b,a)^{-1}$.

\emph{Step 2: the diagonal matrix.}  The map $(x,y)\mapsto(-x,y)$ preserves both pieces and carries $\gamma(a,b)$ to $\gamma(-a,b)$.  It therefore carries the loop representing $x(a,b)$ to
\[
 \gamma(-1,1)\,\gamma(-a,1)^{-1}\,\gamma(-a,b)\,\gamma(-1,b)^{-1},
\]
based at the point $-1$ of the first copy.  Conjugating by the path $\gamma(1,1)\gamma(-1,1)^{-1}$ from the point $1$ to the point $-1$ gives
\[
 \gamma(1,1)\gamma(-a,1)^{-1}\gamma(-a,b)\gamma(-1,b)^{-1}\gamma(-1,1)\gamma(1,1)^{-1},
\]
which represents $x(-a,b)\,x(-1,b)^{-1}$.

\emph{Step 3: the homotopy.}  In $\mathrm{GL}_2$ we have
\[
 \begin{pmatrix}0&1\\1&0\end{pmatrix}
 =\begin{pmatrix}-1&0\\0&1\end{pmatrix}
 \begin{pmatrix}1&-1\\0&1\end{pmatrix}
 \begin{pmatrix}1&0\\1&1\end{pmatrix}
 \begin{pmatrix}1&-1\\0&1\end{pmatrix}.
\]
Replacing each off-diagonal entry $t$ of the elementary matrices by $\lambda t$, for $\lambda\in\A^1$, gives an $\aone$-homotopy through automorphisms of $\A^2\setminus0$ from $\operatorname{diag}(-1,1)$ to the interchange of coordinates.  Thus the endomorphisms computed in Steps~1 and~2 agree, which proves the first assertion.

Under $x(a,b)=[a][b]$, the multiplication relation gives $[-a]-[-1]=(1+\eta[-1])[a]=\langle-1\rangle[a]$, so the first assertion reads $-[b][a]=\langle-1\rangle[a][b]$, i.e., $[b][a]=\epsilon[a][b]$.  The suspension of the interchange of factors sends $x(a,b)$ to $x(b,a)$, which proves the second assertion.
\end{proof}

Step 1 shows that the interchange of coordinates of $\A^2\setminus0$ is the suspension of the interchange of factors of $\Gm[\wedge 2]$, followed by reversal of the suspension coordinate.  The latter acts by $-1$ on the abelian group $\FA(2)$, which accounts for the sign in $-\epsilon=\langle-1\rangle$.

Lemma~\ref{lem:swap-epsilon} also explains the hyperbolic relation $\eta\mathfrak h=0$ of Milnor--Witt $K$-theory.  Since $1-\epsilon=1+\langle-1\rangle=\mathfrak h$, the relation is equivalent to $\epsilon\eta=\eta$, i.e., to the compatibility of the interchange of factors with $\eta$.  This compatibility comes from the commutativity of multiplication in $\Gm$, since $\eta$ arises as a multiplication defect (see Corollary~\ref{cor:hopf-defect}).  Working in $\FA(2)=\KMW_2$, we see this relation after multiplication by three symbols.

\begin{corollary}\label{cor:hyperbolic-from-swap}
For units $a$, $b$ and $c$ on a smooth scheme, the multiplication relation and Lemma~\ref{lem:swap-epsilon} imply
\[
 \epsilon\eta[a][b][c]=\eta[a][b][c],\qquad\text{i.e.,}\qquad \eta\mathfrak h[a][b][c]=0.
\]
Consequently the hyperbolic relations in the homogeneous presentation of Lemma~\ref{lem:homogeneous-presentation} in degrees at least two follow from the multiplication relation and the interchange formula of Lemma~\ref{lem:swap-epsilon}.
\end{corollary}
\begin{proof}
Indeed, since $ab=ba$ we have
\[
 \eta[a][b][c]=([ab]-[a]-[b])[c]=\eta[b][a][c]=\epsilon\eta[a][b][c],
\]
where the last equality is Lemma~\ref{lem:swap-epsilon}.  Since $\eta$ and $\mathfrak h$ are central, multiplying by powers of $\eta$ and further symbols gives the assertion in every degree at least two.
\end{proof}

Let us record a consequence of this computation for use here and in Section~\ref{sec:whitehead-central}.  Suppose $w(u_1,\ldots,u_m)$ is a pointed function of $m\geq2$ units with values in a group.  Choose any ordered pair of distinct positions and fix all the other entries.  Suppose the resulting function $W$ always satisfies
\begin{equation}\label{eq:interchange-units}
 W(b,a)=W(-1,b)\,W(-a,b)^{-1}.
\end{equation}
For instance, this holds for every pointed map $\Gm[\wedge m]\to\mathbf{G}$ with $\mathbf{G}$ strongly $\aone$-invariant, by Lemmas~\ref{lem:degrees-zero-two} and~\ref{lem:swap-epsilon} and the observation about families above.

Suppose we interchange the $i$th and $j$th entries of $w$.  By \eqref{eq:interchange-units}, the value after the interchange is
\[
 w(\ldots,-1,\ldots)\,w(\ldots,-u_i,\ldots)^{-1},
\]
where both replacements are made in position $i$.  The point is that this expression is independent of $j$.  Thus the transpositions $(i\,j)$ and $(i\,\ell)$ have the same effect on $w$, so their product preserves $w$.  Since the $3$-cycles generate the alternating group, every even permutation preserves $w$.  In particular, if $w$ is symmetric in any one pair of entries, it is symmetric in all of them.

While $W$ itself need not be symmetric, its multiplication defect is symmetric in the first two variables as soon as the values of $W$ commute.  Combining this observation with \eqref{eq:interchange-units} gives the hyperbolic relation.

\begin{corollary}\label{cor:geometric-hyperbolic}
Suppose $\mathbf{G}$ is a strongly $\aone$-invariant sheaf of groups and $W:\Gm[\wedge 2]\to\mathbf{G}$ is a pointed map.  For every $r\geq0$, the multiplication defect $W_{r+1}$ is symmetric in all its entries.  Moreover, for any tuples $\mathbf u,\mathbf v$ of units on a smooth scheme with $|\mathbf u|+|\mathbf v|=r+3$, we have
\[
 W_{r+2}(\mathbf u,-1,\mathbf v)\,W_{r+1}(\mathbf u,\mathbf v)^2=1.
\]
\end{corollary}
\begin{proof}
We first check that we may apply the interchange formula to the successive multiplication defects.  The argument of Corollary~\ref{cor:hyperbolic-from-swap} will then apply to their values.

\emph{Pointedness.}  We show by induction on $r$ that $W_r$ is pointed in every variable and takes values in the subgroup generated by the values of $W$.  For $r=0$ both assertions follow from $W_0=W$.  Suppose both assertions hold for $W_r$.  For a tuple $\mathbf t$ of $r+1$ units, recall that
\[
 W_{r+1}(a,b,\mathbf t)=W_r(ab,\mathbf t)W_r(a,\mathbf t)^{-1}W_r(b,\mathbf t)^{-1}.
\]
By induction all three factors belong to the indicated subgroup.  If any entry of $\mathbf t$ is $1$, all three factors are trivial.  If $a=1$, the middle factor is trivial and the other two cancel.  If $b=1$, the last factor is trivial and the first two cancel.  This completes the induction.  Thus, fixing all but two entries of $W_r$ gives a pointed map to which \eqref{eq:interchange-units} applies.

\emph{Symmetry.}  By Lemma~\ref{lem:degrees-zero-two} the subgroup generated by the values of $W$ is abelian.  Since $ab=ba$, the displayed formula for $W_{r+1}$ is therefore symmetric in $a$ and $b$.  By the observation following \eqref{eq:interchange-units}, symmetry in these two entries implies symmetry in all $r+3$ entries.

\emph{The hyperbolic relation.}  By symmetry of $W_{r+2}$ it suffices to insert $-1$ in the first position.  Writing the abelian subgroup above additively, we obtain
\begin{align*}
 W_{r+2}(-1,a,b,\mathbf t)
 &=W_{r+1}(-a,b,\mathbf t)-W_{r+1}(-1,b,\mathbf t)-W_{r+1}(a,b,\mathbf t)\\
 &=-W_{r+1}(b,a,\mathbf t)-W_{r+1}(a,b,\mathbf t)
 =-2W_{r+1}(a,b,\mathbf t)
\end{align*}
by \eqref{eq:interchange-units} and symmetry of $W_{r+1}$.
\end{proof}

The restriction $r\geq0$ is essential.  Taking $r=-1$ would give $W_1(-1,a,b)W(a,b)^2=1$, i.e., $\mathfrak h[a][b]=0$ for Milnor--Witt symbols.  This is false in general, and indeed $W$ itself need not be symmetric.

\subsubsection*{Iterated multiplication defects}
We can now check the four families of relations of Definition~\ref{def:intro-presentation} directly.  The only point requiring a little care is the multiplication relation in the second variable of $W$ itself, since we cannot appeal to the symmetry of $W$.

\begin{lemma}\label{lem:two-variable-relations}
Suppose $\mathbf{G}$ is a strongly $\aone$-invariant sheaf of groups and $W:\Gm[\wedge 2]\to\mathbf{G}$ is a pointed map.  Then $W$ satisfies the commutation, Steinberg, multiplication and hyperbolic relations of Definition~\ref{def:intro-presentation}.  If $\Phi:\KMW_2\to\mathbf{G}$ is the unique homomorphism extending $W$ given by Lemma~\ref{lem:degrees-zero-two}, then for every $r\geq0$ we have
\[
 W_r(u_1,\ldots,u_{r+2})=\Phi\bigl(\eta^r[u_1]\cdots[u_{r+2}]\bigr).
\]
\end{lemma}
\begin{proof}
We work with units on a smooth scheme $U$.  Commutation follows from Lemma~\ref{lem:degrees-zero-two}, and Corollary~\ref{cor:geometric-hyperbolic} gives the hyperbolic relation.  For the Steinberg relation, fix all but two adjacent entries of $W_r$.  By adjunction as in Corollary~\ref{cor:hopf-defect}, evaluation at $(a,1-a)$ amounts to precomposition with the suspended Steinberg map, which is null-homotopic by Theorem~\ref{thm:steinberg-geometric}.  Here we use the observation about families following Lemma~\ref{lem:degrees-zero-two}.

It remains to check the multiplication relation.  In the first variable this is the definition of $W_{r+1}$, since the values commute.  If $r\geq1$, both $W_r$ and $W_{r+1}$ are symmetric by Corollary~\ref{cor:geometric-hyperbolic}, so we may split any entry.  For $r=0$, write the subgroup generated by the values of $W$ additively.  Applying \eqref{eq:interchange-units} to $(s,t)\mapsto W(t,s)$ gives
\[
 W(a,t)=W(t,-1)-W(t,-a).
\]
Taking the multiplication defect in $t$ gives
\begin{align*}
 W(a,bc)-W(a,b)-W(a,c)
 &=W_1(b,c,-1)-W_1(b,c,-a)\\
 &=W_1(b,a,c)=W_1(a,b,c).
\end{align*}
Indeed, the second equality is \eqref{eq:interchange-units} applied to the last two entries of $W_1$, taken in reverse order, and the last follows from symmetry.  This proves the multiplication relation in the second variable as well.

Finally, let us identify the successive multiplication defects in Milnor--Witt $K$-theory.
Returning to multiplicative notation, we prove the formula for $W_r$ in the statement by induction on $r$.  For $r=0$ it says precisely that $W(a,b)=\Phi([a][b])$.  Suppose the formula holds for $r$ and fix a tuple $\mathbf v$ of $r+1$ units.  By definition of the multiplication defect and the induction hypothesis,
\begin{align*}
 W_{r+1}(a,b,\mathbf v)
 &=W_r(ab,\mathbf v)W_r(a,\mathbf v)^{-1}W_r(b,\mathbf v)^{-1}\\
 &=\Phi\bigl(\eta^r[ab][\mathbf v]\bigr)
   \Phi\bigl(\eta^r[a][\mathbf v]\bigr)^{-1}
   \Phi\bigl(\eta^r[b][\mathbf v]\bigr)^{-1}\\
 &=\Phi\bigl(\eta^r([ab]-[a]-[b])[\mathbf v]\bigr)\\
 &=\Phi\bigl(\eta^{r+1}[a][b][\mathbf v]\bigr).
\end{align*}
The third equality uses the fact that $\Phi$ is a homomorphism from the additive group of $\KMW_2(U)$, and the last is the multiplication relation in Milnor--Witt $K$-theory.  This completes the induction.
\end{proof}

Geometrically, by Corollary~\ref{cor:hopf-defect} and induction on $r$, the defect $W_r$ is adjoint to the composite \[ \Sigma\Gm[\wedge (r+2)] \longxrightarrow{\widehat\eta_{r+1}}\Sigma\Gm[\wedge (r+1)] \longrightarrow\cdots\longxrightarrow{\widehat\eta_2} \Sigma\Gm[\wedge 2]\longxrightarrow{\bar W}B\mathbf{G}, \] with no Hopf maps when $r=0$.  In this sense, the multiplication defects are the motivic counterpart of precomposition with iterated Hopf maps.  The identity $\epsilon\eta=\eta$ also explains why the inversion used to normalize the Hopf map in \eqref{eq:ordered-hopf} does not change its stable class, since inversion acts stably by $\epsilon$ \cite[Lemmas~3.5--3.7 and~7.25]{Mor12}.

\subsubsection*{The homogeneous Milnor--Witt presentation}
Conversely, read as additive relations on the symbols $\eta^r[u_1]\cdots[u_{r+2}]$, the last three relations give a presentation of $K_2^{\mathrm{MW}}(F)$ over a field $F$.  We recall the statement in arbitrary positive degree.

\begin{lemma}[Morel {\cite[Definition~3.3 and Lemma~3.4, p.~50]{Mor12}}]\label{lem:homogeneous-presentation}
If $F$ is a field and $m\geq1$, then $K_m^{\mathrm{MW}}(F)$ is the abelian group on symbols $\eta^r[u_1]\cdots[u_{m+r}]$, $r\geq0$, subject to the following relations: a symbol vanishes if two adjacent entries are $a,1-a$; splitting any entry $ab$ gives the sum of the two symbols with entries $a$ and $b$ and the symbol with entries $a,b$ and one additional $\eta$; and insertion of $-1$ with two additional $\eta$'s is minus twice the symbol with one additional $\eta$. These relations may be imposed in any position.
\end{lemma}

As Morel observes, once we use centrality of $\eta$ to move all powers of $\eta$ to the left, it suffices to take the degree-$m$ part of the ideal of relations in the graded ring.  Multiplying the Steinberg, multiplication and hyperbolic relations on either side by monomials gives precisely the relations above in every position.

\subsubsection*{The canonical comparison}
The presentation of $P_n$ is compatible with filtered colimits of rings since words and proofs of relations involve only finitely many units and equalities.  Thus, for an essentially smooth field extension $F/k$, we have $a_{\Nis}P_n(F)=P_n(F)$ since Nisnevich covers of a field split.  Imposing the four families on the free sheaf of groups $\FNis(\Gm[\wedge n])$, whose sections are generated by the universal symbols $x(u_1,\ldots,u_n)$ subject to the basepoint relations, gives an epimorphism $\FNis(\Gm[\wedge n])\longtwoheadrightarrow a_{\Nis}P_n$.  We can now construct the comparison map.

\begin{proposition}\label{prop:formal-canonical-comparison}
For every strongly $\A^1$-invariant sheaf of groups $\mathbf{G}$, a pointed map $\Gm[\wedge n]\to \mathbf{G}$ extends uniquely to a homomorphism $a_{\Nis}P_n\to \mathbf{G}$. In particular, the universal symbol induces a canonical comparison \[ a_{\Nis}P_n\longrightarrow\FA(n). \]
\end{proposition}
\begin{proof}
The pointed map extends to a homomorphism $\FNis(\Gm[\wedge n])\to\mathbf{G}$.  A pointed word whose coefficients are units on a smooth $k$-scheme $U$ defines a pointed map $(\Gm\wedge\Gm)|_U\to\mathbf{G}|_U$.  By the observation following Lemma~\ref{lem:degrees-zero-two}, we may apply Lemma~\ref{lem:two-variable-relations} to this family.  Thus the four families of relations hold in $\mathbf{G}(U)$, and the homomorphism factors through $a_{\Nis}P_n$.  Uniqueness follows from the epimorphism $\FNis(\Gm[\wedge n])\twoheadrightarrow a_{\Nis}P_n$.
\end{proof}

The proposition does not say that the comparison map is an epimorphism, i.e., that the universal symbols generate $\FA(n)$.  This is not formal, as we explain at the end of this section, and we establish it in Proposition~\ref{prop:formal-comparison-criterion}.

\subsubsection*{Degree one}
We now use the identification \eqref{eq:degree-two-start} to express the factor set in degree $1$ as a Milnor--Witt symbol.

\begin{proposition}\label{prop:degree-one-schreier}
If $x\colon\Gm\to\FA(1)$ is the universal pointed map, then there is a central extension \[ 1\longrightarrow\KMW_2\longxrightarrow{j}\FA(1) \longrightarrow\Gm\longrightarrow1, \] in which
\begin{equation}\label{eq:degree-one-defect}
j([a][b])=x(a)x(b)x(ab)^{-1}.
\end{equation}
The section $x$ identifies the underlying sheaf of sets with $\KMW_2\times\Gm$, with multiplication
\begin{equation}\label{eq:degree-one-law}
(\alpha,u)(\beta,v)=(\alpha+\beta+[u][v],uv).
\end{equation}
\end{proposition}
\begin{proof}
We follow Morel's description of the extension in \cite[Remark~7.30, pp.~192--193]{Mor12}.  We first give two descriptions of the same short exact sequence, one in terms of free groups and the other in terms of joins.  We then pass to $\aone$-localization and finally check centrality and compute the multiplication law.

\emph{Step 1: the kernel before localization.}  Suppose first that $G$ is a discrete group.  Write $F(G)$ for the free group on the underlying pointed set of $G$ and $x(g)$ for the generator corresponding to $g$, with $x(1)=1$.  By freeness we have a surjection
\[
\begin{aligned}
 x(g)&\longmapsto g\\
 F(G)&\longrightarrow G.
\end{aligned}
\]
In Milnor's model of $\Omega\Sigma G$ (see \cite{Mil72} and \cite[Proposition~4.15]{Cur71}), this is the map
\[
 \Omega\Sigma G\longrightarrow\Omega BG\simeq G
\]
obtained by looping the map $\Sigma G\to BG$ adjoint to the identity of $G$.

By the Nielsen--Schreier theorem the kernel is free.  To see which elements freely generate it, take the $x(g)$ as coset representatives and put
\[
 c(g,u)=x(g)x(u)x(gu)^{-1}.
\]
Reading a word from left to right, we collect the factors in the kernel by means of the identities
\[
 x(g)x(u)=c(g,u)x(gu),\qquad
 x(g)x(u)^{-1}=c(gu^{-1},u)^{-1}x(gu^{-1}).
\]
The coset representative left at the end is $x(1)$ precisely when the word lies in the kernel.  This proves that the $c(g,u)$ generate the kernel.  Since each coset representative has length at most one, the representatives form a Schreier system.  By Schreier's theorem the nontrivial $c(g,u)$ freely generate the kernel \cite{Sch27}, \cite[Theorem~4.6, p.~139]{Cur71}.\footnote{\interlinepenalty=10000\relax Morel was intimately familiar with Curtis's paper.  Indeed, immediately after describing $\piaone(\mathbb P^1)$ by means of the Hopf map \cite[Theorem~7.29]{Mor12}, Morel \cite[Remark~7.30]{Mor12} explicitly cites Curtis's formulation of Schreier's theorem and applies it to the surjection at hand.  We write $\FNis$ for the functor Morel denotes by $F$.}  Now $c(g,u)=1$ precisely when $g=1$ or $u=1$.  Thus we have an isomorphism, natural in $G$,
\[
\begin{aligned}
 x(g,u)&\longmapsto c(g,u)\\
 F(G\wedge G)&\longxrightarrow{\ \sim\ }\ker(F(G)\to G).
\end{aligned}
\]

For a sheaf of groups $G$, applying this construction sectionwise and sheafifying gives a short exact sequence
\[
 1\longrightarrow\FNis(G\wedge G)\longrightarrow\FNis(G)\longrightarrow G\longrightarrow1.
\]
There is also a geometric description of this sequence.  The pullback of the universal $G$-torsor along $\Sigma G\to BG$ is the first stage of Milnor's join construction of universal bundles \cite[\S\S3--4, pp.~432--433]{Mil56}.  Applying this construction sectionwise gives a simplicial fiber sequence
\[
 \Sigma(G\wedge G)\simeq G*G\longrightarrow\Sigma G\longrightarrow BG.
\]
On passing to fundamental sheaves of groups we recover the surjection above.  To see explicitly which identification of the join with $\Sigma(G\wedge G)$ gives the Schreier generators, write $\gamma(a,b)$ for the edge of $G*G$ joining $a$ in the first copy of $G$ to $b$ in the second, and observe that under the diagonal left action of $G$ the orbit of the edge $\gamma(a,b)$ is indexed by $a^{-1}b$.  Thus $\gamma(a,b)$ projects to $x(a^{-1}b)$ in the reduced suspension.  The edges $\gamma(1,b)$ and $\gamma(a,a)$ form a spanning tree.  On collapsing this tree, index the remaining edge $\gamma(g,gu)$ by $(g,u)$.  The corresponding loop
\[
 \gamma(1,g)\,\gamma(g,g)^{-1}\,\gamma(g,gu)\,\gamma(1,gu)^{-1}
\]
projects to $x(g)x(u)x(gu)^{-1}=c(g,u)$.

\emph{Step 2: localization.}  Take $G=\Gm$.  Since $\Gm$ is strongly $\aone$-invariant, the pullback torsor is an $\aone$-covering and remains a covering with fiber $\Gm$ after $\aone$-localization \cite[Lemmas~7.5--7.9]{Mor12}.  Its total space is $\aone$-connected, so the long exact sequence in homotopy gives
\[
 1\longrightarrow\FA(2)\longrightarrow\FA(1)\longrightarrow\Gm\longrightarrow1.
\]
With the choice of spanning tree above and the identification \eqref{eq:degree-two-start}, the Schreier generator $x(a)x(b)x(ab)^{-1}$ corresponds to the symbol $[a][b]$, which gives \eqref{eq:degree-one-defect}.

\emph{Step 3: centrality and the multiplication law.}  Associativity gives \[ x(a)j([b][c])x(a)^{-1} =j([a][b])j([ab][c])j([a][bc])^{-1}. \] In Milnor--Witt $K$-theory,
\begin{align*}
[a][b]+[ab][c]-[a][bc] &=[a][b]+[a][c]+[b][c]+\eta[a][b][c]\\ &\quad-[a][b]-[a][c]-\eta[a][b][c]\\ &=[b][c].
\end{align*}
Thus $x(a)$ commutes with $j([b][c])$. The symbols $[a][b]$ generate $K_2^{\mathrm{MW}}$ over fields: each symbol with a factor $\eta$ is a multiplication defect of a symbol with one fewer factor $\eta$.  The injectivity of sections of an $\A^1$-invariant sheaf into its sections over function fields \cite[Corollary 2.4]{Bac24}, applied to $\FA(1)$, therefore gives centrality as a statement of sheaves. Every section of $\FA(1)$ has a unique expression $j(\alpha)x(u)$, since its image in $\Gm$ determines $u$ and its remaining factor lies in the kernel. Multiplication of these expressions gives \eqref{eq:degree-one-law}.\footnote{The work of Morel and Sawant brings us full circle.  Their motivic version of Matsumoto's theorem extends the identification $\piaone(\mathrm{SL}_2)\cong\KMW_2$ to all split symplectic groups \cite[Theorem~1 and Remark~2]{MS23}.  For $K$ infinite, restricting Moore's section of the universal central extension of $\mathrm{SL}_2(K)$ to the diagonal torus yields the factor set $c(u,v)$ \cite[\S9, especially Theorem~9.2]{Moo68}.  This is precisely the factor set in \eqref{eq:degree-one-defect} under the identification $c(u,v)\mapsto [u][v]$ of \cite[Theorem~2.5]{HT08}.  Thus $\piaone(\mathbb P^1)(K)$ realizes geometrically the pullback of the Matsumoto--Moore extension along $K^\times\hookrightarrow\mathrm{SL}_2(K)$.}
\end{proof}

\begin{remark}
The injection $j$ uses values of the factor set as generators of the kernel. The injection $j'$ obtained from the geometric Hopf map in Proposition~\ref{prop:hopf-formula} instead satisfies \[ j'([a][b])=x(a^{-1})^{-1}x(a^{-1}b)x(b)^{-1}. \] These injections are related by $j=j'\circ\langle-1\rangle$. Indeed, the Milnor--Witt identities give $-[a^{-1}][b]=\langle-1\rangle[a][b]$. Consequently the multiplication law in the coordinates $j'(\alpha)x(u)$ has correction term $-[u^{-1}][v]$, whereas \eqref{eq:degree-one-law} has correction term $[u][v]$. These are two normalizations of the same group \cite[Theorem 7.29 and Remark 7.30]{Mor12}.
\end{remark}

The following description of the commutator subgroup is implicit in Morel's computation \cite[Theorem~7.29]{Mor12} and was explicitly noted over fields by Choudhury and Hogadi \cite[Remark~4.2, p.~187]{CH22}.

\begin{corollary}\label{cor:degree-one-commutators}
In the normalization of Proposition~\ref{prop:degree-one-schreier}, \[ [x(a),x(b)]=j((1+\langle-1\rangle)[a][b]),\qquad \Gamma_2\FA(1)=j((1+\langle-1\rangle)\KMW_2),\qquad \Gamma_3\FA(1)=1. \] In these coordinates the abelianization map is
\[
\begin{aligned}
 j(\alpha)x(u)&\longmapsto [u]-\eta\alpha\\
 \FA(1)&\longrightarrow\KMW_1.
\end{aligned}
\]
\end{corollary}
\begin{proof}
The multiplication law gives the commutator $j([a][b]-[b][a])$. The Milnor--Witt symmetry $[b][a]=-\langle-1\rangle[a][b]$ gives the first formula. As $j(\KMW_2)$ is central, the commutator of $j(\alpha)x(a)$ and $j(\beta)x(b)$ is just $[x(a),x(b)]$.  Since pure symbols generate $\KMW_2$ over essentially smooth henselian local rings (see Lemmas~\ref{lem:units} and~\ref{lem:char-two-local-units}), these commutators generate $j(\mathfrak h\KMW_2)$ as a sheaf, and centrality gives $\Gamma_3\FA(1)=1$. The abelianization is an extension of $\Gm$ by $\KMW_2/(1+\langle-1\rangle)\KMW_2$. The latter is strictly invariant by \cite[Corollary 6.24]{Mor12}; the cohomology sequence then makes the extension strictly invariant as well. Its universal property identifies it with the free strictly invariant abelian sheaf on $\Gm$, namely $\KMW_1$ \cite[Theorem 3.37]{Mor12}. Its map sends $x(u)$ to $[u]$ and therefore sends the value $j([a][b])$ of the factor set to $[a]+[b]-[ab]=-\eta[a][b]$, as asserted.
\end{proof}

We now revisit the description of $\FA(1)$ above from the point of view of generators and relations.  In particular, we claim that, over fields, the relations of Definition~\ref{def:intro-presentation} already suffice to recover the central extension just described.

\begin{proposition}\label{prop:degree-one-field-presentation}
If $F/k$ is a field extension, then the canonical comparison identifies $P_1(F)$ with $\FA(1)(F)$, and every element has a unique expression $j(\alpha)x(u)$ with $\alpha\in K_2^{\mathrm{MW}}(F)$ and $u\in F^\times$.
\end{proposition}

To establish this assertion, we would like to recover the factor set describing the central extension directly from the defining relations.  Consider the expression
\[
 x(a)x(b)x(ab)^{-1}.
\]
Setting either $a$ or $b$ equal to $1$ and using $x(1)=1$ leaves two inverse factors.  Thus this word is pointed and the relations of Definition~\ref{def:intro-presentation} apply to it.  In particular, its values commute with one another.  However, we must show that these values commute with every generator $x(c)$ and hence lie in the center of $P_1(F)$.  Since the same argument applies to any pointed one-variable word in the generators of $P_n(R)$, we establish the following slightly more general assertion.

\begin{lemma}\label{lem:one-variable-from-two}
If $w(s)$ is a pointed one-variable word in the generators of $P_n(R)$, then the values of $w$ satisfy all the defining relations of $P_1(R)$.  In particular,
\[
 [w(a)w(b)w(ab)^{-1},w(c)]=1,
\]
so the multiplication defects of $w$ are central in the subgroup generated by the values of $w$.
\end{lemma}
\begin{proof}
Substitution of $w(s)$ for the generator $x(s)$ sends every pointed word in two variables in the degree-one presentation to such a word in the generators of $P_n(R)$.  Indeed, substituting $cs^pt^q$ for the variable in an entry $du^e$ of $w(u)$ gives $dc^es^{pe}t^{qe}$, and the cancellations at $s=1$ or $t=1$ are preserved.  Thus all defining relations of $P_1(R)$ hold on the values of $w$.

For the centrality assertion, consider the word $d_0(s,t)=w(s)w(t)w(st)^{-1}$, which is pointed in both variables, and write $d_{r+1}$ for the multiplication defect of $d_r$, with the recursion of Definition~\ref{def:pointed-word}.  The defining relations therefore make the values of $d_0$ commute with one another and impose on its iterated defects all the homogeneous degree-two relations.  We compute $d_0(a,b)d_0(ab,c)$ in two ways.  On the one hand, use the multiplication relation to expand $d_0(a,bc)$ in its second entry and $d_0(ab,c)$ in its first.  Both expansions involve the same next defect $d_1(a,b,c)$, which cancels, and since the remaining values commute we obtain the cocycle identity
\[
 d_0(a,b)d_0(ab,c)=d_0(b,c)d_0(a,bc).
\]
On the other hand, associativity of the original words gives
\[
 d_0(a,b)d_0(ab,c)=w(a)d_0(b,c)w(a)^{-1}d_0(a,bc).
\]
Comparing the two expressions shows that $w(a)$ commutes with $d_0(b,c)$, which is the required centrality after renaming the variables.
\end{proof}

\begin{proof}[Proof of Proposition~\ref{prop:degree-one-field-presentation}]
Applying Lemma~\ref{lem:one-variable-from-two} to $w(s)=x(s)$, we see that
\[
 d_0(a,b)=x(a)x(b)x(ab)^{-1}
\]
is central in $P_1(F)$.  The same is therefore true of its successive multiplication defects
\[
 d_{r+1}(a,b,\mathbf v)=d_r(ab,\mathbf v)d_r(a,\mathbf v)^{-1}d_r(b,\mathbf v)^{-1}.
\]
By Definition~\ref{def:intro-presentation}, the $d_r$ satisfy the homogeneous degree-two Milnor--Witt relations of Lemma~\ref{lem:homogeneous-presentation}, i.e., the adjacent Steinberg relation, the multiplication-defect relation in every position, and
\[
 d_{r+2}(\mathbf u,-1,\mathbf v)d_{r+1}(\mathbf u,\mathbf v)^2=1.
\]
The relations just deduced give a homomorphism
\[
\begin{aligned}
 \eta^r[u_1]\cdots[u_{r+2}]&\longmapsto d_r(u_1,\ldots,u_{r+2})\\
 j\colon K_2^{\mathrm{MW}}(F)&\longrightarrow P_1(F)
\end{aligned}
\]
whose image is the central subgroup generated by the values of the $d_r$.  Using $x(a)x(b)=d_0(a,b)x(ab)$, and the same identity to eliminate inverses, we can write every word as $j(\alpha)x(u)$. Since the defining relations hold in every strongly $\A^1$-invariant sheaf of groups, the universal symbol gives a homomorphism $P_1(F)\to\FA(1)(F)$ (see Proposition~\ref{prop:formal-canonical-comparison}). In the coordinates of Proposition~\ref{prop:degree-one-schreier}, it sends $j(\alpha)x(u)$ to $(\alpha,u)$, so an expression is the identity only when $\alpha=0$ and $u=1$. Thus the comparison is an isomorphism and the expression $j(\alpha)x(u)$ is unique.
\end{proof}

\subsubsection*{Generation by universal symbols}
We pause to explain why generation by universal symbols, which we have just seen in degree one, cannot be taken for granted.  The remark describes what would have to be proved, and the example shows that the corresponding assertion fails for some pointed sheaves.

\begin{remark}\label{rem:localization-generation}
It would, of course, be nice to know that the comparison map of Proposition~\ref{prop:formal-canonical-comparison} is surjective {\em a priori}, but such an assertion is not formal.  More generally, given a pointed sheaf $\mathscr S$, one may ask whether the canonical homomorphism $\FNis(\mathscr S)\to\boldsymbol\pi_1(\mathrm{L}_{\mathrm{mot}}\Sigma\mathscr S)$ is an epimorphism.  To see why this requires some argument, form the suspension and loop space in Nisnevich sheaves of spaces and consider the factorization
\[
 \FNis(\mathscr S)=\boldsymbol\pi_0(\Omega\Sigma\mathscr S)
 \longtwoheadrightarrow \boldsymbol\pi_0(\mathrm{L}_{\mathrm{mot}}\Omega\Sigma\mathscr S)
 \longrightarrow \boldsymbol\pi_1(\mathrm{L}_{\mathrm{mot}}\Sigma\mathscr S).
\]
The first arrow is an epimorphism by \cite[\S2, Corollary~3.22]{MV99}.  Since motivic spaces are closed under limits, $\Omega\mathrm{L}_{\mathrm{mot}}\Sigma\mathscr S$ is $\aone$-local.  This gives the comparison map
\[
 \mathrm{L}_{\mathrm{mot}}\Omega\Sigma\mathscr S
 \longrightarrow \Omega\mathrm{L}_{\mathrm{mot}}\Sigma\mathscr S
\]
inducing the second arrow.  By \cite[Theorem~6.46]{Mor12}, this comparison is an equivalence if and only if $\boldsymbol\pi_0(\mathrm{L}_{\mathrm{mot}}\Omega\Sigma\mathscr S)$ is strongly $\aone$-invariant.

Already for $\mathscr S=\Gm$ the second arrow fails to be injective.  Indeed, write $e_u$ for the generator corresponding to $u$ in the free abelian Nisnevich sheaf $\Z[\Gm]$.  Since this sheaf is $\aone$-invariant \cite[\S4]{Cho14}, the homomorphism
\[
\begin{aligned}
 x(u)&\longmapsto e_u-e_1\\
 \FNis(\Gm)&\longrightarrow\Z[\Gm]
\end{aligned}
\]
factors through the first arrow.  Over $k(t)$ the word
\[
 x(t)x(1-t)x(t(1-t))^{-1}
\]
therefore survives the first arrow, since its image in $\Z[\Gm](k(t))$ is $e_t+e_{1-t}-e_{t(1-t)}-e_1\ne0$.  On the other hand, its image in $\FA(1)(k(t))$ is trivial by \eqref{eq:degree-one-defect} and the Steinberg relation $[t][1-t]=0$.  Nevertheless, \eqref{eq:degree-one-defect} also shows that the universal symbols generate $\FA(1)$, since the symbols $[a][b]$ generate $\KMW_2$ as a sheaf (see Lemmas~\ref{lem:units} and~\ref{lem:char-two-local-units}).  Thus surjectivity of the second arrow, which is what generation by universal symbols requires, can hold even when the comparison of loop spaces fails.  For $\FA(n)$, surjectivity follows from the calculation of the lower central series over fields (see Proposition~\ref{prop:formal-comparison-criterion}); Example~\ref{ex:punctured-abelian-surface} shows that it can fail in general.
\end{remark}

\begin{example}\label{ex:punctured-abelian-surface}
The concern from Remark~\ref{rem:localization-generation} is not merely a technical aside.  Let $k$ be any field and let $A$ be an abelian surface over $k$ equipped with a point $b\in A(k)$ different from the origin.  Point $U=A\setminus\{0\}$ at $b$.  We claim that the inclusion $U\hookrightarrow A$ induces an identification
\[
 \piaone(\Sigma(U,b))\cong\FNis(A,b).
\]

Indeed, for any abelian variety $A$ pointed at a rational point $b$, the free Nisnevich sheaf of groups $\FNis(A,b)$ is strongly $\aone$-invariant.  Since $A$ is birational by Weil's extension theorem and $\aone$-rigid, the argument of \cite[Lemma~2.4 and Example~2.6]{AH11} for the free abelian sheaf applies verbatim to free groups in degrees zero and one.  In particular, $\FNis(A,b)$ is itself birational and $\aone$-invariant, and its Nisnevich locally trivial torsors on smooth schemes are trivial.

Now for every strongly $\aone$-invariant sheaf of groups $\mathbf{G}$, restriction $\mathbf{G}(A)\to\mathbf{G}(U)$ is a bijection (compare the proof of \cite[Lemma~2.8]{Bac24}).  Indeed, since the origin is smooth over $k$, homotopy purity \cite[\S3, Theorem~2.23]{MV99} identifies $A/U$ with $\Sigma^2\Gm[\wedge 2]$.  The space of pointed maps from this double suspension to $B\mathbf{G}$ is contractible, since $B\mathbf{G}$ is $\aone$-local and $1$-truncated.  Mapping the cofiber sequence $U_+\to A_+\to A/U$ into $B\mathbf{G}$ and taking fundamental groups at the trivial torsors gives the asserted bijection.  The same holds for sections taking the value $1$ at $b$.  Thus $\FNis(A,b)$ has the universal property of the free strongly $\aone$-invariant sheaf of groups on $(U,b)$, proving the claim.

Under this identification, the homomorphism of Remark~\ref{rem:localization-generation} evaluated at $k$ is the inclusion
\[
 F\bigl(A(k)\setminus\{0,b\}\bigr)\lhook\joinrel\longrightarrow
 F\bigl(A(k)\setminus\{b\}\bigr),
\]
where $F$ denotes the free group on a set.  The generator corresponding to the origin is missing.  Since Nisnevich covers of $\Spec k$ split, the homomorphism is not an epimorphism of sheaves.
\end{example}

We have now settled the comparison in degree one over fields.  We return to the assertion for sheaves in Proposition~\ref{prop:low-degree-sheaf-comparison}.  For $n\geq2$, Section~\ref{sec:whitehead-central} uses the relations to control the lower central series of $P_n$ over fields.  Section~\ref{sec:formal-completeness} reduces the Nisnevich comparison of Theorem~\ref{thm:intro-presentation}(1) to two local conditions and establishes Gersten injectivity over henselian local rings using the results of Appendix~\ref{sec:local-milnor}, except for odd $n$ in characteristic three.  Section~\ref{sec:specialization-affine-line} constructs specialization maps and verifies the affine-line condition.  We complete the argument for odd $n$ in characteristic three in Section~\ref{sec:characteristic-three}.

\section{Whitehead products and the lower central series}\label{sec:whitehead-central} With a presentation in hand, one would like to understand the group it presents, and the first question is how far from abelian it can be.  In this section, we establish what can be said about the lower central series before the comparison map is known to be an isomorphism.  Unless otherwise indicated, we work over a perfect field of characteristic different from $2$.  We obtain two kinds of results.  First, we give a criterion for a sheaf of groups $G$ to be right orthogonal to the symbol map $\FNis(\Gm[\wedge 2])\to\KMW_2$ (see Definition~\ref{def:right-orthogonality} and Lemma~\ref{lem:invariance}).  Such a sheaf is automatically $\aone$-invariant and generically injective, which allows calculations over fields to be promoted to sheaves.  If, moreover, $G$ is generated by a pointed map $\Gm[\wedge n]\to G$, then $\Gamma_3G=1$ for even $n$ and $\Gamma_4G=1$ for odd $n$ (see Proposition~\ref{prop:nilpotence}).  Second, over an arbitrary field $F$ the same bounds hold for $P_n(F)$, its abelianization is $K_n^{\mathrm{MW}}(F)$, and right-nested commutators give epimorphisms from Milnor--Witt $K$-theory onto the graded pieces (see Theorem~\ref{prop:formal-field-consequences}).  The comparison theorems then give the uniform bounds for $\FA(n)$ in Theorems~\ref{thm:intro-central-series-even} and~\ref{thm:intro-central-series-odd} (see Theorems~\ref{thm:comparison} and~\ref{thm:char-two-strong-comparison}).

Iterated commutators of universal symbols are pointed maps in their unit entries; classically, they arise as Whitehead products, which we recall first.  The nilpotence bounds then come from coordinate symmetries of such maps, which allow us to permute entries evenly and to remove repetitions.  Finally, we construct maps in each direction between commutators and Milnor--Witt $K$-theory: Milnor--Witt symbols map onto the abelian quotients of the lower central series, while, for odd $n$, a homomorphism to a central extension of $\KMW_n$ by $\KMW_{2n}$ detects commutators through multiplication by $\mathfrak h$.  The latter is used for Gersten injectivity in Section~\ref{sec:formal-completeness} and for the kernel of the Hurewicz map in Section~\ref{sec:kernel}.

\subsubsection*{Whitehead products}
Classically, the nonabelian structure of a loop space $\Omega\Sigma X$ is measured by Samelson products, that is, by commutators of loops, or equivalently by generalized Whitehead products on $\Sigma X$ \cite[Definitions 2.2 and 2.3 and Theorem 2.4]{Ark62}; for spheres, iterated brackets of the identity control the homotopy nilpotency of $\Omega S^{n+1}$ \cite[Theorem 4.6]{BG61}, \cite[Corollary 2.4]{Sna76}.\footnote{\interlinepenalty=10000\relax It is perhaps worth returning to the surface relation in the introduction.  In genus one, the commutator is the attaching map of the $2$-cell of the torus.  More generally, the attaching map of the top cell of $S^p\times S^q$ gives the Whitehead product of the two inclusions in $S^p\vee S^q$, up to a choice of orientation.  Whitehead introduced the product in a paper entitled, appropriately enough, {\em On adding relations to homotopy groups} \cite[\S3]{JHC41R}.  Samelson \cite[p.~750]{Sam53} identified the adjoint of the Whitehead product, up to sign, with the commutator of the adjoints.  Arkowitz \cite[Theorem~2.4]{Ark62} extended this identification from spheres to suspensions.}  Since $\FA(n)$ is the sheaf of connected components of $\Omega\mathrm{L}_{\mathrm{mot}}\Sigma\Gm[\wedge n]$, Whitehead products are the natural place to look first for its commutators.\footnote{Morel pointed out to the author many years ago that the James construction ``works'' in $\aone$-homotopy theory, an observation he had recorded in unpublished notes.  In \cite[Theorem~2.1.1 and \S3.1]{AWW17} we used Wu's account of the James construction to work out Morel's suggestion in detail.  In that work, written jointly with Wickelgren and Williams, we studied James--Hopf maps (building on Wu's treatment \cite[Theorems~3.24 and 3.25 and p.~169]{Wu10}) and generalized Whitehead products in $\aone$-homotopy theory in order to describe the map $P$ in the $\aone$-EHP sequence in terms of the Whitehead square of the identity \cite[\S4.1 and Theorem~4.2.1]{AWW17}.  The low-degree terms in this sequence arose in connection with a conjecture of Fasel and the author about the next nonvanishing $\aone$-homotopy sheaf of $\A^n\setminus 0$ (see \cite[Theorem~4 and Conjecture~7]{AF13}).}  We recall the construction and observe that it produces exactly the iterated commutators of universal symbols.  In this section only the underlying pointed maps are used; the geometric description is what lets us compare commutators with the classical brackets in Section~\ref{sec:realization}.

For pointed spaces $A,B,X$ and maps $\alpha:\Sigma A\to X$, $\beta:\Sigma B\to X$, take the commutator of their adjoints in $\Omega X$.  It is trivial on $A\vee B$, strictly if we work in a loop-group model and by a canonical null-homotopy otherwise, and therefore induces a map $A\wedge B\to\Omega X$.  Its adjoint is the generalized Whitehead product $[\alpha,\beta]:\Sigma(A\wedge B)\to X$, with loop formula $aba^{-1}b^{-1}$ \cite[Definition 2.2]{Ark62}, \cite[Construction 4.1.1 and Definition 4.1.2]{AWW17}.  We apply this construction with $X=B\mathbf{G}$ for a strongly $\aone$-invariant sheaf of groups $\mathbf{G}$, and record the result.

\begin{lemma}\label{lem:iterated-whitehead}
If $\mathbf{G}$ is a strongly $\aone$-invariant sheaf of groups and $\alpha:\Gm[\wedge a]\to \mathbf{G}$ and $\beta:\Gm[\wedge b]\to \mathbf{G}$ are pointed maps, then the Whitehead product of the adjoint maps $\Sigma\Gm[\wedge a]\to B\mathbf{G}$ and $\Sigma\Gm[\wedge b]\to B\mathbf{G}$ corresponds to the homomorphism
\[
\begin{aligned}
 x(\mathbf u,\mathbf v)&\longmapsto [\alpha(\mathbf u),\beta(\mathbf v)]\\
 \FA(a+b)&\longrightarrow \mathbf{G}.
\end{aligned}
\]
In particular, iterating this construction with $\mathbf{G}=\FA(n)$, starting from the universal symbol, gives for each $r\geq2$ a homomorphism $\FA(rn)\to\FA(n)$ sending $x(\mathbf u_1,\ldots,\mathbf u_r)$ to the right-nested commutator of $x(\mathbf u_1),\ldots,x(\mathbf u_r)$.  The classes of these commutators in $\Gamma_r\FA(n)/\Gamma_{r+1}\FA(n)$ are the corresponding iterated Lie brackets.
\end{lemma}
\begin{proof}
Since $\mathbf{G}$ is strongly $\aone$-invariant, $B\mathbf{G}$ is $\aone$-local and $\mathbf{G}\simeq\Omega B\mathbf{G}$.  The loop formula therefore identifies the adjoint of the Whitehead product, restricted to $\Gm[\wedge (a+b)]$, with the pointed map $(\mathbf u,\mathbf v)\mapsto[\alpha(\mathbf u),\beta(\mathbf v)]$, and the universal property of $\FA(a+b)$ gives the homomorphism.  Iterating, the values on universal symbols are right-nested $r$-fold commutators, which lie in $\Gamma_r\FA(n)$.  By definition, the classes of these commutators in the associated graded are the iterated brackets of the classes of the $x(\mathbf u_i)$.
\end{proof}

\subsubsection*{Orthogonality and nilpotence}
We now look for conditions under which the iterated Whitehead products just described vanish.  Let us first consider iterated commutators formed from a fixed finite collection of symbols in $\FA(n)(F)$ over a field $F$.  As the length of the commutator increases, we are obliged to repeat more and more of the entries of these symbols.

To see how to exploit these repetitions, regard the $rn$ entries of an $r$-fold commutator as independent variables before evaluating it.  Fixing all but two gives a pointed map $\Gm\wedge\Gm\to\FA(n)$ over $F$.  Since $\FA(2)=\KMW_2$, this map factors through the Milnor--Witt symbol map.  Thus the identity $[a][a]=[a][-1]$ allows us to replace all but one occurrence of each repeated unit by $-1$ without changing the value of the commutator.  In a sufficiently long commutator at least two of the symbols then coincide with $x(-1,\ldots,-1)$.  If we can move these two symbols to the innermost bracket, the commutator vanishes.

We would like to use this argument even when we have yet to establish strong $\aone$-invariance of the sheaf in question.  We therefore isolate the factorization property just used.  Since the entries we fix may be units on any smooth $U$, we require the factorization over each such $U$.\footnote{Compare the classical study of varieties of groups, e.g., \cite{Neu67}.  One peculiarity of the present situation is that the identities we impose concern words in symbols, in which we are free to vary the entries of the symbols.  That sufficiently long iterated commutators of arbitrary elements vanish will be a consequence of these identities.}

\begin{definition}\label{def:right-orthogonality}
Let $f:A\to B$ be a morphism of sheaves of groups.  We say that a sheaf of groups $G$ is \emph{right orthogonal} to $f$ if, for every smooth $U$ and every homomorphism $A|_U\to G|_U$, there is a unique homomorphism $B|_U\to G|_U$ making the diagram on the left commute.  The diagram on the right gives the case of the \emph{symbol map} $\sigma$, defined by $\sigma(x(a,b))=[a][b]$.
\[
\begin{tikzcd}
 A|_U \arrow[r] \arrow[d,"{f|_U}"'] & G|_U \\
 B|_U \arrow[ur,dashed] &
\end{tikzcd}
\qquad\qquad
\begin{tikzcd}
 \FNis(\Gm[\wedge 2])|_U \arrow[r,"\widetilde W"] \arrow[d,"{\sigma|_U}"'] & G|_U \\
 \KMW_2|_U \arrow[ur,dashed,"\varphi"'] &
\end{tikzcd}
\]
\end{definition}

Here $\Gm\wedge\Gm$ is a pointed sheaf of sets.  By the universal property of the free sheaf of groups, giving $\widetilde W$ amounts to giving a pointed map $W:(\Gm\wedge\Gm)|_U\to G|_U$.  Thus right orthogonality to $\sigma$ says precisely that for each such $W$ there is a unique homomorphism $\varphi:\KMW_2|_U\to G|_U$ satisfying
\[
 W(a,b)=\varphi([a][b]).
\]

The symbol map is an epimorphism since pure unit symbols generate $\KMW_2$ at henselian local rings of smooth schemes (see Lemma~\ref{lem:units} in Appendix~\ref{sec:local-milnor} and Lemma~\ref{lem:char-two-local-units} in characteristic two).  Thus in this case it suffices to establish existence of the dashed arrow.

\begin{proposition}\label{prop:nilpotence}
If $G$ is a sheaf of groups right orthogonal to the symbol map $\FNis(\Gm[\wedge 2])\to\KMW_2$, then the following hold.
\begin{enumerate}
\item The sheaf $G$ is $\aone$-invariant and generically injective.  Every subgroup sheaf of $G$ is again right orthogonal to the symbol map and enjoys both properties.
\item If $G$ is generated as a Nisnevich sheaf by a pointed map $\Gm[\wedge n]\to G$, then $\Gamma_3G=1$ and $2\Gamma_2G=0$ for even $n$, and $\Gamma_4G=1$ and $3\Gamma_3G=0$ for odd $n$.
\end{enumerate}
\end{proposition}

For part (2), the coordinate symmetries of Lemma~\ref{lem:symmetry} will allow us to move the two identical symbols to the innermost bracket.  The resulting nilpotence bound depends on the finite collection of symbols with which we started.  The Jacobi identity in the associated graded Lie ring will give a bound independent of this choice, and generic injectivity from part (1) will allow us to pass from fields to sheaves.

We first prove part (1) and explain how to check right orthogonality to the symbol map using the four families of relations in Definition~\ref{def:intro-presentation}.  To deduce $\aone$-invariance from the defining relations, we will need a $k$-rational point of $\A^1\setminus\{0,1\}$.  Over $\mathbb F_2$ there is no pair of units $(a,1-a)$, and the four families of relations alone need not imply $\aone$-invariance (see Proposition~\ref{prop:char-two-substitution-counterexample}).  The calculation of the lower central series over fields, on the other hand, works in every characteristic.

\begin{lemma}\label{lem:invariance}
If $G$ is a sheaf of groups, then the following conditions are equivalent:
\begin{enumerate}
\item the four families of Definition~\ref{def:intro-presentation} hold for every pointed map $(\Gm\wedge\Gm)|_U\to G|_U$ and every smooth $U$;
\item $G$ is right orthogonal to the symbol map $\FNis(\Gm[\wedge 2])\to\KMW_2$.
\end{enumerate}
If they hold, then $G$ is $\A^1$-invariant and generically injective.  Moreover, the class of sheaves satisfying them is closed under subgroup sheaves and products.
\end{lemma}

\begin{proof}
We proceed in four steps: we first deduce $\A^1$-invariance and generic injectivity from (1), then prove the equivalence of (1) and (2) in both directions, and finally treat subgroups and products.

\emph{Step 1: $\A^1$-invariance and generic injectivity.}  Assume (1).  Over any field in which $2$ is invertible, we have the distinguished point $-1$ of $\A^1\setminus\{0,1\}$.\footnote{In fact, this argument works over any field with more than two elements.  Given $a\in k\setminus\{0,1\}$, replace $-\tfrac12$ in the formula below by $1/(a(1-a))$ and evaluate at $(s,t)=(a,1-a)$.  The advantage of $-1$ is that it is already defined over the prime field, whereas in characteristic two the prime field supplies no such point.}  Let $g\in G(X\times\A^1)$, and for a function $f$ on a scheme over $X$ write $g(f)$ for the pullback of $g$ along $f$.  Consider the family of maps
\[
 w(s,t;z)=g\!\left(-\tfrac12 z(s-1)(t-1)\right)g(0)^{-1},
\]
parametrized by $X\times\A^1_z$; the constant $-\tfrac12$ is chosen so that the argument of the first factor becomes $z$ at $(s,t)=(-1,2)$.  If $s=1$ or $t=1$, then this argument is $0$, so $w$ is pointed in $s,t$.  The Steinberg relation (the second family with $r=0$) therefore gives $w(-1,2;z)=1$, i.e., $g(z)=g(0)$.  Thus $g$ is the pullback along the projection of its restriction along the zero section, and since the zero section splits the projection, the pullback map $G(X)\to G(X\times\A^1)$ is bijective.  Finally, an $\A^1$-invariant Nisnevich sheaf is generically injective, by the presentation lemma, also over finite fields \cite[Theorem 2.1 and Corollary 2.4]{Bac24}.

\emph{Step 2: (1) implies (2).}  Assume (1), and let $W:\Gm\wedge\Gm\to G$ be a pointed map.  Over every field, the four families together with Lemma~\ref{lem:homogeneous-presentation} show that $[a][b]\mapsto W(a,b)$ extends to a homomorphism from $K_2^{\mathrm{MW}}$ of that field.  To obtain a homomorphism of sheaves, consider the homomorphism $\FNis(\Gm[\wedge 2])\to G$ defined by $W$; we show that it kills $\ker(\FNis(\Gm[\wedge 2])\to\KMW_2)$.  It suffices to check this over an essentially smooth henselian local ring $R$.  If a word lies in this kernel at $R$, then its restriction lies in the kernel at $\operatorname{Frac}(R)$, where the field homomorphism kills it.  The map $G(R)\to G(\operatorname{Frac}(R))$ is injective by Step 1, so the image of the word is already trivial at $R$.  Since $\FNis(\Gm[\wedge 2])\to\KMW_2$ is an epimorphism (see Lemma~\ref{lem:units}), we obtain a unique homomorphism $\KMW_2\to G$ extending $W$.  The same argument over each smooth $U$ gives the statement for maps $(\Gm\wedge\Gm)|_U\to G|_U$.

\emph{Step 3: (2) implies (1).}  By right orthogonality, every pointed map $(\Gm\wedge\Gm)|_U\to G|_U$ is the composite of the symbol map with a homomorphism $\KMW_2|_U\to G|_U$.  Apply Lemma~\ref{lem:two-variable-relations} to the symbol map with target $\KMW_2$ and then apply this homomorphism to the resulting identities.

\emph{Step 4: subgroups and products.}  For a subgroup sheaf $H\subset G$, a pointed map to $H$ gives a homomorphism $\FNis(\Gm[\wedge 2])\to H\to G$, which factors through $\KMW_2$ by right orthogonality of $G$.  The image of this factorization lies in $H$ because $\FNis(\Gm[\wedge 2])\to\KMW_2$ is an epimorphism, and uniqueness is inherited from $G$.  Products are treated componentwise, and the same arguments apply to maps over each smooth $U$.
\end{proof}

\begin{lemma}\label{lem:symmetry}
If $G$ is right orthogonal to the symbol map and $w:\Gm[\wedge j]|_U\to G|_U$ is a pointed map with $j\geq2$, then every even coordinate permutation preserves $w$, and repeated entries satisfy \[ w(\ldots,a,\ldots,a,\ldots) =w(\ldots,a,\ldots,-1,\ldots). \]
\end{lemma}
\begin{proof}
Fix all but two entries at units on a smooth $V$ over $U$.  By right orthogonality the resulting map is of the form $(a,b)\mapsto\varphi([a][b])$ for a homomorphism $\varphi:\KMW_2|_V\to G|_V$.  Applying $\varphi$ to the identity of Lemma~\ref{lem:swap-epsilon} gives \eqref{eq:interchange-units} for these two entries.  The argument following \eqref{eq:interchange-units} therefore shows that every even permutation preserves $w$.  Applying $\varphi$ to $[a][a]=[a][-1]$ \cite[Lemma~3.7]{Mor12} gives the assertion about repeated entries.
\end{proof}

\begin{proof}[Proof of Proposition~\ref{prop:nilpotence}]
Part (1) is Lemma~\ref{lem:invariance}.  For part (2), suppose that $G$ is generated by a pointed map $g\colon\Gm[\wedge n]\to G$.  We first work over a finitely generated field extension $F/k$ and show that every subgroup of $G(F)$ generated by finitely many values of $g$ is nilpotent (Step~1).  We then use the associated graded Lie ring to obtain bounds and exponents independent of the subgroup, first for even $n$ (Step~2) and then for odd $n$ (Step~3).  Finally, generic injectivity allows us to pass from fields to sheaves (Step~4).  Apart from the Hall--Witt identity, the only input is Lemma~\ref{lem:symmetry}, which we apply to iterated commutators of values of $g$, regarded as functions of all of their entries.

\emph{Commutators as pointed maps.}  For $r\geq1$ and $\mathbf u_1,\ldots,\mathbf u_r\in(F^\times)^n$, consider the right-nested commutator
\begin{equation}\label{eq:nilpotence-commutator}
 \bigl[g(\mathbf u_1),\bigl[g(\mathbf u_2),\bigl[\ldots,\bigl[g(\mathbf u_{r-1}),g(\mathbf u_r)\bigr]\cdots\bigr]\bigr]\bigr],
\end{equation}
which is $g(\mathbf u_1)$ if $r=1$.  As a function of its $nr$ entries, it is a pointed map $\Gm[\wedge nr]\to G$: if some entry equals $1$, then the corresponding value of $g$ is trivial, and hence so is the commutator.  We call the $r$ consecutive groups of $n$ coordinates the \emph{blocks} of \eqref{eq:nilpotence-commutator}.  A permutation $\pi$ of the blocks induces a permutation of the $nr$ coordinates whose sign is $\operatorname{sgn}(\pi)^n$.  Hence, for $nr\geq2$, Lemma~\ref{lem:symmetry} gives the following two facts about \eqref{eq:nilpotence-commutator}.
\begin{enumerate}[label=(\alph*),noitemsep,topsep=1pt]
\item If $n$ is even, it is invariant under every permutation of its blocks; if $n$ is odd, it is invariant under every even permutation of its blocks.
\item If an entry occurs more than once, replacing all but one of its occurrences by $-1$ does not change the value of the commutator.
\end{enumerate}

\emph{Step 1: finitely generated subgroups.}  Every Nisnevich cover of $\Spec F$ has a section, so $G(F)$ is generated by the values $g(\mathbf u)$ with $\mathbf u\in(F^\times)^n$.  Let $H\subset G(F)$ be the subgroup generated by the values $g(\mathbf u)$ for $\mathbf u$ in a finite set $S$, and let $q$ be the number of distinct entries different from $-1$ that occur in the tuples of $S$.  We claim that the commutator \eqref{eq:nilpotence-commutator} with $r=q+2$ is trivial for all $\mathbf u_1,\ldots,\mathbf u_{q+2}\in S$, repetitions allowed.  Using (b) repeatedly, we replace all but one occurrence of each entry different from $-1$ by $-1$ without changing the value.  Afterwards at most $q$ coordinates differ from $-1$, so at least two of the $q+2$ blocks consist entirely of $-1$.  Choose a permutation $\pi$ of the blocks that moves two such blocks to the last two positions.  If $n$ is odd and $\pi$ is odd, compose $\pi$ with the transposition of these two blocks; this does not change the tuple of entries and makes the permutation even.  By (a), the value is unchanged, and it is now a commutator whose innermost bracket is
\[
 \bigl[g(-1,\ldots,-1),g(-1,\ldots,-1)\bigr]=1.
\]  This proves the claim.

The claim implies that $H$ is nilpotent.  Indeed, we show by induction on $m\geq1$ that a group generated by a set $X$, in which every right-nested commutator of length $m$ in elements of $X$ is trivial, is nilpotent of class less than $m$.  For $m=1$ the group is trivial.  In general, if $c$ is a right-nested commutator of length $m-1$ in elements of $X$, then $[x,c]$ is a right-nested commutator of length $m$ for every $x\in X$, so $c$ commutes with the generators and is central.  In the quotient by the center, every right-nested commutator of length $m-1$ in the images of $X$ is therefore trivial, so the quotient is nilpotent of class less than $m-1$ by induction, and the group is nilpotent of class less than $m$.

\emph{Step 2: even $n$.}  By definition of the lower central series, the associated graded Lie ring $\operatorname{gr}_\Gamma H=\bigoplus_i\Gamma_iH/\Gamma_{i+1}H$ is generated in degree one by the classes $\bar g(\mathbf u)$ with $\mathbf u\in S$; the bracket is induced by the commutator, and the Jacobi identity by the Hall--Witt identity (see \eqref{eq:commutator-identities}).  The class of \eqref{eq:nilpotence-commutator} in degree $r$ is the right-nested bracket
\[
 \bigl[\bar g(\mathbf u_1),\bigl[\bar g(\mathbf u_2),\bigl[\ldots,\bigl[\bar g(\mathbf u_{r-1}),\bar g(\mathbf u_r)\bigr]\cdots\bigr]\bigr]\bigr].
\]
By (a), for even $n$ right-nested brackets of generators are symmetric in their arguments, and hence, by multilinearity, so are right-nested brackets of arbitrary elements of degree one.  For elements $a,b,c$ of degree one, symmetry in the last two arguments, combined with antisymmetry of the inner bracket, gives
\[
 [a,[b,c]]=[a,[c,b]]=-[a,[b,c]],
\]
so $2[a,[b,c]]=0$.  Symmetry under cyclic permutations, combined with the Jacobi identity, gives
\[
 3[a,[b,c]]=[a,[b,c]]+[b,[c,a]]+[c,[a,b]]=0.
\]
Hence $[a,[b,c]]=0$.  Since $\Gamma_3H/\Gamma_4H$ is generated by such brackets, we obtain $\Gamma_3H=\Gamma_4H$, and nilpotence gives $\Gamma_3H=1$.  Consequently $\Gamma_2H=\Gamma_2H/\Gamma_3H$ is abelian and generated by the brackets $[a,b]$ of elements of degree one.  Since these are both symmetric, by (a), and antisymmetric, we obtain $2\Gamma_2H=0$.

\emph{Step 3: odd $n$.}  For odd $n$, fact (a) says that right-nested brackets of generators are invariant under even permutations of their arguments.  The transposition of the last two arguments negates such a bracket, by antisymmetry of the innermost bracket, and every odd permutation is the composite of this transposition with an even permutation.  Hence
\[
 \bigl[a_{\pi(1)},\bigl[\ldots,\bigl[a_{\pi(r-1)},a_{\pi(r)}\bigr]\cdots\bigr]\bigr]=\operatorname{sgn}(\pi)\,\bigl[a_1,\bigl[\ldots,\bigl[a_{r-1},a_r\bigr]\cdots\bigr]\bigr]
\]
for generators, and by multilinearity for all elements of degree one.  Cyclic permutations of three arguments are even, so the Jacobi identity again gives
\[
 3[a,[b,c]]=[a,[b,c]]+[b,[c,a]]+[c,[a,b]]=0.
\]
Thus $\Gamma_3H/\Gamma_4H$, which is generated by such brackets, is killed by three.  So is $\Gamma_4H/\Gamma_5H$, which is generated by brackets of elements of degree one with elements of degree three.

To see that $\Gamma_4H/\Gamma_5H$ is also killed by four, let $a,b,c,d$ be classes of generators.  The Jacobi identity in the form $[[a,b],z]=[a,[b,z]]-[b,[a,z]]$, with $z=[c,d]$, and the sign rule just established give
\[
 [[a,b],[c,d]]=[a,[b,[c,d]]]-[b,[a,[c,d]]]=2[a,[b,[c,d]]].
\]
The double commutator $[[g(\mathbf u_1),g(\mathbf u_2)],[g(\mathbf u_3),g(\mathbf u_4)]]$ is also a pointed map of its $4n$ entries, so Lemma~\ref{lem:symmetry} applies to it.  Interchanging the first pair of blocks with the second is a product of two block transpositions, hence an even coordinate permutation, and so preserves the double commutator.  On the other hand, it negates the class $[[a,b],[c,d]]$ by antisymmetry.  Hence $2[[a,b],[c,d]]=0$, and therefore $4[a,[b,[c,d]]]=0$ for generators and, by multilinearity, for all elements of degree one.  Since $\Gamma_4H/\Gamma_5H$ is generated by these brackets, it is killed by both three and four, and so vanishes.  Nilpotence gives $\Gamma_4H=1$.  Consequently $\Gamma_3H=\Gamma_3H/\Gamma_4H$ is central, generated by the brackets $[a,[b,c]]$ of elements of degree one, and killed by three.

\emph{Step 4: sheaves.}  Every element of $G(F)$ lies in a subgroup $H$ as in Step~1, and $\Gamma_i(G(F))$ is the union of the subgroups $\Gamma_iH$.  Since the bounds and exponents of Steps~2 and~3 do not depend on $H$, they hold for $G(F)$.  The sections of the subgroup sheaf $\Gamma_iG$ over $F$ are $\Gamma_i(G(F))$, since every Nisnevich cover of $\Spec F$ has a section.  By part (1), the sheaves $\Gamma_iG$ are generically injective.  It suffices to treat a smooth integral $U$, whose function field $k(U)$ is finitely generated over $k$.  For even $n$, a section of $\Gamma_3G$ over $U$, or the square of a section of $\Gamma_2G$, restricts to the identity in $G(k(U))$ and is therefore trivial.  For odd $n$, the same argument applies to sections of $\Gamma_4G$ and to cubes of sections of $\Gamma_3G$.
\end{proof}

\subsubsection*{Maps to and from Milnor--Witt $K$-theory}
We next construct maps between commutators and Milnor--Witt $K$-theory in each direction, as outlined at the beginning of this section.  For the first construction, we would like to understand what becomes of a pointed word in the generators of $P_n(F)$ on passing to an abelian subquotient.  For example, a right-nested commutator of $i$ generators takes values in $\Gamma_iP_n(F)$, and we are interested in its image in $\Gamma_iP_n(F)/\Gamma_{i+1}P_n(F)$.  It is convenient to phrase the argument axiomatically, specifying just the relations we need on the word and its successive multiplication defects.

\begin{lemma}\label{lem:abelian-word}
If $F$ is a field of arbitrary characteristic, $H\to A$ is a homomorphism from a group to an abelian group, and $w:(F^\times)^m\to H$, with $m\geq2$, is a pointed map such that the four families of relations in Definition~\ref{def:intro-presentation} hold for every two-variable restriction of $w$ and of its successive multiplication defects, obtained by fixing all the other entries, then there is a unique homomorphism $K_m^{\mathrm{MW}}(F)\to A$ making the following diagram commute
\[
\begin{tikzcd}
(F^\times)^m \arrow[r,"w"] \arrow[d,"\sigma"'] & H \arrow[d]\\
K_m^{\mathrm{MW}}(F) \arrow[r,dashed] & A,
\end{tikzcd}
\]
where $\sigma(u_1,\ldots,u_m)=[u_1]\cdots[u_m]$.
\end{lemma}
\begin{proof}
Write $f$ for the composite of $w$ with $H\to A$, written additively, and let $\Delta_i f$ be its multiplication defect in coordinate $i$:
\[
 \Delta_i f(\ldots,a,b,\ldots)= f(\ldots,ab,\ldots)-f(\ldots,a,\ldots)-f(\ldots,b,\ldots).
\]
Put $f_0=f$ and $f_{j+1}=\Delta_1 f_j$.  Since $H\to A$ is a homomorphism, $f_j$ is the image of the $j$th successive multiplication defect of $w$.  Thus the hypotheses apply to every two-variable restriction of $f_j$.  Relation~(1) of Definition~\ref{def:intro-presentation} is automatic in $A$.  We will use relations~(2)--(4) with $r=0$ for each of these restrictions.

To see why it matters that relation~(3) is imposed in every position, fix all but the $i$th and $(i+1)$st entries of $f_j$ and write $W$ for the resulting function of two variables.  By definition of $W_1$ and by relation~(3) applied in the second variable, we have
\[
\begin{aligned}
 \Delta_i f_j(\ldots,a,b,c,\ldots)
   &= W(ab,c)-W(a,c)-W(b,c)\\
   &= W_1(a,b,c)\\
   &= W(a,bc)-W(a,b)-W(a,c)\\
   &= \Delta_{i+1} f_j(\ldots,a,b,c,\ldots).
\end{aligned}
\]
Consequently $\Delta_i f_j=f_{j+1}$ for every $i$.  Since $\Delta_i f_j$ is symmetric in the two entries obtained by splitting the $i$th coordinate, $f_{j+1}$ is invariant under every adjacent transposition and is therefore symmetric.

We now check that the following rule defines the dashed homomorphism in the statement.
\[
\begin{aligned}
 \eta^j[u_1]\cdots[u_{m+j}]&\longmapsto f_j(u_1,\ldots,u_{m+j})\\
 K_m^{\mathrm{MW}}(F)&\longrightarrow A.
\end{aligned}
\]
It suffices to check the relations of Lemma~\ref{lem:homogeneous-presentation}.  Relation~(2) applied to any two adjacent entries of $f_j$ gives the Steinberg relation.  The equality $\Delta_i f_j=f_{j+1}$ gives the multiplication relation in every position.  Finally, take $W(s,t)=f_j(s,t,\mathbf v)$, fixing the remaining entries $\mathbf v$.  Since the successive defects are taken in the first variable, relation~(4) with $-1$ in the first position reads
\[
 f_{j+2}(-1,a,b,c,\mathbf v)+2f_{j+1}(a,b,c,\mathbf v)=0.
\]
Symmetry of $f_{j+2}$ gives the hyperbolic relation with $-1$ in any position.  This proves existence.  The multiplication relation determines the images of the symbols with $j+1$ factors of $\eta$ from those with $j$ factors, so the images of the pure symbols determine the homomorphism uniquely.
\end{proof}

We now turn to the construction in the other direction, for which we need a way to tell whether the commutator of two given universal symbols survives modulo $\Gamma_3$.  Recall that in degree one the product $[a][b]$ gives the factor set of a central extension of $\Gm$ by $\KMW_2$ (see Proposition~\ref{prop:degree-one-schreier}).  This suggests using multiplication in Milnor--Witt $K$-theory itself as a factor set, this time for an extension of $\KMW_n$ by $\KMW_{2n}$.  The point is that the commutator of two lifts is then computed by interchanging the factors and taking the difference.

\begin{lemma}\label{lem:milnor-witt-central-extension}
If $k$ is a perfect field of arbitrary characteristic and $n\geq1$, then the multiplication
\[
 (a,u)(b,v)=(a+b,u+v+ab)
\]
makes $\KMW_n\times\KMW_{2n}$ a strongly $\aone$-invariant central extension of $\KMW_n$ by $\KMW_{2n}$.  The Hurewicz map $h$ lifts to a homomorphism
\[
\begin{aligned}
 x(u_1,\ldots,u_n)&\longmapsto ([u_1]\cdots[u_n],0)\\
 \FA(n)&\longrightarrow\KMW_n\times\KMW_{2n}.
\end{aligned}
\]
The induced homomorphism on the second lower central quotient fits into a commutative diagram
\[
\begin{tikzcd}[column sep=large]
 \FA(n)\times\FA(n) \arrow[r,"{[-,-]}"] \arrow[d,"h\times h"'] &
 \operatorname{gr}_2\FA(n) \arrow[d]\\
 \KMW_n\times\KMW_n \arrow[r,"{(a,b)\mapsto ab-ba}"'] & \KMW_{2n}.
\end{tikzcd}
\]
For odd $n$ the lower arrow sends $(a,b)$ to $\mathfrak h\,ab$, where $\mathfrak h=1-\epsilon=2+\eta\rho$.  For even $n$ it is zero.
\end{lemma}
\begin{proof}
Biadditivity of multiplication gives associativity.  The identity is $(0,0)$ and the inverse of $(a,u)$ is $(-a,-u+a^2)$.  The second factor is central, and strong $\aone$-invariance follows from \cite[Lemma~3.1.14(2)]{AFH22}.  The universal property of $\FA(n)$ therefore gives the asserted homomorphism.  Its first coordinate agrees with $h$ on universal symbols, so the two homomorphisms to $\KMW_n$ agree by uniqueness in the same universal property.

Since the first coordinate is abelian, $\Gamma_2\FA(n)$ maps into the central second factor.  Thus $\Gamma_3\FA(n)$ maps to the identity, giving the right vertical arrow.  Comparing the products in the two orders gives
\[
 [(a,u),(b,v)]=(0,ab-ba)=(0,(1-\epsilon^{n^2})ab),
\]
where the last equality follows from graded $\epsilon$-commutativity.  This proves commutativity of the diagram and both assertions about the lower arrow.
\end{proof}

\subsubsection*{The lower central series over fields}
We now turn to the groups $P_n(F)$.  Here the symbols generate by definition.  Whether their images generate $\FA(n)(F)$ is a question we can leave until Section~\ref{sec:formal-completeness}.  To establish the nilpotence bounds we need only the argument over fields in the proof of Proposition~\ref{prop:nilpotence}(2), i.e., the argument with repeated entries and the subsequent calculation in the associated graded Lie ring.  Part (1) intervened only at the last step, where we used generic injectivity to pass from fields to sheaves.

Let us isolate the use of right orthogonality to the symbol map in the argument over fields.  In Lemma~\ref{lem:symmetry}, right orthogonality allowed us to factor the restriction of a pointed map to any two variables through the Milnor--Witt symbol map.  For $P_n(F)$ we need this factorization only for pointed words in the generators, and in this case it follows directly from the defining relations.

\begin{theorem}[The lower central series over fields]\label{prop:formal-field-consequences}
If $F$ is a field of arbitrary characteristic and $n\geq2$, then
\[
 P_n(F)^{\mathrm{ab}}\cong K_n^{\mathrm{MW}}(F),\qquad
 \Gamma_3P_n(F)=1\quad(n\text{ even}),\qquad
 \Gamma_4P_n(F)=1\quad(n\text{ odd}).
\]
Moreover, for $i\geq1$ the right-nested commutator of $i$ generators (the generator itself if $i=1$) induces an epimorphism
\[
 K_{ni}^{\mathrm{MW}}(F)\longrightarrow \Gamma_iP_n(F)/\Gamma_{i+1}P_n(F).
\]
\end{theorem}
\begin{proof}
The first two steps give the nilpotence bounds.  We then use the same relations to construct the epimorphisms onto the successive quotients of the lower central series and show that the first of these is an isomorphism.

\emph{Step 1: two-variable factorization.}  Let $w$ be a pointed word in the sense of Definition~\ref{def:pointed-word}, with coefficients in $F^\times$.  Choose two of its variables, say $s,t$, and fix all the others at units of $F$.  Each entry of each symbol now has the form $cs^pt^q$ with $c\in F^\times$ and $p,q\in\Z$.  The cancellations obtained on setting $s=1$ or $t=1$ still hold after fixing the other variables.  Thus we obtain a pointed word $W(s,t)$ to which the relations of Definition~\ref{def:intro-presentation} apply.

We claim that there is a homomorphism
\[
\begin{aligned}
 \eta^r[u_1]\cdots[u_{r+2}]&\longmapsto W_r(u_1,\ldots,u_{r+2})\\
 \Phi_W\colon K_2^{\mathrm{MW}}(F)&\longrightarrow P_n(F).
\end{aligned}
\]
Here it matters that we have fixed $W$.  By relation~(1), the values $W(a,b)$ generate an abelian subgroup of $P_n(F)$.  Every value of every successive multiplication defect $W_r$ belongs to this same subgroup, since it is a product of values of $W$ and their inverses.  We may therefore use the presentation of the abelian group $K_2^{\mathrm{MW}}(F)$ in Lemma~\ref{lem:homogeneous-presentation}.

Under the proposed assignment, relation~(2) says
\[
 W_r(\mathbf u,a,1-a,\mathbf v)=1,
\]
so it kills a symbol with adjacent entries $a,1-a$.  Relation~(3) says
\[
 W_r(\mathbf u,ab,\mathbf v)=W_r(\mathbf u,a,\mathbf v)\,W_r(\mathbf u,b,\mathbf v)\,W_{r+1}(\mathbf u,a,b,\mathbf v),
\]
that is, splitting an entry $ab$ of $W_r$ gives the product of the two values of $W_r$ with entries $a$ and $b$, respectively, and the value of $W_{r+1}$ with entries $a,b$.  This accounts for the multiplication relation in any position, even though we defined $W_{r+1}$ by taking a defect in the first variable.  Finally, relation~(4) gives
\[
 W_{r+2}(\mathbf u,-1,\mathbf v)=W_{r+1}(\mathbf u,\mathbf v)^{-2},
\]
which is precisely what is required by the hyperbolic relation $\eta^2[-1]+2\eta=0$.  This proves the claim.

In particular, $W(a,b)=\Phi_W([a][b])$.  Applying $\Phi_W$ to the identities of Lemma~\ref{lem:swap-epsilon} and to $[a][a]=[a][-1]$ gives
\[
 W(b,a)=W(-1,b)\,W(-a,b)^{-1},\qquad W(a,a)=W(a,-1).
\]
Thus \eqref{eq:interchange-units} and the identity for repeated entries hold for every two-variable restriction of $w$, exactly as in the proof of Lemma~\ref{lem:symmetry}.  Consequently every even permutation preserves $w$, and we may replace one of two equal entries by $-1$.  In characteristic two, a repeated entry therefore makes $w$ trivial.

\emph{Step 2: nilpotence bounds.}  Form an iterated commutator of generators, giving each occurrence of a generator its own $n$ variables.  Setting any one variable equal to $1$ makes the corresponding generator trivial and hence makes the whole commutator trivial.  Thus Step~1 applies to this word, even if we subsequently evaluate several of the generators at the same tuple of units.

Let $H$ be the subgroup of $P_n(F)$ generated by a finite set of symbols, and let $q$ be the number of distinct entries different from $-1$ occurring in these symbols.  In a right-nested commutator of $q+2$ of them, replace all but one occurrence of each such entry by $-1$.  At most $q$ of the $q+2$ symbols now have an entry different from $-1$.  Move two of the remaining symbols to the innermost bracket.  We can always choose an even permutation of the blocks to do this, since we are free to interchange the two identical blocks.  Such a permutation is even on the entries as well.  The innermost bracket is now trivial.  By the induction in Step~1 of the proof of Proposition~\ref{prop:nilpotence}, $H$ is nilpotent.

To obtain a bound independent of $q$, we pass to the associated graded Lie ring of $H$, which is generated in degree one by the classes of the symbols.  Steps~2 and~3 of the proof of Proposition~\ref{prop:nilpotence} use only the nilpotence of $H$, the Jacobi identity and the invariance of iterated commutators, including the double commutator of four generators, under even permutations of their entries.  Step~1 supplies this invariance here.  The same calculation therefore gives $\Gamma_3H=1$ and $2\Gamma_2H=0$ for even $n$, and $\Gamma_4H=1$ and $3\Gamma_3H=0$ for odd $n$.  These assertions do not depend on the finite set of symbols, so they hold for $P_n(F)$, the union of these subgroups.

\emph{Step 3: graded quotients.}  Regard the right-nested commutator of $i$ generators as a pointed word in $ni$ variables, taking the word $x(u_1,\ldots,u_n)$ itself when $i=1$.  Its values lie in $\Gamma_iP_n(F)$, as do the values of its successive multiplication defects.  Each defect is again a pointed word.  Indeed, in taking a defect, setting either of the two new variables equal to $1$ cancels the two remaining factors, and setting any other variable equal to $1$ makes all three factors trivial.  Consequently, fixing all but two variables in any of these words gives a pointed word as in Step~1.  The relations of Definition~\ref{def:intro-presentation} hold for its values in $\Gamma_iP_n(F)$ since they hold in $P_n(F)$ itself.

Applying Lemma~\ref{lem:abelian-word}, with $H=\Gamma_iP_n(F)$ and $A=\Gamma_iP_n(F)/\Gamma_{i+1}P_n(F)$, to the quotient homomorphism
\[
 \Gamma_iP_n(F)\longrightarrow\Gamma_iP_n(F)/\Gamma_{i+1}P_n(F)
\]
gives the asserted homomorphism from $K_{ni}^{\mathrm{MW}}(F)$.  It is surjective since the associated graded Lie ring is generated by the classes of the symbols in degree one, and the Jacobi identity expresses every bracket as a sum of right-nested brackets.

\emph{Step 4: the abelianization.}  For $i=1$ the map just constructed sends $[u_1]\cdots[u_n]$ to the class of $x(u_1,\ldots,u_n)$.  To construct its inverse, work over the prime field of $F$, which is perfect.  The symbol map $\Gm[\wedge n]\to\KMW_n$ is pointed and $\KMW_n$ is strictly, hence strongly, $\aone$-invariant.  Proposition~\ref{prop:formal-canonical-comparison} therefore gives a homomorphism $a_{\Nis}P_n\to\KMW_n$.

Evaluating on finitely generated extensions of the prime field and passing to the filtered colimit over such subfields of $F$ gives
\[
\begin{aligned}
 \overline{x(u_1,\ldots,u_n)}&\longmapsto [u_1]\cdots[u_n]\\
 P_n(F)^{\mathrm{ab}}&\longrightarrow K_n^{\mathrm{MW}}(F).
\end{aligned}
\]
Indeed, Nisnevich covers of fields split, the presentations of $P_n$ and Milnor--Witt $K$-theory commute with filtered colimits of fields, and the target is abelian.  The composite from $K_n^{\mathrm{MW}}(F)$ back to itself fixes every pure symbol, so it is the identity by uniqueness in Lemma~\ref{lem:abelian-word}.  Since the map of Step~3 is surjective, this proves the asserted isomorphism.
\end{proof}

\begin{corollary}\label{cor:formal-field-low}
If $F$ is a field of arbitrary characteristic, then the canonical comparison identifies $P_2(F)$ with $\FA(2)(F)=K_2^{\mathrm{MW}}(F)$.  If $F$ is finite, then $P_n(F)=1$ for every $n\geq2$.
\end{corollary}
\begin{proof}
Taking $W(s,t)=x(s,t)$ in the first family of relations shows that $P_2(F)$ is abelian.  The first assertion therefore follows from Theorem~\ref{prop:formal-field-consequences} and the identification \eqref{eq:degree-two-start}, whose proof over the prime field applies in every characteristic.

Suppose now that $F$ is finite.  We claim that $K_2^{\mathrm{MW}}(F)=0$.  In odd characteristic, $K_2^{\mathrm M}(F)=0$ by \cite[Example~1.5]{Mil70} and $I^2(F)=0$ as recalled in Lemma~\ref{lem:units}.  The claim follows from the exact sequence
\[
 0\longrightarrow I^3(F)\longrightarrow K_2^{\mathrm{MW}}(F)\longrightarrow K_2^{\mathrm M}(F)\longrightarrow0
\]
(see \cite[Remark~3.12]{Mor12}).  In characteristic two, choose a generator $g$ of $F^\times$.  By the multiplication relation every $[a]$ is a multiple of $[g]$ over $K_0^{\mathrm{MW}}(F)$, and $[g]^2=0$.  Thus every pure symbol of degree two vanishes.  Finally, fixing the last $n-2$ entries in $x(s,t,\mathbf u)$ gives a homomorphism $K_2^{\mathrm{MW}}(F)\to P_n(F)$ as in the proof of Theorem~\ref{prop:formal-field-consequences}.  Every generator of $P_n(F)$ is therefore trivial.
\end{proof}

By Proposition~\ref{prop:formal-canonical-comparison}, the universal strongly $\aone$-invariant sheaf of groups receiving a homomorphism from $a_{\Nis}P_n$ is $\FA(n)$.  In Theorem~\ref{thm:formal-completeness} we will see that, away from characteristic two, $a_{\Nis}P_n$ is already strongly $\aone$-invariant.  The following remark describes $P_n(R)$ as a pushout involving one copy of $P_2(R)$ for each pointed word in two variables over $R$, and explains why sheafifying this description does not by itself give right orthogonality to the symbol map.

\begin{remark}\label{rem:colimit}
Let us explain the connection between right orthogonality to the symbol map and the presentation of Remark~\ref{rem:intro-short-presentation}.  We first observe that, for $U$ smooth and integral, \emph{every} pointed map
\[
 (\Gm\wedge\Gm)|_U\longrightarrow\FNis(\Gm[\wedge n])|_U
\]
is given by a pointed word in two variables with coefficients in $\Gamma(U,\mathcal O_U)^\times$.

Indeed, a section of $\FNis(\Gm[\wedge n])$ over $U$ is a reduced word in symbols with entries in $\Gamma(U,\mathcal O_U)^\times$.  To see this, restrict the section to the generic point of $U$.  Since Nisnevich covers of fields split, we obtain a unique reduced word over $k(U)$.  Choose a Nisnevich cover by integral schemes $U_i$ on which the section is represented by reduced words.  Each $U_i$ dominates $U$, and extending the field of coefficients of a reduced word introduces no new cancellations.  Thus the word over $U_i$ agrees entry by entry at its generic point with the word over $k(U)$.  The corresponding entries therefore agree on overlaps and descend to units on $U$.

A pointed map as above is a section over $U\times\Gm\times\Gm$ restricting to the identity when either coordinate $s$ or $t$ is $1$.  Every unit is of the form $cs^pt^q$ with $c$ a unit on $U$.  Thus the two restrictions amount precisely to the cancellations in Definition~\ref{def:pointed-word}.  For arbitrary smooth $U$ we argue on each connected component.

Now let $R$ be a reduced commutative ring and write $F(S)$ for the free group on a pointed set $S$ with the basepoint set equal to $1$.  We have a pushout of groups
\[
\begin{tikzcd}
 \mathop{\ast}\limits_{\text{pointed }W} F((R^\times)^{\wedge 2}) \arrow[r] \arrow[d,two heads] &
 F((R^\times)^{\wedge n}) \arrow[d,two heads] \\
 \mathop{\ast}\limits_{\text{pointed }W} P_2(R) \arrow[r] & P_n(R).
\end{tikzcd}
\]
Here $W$ ranges over the set of pointed words in two variables with coefficients in $R^\times$, and each free product has one factor for each such word.  On the factor indexed by $W$ the upper arrow sends $x(a,b)$ to $W(a,b)$ and the left arrow is the defining quotient.  Indeed, the four families of relations for $W$ are the images of those for $x(s,t)$, and substituting one pointed word into another again gives a pointed word.  Thus the pushout imposes precisely the relations of Definition~\ref{def:intro-presentation}.  Care must be taken for $n=1$, since under $x(u)\mapsto u$ every pointed two-variable word becomes a monomial trivial on both axes, hence identically $1$.

Over a field $K$, Corollary~\ref{cor:formal-field-low} identifies $P_2(K)$ with $K_2^{\mathrm{MW}}(K)$.  As $R$ varies, the words vary functorially with their coefficients, and sheafifying the square gives a pushout of Nisnevich sheaves of groups.  Thus the composite of any pointed map as above with the quotient $\FNis(\Gm[\wedge n])\to a_{\Nis}P_n$ factors over $U$ through $a_{\Nis}P_2$.  Right orthogonality to the symbol map requires \emph{every} pointed map into $a_{\Nis}P_n$ over $U$ to factor through $\KMW_2$, and we have no reason \emph{a priori} to suppose that such a map lifts to the free sheaf.
\end{remark}

\section{Identifying the presented sheaf}\label{sec:formal-completeness} We now prove that the word presentation computes $\FA(n)$, at least away from characteristic two.  The proof combines the nilpotence bounds over fields of Section~\ref{sec:whitehead-central} with two further inputs: the comparisons for Milnor $K$-theory of local rings in Appendix~\ref{sec:local-milnor}, and an affine-line calculation for words, which is more technical and is deferred to Section~\ref{sec:specialization-affine-line}.  For odd $n$ in characteristic three, Gersten injectivity requires a calculation of $\Gamma_3P_n$ over fields, and we complete the proof in Section~\ref{sec:characteristic-three}.  We begin by stating the result, from which the Nisnevich comparison in Theorem~\ref{thm:intro-presentation} follows by base change from the prime field (see Proposition~\ref{prop:arbitrary-field}).  Throughout, $n\geq2$; the cases $n=0,1$ are treated at the end of the section (see Proposition~\ref{prop:low-degree-sheaf-comparison}).

\begin{theorem}[Identification of the presented sheaf; cf.\ Theorem~\ref{thm:intro-presentation}]\label{thm:formal-completeness}
If $k$ is a perfect field of characteristic different from two and $n\geq2$, then the canonical comparison is an isomorphism \[ a_{\Nis}P_n\longxrightarrow{\ \sim\ }\FA(n). \] In particular, $a_{\Nis}P_n$ is strongly $\A^1$-invariant, and the comparison identifies $P_n(F)$ with $\FA(n)(F)$ for every finitely generated extension $F/k$.  These groups are generated by the universal symbols, and are trivial for finite $F$.
\end{theorem}

The assertions about fields follow from the comparison isomorphism and Corollary~\ref{cor:formal-field-low}, since Nisnevich covers of fields split.

\subsubsection*{Outline of the proof}
By Proposition~\ref{prop:formal-canonical-comparison}, the defining relations hold in $\FA(n)$, so the homomorphism given by the universal symbols factors as
\[
 \FNis(\Gm[\wedge n])\longtwoheadrightarrow a_{\Nis}P_n\longrightarrow\FA(n).
\]
The composite is an epimorphism of Nisnevich sheaves: using only the calculation over fields in Theorem~\ref{prop:formal-field-consequences}, we prove in Proposition~\ref{prop:formal-comparison-criterion} that the universal symbols generate $\FA(n)$.  Thus the second arrow is already an epimorphism.  It remains to prove that it is injective.  We proceed in four steps.
\begin{enumerate}
\item \emph{Reduction to $\aone$-invariance.}  To prove injectivity, it suffices to show that $a_{\Nis}P_n$ is $\aone$-invariant (see Proposition~\ref{prop:formal-comparison-criterion}).  Indeed, $\aone$-invariance implies generic injectivity, so the nilpotence bounds over fields of Theorem~\ref{prop:formal-field-consequences} hold for $a_{\Nis}P_n$.  Descending through the lower central series, each graded piece is an $\aone$-invariant quotient of Milnor--Witt $K$-theory, hence strictly invariant, and closure under extensions makes $a_{\Nis}P_n$ strongly invariant.
\item \emph{Two local conditions.}  $\aone$-invariance follows from Gersten injectivity, that is, injectivity of $P_n(R)\to P_n(\operatorname{Frac}R)$ for henselizations $R$ of local rings of smooth schemes, together with a condition on sections over the affine line over fields (see Lemma~\ref{lem:formal-local-tests}).
\item \emph{Gersten injectivity.}  This is the main local input.  A generically trivial word lies in the commutator subgroup, and we show that each lower central quotient injects.  The argument depends on the parity of $n$, on the residue field, and on the characteristic:
\begin{itemize}
\item for even $n$ and infinite residue field, the commutator subgroup is killed by two, and roots of principal units identify it with its counterpart over the residue field (see Proposition~\ref{prop:formal-henselian-even});
\item for odd $n$ and infinite residue field, we use multiplication by $\mathfrak h$ together with reduction to the residue field to test vanishing in the second lower central quotient.  Indeed, a generically trivial element has a Milnor--Witt lift in the kernel of $\mathfrak h$, and rigidity of that kernel shows that the lift comes from the residue field, where the element is trivial; when $3$ is invertible, roots of principal units identify the third lower central subgroup with its counterpart over the residue field (see Proposition~\ref{prop:formal-henselian-odd});
\item for finite residue field, the abelianization is ordinary Milnor $K$-theory, the higher lower central quotients receive epimorphisms from Milnor $K$-groups in the corresponding degrees, and the comparison with improved Milnor $K$-theory in Appendix~\ref{sec:local-milnor} lets Gersten injectivity apply (see Proposition~\ref{prop:formal-finite-residue});
\item in characteristic three and odd degree, the third lower central subgroup is detected instead by logarithmic differentials; this case is completed in Section~\ref{sec:characteristic-three}, after the calculation of $\Gamma_3P_n$ over fields.
\end{itemize}
\item \emph{The affine line.}  Sections over $\A^1_E$ have constant leading term at every closed point, with respect to the specialization maps constructed in Section~\ref{sec:specialization-affine-line}, so the affine-line condition follows from Theorem~\ref{thm:formal-field-affine-exactness}, which is proved there.
\end{enumerate}
Once the theorem is established, we record three consequences: the resulting sheaf-level description of the lower central series, base change from the prime field, and the comparison in degrees zero and one.  Characteristic two requires an additional quotient, and we postpone it to Section~\ref{sec:characteristic-two}.

\subsubsection*{The comparison criterion}
We begin with the first step of the outline.  The descent through the lower central series uses the following lemma, which is also used in Section~\ref{sec:kernel}.
\begin{lemma}\label{lem:quotient}
In an exact sequence $1\to \mathbf{H}\to G\to A\to1$, if $\mathbf{H}$ is strongly $\A^1$-invariant and $G$ is $\aone$-invariant, then $A$ is $\aone$-invariant.
\end{lemma}
\begin{proof}
Let $a\in A(U\times\A^1)$, and let $a_0$ denote its restriction at zero, also viewed as a section pulled back to $U\times\A^1$.  Pulling back $G\to A$ along $a$ and $a_0$ gives right $\mathbf{H}$-torsors with the same restriction at zero, and since $\mathbf{H}$ is strongly invariant, these torsors are isomorphic.

Choose such an isomorphism from the torsor of lifts of $a_0$ to that of $a$.  On a common Nisnevich trivializing cover, let $g_0$ be a lift of $a_0$ and let $g$ be its image under this isomorphism.  The quotient $gg_0^{-1}$ does not depend on the chosen lift, because replacing $g_0$ by $g_0h$ replaces $g$ by $gh$, so these quotients glue to $b\in G(U\times\A^1)$ with $a=\bar ba_0$.  Since $G$ is $\aone$-invariant, $b$ is pulled back from $U$, and restricting to zero gives $a_0=\bar b|_0a_0$, that is, $\bar b|_0=1$.  Hence $a=a_0$.  Pullback on sections of $A$ is injective because the zero section splits it.
\end{proof}

\begin{proposition}\label{prop:formal-comparison-criterion}
Over a perfect field of characteristic different from two, the universal symbols generate $\FA(n)$ as a Nisnevich sheaf of groups.  The canonical comparison $a_{\Nis}P_n\to\FA(n)$ is therefore an epimorphism, and it is an isomorphism if and only if $a_{\Nis}P_n$ is $\A^1$-invariant.
\end{proposition}
\begin{proof}
We first show that every $\aone$-invariant quotient $G$ of $a_{\Nis}P_n$ is strongly $\aone$-invariant.  We will apply this observation first to the image of the comparison map and then to $a_{\Nis}P_n$ itself.  Over a finitely generated field extension $F/k$, the group $G(F)$ is a quotient of $P_n(F)$ since Nisnevich covers of fields split.  Thus the nilpotence bounds of Theorem~\ref{prop:formal-field-consequences} hold for $G(F)$, and hence for $G$ by generic injectivity \cite[Corollary~2.4]{Bac24}.

We show by descending induction that each $\Gamma_iG$ is strongly invariant.  Suppose that $\Gamma_{i+1}G$ is strongly invariant, beginning with the trivial last term.  Every subgroup sheaf of $G$ inherits $\aone$-invariance, since a section over $U\times\A^1$ is the pullback of its restriction at zero.  In particular, $\Gamma_iG$ is $\aone$-invariant.  By Lemma~\ref{lem:quotient}, the quotient $\mathbf{A}_i=\Gamma_iG/\Gamma_{i+1}G$ is therefore $\aone$-invariant, and hence generically injective as well.

We next show that $\mathbf{A}_i$ is a quotient of Milnor--Witt $K$-theory.  By construction the symbols generate $a_{\Nis}P_n$, so their images generate its quotient $G$.  The associated graded Lie ring of $G$ is therefore generated in degree one by the classes of these images, so by multilinearity and the Jacobi identity every section of $\mathbf{A}_i$ is locally a sum of right-nested brackets of $i$ such classes.  Thus right-nested commutators of $i$ such images give an epimorphism $\FNis(\Gm[\wedge ni])\to\mathbf{A}_i$.  Over fields this homomorphism factors through Milnor--Witt $K$-theory by Theorem~\ref{prop:formal-field-consequences}, followed by passage to the corresponding lower central quotient of $G$.  Consequently, over a smooth integral $U$, a section of the kernel of $\FNis(\Gm[\wedge ni])\to\KMW_{ni}$ maps to zero in $\mathbf{A}_i(k(U))$, hence also in $\mathbf{A}_i(U)$ by generic injectivity.  Since pure unit symbols generate $\KMW_{ni}$ as a sheaf (see Lemma~\ref{lem:units}), we obtain an epimorphism of sheaves $\KMW_{ni}\to \mathbf{A}_i$.

An $\aone$-invariant quotient of a strictly invariant sheaf is strictly invariant \cite[Proposition 2.8]{ABH24}, so $\mathbf{A}_i$ is strictly invariant.  Since strongly invariant sheaves of groups are closed under extensions \cite[Lemma 3.1.14(2)]{AFH22}, $\Gamma_iG$ is strongly invariant.  This completes the induction.

Now take $G$ to be the image of $a_{\Nis}P_n\to\FA(n)$, i.e., the subgroup sheaf generated by the universal symbols (Proposition~\ref{prop:formal-canonical-comparison}).  As a subgroup sheaf of $\FA(n)$ it is $\aone$-invariant, and hence strongly invariant by what we have just proved.  Thus the pointed map $\Gm[\wedge n]\to G$ extends to a homomorphism $\FA(n)\to G$.  The composite $\FA(n)\to G\hookrightarrow\FA(n)$ and the identity restrict to the same pointed map $\Gm[\wedge n]\to\FA(n)$.  By uniqueness in the universal property they coincide.  Thus $G=\FA(n)$.

Finally, if $a_{\Nis}P_n$ itself is $\aone$-invariant, the same argument gives a homomorphism $\FA(n)\to a_{\Nis}P_n$ carrying each universal symbol to the corresponding generator.  This is a left inverse to the comparison map since the symbols generate $a_{\Nis}P_n$ by construction.  The converse follows from strong $\aone$-invariance of $\FA(n)$.
\end{proof}

We may now conclude that the homomorphism $\FA(rn)\to\FA(n)$ of Lemma~\ref{lem:iterated-whitehead} takes values in $\Gamma_r\FA(n)$.  Indeed, we checked this on universal symbols in that lemma, and we now know that these generate $\FA(rn)$ as a Nisnevich sheaf of groups.

Before sheafification, the presentation already has an elementary invariance property, which we use in Lemma~\ref{lem:formal-local-tests} and in the affine-line step of the proof of Theorem~\ref{thm:formal-completeness}:
\begin{equation}\label{eq:formal-presheaf-invariance}
 P_n(R)\longxrightarrow{\ \sim\ }P_n(R[z])
 \qquad(R\text{ reduced}).
\end{equation}
This follows directly from the presentation: since $R[z]^\times=R^\times$ for reduced $R$, the coefficient units, the free cancellations on the coordinate axes, and every evaluation of the four families are the same over the two rings.

\begin{remark}
Even before proving Gersten injectivity, we can thus identify $\FA(n)$ as the universal $\aone$-invariant quotient of $a_{\Nis}P_n$.  Indeed, every such quotient is strongly $\aone$-invariant by the proof of Proposition~\ref{prop:formal-comparison-criterion}, so the quotient map factors uniquely through $\FA(n)$.  We will use this point of view in characteristic two (see Theorem~\ref{thm:char-two-invariant-quotient}).
\end{remark}

\subsubsection*{The two local conditions}
We next reduce $\aone$-invariance to two conditions, one on henselian local rings and the other on the affine line over fields.\footnote{The first condition is the analogue of the injectivity assertion in Gersten's conjecture.  Compare Quillen's proof for algebraic $K$-theory \cite[\S7, Theorem~5.11]{Qui73}, its adaptation by Bloch and Ogus \cite[Theorem~4.2]{BO74} and the axiomatic treatment of Colliot-Th\'el\`ene, Hoobler and Kahn \cite[Corollary~6.2.4 and Theorem~6.2.5]{CTHK97}.  In connection with the Grothendieck--Serre conjecture, Colliot-Th\'el\`ene and Ojanguren \cite[Th\'eor\`eme~1.1]{CTO92} had already formulated a criterion for triviality of the kernel of restriction to the fraction field for functors with values in pointed sets.  For the reduction to the affine line over fields, compare Morel \cite[Lemma~2.16(2)]{Mor12} for unramified sheaves of sets.  Here it suffices that restriction to the generic point be injective.}

\begin{lemma}\label{lem:formal-local-tests}
If the following two conditions hold, then $a_{\Nis}P_n$ is $\A^1$-invariant, and hence $a_{\Nis}P_n\cong\FA(n)$:
\begin{enumerate}
\item $P_n(A)\to P_n(\operatorname{Frac}(A))$ is injective for henselian local rings $A$ of smooth schemes;
\item $P_n(E[t])\to a_{\Nis}P_n(\A^1_E)$ is surjective for every finitely generated field extension $E/k$.
\end{enumerate}
\end{lemma}
\begin{proof}
By the first condition, $a_{\Nis}P_n(X)\to P_n(k(X))$ is injective for smooth integral $X$, since a generically trivial section is trivial over the henselian local ring of $X$ at each point.  By the second condition and $P_n(E[t])=P_n(E)$ (see \eqref{eq:formal-presheaf-invariance}), pullback $a_{\Nis}P_n(E)\to a_{\Nis}P_n(\A^1_E)$ is surjective; it is injective because the zero section splits it.  Treating connected components separately, we may assume that $X$ is integral.  Now let $g\in a_{\Nis}P_n(X\times\A^1)$, and compare $g$ with the pullback of its restriction along the zero section.  The two sections agree on $\A^1_{k(X)}$, hence at the generic point of $X\times\A^1$, and therefore agree everywhere by the first condition.  Thus $a_{\Nis}P_n$ is $\A^1$-invariant, and it is identified with $\FA(n)$ by Proposition~\ref{prop:formal-comparison-criterion}.
\end{proof}

\subsubsection*{Local presentations}
We turn to Gersten injectivity, the first condition of Lemma~\ref{lem:formal-local-tests}.  To study the kernel of $P_n(R)\to P_n(\operatorname{Frac}R)$, we first describe the successive quotients of the lower central series of $P_n(R)$ in terms of Milnor--Witt symbols over $R$.  When $R$ is henselian, a choice of coefficient field will allow us to compare these quotients with those over the residue field (see Lemma~\ref{lem:coefficient-field}).  We return to the second condition in the proof of Theorem~\ref{thm:formal-completeness}, using Section~\ref{sec:specialization-affine-line}.

We first separate the algebra of unit symbols from its comparison with unramified Milnor--Witt $K$-theory. Write $K_*^{\mathrm{MW},\mathrm{pre}}(R)$ for the graded ring defined by the usual unit and $\eta$ generators and the four Milnor--Witt relations over a local ring $R$; see \cite[Definition 5.1]{GSZ16}, with Morel's sign convention for $\eta$. The superscript distinguishes this presentation from the sections $\KMW_*(R)$ of the unramified sheaf. Write $K_*^{\mathrm M}(R)$ for the tensor algebra on $R^\times$ modulo the Steinberg relations, without replacing it by improved Milnor $K$-theory.

\begin{lemma}\label{lem:formal-local-presentation}
If $n\geq2$ and $R$ is a reduced local ring with $2\in R^\times$, then
\[
 P_n(R)^{\mathrm{ab}}\cong K_n^{\mathrm{MW},\mathrm{pre}}(R),
 \qquad
 K_{ni}^{\mathrm{MW},\mathrm{pre}}(R)\longtwoheadrightarrow
       \Gamma_iP_n(R)/\Gamma_{i+1}P_n(R).
\]
For even $n$, $\Gamma_3P_n(R)=1$ and $\Gamma_2P_n(R)$ is killed by two. For odd $n$, $\Gamma_4P_n(R)=1$ and $\Gamma_3P_n(R)$ is killed by three. In particular $P_2(R)=K_2^{\mathrm{MW},\mathrm{pre}}(R)$.

Moreover, for any $n\geq1$ the first three families of relations in Definition~\ref{def:intro-presentation}, together with the basepoint relations, imply the fourth.  This last assertion holds also over fields of arbitrary characteristic and over reduced local rings of characteristic two with more than two elements in the residue field.
\end{lemma}
\begin{proof}
We begin with the last assertion.  For the other assertions we repeat the proof of Theorem~\ref{prop:formal-field-consequences} over $R$, using $K_*^{\mathrm{MW},\mathrm{pre}}(R)$ in place of the Milnor--Witt $K$-theory of a field.  In checking the identities needed to permute entries and replace repeated entries by $-1$, we keep track of where the hyperbolic relation enters.

\emph{Step 1.  Identities over $R$.}  We make the calculation of Corollary~\ref{cor:hyperbolic-from-swap} without assuming the hyperbolic relation.  Consider the graded ring on the same generators $[a]$ and $\eta$ as above, imposing only the multiplication and Steinberg relations, centrality of $\eta$ and $[1]=0$.  The last relation comes from pointedness in the application to words.

Put $\langle a\rangle=1+\eta[a]$, $\epsilon=-\langle-1\rangle$ and $\mathfrak h=1-\epsilon$.  Comparing the expansions of $[ab]$ and $[ba]$ gives $\eta[a][b]=\eta[b][a]$, so the $\langle a\rangle$ are central.  They are units since $\langle a\rangle\langle b\rangle=\langle ab\rangle$ and $\langle1\rangle=1$.

If $1-a$ is a unit, so is $1-a^{-1}$, and
\[
 [-a]=[1-a]-\langle-a\rangle[1-a^{-1}],\qquad
 [a]=-\langle a\rangle[a^{-1}].
\]
Multiplying the first identity on either side by $[a]$ and using the second and the Steinberg relations gives $[a][-a]=[-a][a]=0$.  If $1-a$ is not a unit and $2$ is invertible, apply the same argument to $-a$, since $1+a$ is then a unit.

In characteristic two we have thus proved $[a]^2=0$ if $1-a$ is a unit.  Over a field the only remaining value is $a=1$, already accounted for by $[1]=0$.  If $a$ has residue $1$ and the residue field has more than two elements, choose a unit $s$ with residue different from $1$.  Then $[s]^2=[sa]^2=[s^2a]^2=0$.  Expanding
\[
 0=[s^2a]^2=([s]+\langle s\rangle[sa])^2
\]
shows that $[s]$ and $[sa]$ anticommute.  Thus $[a]=\langle s\rangle^{-1}([sa]-[s])$ also has square zero.

As in \cite[Lemma~3.7]{Mor12}, expand
\[
 0=[ab][-ab]=[a][-ab]+\langle a\rangle[b][-ab]
   =\langle-a\rangle[a][b]+\langle a\rangle[b][a].
\]
Indeed, write $-ab=(-a)b$ in the first summand and $-ab=a(-b)$ in the second.  Cancelling $\langle a\rangle$ gives $[b][a]=\epsilon[a][b]$.  Thus, just as in Corollary~\ref{cor:hyperbolic-from-swap},
\[
 \eta[a][b]=\eta[b][a]=\epsilon\eta[a][b],\qquad
 \eta\mathfrak h[a][b]=0.
\]
This suffices in every positive degree, since any monomial multiple of $\eta\mathfrak h$ of positive degree contains at least two unit symbols.\footnote{Over a field with more than two elements, even $[1]=0$ follows from the multiplication and Steinberg relations.  Indeed, for $u\ne0,1$ we have $[1]=-\eta[u][1]=\eta^2[u][1-u][1]=0$.  Over $\mathbb F_2$ we must retain $[1]=0$ here, since $[1]\mapsto-\eta^{-1}$ in $\Z[\eta,\eta^{-1}]$ satisfies the first three relations of Definition~\ref{def:mw-ring}.  For the full graded ring the hyperbolic relation is indispensable over every field.  Sending every $[a]$ to zero in $\Z[\eta]$ respects the other relations and sends $\eta\mathfrak h$ to $2\eta\ne0$.}

To see the consequence for words, impose just the basepoint relations and families~(1)--(3) of Definition~\ref{def:intro-presentation}.  Fix a pointed word $W$ in two variables.  By~(1) its values generate an abelian subgroup.  We obtain a homomorphism
\[
\begin{aligned}
 \eta^r[u_1]\cdots[u_{r+2}]&\longmapsto W_r(u_1,\ldots,u_{r+2})\\
 \text{degree-two part of the ring above}&\longrightarrow \langle W(a,b)\mid a,b\in R^\times\rangle.
\end{aligned}
\]
Indeed, moving the powers of $\eta$ to the left, we need only check the degree-two multiples of the relations defining this ring.  Taking a multiplication defect preserves pointedness, so every $W_r$ is pointed and the multiples of $[1]$ map to the identity.  The Steinberg and multiplication relations in all positions are precisely~(2) and~(3).  For $|\mathbf u|+|\mathbf v|=r+3$, the identity
\[
 0=\eta^{r+1}\mathfrak h[\mathbf u][\mathbf v]
  =\eta^{r+2}[\mathbf u][-1][\mathbf v]+2\eta^{r+1}[\mathbf u][\mathbf v]
\]
just proved therefore gives exactly~(4).

Returning to $K_*^{\mathrm{MW},\mathrm{pre}}(R)$, we have $[1]=\mathfrak h[-1]$ by multiplication, so $\eta[1]=0$ by the defining hyperbolic relation and expanding $[1\cdot1]$ gives $[1]=0$.  Thus the preceding identities hold here as well.  Expanding $[a][-a]=[-a][a]=0$ using $[-a]=[-1]+\langle-1\rangle[a]$ and $\langle-1\rangle[-1]=-[-1]$ gives $[a]^2=[a][-1]=[-1][a]$.  Consequently $[a^2]=\mathfrak h[a]$ and $\langle a^2\rangle=1$.

\emph{Step 2: the symbol homomorphism.}  We check that the following rule defines a homomorphism.
\[
\begin{aligned}
 x(u_1,\ldots,u_n)&\longmapsto [u_1]\cdots[u_n]\\
 P_n(R)&\longrightarrow K_n^{\mathrm{MW},\mathrm{pre}}(R).
\end{aligned}
\]
In the additive target a word $W(s,t)$ as in Definition~\ref{def:pointed-word} expands as
\[
 A+B[s]+C[t]+\Delta[s][t],
\]
where the coefficients depend only on the coefficient units of $W$, and $\Delta$ has degree $n-2$. Indeed, we use the multiplication relation to expand each $[cs^pt^q]$, the commutation identity to order the entries and the identity for equal entries to remove repeated factors $[s]$ and $[t]$. Negative powers are treated by $[s^{-1}]=-\langle s\rangle[s]$ and the same reduction. If $W$ is pointed, setting $s=t=1$ gives $A=0$; setting one variable equal to $1$ gives $B[s]=C[t]=0$ for all unit arguments. Thus its value is $\Delta[s][t]$, and its $r$th successive multiplication defect is $\Delta\eta^r[u_1]\cdots[u_{r+2}]$. All four defining relation families therefore hold in the target.

\emph{Step 3: the commutator calculation.}  The homogeneous presentation of Lemma~\ref{lem:homogeneous-presentation} is obtained by taking the appropriate degree of a homogeneous ideal, so it applies to this presented ring over $R$ as well. Each pointed two-variable word consequently induces $K_2^{\mathrm{MW},\mathrm{pre}}(R)\to P_n(R)$. In particular, the interchange formula \eqref{eq:interchange-units} and the identity $W(a,a)=W(a,-1)$ follow from Step~1.  The commutator calculation in the proof of Theorem~\ref{prop:formal-field-consequences} gives the displayed epimorphisms and the asserted bounds on nilpotence and exponents. For $i=1$ the epimorphism is inverse, on pure symbols, to the homomorphism just constructed. For $n=2$ the values of $x(s,t)$ commute by~(1), so the identification of the abelianization gives $P_2(R)\cong K_2^{\mathrm{MW},\mathrm{pre}}(R)$.
\end{proof}

\begin{corollary}\label{cor:formal-regular-local}
If $R$ is a regular local $k$-algebra containing an infinite field, with $2\in R^\times$, and $n\geq2$, then the homomorphism sending $x(u_1,\ldots,u_n)$ to $[u_1]\cdots[u_n]$ induces
\[
 P_n(R)^{\mathrm{ab}}\cong \KMW_n(R),\qquad
 \KMW_{ni}(R)\longtwoheadrightarrow
                \Gamma_iP_n(R)/\Gamma_{i+1}P_n(R).
\]
Moreover $\Gamma_3P_n(R)=1$ for even $n$, and $\Gamma_4P_n(R)=1$ for odd $n$. In even degree the commutator map factors as
\[
 \KMW_{2n}(R)/2\longtwoheadrightarrow\Gamma_2P_n(R).
\]
For $n=2$ the symbol homomorphism $P_2(R)\to \KMW_2(R)$ is an isomorphism.
\end{corollary}
\begin{proof}
This follows immediately from Lemma~\ref{lem:formal-local-presentation} since, under the stated hypotheses, the natural map $K_m^{\mathrm{MW},\mathrm{pre}}(R)\to \KMW_m(R)$ is an isomorphism for every $m$ \cite[Theorem~6.3]{GSZ16}.
\end{proof}

We can now verify the assertions of Remark~\ref{rem:intro-short-presentation} comparing Definition~\ref{def:intro-presentation} with the shorter presentation displayed there, and with the presentation obtained by omitting the hyperbolic relation.

\begin{proposition}\label{prop:short-presentation}
Suppose $R$ is a reduced commutative ring and $n\geq1$.
\begin{enumerate}
\item The three relations of Remark~\ref{rem:intro-short-presentation}, imposed for every pointed two-variable word together with the basepoint relations, imply the four families of relations in Definition~\ref{def:intro-presentation}.
\item If $R$ is a field, a reduced local ring with $2\in R^\times$, or a reduced local ring of characteristic two whose residue field has more than two elements, then the first three families of relations in Definition~\ref{def:intro-presentation}, together with the basepoint relations, imply the three relations of Remark~\ref{rem:intro-short-presentation}.  In particular, over such rings the three presentations define the same group.
\item If $k$ is a field different from $\mathbb F_2$, then the shorter presentation and the presentation omitting the hyperbolic relation have the same Zariski and Nisnevich sheafifications as $P_n$.  If $k$ has characteristic two, either change also leaves $\overline P_n$ unchanged.
\end{enumerate}
\end{proposition}
\begin{proof}
\emph{Step 1: part (1).}  Impose the three relations of Remark~\ref{rem:intro-short-presentation}.  Fixing all but two entries of any $W_r$ again gives a pointed word in two variables.  Pointedness follows by induction, since setting one of the two entries obtained by splitting a variable equal to $1$ leaves two factors that cancel.  In particular, the Steinberg relation holds for $W_r$ in every pair of adjacent positions.  Since all the values of the $W_r$ lie in the abelian subgroup generated by the values of $W$, the argument of Corollary~\ref{cor:geometric-hyperbolic} gives symmetry of $W_{r+1}$ and the hyperbolic relation.  The calculation in Lemma~\ref{lem:two-variable-relations} then gives the multiplication relation in every position.

\emph{Step 2: part (2).}  The rings in part (2) are those in the last assertion of Lemma~\ref{lem:formal-local-presentation}.  Over such a ring, apply the homomorphism constructed in Step~1 of its proof to $[b][a]=\epsilon[a][b]=[-1][b]-[-a][b]$.  This gives the interchange formula, even if we impose only the first three families in Definition~\ref{def:intro-presentation}.  The commutation and Steinberg relations are among the first three families, and the hyperbolic relation follows from them by the last assertion of Lemma~\ref{lem:formal-local-presentation}.  Together with part (1), this shows that the three presentations agree over such rings.

\emph{Step 3: part (3).}  The presentations commute with filtered colimits.  By part (2) they agree over the local rings of smooth schemes over $k$, whose residue fields contain $k$; this gives the assertion about sheafifications.  In characteristic two, either change also preserves $\overline P_n$, since for $R$ integral this is just the subgroup of $P_n(\operatorname{Frac}R)$ generated by symbols in units of $R$.
\end{proof}

\begin{example}\label{ex:short-presentation-rings}
Before sheafification the three presentations can differ, and omitting the hyperbolic relation changes the group for every $n\geq1$, even for a henselian local ring that is essentially smooth over $\mathbb F_2$.  First, the shorter presentation differs from Definition~\ref{def:intro-presentation} already over $\Gm$.  Take $R=k[t,t^{-1}]$ and write $v(ct^i)=i$ for $c\in k^\times$.  We claim that there is a homomorphism
\[
\begin{aligned}
 x(a,b)&\longmapsto v(a)v(b)\\
 P_2(R)&\longrightarrow\Z.
\end{aligned}
\]
Indeed, $v(ca^p b^q)=v(c)+pv(a)+qv(b)$ for $c\in R^\times$, so the image of any word $W(a,b)$ is a polynomial of degree at most two in $v(a),v(b)$.  If $W$ is pointed this polynomial vanishes on both axes, hence is a multiple of $v(a)v(b)$.  Its multiplication defects vanish, and if $a$ and $1-a$ are units, both are constant.  However, for $W(a,b)=x(a,b)$ and $a=b=t$, the interchange formula would give $1=-1$ in $\Z$.

Second, omitting~(4) alone changes the answer for every $n\geq1$.  Replace $v$ by its reduction $\lambda$ modulo two, taking values in $\{0,1\}$, and send $x(u_1,\ldots,u_n)$ to $\prod_i\lambda(u_i)$ in $\Z$.  The image of a pointed word $W(a,b)$ depends only on the two parities and vanishes on the axes, so it is $d\lambda(a)\lambda(b)$ for some integer $d$.  Since $\lambda(ab)=\lambda(a)+\lambda(b)-2\lambda(a)\lambda(b)$, induction gives
\[
 W_r(u_1,\ldots,u_{r+2})\longmapsto d(-2)^r\prod_i\lambda(u_i).
\]
Thus~(1)--(3) hold in every position.  However, since $\lambda(-1)=0$, the left hand side of~(4) for $r=0$ and all three remaining entries equal to $t$ maps to $-4d$.  For $n\geq2$ take $W(a,b)=x(a,b,t,\ldots,t)$, so $d=1$.  For $n=1$ the word $x(a)x(b)x(ab)^{-1}$ gives $d=2$.

Over $\mathbb F_2$ this last example persists for a henselian local ring.  Take the henselization of $\mathbb F_2[t]_{(t)}$ and define $\lambda(u)$ by $u\equiv1+\lambda(u)t\bmod t^2$.  The same calculation applies with $1+t$ in place of $t$, since there are no units $a$ for which $1-a$ is a unit.
\end{example}

When $R$ is henselian, Hensel's lemma lets us write any unit as a unit of a coefficient field times a high power of a principal unit.  Modulo integers invertible in $R$, this shows that Milnor--Witt $K$-theory of $R$ is controlled by its residue field.  We will apply this with $\ell=2$, where it controls the commutator subgroup for even $n$, and with $\ell=3$, where it controls the third lower central subgroup for odd $n$.

\begin{lemma}\label{lem:henselian-mw-modulo}
If $R$ is the henselization of a local ring of a smooth scheme over a perfect field of characteristic different from two, with infinite residue field $\kappa$, then for $m\geq1$ and every positive integer $\ell$ invertible in $R$, reduction induces an isomorphism
\begin{equation}\label{eq:formal-mw-henselian-modulo}
 K_m^{\mathrm{MW}}(R)/\ell\longxrightarrow{\ \sim\ }K_m^{\mathrm{MW}}(\kappa)/\ell.
\end{equation}
\end{lemma}
\begin{proof}
Choose a coefficient field by Lemma~\ref{lem:coefficient-field}.  The local presentation of Corollary~\ref{cor:formal-regular-local} applies because $\kappa$ is infinite. For $u\in R^\times$, regard $\bar u$ as an element of this coefficient field. Hensel's lemma writes $u=\bar u b^{2\ell}$ with $b\in1+\mathfrak m_R$, since $2\ell$ is invertible. The identities $[b^2]=\mathfrak{h}[b]$ and $\langle b^2\rangle=1$ give
\[
 [u]-[\bar u]=\langle\bar u\rangle[b^{2\ell}]
             =\ell\langle\bar u\rangle\mathfrak{h}[b].
\]
Hence every pure unit symbol comes from $\kappa$ modulo $\ell$, and since pure symbols generate by the local presentation, inclusion of the coefficient field is surjective modulo $\ell$.  Reduction is a left inverse of this inclusion, so both maps are isomorphisms.
\end{proof}

\subsubsection*{Infinite residue fields}
We now prove Gersten injectivity at henselian local rings $R$ with infinite residue field $\kappa$.  Choose a coefficient field $\kappa\subset R$ (see Lemma~\ref{lem:coefficient-field}).\footnote{One might think here of Cohen's structure theorem for complete equicharacteristic local rings \cite[Theorem~9]{Coh46}.  Our rings are only henselian, but $\kappa$ is finitely generated and separably generated over $k$.  Having lifted a separating transcendence basis, we can thus lift a primitive element by Hensel's lemma.  We use Hensel's lemma again to extract $\ell$th roots of principal units whenever $\ell$ is invertible in $R$.}  A generically trivial element of $P_n(R)$ lies in the commutator subgroup and reduces to the identity in $P_n(\kappa)$.  We analyze its image in the successive lower central quotients.  For even $n$, the commutator subgroup is killed by two, and Lemma~\ref{lem:henselian-mw-modulo} with $\ell=2$ identifies it with its counterpart over $\kappa$.  For odd $n$, the class of our element in the second lower central quotient lifts to an element of $K_{2n}^{\mathrm{MW}}(R)$ killed by $\mathfrak h$.  It is this lift that comes from $\kappa$ by Lemma~\ref{lem:hyperbolic-kernel-rigidity}.  The third lower central subgroup is killed by three, so we can apply Lemma~\ref{lem:henselian-mw-modulo} with $\ell=3$ when the characteristic is different from three.  We treat the case of odd $n$ in characteristic three in Section~\ref{sec:characteristic-three}.

\begin{proposition}\label{prop:formal-henselian-even}
If $k$ is a perfect field of characteristic different from two, $R$ is the henselization of a local ring of a smooth $k$-scheme with infinite residue field $\kappa$, and $n\geq2$ is even, then reduction and the symbol homomorphism give an isomorphism
\begin{equation}\label{eq:formal-henselian-pullback}
\begin{aligned}
 x(u_1,\ldots,u_n)&\longmapsto \bigl(x(\bar u_1,\ldots,\bar u_n),[u_1]\cdots[u_n]\bigr)\\
 P_n(R)&\longxrightarrow{\ \sim\ }P_n(\kappa)\mathop{\times}_{K_n^{\mathrm{MW}}(\kappa)}K_n^{\mathrm{MW}}(R).
\end{aligned}
\end{equation}
The group law on the right is the fiber product group law. Furthermore,
\[
 P_n(R)\longrightarrow P_n(\operatorname{Frac}R)
\quad\text{is injective}.
\]
\end{proposition}
\begin{proof}
Choose a coefficient field $\kappa\subset R$ (see Lemma~\ref{lem:coefficient-field}); since it is infinite, Corollary~\ref{cor:formal-regular-local} applies even when $k$ is finite.  The point is that the commutator subgroup is controlled by the coefficient field.  Indeed, the commutator map gives an epimorphism $K_{2n}^{\mathrm{MW}}(R)/2\twoheadrightarrow\Gamma_2P_n(R)$ (see Corollary~\ref{cor:formal-regular-local}) whose source comes from the coefficient field (see Lemma~\ref{lem:henselian-mw-modulo} with $\ell=2$).  Since the commutator map commutes with inclusion of that field, $\Gamma_2P_n(\kappa)\to\Gamma_2P_n(R)$ is surjective, and it is injective because reduction is a retraction.  Consequently reduction identifies the kernels in the diagram of exact sequences
\[
\begin{tikzcd}
1 \arrow[r] & \Gamma_2P_n(R) \arrow[r]\arrow[d,"\sim"] & P_n(R) \arrow[r]\arrow[d] & K_n^{\mathrm{MW}}(R) \arrow[r]\arrow[d] & 0\\
1 \arrow[r] & \Gamma_2P_n(\kappa) \arrow[r] & P_n(\kappa) \arrow[r] & K_n^{\mathrm{MW}}(\kappa) \arrow[r] & 0.
\end{tikzcd}
\]
It follows that \eqref{eq:formal-henselian-pullback} is an isomorphism.  Explicitly, an element of its kernel lies in the commutator subgroup of $P_n(R)$ and reduces to the identity, so it is trivial.  For a pair on the right, lift its Milnor--Witt coordinate to $P_n(R)$. The difference between its reduction and the prescribed element of $P_n(\kappa)$ lies in $\Gamma_2P_n(\kappa)$; lifting that difference corrects the chosen lift.

For generic injectivity, let $g\in P_n(R)$ become trivial over $\operatorname{Frac}R$.  A generically trivial word in units reduces to the identity in $P_n(\kappa)$ (see Lemma~\ref{lem:generic-relations-specialize} in Section~\ref{sec:specialization-affine-line}).  Its Milnor--Witt image also vanishes, by the injectivity in \cite[Theorem 6.3]{GSZ16}.  Both coordinates in \eqref{eq:formal-henselian-pullback} are therefore trivial, so $g=1$.
\end{proof}

For odd $n$, the quotient $\Gamma_2P_n(R)/\Gamma_3P_n(R)$ need not be killed by two.  Instead we use the central extension of Lemma~\ref{lem:milnor-witt-central-extension}, which detects commutators through multiplication by $\mathfrak h$, together with the rigidity of the kernel of $\mathfrak h$ (see Lemma~\ref{lem:hyperbolic-kernel-rigidity}).

\begin{proposition}\label{prop:formal-henselian-odd}
If $k$ is a perfect field of characteristic different from two and three, $R$ is the henselization of a local ring of a smooth $k$-scheme with infinite residue field, and $n\geq3$ is odd, then
\[
 P_n(R)\longrightarrow P_n(\operatorname{Frac}R)
\quad\text{is injective}.
\]
If $k$ is infinite, it follows that $a_{\Nis}P_n$ is generically injective.
\end{proposition}
\begin{proof}
Write $\kappa$ for the residue field and choose a coefficient field $\kappa\subset R$. Let $g\in P_n(R)$ become trivial over $\operatorname{Frac}R$. Its Milnor--Witt image is zero, by \cite[Theorem 6.3]{GSZ16}, so $g\in\Gamma_2P_n(R)$ by Corollary~\ref{cor:formal-regular-local}. Since generically trivial words in units reduce to the identity, $g$ has trivial image in $P_n(\kappa)$ (see Lemma~\ref{lem:generic-relations-specialize}).

\emph{Step 1: the second lower central quotient.}  We first show that $g\in\Gamma_3P_n(R)$.  Write
\[
 \gamma_R:K_{2n}^{\mathrm{MW}}(R)\longtwoheadrightarrow
                    \Gamma_2P_n(R)/\Gamma_3P_n(R)
\]
for the commutator epimorphism and choose $\alpha$ mapping to the class of $g$.  The defining relations of $P_n$ hold in every strongly $\aone$-invariant sheaf of groups (see Proposition~\ref{prop:formal-canonical-comparison}), so the homomorphism of Lemma~\ref{lem:milnor-witt-central-extension} to the central extension of $\KMW_n$ by $\KMW_{2n}$ with cocycle $ab$ is defined on $P_n(R)$.  Its commutator calculation gives a homomorphism
\[
 \Gamma_2P_n(R)/\Gamma_3P_n(R)\longrightarrow K_{2n}^{\mathrm{MW}}(R)
\]
whose composite with $\gamma_R$ is multiplication by $\mathfrak{h}$. The image of $g$ under this homomorphism vanishes generically, and therefore vanishes over $R$. Thus $\mathfrak{h}\alpha=0$.

Since $\alpha$ lies in the kernel of $\mathfrak h$, Lemma~\ref{lem:hyperbolic-kernel-rigidity} shows that it is the image of its reduction $\bar\alpha$ under the chosen coefficient field inclusion.  As $g$ reduces to the identity, $\gamma_\kappa(\bar\alpha)=0$, and naturality of the commutator maps gives $\gamma_R(\alpha)=0$.

\emph{Step 2: the third lower central subgroup.}  It remains to show that $\Gamma_3P_n(R)$ injects into $\Gamma_3P_n(\kappa)$.  By Lemma~\ref{lem:formal-local-presentation}, this subgroup is central and killed by three, so the commutator epimorphism of Corollary~\ref{cor:formal-regular-local} factors through
\[
 K_{3n}^{\mathrm{MW}}(R)/3\longtwoheadrightarrow\Gamma_3P_n(R).
\]
By Lemma~\ref{lem:henselian-mw-modulo}, now with $\ell=3$, this source is generated by coefficient-field values, so $\Gamma_3P_n(\kappa)\to\Gamma_3P_n(R)$ is surjective, and since reduction is a left inverse, it is an isomorphism.  As $g$ lies in this subgroup and reduces to the identity, $g=1$.  When $k$ is infinite, every essentially smooth henselian local ring has infinite residue field, so the argument applies to all such rings and proves generic injectivity.
\end{proof}

\subsubsection*{Finite residue fields}
It remains to treat closed points over a finite base field, where the residue field is finite; at all other points the residue field is infinite.  At such closed points there is the following reduction to ordinary Milnor $K$-theory.

\begin{proposition}\label{prop:formal-finite-residue}
If $R$ is the henselization of a smooth local ring over a finite field of odd characteristic, with finite residue field $\kappa$, then for $m\geq1$ and $n\geq2$ the homomorphisms defined by unit symbols induce
\[
 K_m^{\mathrm{MW},\mathrm{pre}}(R)\cong K_m^{\mathrm M}(R),
 \qquad P_n(R)^{\mathrm{ab}}\cong K_n^{\mathrm M}(R).
\]
If $n\geq2$ is even, then already
\begin{equation}\label{eq:finite-residue-formal-group}
 P_n(R)\cong K_n^{\mathrm M}(R).
\end{equation}
If $n$ is odd and $\operatorname{char}\kappa\ne3$, then $\Gamma_3P_n(R)=1$. If $n$ is even, or if $n$ is odd and $\operatorname{char}\kappa\ne3$, the map $P_n(R)\to P_n(\operatorname{Frac}R)$ is injective, with no restriction on the size of $\kappa$.
\end{proposition}

\begin{proof}
We proceed in four steps: we identify the presented Milnor--Witt groups with Milnor $K$-groups, deduce that $\Gamma_2P_n(R)=1$ for even $n$ and that $\Gamma_3P_n(R)=1$ for odd $n$ when three is invertible, and then prove Gersten injectivity for even and for odd $n$.

\emph{Step 1: Milnor--Witt and Milnor $K$-theory.}  Choose a coefficient field $\kappa\subset R$ (see Lemma~\ref{lem:coefficient-field}).  Every unit is $cb^2$, with $c\in\kappa^\times$ and $b\in1+\mathfrak m_R$. In the quotient $K_*^{\mathrm{MW},\mathrm{pre}}(R)/(\mathfrak{h})$ the identity $[b^2]=\mathfrak{h}[b]$ (see the proof of Lemma~\ref{lem:formal-local-presentation}) gives $[cb^2]=[c]$. The quotient ring is therefore generated by coefficient-field symbols and $\eta$. Inclusion and reduction are inverse, giving
\[
 K_*^{\mathrm{MW},\mathrm{pre}}(R)/(\mathfrak{h})
       \cong K_*^{\mathrm{MW}}(\kappa)/(\mathfrak{h}).
\]
The right-hand side is Witt $K$-theory of $\kappa$, whose degree-$j$ group is $I^j(\kappa)$; see \cite[Remark 3.12]{Mor12}. It is zero for $j\geq2$.

Quotienting the presented Milnor--Witt ring by $\eta$ gives ordinary Milnor $K$-theory by its defining relations. The kernel in degree $m$ is the image of multiplication by $\eta$ from degree $m+1$. Since $\eta\mathfrak{h}=0$, this multiplication factors through the degree-$m+1$ part of the quotient by $\mathfrak{h}$, which vanishes for $m\geq1$. This gives the first isomorphism, and the second follows because $P_n(R)^{\mathrm{ab}}$ is the presented Milnor--Witt group (see Lemma~\ref{lem:formal-local-presentation}).

\emph{Step 2: the higher lower central quotients.}  For every positive integer $\ell$ prime to $\operatorname{char}\kappa$, Hensel's lemma writes each unit as $cb^\ell$. Multilinearity then shows that
\[
 K_j^{\mathrm M}(\kappa)/\ell
       \longrightarrow K_j^{\mathrm M}(R)/\ell
\]
is surjective; reduction is a left inverse, so it is an isomorphism. Both groups vanish for $j\geq2$, since Milnor $K$-theory of a finite field vanishes in these degrees \cite[Example 1.5]{Mil70}. For even $n$, the epimorphism $K_{2n}^{\mathrm{MW},\mathrm{pre}}(R)/2\to\Gamma_2P_n(R)$ therefore has zero source. For odd $n$, when three is invertible, the same applies to $K_{3n}^{\mathrm{MW},\mathrm{pre}}(R)/3\to\Gamma_3P_n(R)$, which gives the asserted vanishing.

\emph{Step 3: even $n$.}  Ordinary and improved Milnor $K_n(R)$ agree by Theorem~\ref{thm:uniform-finite-milnor-comparison}; the improved group injects into $K_n^{\mathrm M}(\operatorname{Frac}R)$ by \cite[Proposition 10(8)]{Ker10}. Under \eqref{eq:finite-residue-formal-group}, this injection is the composite of $P_n(R)\to P_n(\operatorname{Frac}R)$ with the homomorphism to Milnor--Witt $K$-theory followed by its Milnor quotient. Hence the first map is injective.

\emph{Step 4: odd $n$.}  Suppose that $n$ is odd and three is invertible, and let $g\in P_n(R)$ have trivial generic image.  Comparison with improved Milnor $K_n$, as in Step 3, first shows that $g\in\Gamma_2P_n(R)$; this subgroup is central because $\Gamma_3P_n(R)=1$ by Step 2.  Lift $g$ to $\alpha\in K_{2n}^{\mathrm{MW},\mathrm{pre}}(R)$.  As in the proof of Proposition~\ref{prop:formal-henselian-odd}, the central extension of Lemma~\ref{lem:milnor-witt-central-extension} sends $g$ to the section $\mathfrak h\alpha$ of the unramified sheaf $\KMW_{2n}$ over $R$, and this section vanishes because its generic value does.  By Lemma~\ref{lem:hyperbolic-kernel-rigidity}, and since $K_{2n}^{\mathrm{MW}}(\kappa)=0$, the image of $\alpha$ in $\KMW_{2n}(R)$ is zero, and hence so is its image in $K_{2n}^{\mathrm M}(\operatorname{Frac}R)$.  Applying Theorem~\ref{thm:uniform-finite-milnor-comparison} and Gersten injectivity \cite[Proposition 10(8)]{Ker10} in degree $2n$, we conclude that $\alpha=0$, and so $g=1$.
\end{proof}

\subsubsection*{Proof of the identification theorem}
\begin{proof}[Proof of Theorem~\ref{thm:formal-completeness} for even $n$ or $\operatorname{char} k\ne 3$]
By Propositions~\ref{prop:formal-canonical-comparison} and~\ref{prop:formal-comparison-criterion} we already have an epimorphism $a_{\Nis}P_n\longtwoheadrightarrow\FA(n)$.  It remains to check injectivity.  By the comparison criterion and Lemma~\ref{lem:formal-local-tests}, it suffices to show that sections over henselian local rings inject into their fraction fields and that sections over $\A^1_E$ come from $E$.
\begin{enumerate}
\item \emph{Gersten injectivity.}
For a henselian local ring with infinite residue field, use Propositions~\ref{prop:formal-henselian-even} and \ref{prop:formal-henselian-odd}. For finite residue fields, Proposition~\ref{prop:formal-finite-residue} gives the same injectivity, using the comparison of ordinary and improved Milnor $K$-theory in Theorem~\ref{thm:uniform-finite-milnor-comparison}.  Hence $a_{\Nis}P_n$ is generically injective.

\item \emph{Affine-line descent.}
For a finitely generated field extension $E/k$ and $g\in a_{\Nis}P_n(\A^1_E)$, the germ of $g$ over the henselization at each closed point is represented by a word in units.  Its leading term is therefore constant by \eqref{eq:formal-dvr-image}, so the generic value of $g$ lies in the intersection considered in Theorem~\ref{thm:formal-field-affine-exactness}.  That theorem shows that the generic value is constant, and by generic injectivity $g$ is the corresponding constant section. Since $P_n(E[t])=P_n(E)$, this proves the affine-line condition.
\end{enumerate}
Thus $a_{\Nis}P_n$ is $\A^1$-invariant (see Lemma~\ref{lem:formal-local-tests}), hence isomorphic to $\FA(n)$ (see Proposition~\ref{prop:formal-comparison-criterion}).  Nisnevich covers of fields split, so sheafification leaves the field values $P_n(F)$ unchanged.  These groups are generated by the universal symbols and are trivial for finite $F$ because $K_2^{\mathrm{MW}}(F)=0$ there (see Corollary~\ref{cor:formal-field-low}).  For odd $n$ in characteristic three, it remains to prove Gersten injectivity.  We do so in Section~\ref{sec:characteristic-three} by computing $\Gamma_3P_n(F)$ directly over fields $F$, before identifying $a_{\Nis}P_n$ with $\FA(n)$.
\end{proof}

\subsubsection*{Abelianization and the lower central series}
With the identification in hand, we obtain the following sheaf-level structure statement. Proposition~\ref{prop:arbitrary-field} extends it to arbitrary fields of characteristic different from two.

\begin{theorem}[Abelianization and lower central quotients; cf.\ Theorems~\ref{thm:intro-central-series-even}(1) and~\ref{thm:intro-central-series-odd}(1)]\label{thm:comparison}
If $k$ is perfect of characteristic different from two and $n\geq2$, then the abelianization of $\FA(n)$ is $\KMW_n$, with Hurewicz map $h:\FA(n)\to\KMW_n$. Every $\Gamma_i\FA(n)$ is strongly $\A^1$-invariant, and every $\Gamma_i\FA(n)/\Gamma_{i+1}\FA(n)$ is strictly $\A^1$-invariant. Moreover,
\[
 \Gamma_3\FA(n)=1\quad(n\text{ even}),\qquad
 \Gamma_4\FA(n)=1\quad(n\text{ odd}).
\]
The kernel of $h$ is $\Gamma_2\FA(n)$ and is abelian and strictly invariant. For odd $n$, the central subgroup $\Gamma_3\FA(n)$ is killed by three.  For every $i\geq1$, the right-nested commutator of $i$ universal symbols induces an epimorphism $\KMW_{ni}\twoheadrightarrow\Gamma_i\FA(n)/\Gamma_{i+1}\FA(n)$.
\end{theorem}
\begin{proof}
Since $\FA(n)\cong a_{\Nis}P_n$ (see Theorem~\ref{thm:formal-completeness}), the lower central series induction proving strong invariance of each $\Gamma_i$ and strict invariance of its successive quotient (see the proof of Proposition~\ref{prop:formal-comparison-criterion}) applies to $\FA(n)$; that induction also constructs the epimorphisms $\KMW_{ni}\twoheadrightarrow\Gamma_i\FA(n)/\Gamma_{i+1}\FA(n)$ induced by right-nested commutators. Generic injectivity transports the nilpotence identities proved over fields in Theorem~\ref{prop:formal-field-consequences} to sheaves; the exponent-three assertion is the commutator calculation of Proposition~\ref{prop:nilpotence}.

The abelianization is consequently strictly invariant. Its universal property among strictly invariant abelian sheaves is that of $\KMW_n$ \cite[Theorem 3.37]{Mor12}, identifying the homomorphism $x(u_1,\ldots,u_n)\mapsto[u_1]\cdots[u_n]$ with the Hurewicz map and its kernel with $\Gamma_2\FA(n)$. This kernel is abelian because $[\Gamma_2\FA(n),\Gamma_2\FA(n)]\subset\Gamma_4\FA(n)=1$. Its strong invariance therefore implies strict invariance \cite[Corollary 5.45]{Mor12}.
\end{proof}

\begin{remark}
It follows that the $\aone$-lower central series of $\mathbf{G}=\FA(n)$ coincides with its ordinary lower central series.  Indeed, any $\mathbf{G}$-equivariant homomorphism from $\Gamma_r\mathbf{G}$ to a strictly $\aone$-invariant sheaf of abelian groups with trivial $\mathbf{G}$-action kills $[\Gamma_r\mathbf{G},\mathbf{G}]=\Gamma_{r+1}\mathbf{G}$.  Since $\Gamma_r\mathbf{G}/\Gamma_{r+1}\mathbf{G}$ is itself strictly $\aone$-invariant, the quotient map has the universal property of \cite[Lemma~4.7(1)]{ABH24}.  Taking kernels gives the assertion by induction on $r$, starting with $\mathbf{G}$ \cite[Construction~4.9 and Definition~4.10]{ABH24}.  The same argument applies in characteristic two by Theorem~\ref{thm:char-two-strong-comparison} and over arbitrary fields by Proposition~\ref{prop:arbitrary-field}.

Nilpotence alone does not suffice to identify the kernel of the Hurewicz map with the ordinary commutator subsheaf.  Du gives an example of a smooth rational affine $\aone$-connected variety $X$ over $\mathbb C(u^2,v^2)$ for which $\piaone(X)$ is nilpotent of class two and yet its ordinary abelianization fails even to be $\aone$-invariant \cite[Main Theorem~B]{Du26}.  Indeed, the Milnor symbol $\{u,v\}\in K_2^{\mathrm M}(\mathbb C(u,v))$ gives a nonzero section of the ordinary abelianization over the ground field that can be joined to zero by an affine line \cite[Theorem~6.1 and Proposition~6.5]{Du26}.
\end{remark}

\subsubsection*{Base change from the prime field}
Morel proves strong $\A^1$-invariance of the fundamental sheaf over perfect fields \cite[Theorem 6.1]{Mor12}; base change extends this to arbitrary fields \cite[Lemmas A.2--A.5]{Hoy15}; \cite[Theorem 3.1.8(2)]{AFH22}. Perfection enters our direct proofs through strict invariance of abelian sheaves, including the quotient argument of \cite[Proposition 2.8]{ABH24}. We now explain how the comparisons over perfect fields extend to arbitrary fields.  As a result, to establish the Nisnevich comparisons and structural results of this paper for every $n\geq0$ over arbitrary fields, it suffices to establish them over perfect fields; this is how Proposition~\ref{prop:arbitrary-field} is used throughout.

\begin{proposition}\label{prop:arbitrary-field}
The sheaves $a_{\Nis}P_n$ and $\FA(n)$, and their canonical comparison map, are pulled back from the prime field.  The same holds for $a_{\Nis}\overline P_n$ and its comparison map in characteristic two, for the lower central series of these sheaves, the Milnor--Witt maps to and from its graded pieces, and their kernels and contractions, and for the $\aone$-homology sheaves and the Lie powers $\LieA_r(\KMW_n)$.  Base change preserves strong and strict $\aone$-invariance.
\end{proposition}
\begin{proof}
Let $k_0$ be the prime field.  By \cite[Lemmas A.2--A.5]{Hoy15}, base change along $\Spec k\to\Spec k_0$ commutes with homotopy sheaves and preserves strong and strict $\A^1$-invariance; see also \cite[Theorem 3.1.8(2)]{AFH22}.  The generators and relations of $P_n$ involve finitely many units and equalities, so they descend to smooth models over $k_0$.  For $\overline P_n$ in characteristic two, a relation holding in $P_n(k(X))$ is a finite product of conjugates of defining relators; the units, coefficients, and rational functions in this expression descend to an integral smooth model over $k_0$, after enlarging the model if necessary.  The relation then holds over its function field, and conversely such an equality persists on passage to $k(X)$.  Their Nisnevich sheafifications therefore commute with this base change, and the comparisons over $k_0$ pull back to those over $k$.

Pullback is computed by filtered colimits over these models and preserves finite limits and colimits.  It consequently preserves the kernels, quotients, and lower central series in question, and commutes with contraction.

Let $f:\Spec k\to\Spec k_0$.  For a connective complex $C$ of Nisnevich sheaves of abelian groups over $k_0$ we have
\[
 f^*L_{\aone}^{\mathrm{ab}}C\simeq L_{\aone}^{\mathrm{ab}}f^*C.
\]
Indeed, pullback preserves $\aone$-equivalences of complexes since it takes the projections $\Z(U\times\aone)\to\Z(U)$ defining the localization to the corresponding projections over $k$.  It also preserves locality here.  By stable $\aone$-connectivity \cite[Theorem~6.22]{Mor12}, $L_{\aone}^{\mathrm{ab}}C$ is connective.  Its locality can thus be tested on the spaces obtained by applying Dold--Kan to all its nonnegative suspensions, since these spaces represent its Nisnevich hypercohomology in all degrees.  Pullback commutes with Dold--Kan and preserves locality of these spaces by \cite[Lemmas~A.2 and~A.4]{Hoy15}.

Applying this observation to the free abelian chain complex of a space gives the assertion about $\aone$-homology.  Ordinary Lie powers commute with pullback by their presentation by brackets and relations.  Applying the same observation to $\mathcal L_r(\KMW_n)[0]$ shows that its localized zeroth homology pulls back to a strictly invariant sheaf.  Since $\mathbf{M}[0]$ is $\aone$-local for every strictly invariant sheaf $\mathbf{M}$ over $k$, a map from the ordinary Lie power sheaf to $\mathbf{M}$ extends uniquely across localization and then, by connectivity, factors uniquely through zeroth homology; this is the universal property of $\LieA_r(\KMW_n)$ over $k$.
\end{proof}

\subsubsection*{The comparison in degrees zero and one}
\begin{proposition}\label{prop:low-degree-sheaf-comparison}
If $k$ is perfect and $\operatorname{char}k\ne2$, then $a_{\Nis}P_n\cong\FA(n)$ for $n=0,1$. In characteristic two, the same assertion holds for $a_{\Nis}\overline P_n$ of Definition~\ref{def:intro-characteristic-two}. For $n=0$, this extra quotient leaves $P_0$ unchanged.
\end{proposition}
\begin{proof}
For $n=0$ this is the constant sheaf calculation of Lemma~\ref{lem:degrees-zero-two}.  For $n=1$ we proceed in three steps: if $2$ is invertible, we first compare $\FA(1)$ with a group defined by fewer relations, then show that $a_{\Nis}P_1$ lies between them, and finally treat characteristic two.

\emph{Step 1: a smaller presentation.}  Suppose that $2$ is invertible, and let $R$ be a henselian local ring of a smooth scheme.  Consider the group on the generators $x(u)$, $u\in R^\times$, in which we impose only that the values of the factor set $x(a)x(b)x(ab)^{-1}$ are central and satisfy the homogeneous Milnor--Witt relations of degree two; we call it the smaller presentation. Collecting every word uniquely as $j(\alpha)x(u)$, as in Proposition~\ref{prop:degree-one-field-presentation}, identifies this group with
\[
 K_2^{\mathrm{MW},\mathrm{pre}}(R)\times R^\times,
 \qquad
 (\alpha,u)(\beta,v)=(\alpha+\beta+[u][v],uv).
\]
The multiplication relations give the cocycle identity, and the central factor has precisely the homogeneous degree-two presentation.  Since $P_2(R)$ is the presented group $K_2^{\mathrm{MW},\mathrm{pre}}(R)$ (see Lemma~\ref{lem:formal-local-presentation}) and $a_{\Nis}P_2=\KMW_2$ (see Theorem~\ref{thm:formal-completeness}), this central factor sheafifies to $\KMW_2$.  The sheafification of the smaller presentation therefore maps isomorphically to $\FA(1)$, since $\FA(1)$ is the extension of $\Gm$ by $\KMW_2$ with cocycle $[u][v]$ (see Proposition~\ref{prop:degree-one-schreier}).

\emph{Step 2: comparison with $a_{\Nis}P_1$.}  Every relation of the smaller presentation holds in $P_1(R)$ by Lemma~\ref{lem:one-variable-from-two}, so the map just constructed factors through an epimorphism onto $a_{\Nis}P_1$. All the defining word relations hold in $\FA(1)$ by right orthogonality to the symbol map. The composite from the smaller presentation through $a_{\Nis}P_1$ to $\FA(1)$ is the preceding isomorphism, so both maps are isomorphisms.

\emph{Step 3: characteristic two.}  In characteristic two the geometric calculation $\FA(2)=\KMW_2$ and the covering proof of Proposition~\ref{prop:degree-one-schreier} still apply. The homogeneous Milnor--Witt presentation over fields is verified in Section~\ref{sec:characteristic-two}; collecting words as $j(\alpha)x(u)$ gives $P_1(F)=\FA(1)(F)$. For a smooth integral $R$ with fraction field $F$, collecting a word in $P_1(R)$ inside this field group gives $j(\alpha)x(u)$, where $u\in R^\times$ and $\alpha$ is a sum of symbols $[a][b]$ with entries in $R^\times$. Conversely, every such symbol occurs as a value of the factor set on two regular units. The possible $\alpha$ are therefore exactly $\overline P_2(R)\subset K_2^{\mathrm{MW}}(F)$, and
\[
 \overline P_1(R)=\overline P_2(R)\times R^\times
\]
with the same multiplication law. This image construction is functorial: its kernel is the kernel of the natural map $P_1(R)\to\FA(1)(R)$, since $\FA(1)(R)$ injects into its generic sections. The degree-two comparison of Theorem~\ref{thm:char-two-strong-comparison}, whose proof for $n\geq2$ is independent of this degree-one comparison, now proves the result after sheafification.
\end{proof}

\section{Specialization and the affine line}\label{sec:specialization-affine-line} In Section~\ref{sec:formal-completeness}, working over a perfect field of characteristic different from two, we reduced the identification of $a_{\Nis}P_n$ with $\FA(n)$ to $\aone$-invariance of $a_{\Nis}P_n$, and $\aone$-invariance to two conditions: Gersten injectivity over henselian local rings, and the requirement that every section of $a_{\Nis}P_n$ over the affine line $\A^1_E$ over a field $E$ come from $E$ (see Proposition~\ref{prop:formal-comparison-criterion} and Lemma~\ref{lem:formal-local-tests}).  The first was established there, except for odd $n$ in characteristic three (see Section~\ref{sec:characteristic-three}), using the Milnor $K$-theory of local rings collected in Appendix~\ref{sec:local-milnor} together with the specialization maps constructed below.  We turn now to the affine line.  Here the difficulty is combinatorial rather than $K$-theoretic: it lies in manipulating words.  The main result is Theorem~\ref{thm:formal-field-affine-exactness}, which asserts that a word over $E(t)$ whose leading term at every monic irreducible polynomial is constant already lies in $P_n(E)$.  Throughout this section $n\geq2$ and $k$ is a field of arbitrary characteristic.  We work directly with the groups $P_n$ over fields and discrete valuation rings.

If we write an entry of a word as $u\pi^e$, with $u$ a unit in the valuation ring and $\pi$ a uniformizer, its leading term records both the residue of $u$ and the exponent $e$.  Composing specializations along a regular system of parameters also shows that generically trivial words in units reduce to the identity (see Lemma~\ref{lem:generic-relations-specialize}), a fact used for Gersten injectivity in Sections~\ref{sec:formal-completeness}, \ref{sec:characteristic-two}, and~\ref{sec:characteristic-three}.

The proof combines Tate and Milnor's filtration by polynomial degree \cite[Theorem~2.3]{Mil70} with Hall's collecting process \cite[\S3.3, pp.~66--68]{Hal34}.  To lower the degree we would like to bring together all the occurrences of a given irreducible polynomial of highest degree in a word.  Recall that Hall's collecting process is algorithmic.  Order the letters and their iterated commutators by increasing weight, choosing any order within each weight.  With our commutator convention it is convenient to collect to the right.  Using $xy=[x,y]yx$, we move the occurrences of the first letter, starting with the rightmost, to the end of the word.  Leaving the part already collected undisturbed, we proceed in the same fashion with the remaining letters, then with the commutators of weight two, and so on.  Each stage takes only finitely many steps since interchanging factors of weights $i$ and $j$ introduces a commutator of weight $i+j$, to be collected at a later stage.  In our case the nilpotence bounds of Section~\ref{sec:whitehead-central} allow us to stop after weight three.

\subsubsection*{Specialization at a discrete valuation}
Let $v$ be a discrete valuation of $F/k$, trivial on $k$, with valuation ring $R$, residue field $\kappa$, and uniformizer $\pi$.  The choice of $\pi$ gives rise to two specialization maps.\footnote{The first is the analogue of the specialization map in Milnor's paper on quadratic forms \cite[Lemma~2.2]{Mil70}.  In a note added in proof \cite[p.~323, footnote~1]{Mil70}, Milnor attributes to Serre the suggestion of adjoining to the Milnor ring of $\kappa$ a generator $\xi$ of degree one, anticommuting with elements of degree one and subject to $\xi^2=\xi[-1]$, and sending $[\pi^m u]$ to $[\bar u]+m\xi$ for $u\in R^\times$.  Morel explicitly follows Serre in \cite[Lemma~3.16]{Mor12}.  Here we can retain both the residue of $u$ and the integer $m$ simply by replacing $\pi^m u$ by $\bar u T^m$.}

\begin{proposition}\label{prop:formal-specialization}
Writing each entry of a symbol uniquely as $u_i\pi^{e_i}$ with $u_i\in R^\times$ and $e_i\in\Z$, we obtain homomorphisms
\[
\begin{aligned}
 x(u_1\pi^{e_1},\ldots,u_n\pi^{e_n})&\longmapsto x(\bar u_1,\ldots,\bar u_n)\\
 s_v^\pi\colon P_n(F)&\longrightarrow P_n(\kappa),\\[4pt]
 x(u_1\pi^{e_1},\ldots,u_n\pi^{e_n})&\longmapsto x(\bar u_1T^{e_1},\ldots,\bar u_nT^{e_n})\\
 \Theta_v^\pi\colon P_n(F)&\longrightarrow P_n(\kappa(T)).
\end{aligned}
\]
On symbols with entries in $R^\times$, the map $s_v^\pi$ simply reduces each entry modulo the maximal ideal and is thus independent of $\pi$.  In particular, $P_n(E)\to P_n(E(t))$ is split injective for every field $E/k$.
\end{proposition}
\begin{proof}
Both substitutions on entries are multiplicative and preserve $-1$. They therefore send words to words and preserve free-reduction identities, normalization, multiplication defects, the commutativity relations, and the hyperbolic relation. It remains to check the Steinberg relations.

For $a,1-a\in F^\times$, if $v(a)>0$, the image of $1-a$ is $1$. If $v(a)=0$ and $v(1-a)>0$, the image of $a$ is $1$. If both valuations are zero, the images are the usual Steinberg pair $\bar a,1-\bar a$. Finally, if $v(a)<0$, then $v(1-a)=v(a)$ and the images have the form $b,-b$ (with $b\in\kappa(T)^\times$ for $\Theta_v^\pi$). For every pointed word $W$ in the two selected entries we have $W(b,-b)=\Phi_W([b][-b])=1$ by the calculation in the proof of Theorem~\ref{prop:formal-field-consequences}.  Indeed, the identity $[b][-b]=0$ \cite[Lemma~3.7(1)]{Mor12} holds over every field (see Step~1 of the proof of Lemma~\ref{lem:formal-local-presentation}).  In characteristic two it reads $[b]^2=0$.  The same argument applies to each successive multiplication defect $W_r$.  Thus every defining relator maps to the identity.

If all the entries are units of $R$, then every $e_i$ is zero and $s_v^\pi$ reduces the entries modulo the maximal ideal for any choice of $\pi$.  For $E(t)$ use the valuation at $t=0$ and uniformizer $t$; the resulting specialization is the identity on $P_n(E)$.
\end{proof}

Composing these maps along a regular system of parameters shows that relations holding over the fraction field of a regular local ring persist on the residue field.  This is the form in which specialization enters Gersten injectivity.

\begin{lemma}\label{lem:generic-relations-specialize}
If $R$ is a regular local $k$-algebra, with fraction field $F$ and residue field $\kappa$, over a field $k$ of arbitrary characteristic, then a regular system of parameters determines a homomorphism \[ P_n(F)\longrightarrow P_n(\kappa) \] whose composite with $P_n(R)\to P_n(F)$ is reduction.  In particular, a word in unit symbols that is trivial over $F$ reduces to the identity over $\kappa$.
\end{lemma}
\begin{proof}
For $\dim R=0$, take the identity.  Otherwise choose a regular system of parameters $t_1,\ldots,t_d$. Each quotient $R/(t_1,\ldots,t_i)$ is a regular local domain \cite[Tags 00NP and 00NQ]{Sta26}. Successively apply the specialization homomorphisms of Proposition~\ref{prop:formal-specialization} at the discrete valuation rings \[ \bigl(R/(t_1,\ldots,t_{i-1})\bigr)_{(t_i)}, \qquad 1\leq i\leq d. \] Their fraction and residue fields connect $F$ to $\kappa$. Every entry of the original word remains a unit throughout, so their composite on that word is its reduction modulo $\mathfrak m_R$. Since the maps are homomorphisms, the identity maps to the identity. The calculation on these words in unit symbols is independent of the chosen parameters.
\end{proof}

Returning to the discrete valuation $v$ of $F$, suppose that its valuation ring $R$ is essentially smooth over $k$.  If an element of $P_n(F)$ extends to a section of $a_{\Nis}P_n$ over $R$, we claim that its image under $\Theta_v^\pi$ is independent of $T$.  Indeed, after passing to the henselization $R^h$, we may represent the section by a word in units of $R^h$, since every Nisnevich cover of $\Spec R^h$ admits a section.  Since $\pi$ remains a uniformizer and the residue field is unchanged, we may compute $\Theta_v^\pi$ using this word.  All its entries have valuation zero, so no powers of $T$ occur.  Thus
\begin{equation}\label{eq:formal-dvr-image}
\im\bigl(a_{\Nis}P_n(R)\longrightarrow P_n(F)\bigr) \subseteq(\Theta_v^\pi)^{-1}\bigl(P_n(\kappa)\bigr).
\end{equation}

\subsubsection*{The case of linear factors}
Let $E/k$ be a field extension.  Since a monic irreducible polynomial $\pi\in E[t]$ determines both a valuation $v_\pi$ of $E(t)$ and a preferred uniformizer, we write simply $\Theta_\pi$ for $\Theta_{v_\pi}^\pi$.  We first consider words over $E(t)$ in which the numerator and denominator of each entry factor into linear polynomials over $E$.  We will write such a word as an ordered product, one factor for each $t-a$ that occurs, and recover each factor up to constants by taking the leading term at $a$.

\begin{proposition}\label{prop:split-word-exactness}
Suppose $E/k$ is a field extension, $n\geq2$ and $S=\{a_1,\ldots,a_r\}$ is a finite nonempty subset of $E$.  If $g\in P_n(E(t))$ is represented by a word whose entries are products of constants in $E^\times$ and integral powers of the $t-a$ for $a\in S$, then for any prescribed ordering of $S$ we can write
\[
 g=g_1\cdots g_r,
\]
where $g_i$ is represented by a word all of whose entries have the form $c(t-a_i)^e$ with $c\in E^\times$ and $e\in\Z$.  If, moreover, the leading term of $g$ at each $t-a$ is constant, then $g\in P_n(E)$.  In particular, this holds if for each $a\in S$ we can represent $g$ by a word in units of $E[t]_{(t-a)}$.
\end{proposition}
\begin{proof}
Put $p_a=t-a$ for $a\in S$.  We will first separate the linear factors occurring in $g$.  They might well get mixed up again when we collect in the prescribed order.  The point is that we can repeat the separation in the commutators introduced by collection, without decreasing their weight.

\emph{Separating two linear factors.}  Suppose $p_a$ and $p_b$ occur in our word, with $a\ne b$.  Replace \emph{all} occurrences of $p_a$ and $p_b$ by indeterminates $s$ and $z$, respectively, leaving the other factors fixed.  We obtain a word $w(s,z)$ with $g=w(p_a,p_b)$.  For example, an entry $up_a^ep_b^f$ becomes $us^ez^f$, where $u$ is a product of a constant and powers of the other linear factors.  There is no reason for $w$ to be pointed.  However, the word
\[
 W(s,z)=w(s,z)w(1,z)^{-1}w(1,1)w(s,1)^{-1}
\]
is pointed, as one sees by setting $s=1$ or $z=1$.  Since
\[
 w(p_a,p_b)=W(p_a,p_b)w(p_a,1)w(1,1)^{-1}w(1,p_b),
\]
only the first factor on the right still involves both $p_a$ and $p_b$.

Put $c=b-a=p_a-p_b$.  In $K_2^{\mathrm{MW}}(E(t))$ we have
\begin{equation}\label{eq:two-linear-factors}
 [p_a][p_b]=\langle-1\rangle\bigl([p_a][c]+[c][-p_b]-[c][c]-[p_a][-1]\bigr).
\end{equation}
Indeed, since $1-p_a/c=-p_b/c$, the Steinberg relation gives
\[
 ([p_a]-[c])([-p_b]-[c])=\langle c\rangle^2[p_a/c][1-p_a/c]=0.
\]
Expand the left hand side, substitute $[-p_b]=[-1]+\langle-1\rangle[p_b]$ and use $\langle-1\rangle^2=1$ to obtain \eqref{eq:two-linear-factors}.

Now apply the homomorphism $\Phi_W$ of Step~1 of the proof of Theorem~\ref{prop:formal-field-consequences}.  Since $\langle-1\rangle[u][v]=-[v][u]$, we obtain
\begin{equation}\label{eq:split-cross-commutators}
 W(p_a,p_b)=W(c,p_a)^{-1}W(-p_b,c)^{-1}W(c,c)W(-1,p_a).
\end{equation}
Here the values of $W$ commute with one another.  Each of the resulting words omits at least one of $p_a,p_b$, and no new linear factor has been introduced.  Notice that the powers with which $p_a$ and $p_b$ occurred were immaterial.  By induction on the number of distinct linear factors, we can therefore write $g$ as a product of words each involving at most one linear factor.

\emph{Collecting the factors in a fixed order.}  We can carry out the same separation in a commutator.  Suppose, for example, that $w(s,z)$ is a commutator of two symbols.  On expanding $W$ in \eqref{eq:split-cross-commutators}, all we have to do is evaluate $w$ at various pairs of units and take products and inverses of the resulting values.  Each value is still a commutator of two symbols.  Exactly the same argument applies to an iterated commutator of weight $m$, since we have changed only the entries of the symbols and left all the brackets in place.  Thus we can express any such commutator as a product of commutators of the same weight and their inverses, each involving at most one linear factor.

Write $\Gamma_m$ for the $m$th term of the lower central series of the subgroup generated by the symbols allowed in the statement.  Recall that $\Gamma_m/\Gamma_{m+1}$ is generated by the classes of iterated commutators of weight $m$ in these symbols.  Indeed, this holds by definition for $m=1$, and the induction step follows from bilinearity of the bracket of classes of weights $1$ and $m$.  By the preceding paragraph we may use just those commutators involving at most one linear factor.

Modulo $\Gamma_2$ we may therefore group the factors in any prescribed order, writing $g\equiv g_1\cdots g_r$, where only $t-a_i$ occurs in $g_i$.  Constant symbols may be included in any of the factors.  Suppose we have obtained such an expression modulo $\Gamma_m$, with $m\geq2$.  The error belongs to $\Gamma_m$, so we may write
\[
 g(g_1\cdots g_r)^{-1}\equiv k_1\cdots k_r\pmod{\Gamma_{m+1}},
\]
where $k_i$ is a product of commutators of weight $m$ and their inverses involving at most the linear factor $t-a_i$.  Since $\Gamma_m/\Gamma_{m+1}$ is central in $\Gamma_1/\Gamma_{m+1}$, we may move each $k_i$ next to $g_i$ and replace $g_i$ by $k_i g_i$.  This gives the required expression modulo $\Gamma_{m+1}$.  The process ends since $\Gamma_4=1$ by Theorem~\ref{prop:formal-field-consequences}.

\emph{Detecting each factor at its point.}  Fix $a=a_i$.  For $j\ne i$ the leading term at $a$ replaces $t-a_j$ by $a-a_j\in E^\times$, so $g_j$ maps to a constant.  On the entries of $g_i$ it replaces $t-a_i$ by $T$, which is exactly what the field isomorphism $E(t)\to E(T)$ sending $t$ to $T+a_i$ does.  Thus
\[
 \Theta_{p_a}(g)=A\,\Theta_{p_a}(g_i)\,B,\qquad A,B\in P_n(E),
\]
where $A$ and $B$ come from the factors preceding and following $g_i$, respectively.  If the left hand side is constant, so is the image of $g_i$ under the field isomorphism, whence $g_i\in P_n(E)$.  Applying this argument for every $i$ proves the assertion.  Finally, a word in units at $a$ has constant leading term there since all its entries have valuation zero.
\end{proof}

\subsubsection*{Reduction by polynomial degree}
For general words we induct on the largest degree of an irreducible polynomial appearing in the entries.\footnote{Milnor \cite[Theorem~2.3 and Lemmas~2.4--2.5]{Mil70} explains that his proof for $K_n^{\mathrm M}(E(t))$ generalizes Tate's argument for $K_2(E(t))$.  Amusingly, this brings us back to the central extensions discussed in Section~\ref{sec:geometry}.  Tate recalls that in Paris in the fall of 1968 Bass explained Steinberg symbols and Moore's work to him and then asked him to compute $K_2(\mathbb Q)$ \cite[comments on {\em Symbols in arithmetic}, pp.~435--436]{Tat16}.  Compare Bass's account \cite[p.~234]{Bas71}.  For the treatment of discrete valuations and the degree filtration by Bass and Tate, see \cite[Chapter~I, Propositions~4.3--4.5, Theorem~5.1 and Lemma~5.2]{BT73}.  See also Rost's formulation of the homotopy property for cycle modules \cite[Proposition~2.2(H)]{Ros96} and Morel's treatment of Milnor--Witt $K$-theory \cite[Theorem~3.24 and Lemma~3.25]{Mor12}.}  The inductive step has two parts.  As in the case of linear factors, a word is an ordered product of factors, each involving a single irreducible polynomial $\pi$ of top degree; and a factor whose leading term at $\pi$ is constant involves only polynomials of smaller degree (see Proposition~\ref{prop:polynomial-leading-terms}(3)).  The second part is where the residue field $E[t]/(\pi)$ differs from $E$: the coefficients of a leading term must be lifted to polynomials of smaller degree, and these lifts are multiplicative only up to principal units at $\pi$, which Lemma~\ref{lem:lower-degree-principal-units} controls.

Let $\pi\in E[t]$ be monic irreducible of degree $d\geq1$ and write $\kappa_\pi=E[t]/(\pi)$.  Recall that the leading term at $\pi$ is given by the homomorphism $\Theta_\pi$ of Proposition~\ref{prop:formal-specialization}, which replaces $u\pi^e$ by $\bar uT^e$ for $u\in E[t]_{(\pi)}^\times$ and $e\in\Z$.  In speaking of the irreducible factors of a rational function we include those of both its numerator and its denominator.  Write $R_{<d}$ for the ring obtained from $E[t]$ by inverting all irreducible polynomials of degree less than $d$.

\begin{lemma}\label{lem:lower-degree-principal-units}
If $b\in R_{<d}^\times$ has residue $1$ at $\pi$ and $w(s,z)$ is a word with coefficients in $R_{<d}^\times$ that reduces to the identity on setting $s=1$, then
\[
 w(b,\pi)\in\im\bigl(P_n(R_{<d})\longrightarrow P_n(E(t))\bigr).
\]
In other words, $w(b,\pi)$ can be written using only irreducible factors of degree less than $d$.  The same holds for the conjugate $f(\pi)w(b,\pi)f(\pi)^{-1}$ whenever $f(z)$ is a word with coefficients in $R_{<d}^\times$.
\end{lemma}
\begin{proof}
Let $\mathcal L_{d-1}$ be the graded subring of $K_*^{\mathrm{MW}}(E(t))$ generated by $\eta$ and the symbols $[u]$ for $u\in R_{<d}^\times$.  For $u\in R_{<d}^\times$ it also contains $\langle u\rangle=1+\eta[u]$ and its inverse $\langle u^{-1}\rangle$.  We first use division with remainder to see how a product $[\pi][A]$ depends on $A$ modulo $\mathcal L_{d-1}$ (Step~1).  We deduce that $[b][\pi]$ belongs to $\mathcal L_{d-1}$ (Step~2), and then transport this relation to words by means of a pointed word (Step~3).

\emph{Step 1: division with remainder.}  For a polynomial $A$ not divisible by $\pi$, write $A\bmod\pi$ for its remainder on division by $\pi$.  We claim that
\begin{equation}\label{eq:division-remainder}
 [\pi][A]\equiv[\pi][A\bmod\pi]\pmod{(\mathcal L_{d-1})_2}
\end{equation}
whenever $A$ is a product of nonzero polynomials of degree less than $d$ (compare \cite[Lemma~3.25(2)]{Mor12}).  All the remainders occurring below are nonzero since $\pi$ is irreducible.

Suppose first that $A=A_1A_2$ is a product of two such polynomials, and write $A_1A_2=\pi Q+A_0$ with $\deg A_0<d$.  If $Q=0$, then $A_0=A$ and there is nothing to prove.  Otherwise $\deg Q<d$, so
\[
 u=\frac{Q}{A_1A_2}\qquad\text{and}\qquad v=\frac{A_0}{A_1A_2}
\]
both belong to $R_{<d}^\times$, and $\pi u+v=1$.  Expanding the Steinberg relation for this pair, with the entry $u$ first, gives
\[
 0=[\pi u][v]=[u\pi][v]=[u][v]+\langle u\rangle[\pi][v].
\]
Since $[u][v]$ and $\langle u\rangle^{-1}$ belong to $\mathcal L_{d-1}$, so does $[\pi][v]$.  Notice that no factor $\langle\pi\rangle$ appears, thanks to the order in which we expanded.  As $A_0=A_1A_2v$, we have $[A_0]-[A_1A_2]=\langle A_1A_2\rangle[v]$.  Multiplying by $[\pi]$ proves \eqref{eq:division-remainder} in this case.

In general we argue by induction on the number of factors.  Write $A=A'C$, where $C$ is one of the factors and the claim holds for $A'$, and put $A'_0=A'\bmod\pi$.  By the multiplication relation and the induction hypothesis,
\[
 [\pi][A'C]=[\pi]\bigl([A']+[C]+\eta[A'][C]\bigr)
 \equiv[\pi]\bigl([A'_0]+[C]+\eta[A'_0][C]\bigr)=[\pi][A'_0C].
\]
Here we have used the fact that $\mathcal L_{d-1}$ is a subring containing $\eta[C]$.  Now $A'_0C$ is a product of two polynomials of degree less than $d$ with the same remainder as $A$, so the case already treated proves the claim.

\emph{Step 2: the symbol $[b][\pi]$.}  We next show that
\begin{equation}\label{eq:lower-degree-principal-symbol}
[b][\pi]\in (\mathcal L_{d-1})_2.
\end{equation}
Write $b=A/B$, where $A$ and $B$ are products of nonzero polynomials of degree less than $d$.  Since $b$ has residue $1$ at $\pi$, the remainders of $A$ and $B$ agree.  By \eqref{eq:division-remainder} we obtain
\[
 [\pi][A]\equiv[\pi][B]\pmod{(\mathcal L_{d-1})_2}.
\]
As $A=Bb$, we have $[A]-[B]=\langle B\rangle[b]$, so $\langle B\rangle[\pi][b]$ belongs to $\mathcal L_{d-1}$.  The same is then true of $[\pi][b]$, since $\langle B\rangle^{-1}\in\mathcal L_{d-1}$, and of $[b][\pi]=-\langle-1\rangle[\pi][b]$.

\emph{Step 3: from symbols to words.}  The word $w$ need not be pointed, so we separate off its value at $z=1$.  Write
\[
 w(s,z)=w(s,1)V(s,z),\qquad V(s,z)=w(s,1)^{-1}w(s,z).
\]
Then $V$ is pointed: it reduces to the identity on setting $z=1$ by construction, and on setting $s=1$ because $w$ does.  By Step~1 of the proof of Theorem~\ref{prop:formal-field-consequences} there is therefore a homomorphism
\[
\begin{aligned}
 {}[x][y]&\longmapsto V(x,y)\\
 \Phi_V\colon K_2^{\mathrm{MW}}(E(t))&\longrightarrow P_n(E(t)).
\end{aligned}
\]
The group $(\mathcal L_{d-1})_2$ is generated by the pure symbols $[x][y]$ with $x,y\in R_{<d}^\times$, as one sees by eliminating each $\eta$ using $\eta[x][y]=[xy]-[x]-[y]$.  Applying $\Phi_V$ to \eqref{eq:lower-degree-principal-symbol} thus expresses $V(b,\pi)$ as a product of values $V(x,y)$ with $x,y\in R_{<d}^\times$ and their inverses.  The coefficients of $V$ are units of $R_{<d}$, so all the entries in these words are units of $R_{<d}$.  The same is true of the entries of $w(b,1)$.  Hence $w(b,\pi)=w(b,1)V(b,\pi)$ belongs to the image of $P_n(R_{<d})$.

Finally, if $f(z)$ is a word with coefficients in $R_{<d}^\times$, then $f(z)w(s,z)f(z)^{-1}$ also reduces to the identity on setting $s=1$.  Applying what we have just proved to this word gives the assertion about conjugates.
\end{proof}

We next describe the leading terms at $\pi$ of the words in which $\pi$ is the only irreducible factor of degree at least $d$.  These words form the subgroup
\[
P_n^{\leq d}(E(t)) := \bigl\langle x(u_1\pi^{e_1},\ldots,u_n\pi^{e_n})\bigm| u_i\in R_{<d}^{\times},\ e_i\in\Z\bigr\rangle \subseteq P_n(E(t)),
\]
which depends on $\pi$ and not just on its degree, although we suppress this from the notation.

\begin{proposition}\label{prop:polynomial-leading-terms}
If $\pi\in E[t]$ is monic irreducible of degree $d$, then the following statements hold for the subgroup $P_n^{\leq d}(E(t))$ obtained from $\pi$.
\begin{enumerate}[noitemsep,topsep=1pt]
\item On this subgroup the image of $\Theta_\pi$ is generated by the symbols
\[
 x(c_1T^{e_1},\ldots,c_nT^{e_n}),\qquad c_i\in\kappa_\pi^\times,\quad e_i\in\Z.
\]
\item The kernel of $\Theta_\pi$ in this subgroup is normally generated by the elements
\[
 x(u_1\pi^{e_1},\ldots,u_n\pi^{e_n})\,x(u'_1\pi^{e_1},\ldots,u'_n\pi^{e_n})^{-1},
\]
where $e_i\in\Z$ and $u_i,u'_i\in R_{<d}^\times$ have the same residue in $\kappa_\pi^\times$ for each $i$.
\item An element $g\in P_n^{\leq d}(E(t))$ can be written using only factors of degree less than $d$ if and only if $\Theta_\pi(g)\in P_n(\kappa_\pi)$.
\end{enumerate}
\end{proposition}
\begin{proof}
\emph{Part~(1).}  By Proposition~\ref{prop:formal-specialization}, $\Theta_\pi$ replaces each entry $u_i\pi^{e_i}$ by $\bar u_iT^{e_i}$.  Conversely, every $c\in\kappa_\pi^\times$ has a unique polynomial representative $\widetilde c$ of degree less than $d$.  Since $\widetilde c\in R_{<d}^\times$, each symbol in~(1) is the image of $x(\widetilde c_1\pi^{e_1},\ldots,\widetilde c_n\pi^{e_n})$.

\emph{Part~(2).}  Let $J$ be the normal subgroup of $P_n^{\leq d}(E(t))$ generated by the changes of coefficients in~(2).  For each $i$ the entries $u_i\pi^{e_i}$ and $u'_i\pi^{e_i}$ have the same leading term $\bar u_iT^{e_i}$, so $\Theta_\pi$ kills $J$.

To see that $J$ is the whole kernel, we will construct a homomorphism $\sigma$ recovering a word modulo $J$ from its leading term at $\pi$.  The choice of representatives $c\mapsto\widetilde c$ in the proof of~(1) need not respect multiplication.

Each entry in $\kappa_\pi(T)^\times$ has a unique expression $f_iT^{e_i}$ with $f_i$ regular and nonzero at $T=0$.  Writing square brackets for classes modulo $J$, we claim that the following rule defines $\sigma$.
\begin{equation}\label{eq:lifted-leading-term-map}
\begin{aligned}
 x(f_1T^{e_1},\ldots,f_nT^{e_n})&\longmapsto\bigl[x\bigl(\widetilde{f_1(0)}\pi^{e_1},\ldots,\widetilde{f_n(0)}\pi^{e_n}\bigr)\bigr]\\
 \sigma\colon P_n(\kappa_\pi(T))&\longrightarrow\dfrac{P_n^{\leq d}(E(t))}{J}.
\end{aligned}
\end{equation}
The lift of $1$ is $1$, so the basepoint relations are respected.  By Proposition~\ref{prop:short-presentation} it suffices to check commutation, interchange and the Steinberg relation for each pointed word $W(s,z)$ over $\kappa_\pi(T)$.  Apply the substitution in \eqref{eq:lifted-leading-term-map} to the coefficients of $W$, leaving the exponents of $s,z$ unchanged, and call the resulting word $V(s,z)$.  Notice that $V$ is already pointed.  Indeed, the cancellations at $s=1$ or $z=1$ compare identical coefficients and exponents, and any entry identically equal to $1$ remains so.

It is when we \emph{evaluate} the word that we need to work modulo $J$.  For example, lifting $cs^pz^q$ after substitution of values for $s,z$ gives the same power of $\pi$ as lifting $c,s,z$ separately and then forming the product, since $v_T$ is additive.  The two coefficients have the same residue at $\pi$ since evaluation at $T=0$ respects products of units.  They involve only irreducible factors of degree less than $d$, so the two symbols agree modulo $J$.  We may therefore evaluate $V$ on the lifted arguments.  Its values commute, and since the lift of $-a$ is the negative of the lift of $a$, the interchange relation follows as well.

For the Steinberg relation take $a,1-a\in\kappa_\pi(T)^\times$.  If one has positive valuation, the other lifts to $1$.  If both valuations are zero and the residues are $c,1-c$, the lifts are $\widetilde c,1-\widetilde c$.  Finally, if $v_T(a)<0$, the lifts have the form $u,-u$.  In this case apply the Milnor--Witt homomorphism of $V$ to $[u][-u]=0$.  Thus \eqref{eq:lifted-leading-term-map} defines a homomorphism.

Taking the leading term of a generator $x(u_1\pi^{e_1},\ldots,u_n\pi^{e_n})$ and then applying $\sigma$ simply replaces each $u_i$ by $\widetilde{\bar u_i}$.  This is one of the identifications defining $J$.  Thus for every $g$ in the subgroup under consideration we have
\begin{equation}\label{eq:leading-term-kernel}
 \sigma\bigl(\Theta_\pi(g)\bigr)=[g].
\end{equation}
If $\Theta_\pi(g)=1$, then $[g]=1$ and hence $g\in J$.  This proves~(2).

\emph{Part~(3).}  We first show that every element of $J$ can be written using only factors of degree less than $d$.  Indeed, change one coefficient at a time.  If $u_i$ is replaced by $u'_i$, put $b=u_i/u'_i$.  The old symbol times the inverse of the new one is of the form $w(b,\pi)$, where replacing $b$ by $1$ makes the symbols cancel.  Since $\bar b=1$ and every element of $P_n^{\leq d}(E(t))$ can be written as $f(\pi)$ with coefficients in $R_{<d}^\times$, Lemma~\ref{lem:lower-degree-principal-units} applies both to this product and to all its conjugates in the subgroup.

Now suppose that $\Theta_\pi(g)$ is constant.  By \eqref{eq:leading-term-kernel}, applying $\sigma$ to this constant word recovers $g$ modulo $J$, and by \eqref{eq:lifted-leading-term-map} the resulting word involves only factors of degree less than $d$.  Since the same is true of every element of $J$, $g$ itself has the desired expression.  Conversely, all entries of such an expression are units at $\pi$ and thus have constant leading term.
\end{proof}

Combining the collection argument with the preceding proposition gives the main result of this section.  It is proved by induction on the degrees of the irreducible polynomials appearing in the entries of a word.

\begin{theorem}\label{thm:formal-field-affine-exactness}
If $k$ is a field of arbitrary characteristic, $E/k$ is a field extension and $n\geq2$, then an element of $P_n(E(t))$ comes from $P_n(E)$ if and only if its leading term at every monic irreducible polynomial is constant.  In other words,
\[
 \bigcap_{\pi\text{ monic irreducible}}(\Theta_\pi)^{-1}\bigl(P_n(\kappa_\pi)\bigr)=P_n(E)
 \qquad\text{in }P_n(E(t)).
\]
\end{theorem}
\begin{proof}
A constant word has constant leading term at every $\pi$ since its entries have valuation zero there.  Conversely, suppose that $\Theta_\pi(g)\in P_n(\kappa_\pi)$ for every monic irreducible $\pi$.  We prove by induction on $d$ that $g\in P_n(E)$ whenever $g$ admits a representative in which every irreducible factor occurring in a numerator or denominator has degree at most $d$.  For $d=0$ the word is constant.  For $d=1$ all the nonconstant factors are linear and the assertion follows from Proposition~\ref{prop:split-word-exactness}.

Suppose $d>1$ and that the assertion holds for $d-1$.  Choose a word as above and let $\pi_1,\ldots,\pi_r$ be the distinct monic irreducible factors of degree $d$ occurring in it.  If $r=0$ we are done by induction.  Otherwise, as in the proof of Proposition~\ref{prop:split-word-exactness}, we will write
\[
 g=g_1\cdots g_r,
\]
where each entry of the word for $g_i$ has the form $u\pi_i^e$ with $u\in R_{<d}^\times$ and $e\in\Z$.

\emph{Separating the factors of degree $d$.}  We carry out the separation for an iterated commutator of weight $m$ in symbols involving only $\pi_1,\ldots,\pi_r$ and factors of smaller degree, regarding a symbol itself as a commutator of weight one.  We claim that it is a product of commutators of the same weight and their inverses, each involving at most one of $\pi_1,\ldots,\pi_r$.

For this we induct on the number of distinct $\pi_i$ occurring in the commutator.  If at most one occurs there is nothing to prove.  Otherwise choose two that occur, say $\pi,\pi'$, and replace all their occurrences by $s,z$, respectively.  Write $w(s,z)$ for the resulting commutator and form the pointed word
\[
 W(s,z)=w(s,z)w(1,z)^{-1}w(1,1)w(s,1)^{-1}.
\]
The proof of Proposition~\ref{prop:split-word-exactness} requires the following change.  The difference $c=\pi-\pi'$ need no longer be constant, but since $\pi,\pi'$ are distinct and monic of the same degree, $c$ is nonzero of degree less than $d$.  Thus $c\in R_{<d}^\times$.  Applying \eqref{eq:two-linear-factors} to $\pi,\pi'$ as in \eqref{eq:split-cross-commutators} gives
\[
 W(\pi,\pi')=W(c,\pi)^{-1}W(-\pi',c)^{-1}W(c,c)W(-1,\pi).
\]
In characteristic two the formula is particularly simple.  Indeed, since $[-1]=0$, $\langle-1\rangle=1$ and $[c]^2=0$, \eqref{eq:two-linear-factors} gives
\[
 [\pi][\pi']=[\pi][c]+[c][\pi'],\qquad\text{whence}\qquad W(\pi,\pi')=W(\pi,c)W(c,\pi').
\]
Now substitute in
\[
 w(\pi,\pi')=W(\pi,\pi')w(\pi,1)w(1,1)^{-1}w(1,\pi')
\]
and expand each occurrence of $W$.  Each value of $w$ so obtained is still a commutator of weight $m$, since we have left all the brackets in place.  Each omits at least one of $\pi,\pi'$, and no new irreducible factor of degree $d$ has been introduced.  We may therefore apply the induction hypothesis to each of these commutators, proving the claim.

\emph{Collecting the factors in order.}  Write $\Gamma_m$ for the $m$th term of the lower central series of the subgroup generated by symbols involving only $\pi_1,\ldots,\pi_r$ and factors of smaller degree.  Starting with $g_1=\cdots=g_r=1$, we have $g\equiv g_1\cdots g_r$ modulo $\Gamma_1$.  Suppose we have obtained such an expression modulo $\Gamma_m$ with the prescribed restriction on the entries of each $g_i$.  Since $\Gamma_m/\Gamma_{m+1}$ is generated by the classes of commutators of weight $m$ in these symbols, the claim gives
\[
 g(g_1\cdots g_r)^{-1}\equiv k_1\cdots k_r\pmod{\Gamma_{m+1}},
\]
where $k_i$ is a product of commutators of weight $m$ and their inverses involving no factor of degree $d$ other than $\pi_i$.  A commutator involving only factors of smaller degree may be included in any $k_i$.  Since $\Gamma_m/\Gamma_{m+1}$ is central in $\Gamma_1/\Gamma_{m+1}$, we can move each $k_i$ next to $g_i$.  Replacing $g_i$ by $k_i g_i$ gives the required expression modulo $\Gamma_{m+1}$.  Taking $m=1,2,3$ in turn gives the asserted equality since $\Gamma_4=1$ by Theorem~\ref{prop:formal-field-consequences}.

\emph{Lowering the degree.}  Fix $\pi=\pi_i$.  Every entry of each of the other factors is a unit at $\pi$.  Applying $\Theta_\pi$ to the ordered product therefore gives
\[
 \Theta_\pi(g)=A\,\Theta_\pi(g_i)\,B,\qquad A,B\in P_n(\kappa_\pi).
\]
By hypothesis $\Theta_\pi(g)$ belongs to $P_n(\kappa_\pi)$, so $\Theta_\pi(g_i)=A^{-1}\Theta_\pi(g)B^{-1}$ does as well.  By construction $g_i$ belongs to the subgroup $P_n^{\leq d}(E(t))$ of Proposition~\ref{prop:polynomial-leading-terms} for this choice of $\pi$.  Part~(3) of that proposition therefore gives a word for $g_i$ involving only irreducible factors of degree less than $d$.

Doing this for each $i$ and multiplying the resulting words in order gives a word for $g$ in which every irreducible factor has degree at most $d-1$.  Notice that we have only used the constancy of the leading term of each $g_i$ at $\pi_i$.  The product still represents $g$ and thus has constant leading term at \emph{every} monic irreducible polynomial.  Applying the induction hypothesis for $d-1$ to this product gives $g\in P_n(E)$.
\end{proof}

\section{The case of characteristic two}\label{sec:characteristic-two}
We now return to the two local conditions of Section~\ref{sec:formal-completeness} in characteristic two.  Here the word presentation still computes the field values of $\FA(n)$, and the nilpotence bounds are unchanged; what can fail is the passage from fields to smooth schemes, since the sheaf $a_{\Nis}P_n$ need not be generically injective.  The reason is local.  Over a henselian local ring with residue field $\mathbb F_2$, the sum of two units is never a unit, so the Steinberg relation has no admissible substitutions, and words that are trivial over the fraction field can be nontrivial (see Proposition~\ref{prop:char-two-formal-counterexample}).  Nor does it help to impose the two-variable relations on all pointed sheaf maps rather than only on words (see Proposition~\ref{prop:char-two-substitution-counterexample}).

The remedy is to impose, in addition, the relations that hold over fraction fields, as in Definition~\ref{def:intro-characteristic-two}; we show that the resulting sheaf is $\FA(n)$.  Over fields, the main input is Omanovi\'c's comparison of Milnor--Witt $K$-theory with symmetric bilinear forms in characteristic $2$ \cite{Oma15}, which builds on Kato's identification of $K^{\mathrm M}_m(F)/2$ with $I^m(F)/I^{m+1}(F)$, where $I(F)$ is the fundamental ideal of the Witt ring of symmetric bilinear forms \cite{Kat82}.  Kato's argument proceeds through logarithmic differential forms.  These reappear in our treatment of characteristic three in Section~\ref{sec:characteristic-three} and again in characteristic two in Section~\ref{sec:witt-commutators}, where we lift the differential symbol in order to recover the Witt ring.  The reader interested only in characteristics different from two may skip this section.  We prove the Nisnevich comparison over a perfect field $k$ of characteristic $2$, and Proposition~\ref{prop:arbitrary-field} then extends it to arbitrary fields.  The calculations over fields require no perfectness hypothesis.

Proposition~\ref{prop:generic-quotient-sheaf} shows that the construction of $\overline P_n$ in Definition~\ref{def:intro-characteristic-two} is functorial even for morphisms that are not dominant.

\begin{theorem}[Characteristic-two comparison; cf.\ Theorem~\ref{thm:intro-characteristic-two}]\label{thm:char-two-strong-comparison}
If $k$ is a perfect field of characteristic two and $n\geq2$, then the sheaf $a_{\Nis}\overline P_n$ is strongly $\A^1$-invariant, and its universal symbol induces an isomorphism
\[
 a_{\Nis}\overline P_n\longxrightarrow{\ \sim\ }\FA(n).
\]
In particular, $\FA(n)(F)=P_n(F)$ for finitely generated extensions $F/k$.  The abelianization of $\FA(n)$ is $\KMW_n$, the commutator subgroup-sheaf is strictly $\A^1$-invariant, and
\[
 \Gamma_3\FA(n)=1\quad(n\text{ even}),\qquad
 \Gamma_4\FA(n)=1\quad(n\text{ odd}).
\]
Every lower central quotient is strictly $\A^1$-invariant, and the right-nested commutator maps induce epimorphisms $\KMW_{nr}\twoheadrightarrow\operatorname{gr}_r\FA(n)$ for $r\geq2$. In particular, $\FA(n)$ is $\A^1$-nilpotent.
\end{theorem}

Theorem~\ref{prop:formal-field-consequences} already gives the lower central series bounds over fields.  To carry out the argument of Section~\ref{sec:formal-completeness} in characteristic two, we first pass to the fraction-field quotient to ensure generic injectivity.  Since this quotient leaves the groups over fields unchanged, we can apply Theorem~\ref{thm:formal-field-affine-exactness} to prove $\aone$-invariance (see Theorem~\ref{thm:char-two-invariant-quotient}).  Finally, unit symbols generate $\KMW_m$: this uses Omanovi\'c's identification of Witt $K$-theory with powers of the fundamental ideal, together with finiteness of the fundamental-ideal filtration at henselian local rings (see Lemma~\ref{lem:char-two-local-units}).  With these inputs, the lower central series induction applies.

\subsubsection*{Symmetric bilinear forms and the field comparison}
We begin with the calculations over fields, using the notation for Witt rings and Pfister forms fixed in the conventions at the end of the introduction; in characteristic two, $W(F)$ is the ring of nonsingular symmetric bilinear forms modulo metabolic forms, and $I(F)$ is the kernel of dimension modulo two.

We give proofs of the results of \cite[Theorem 3.4 and Theorems 4.3.1--4.3.2]{Oma15} that we use. The symbol argument below includes the induction underlying \cite[Lemmas 2.6.1--2.6.2]{Oma15}. For the final comparison we use Kato's published theorem \cite{Kat82}\footnote{Milnor's questions about $K^{\mathrm M}_*(F)/2$ away from characteristic two \cite{Mil70} are discussed in the footnotes in Sections~\ref{sec:witt-commutators} and~\ref{sec:third-term}.  Perhaps slightly less well-known is Milnor's companion paper on symmetric inner products in characteristic two \cite{Mil71}, written before the Milnor--Husemoller book.  There Milnor attributes the Witt ring of nonsingular symmetric bilinear forms to Knebusch \cite{Kne70}; that an object inspired by Witt but studied by Knebusch should inherit Witt's name says something about mathematical naming.  In characteristic two the Witt group $W_q(F)$ of nonsingular quadratic forms is no longer a ring, but it is a module over the Witt ring $W(F)$ of symmetric bilinear forms, and it is for the latter that the comparison with Milnor $K$-theory modulo two takes its simplest form.  Milnor closes not with a conjecture but with a question: there is a canonical surjection $K_nF/2K_nF\to I^n/I^{n+1}$, which is bijective for $n=0,1,2$, ``but the corresponding question for higher values of $n$ remains open'' \cite[pp.~74--75]{Mil71}.  Kato answered it \cite{Kat82}, establishing the isomorphism $K^{\mathrm M}_n(F)/2\cong I^n(F)/I^{n+1}(F)$ for symmetric bilinear forms.  For quadratic forms there is a shift in degree.  Writing $I_q^{n+1}(F)=I^n(F)W_q(F)$, Kato identifies $I_q^{n+1}(F)/I_q^{n+2}(F)$ with $H_2^{n+1}(F)$, the cokernel of the Artin--Schreier operator $\wp\colon\Omega^n_F\to\Omega^n_F/d\Omega^{n-1}_F$.  Both comparisons pass through differential forms.  Kato came to the bilinear question through differential forms: in characteristic two, the theorem on bilinear forms is the injectivity of the differential symbol, which Bloch, Gabber and Kato later established at every prime (see the footnote in Section~\ref{sec:characteristic-three}).}; see also the later proof in \cite[Section 3]{Car23}.

\begin{lemma}\label{lem:char-two-symbol-identities}
For a field $F$ of characteristic two, the defining Milnor--Witt relations imply
\begin{equation}\label{eq:char-two-field-identities}
 [1]=0,\qquad \mathfrak{h}=2,\qquad 2\eta=0,\qquad
 [a]^2=0,\qquad [a][b]=-[b][a].
\end{equation}
Consequently Witt $K$-theory $K_*^{\mathrm W}(F)=K_*^{\mathrm{MW}}(F)/(\mathfrak{h})$ is a commutative graded ring of characteristic two. In this quotient, square factors in a symbol entry may be discarded, and, when $a+b\ne0$,
\begin{equation}\label{eq:char-two-two-slot}
 [a][ab]=[a][b],\qquad
 [a][b]=[a+b][ab].
\end{equation}
For $c=u^2+av^2\ne0$, with $u,v\in F$, one also has
\begin{equation}\label{eq:char-two-norm-slot}
 [a][bc]=[a][b]\quad\text{in }K_*^{\mathrm W}(F).
\end{equation}
\end{lemma}
\begin{proof}
Put $\langle a\rangle=1+\eta[a]$. Expanding the multiplication relation gives $\langle ab\rangle=\langle a\rangle\langle b\rangle$; comparison of $[ab]$ and $[ba]$ shows that these elements are central. We have $\langle1\rangle^2=\langle1\rangle$, whereas the hyperbolic relation multiplied by $[1]$ gives $(\langle1\rangle-1)(\langle1\rangle+1)=0$. Thus $\langle1\rangle=1$, and $[1]=[1]+\langle1\rangle[1]$ gives $[1]=0$. It follows that $\mathfrak{h}=2$, $2\eta=0$, and $\langle a^{-1}\rangle=\langle a\rangle^{-1}$. The multiplication relation also gives
\[
 [a/b]=[a]-\langle a/b\rangle[b],\qquad
 [a^{-1}]=-\langle a^{-1}\rangle[a].
\]
If $a\ne1$, apply these formulas to $-a=(1-a)/(1-a^{-1})$. The two Steinberg relations give
\[
 [a][-a]=[a][1-a]-\langle-a\rangle[a][1-a^{-1}]=0.
\]
Since $-a=a$, this proves $[a]^2=0$; the case $a=1$ was already proved. Expanding $0=[ab]^2=([a]+\langle a\rangle[b])^2$ now gives $\langle a\rangle([a][b]+[b][a])=0$, proving anticommutativity.

Pass to $K_*^{\mathrm W}(F)$, where $2=0$, so symbols commute. Here $[a^2]=2[a]+\eta[a]^2=0$ and hence $[a^2b]=[b]$. The first identity in \eqref{eq:char-two-two-slot} follows by expanding $[ab]$ and using $[a]^2=0$. For the second, square invariance and the Steinberg relation give
\[
 [a+b][ab]=[a(1+b/a)][b/a]
          =[a][b/a]=[a][ab]=[a][b].
\]
Finally, $[a][c]=0$ for $c=u^2+av^2\ne0$. If either coefficient vanishes this follows from square invariance or $[a]^2=0$. Otherwise replace $a$ by $a(v/u)^2$ and $c$ by $c/u^2$ and use Steinberg. Expanding $[bc]=[b]+[c]+\eta[b][c]$ proves \eqref{eq:char-two-norm-slot}.
\end{proof}

The minus sign in \eqref{eq:char-two-field-identities} is negation in the Milnor--Witt group; it disappears only after passing to Witt $K$-theory. Also, the proof of $[a]^2=0$ uses the invertibility of $1-a$. It does not apply to an arbitrary unit of a local ring with residue field $\mathbb F_2$.

We compare Witt $K$-theory with the powers of the fundamental ideal by sending a symbol to the corresponding Pfister form.  Put $I^m(F)=W(F)$ for $m\leq0$.  We claim that the following rule defines a homomorphism of graded rings.
\begin{equation}\label{eq:char-two-witt-map}
\begin{aligned}
 {}[a]&\longmapsto\langle1,a\rangle,\quad\eta\longmapsto1\in I^{-1}(F)\\
 K_*^{\mathrm W}(F)&\longrightarrow I^*(F)
\end{aligned}
\end{equation}
Indeed, the multiplication relation follows by expanding the diagonal forms in the Witt ring.  The Steinberg relation follows from $\langle a,1+a\rangle\cong\langle1,a(1+a)\rangle$, obtained by orthogonalizing the vector $(1,1)$.  Every form added to itself is metabolic, so $2=0$ in $W(F)$, and the remaining relations follow at once.  This homomorphism is surjective in positive degrees.  Indeed, diagonalization modulo alternating, hence metabolic, forms shows that $I(F)$ is generated additively by the forms $\langle1,a\rangle$, so $I^m(F)$ is generated by $m$-fold bilinear Pfister forms.

To see that this homomorphism is also injective, we argue by descending induction on the degree, using the following bound.

\begin{lemma}\label{lem:char-two-pfister-symbols}
If $F$ is a field of characteristic two with $[F:F^2]=2^d<\infty$, then $K_m^{\mathrm W}(F)=I^m(F)=0$ for $m>d$.
\end{lemma}
\begin{proof}
The point is that if $m>d$, then the $2^m$ squarefree monomials in the entries of a pure symbol of degree $m$ are necessarily linearly dependent over $F^2$, and we show that this forces the symbol to vanish.  We first explain how to change the entries of a symbol without changing its value (Step~1).  We then use this to replace one entry by a square (Step~2), and finally pass from pure symbols to the groups in the statement (Step~3).

For $a_1,\ldots,a_r\in F^\times$, let $V$ be the $F^2$-span of the monomials $\prod_{i\in S}a_i$ with $S\subset\{1,\ldots,r\}$, and let $V^\circ\subset V$ be the span of those with $S\ne\varnothing$.  These are precisely the values represented by the diagonal bilinear Pfister form $\bigotimes_i\langle1,a_i\rangle$ and by its pure subform.

\emph{Step 1: changing entries.}  We prove the following two assertions about symbols in $K_*^{\mathrm W}(F)$ simultaneously by induction on $r\geq1$.
\begin{enumerate}[label=(\alph*),noitemsep,topsep=1pt]
\item If $c\in V^\circ$ is nonzero, then there are units $c_2,\ldots,c_r$ such that $[a_1]\cdots[a_r]=[c][c_2]\cdots[c_r]$.
\item If $c\in V$ is nonzero, then $[a_1]\cdots[a_r][b]=[a_1]\cdots[a_r][bc]$ for every $b\in F^\times$.
\end{enumerate}
Suppose first that $r=1$.  A nonzero element of $V^\circ$ is the product of $a_1$ and a square, so (a) holds because square factors may be discarded.  Assertion (b) is \eqref{eq:char-two-norm-slot}.

Suppose now that $r\geq2$ and that both assertions hold for the $r-1$ entries $a_1,\ldots,a_{r-1}$.  To prove (a), separate the monomials that involve $a_r$ from those that do not and write $c=x+a_ry$.  Here $x$ is a value of the pure subform for the first $r-1$ entries and $y$ is a value of their full Pfister form.  There are three cases.
\begin{itemize}[noitemsep,topsep=1pt]
\item If $y=0$, then $c=x$ and we apply (a) to the first $r-1$ entries.
\item If $y\ne0$ and $x=0$, then (b) for the first $r-1$ entries, applied with $b=a_r$, replaces the last entry $a_r$ by $a_ry=c$.  Since symbols commute in $K_*^{\mathrm W}(F)$, we may move this entry to the front.
\item If $x$ and $y$ are both nonzero, we first replace $a_r$ by $a_ry$ as in the preceding case.  By (a) for the first $r-1$ entries we can then write
\[
 [a_1]\cdots[a_r]=[x][x_2]\cdots[x_{r-1}][a_ry]
\]
for some units $x_2,\ldots,x_{r-1}$.  Since $x+a_ry=c$ is nonzero, the second identity in \eqref{eq:char-two-two-slot} gives $[x][a_ry]=[c][xa_ry]$, which makes $c$ the first entry.
\end{itemize}
This proves (a) for $r$ entries.  To prove (b), write $c=z^2+y$ with $z\in F$ and $y\in V^\circ$.  If $y=0$, then $bc$ and $b$ differ by a square.  Otherwise (a) for $r$ entries, which we have just proved, allows us to assume that $y$ is the first entry of our symbol.  Now \eqref{eq:char-two-norm-slot}, applied to $y$ and $c=z^2+y$, gives $[y][bc]=[y][b]$.  This completes the induction.

\emph{Step 2: symbols of degree greater than $d$.}  Suppose $m>d$ and $a_1,\ldots,a_m\in F^\times$.  We claim that $[a_1]\cdots[a_m]=0$ in $K_m^{\mathrm W}(F)$.  Consider the tower of fields
\[
 F^2\subset F^2(a_1)\subset\cdots\subset F^2(a_1,\ldots,a_m)\subset F.
\]
Since $a_i^2\in F^2$, each of the first $m$ steps has degree at most two.  As $[F:F^2]=2^d$ and $m>d$, at least one of them is trivial, i.e., $a_j\in F^2(a_1,\ldots,a_{j-1})$ for some $j$.  If $j=1$, then $a_1$ is a square and $[a_1]=0$.

If $j>1$, let $V$ be the span associated with $a_1,\ldots,a_{j-1}$.  It is closed under multiplication since $a_i^2\in F^2$, and is therefore a finite-dimensional $F^2$-subalgebra of the field $F$.  Consequently $V$ is itself a field, namely $F^2(a_1,\ldots,a_{j-1})$, and $a_j\in V$.  Applying (b) with $b=c=a_j$ gives
\[
 [a_1]\cdots[a_{j-1}][a_j]=[a_1]\cdots[a_{j-1}][a_j^2]=0,
\]
which proves the claim.

\emph{Step 3: conclusion.}  Pure symbols generate $K_m^{\mathrm W}(F)$ for $m\geq1$.  Indeed, we may eliminate the powers of $\eta$ from a homogeneous monomial of positive degree by repeatedly using $\eta[a][b]=[ab]-[a]-[b]$.  Thus $K_m^{\mathrm W}(F)=0$ for $m>d$ by Step~2.  Since \eqref{eq:char-two-witt-map} is surjective in positive degrees, $I^m(F)=0$ as well.
\end{proof}

\begin{proposition}[Omanovi\'c]\label{prop:char-two-witt-comparison}
For every field $F$ of characteristic two, the homomorphism \eqref{eq:char-two-witt-map} is an isomorphism.  In degree $m\geq1$ it is given by
\[
\begin{aligned}
 {}[a_1]\cdots[a_m]&\longmapsto\langle\!\langle a_1,\ldots,a_m\rangle\!\rangle\\
 K_m^{\mathrm W}(F)&\longrightarrow I^m(F).
\end{aligned}
\]
\end{proposition}
\begin{proof}
We begin with the positive-degree assertion of \cite[Theorem 3.4]{Oma15}.  We use the published theorem of Kato that the symbol homomorphism
\[
 K_m^{\mathrm M}(F)/2\longxrightarrow{\ \sim\ }
                   I^m(F)/I^{m+1}(F)
\]
is an isomorphism \cite{Kat82}. Suppose first that $[F:F^2]=2^d$ is finite. The defining relations identify $K_*^{\mathrm W}(F)/(\eta)$ with $K_*^{\mathrm M}(F)/2$, so there is a commutative diagram with exact rows
\[
\begin{tikzcd}
K_{m+1}^{\mathrm W}(F) \arrow[r,"\eta"]\arrow[d] & K_m^{\mathrm W}(F) \arrow[r]\arrow[d] & K_m^{\mathrm M}(F)/2 \arrow[r]\arrow[d,"\sim"] & 0\\
I^{m+1}(F) \arrow[r,hook] & I^m(F) \arrow[r] & I^m(F)/I^{m+1}(F) \arrow[r] & 0.
\end{tikzcd}
\]
The middle vertical map is surjective. To prove injectivity, start in degrees greater than $d$, where both groups vanish by Lemma~\ref{lem:char-two-pfister-symbols}, and descend. An element of the middle kernel is $\eta y$ by the right-hand isomorphism. The image of $y$ in $I^{m+1}(F)$ is zero, since its image under the inclusion into $I^m(F)$ is zero. Injectivity in degree $m+1$ gives $y=0$.

Finally every field of characteristic two is the filtered union of its finitely generated subfields over $\mathbb F_2$. Such a subfield has finite degree over its subfield of squares: if $r$ field generators are chosen, the $2^r$ squarefree monomials span it over its squares. The symbol presentations commute with these unions. So do the groups $I^m$: forms, isometries, and metabolic subspaces are all specified by finitely many field elements. Passing to the filtered colimit proves the assertion in positive degrees for $F$.

The same diagram allows us to continue the descending induction.  For $m=0$, the right vertical map is inverse to the rank modulo two $W(F)/I(F)\to\Z/2=K_0^{\mathrm M}(F)/2$.  For $m<0$, both terms on the right vanish since $K_m^{\mathrm M}(F)=0$ and $I^{m+1}(F)=I^m(F)=W(F)$.  In either case the isomorphism on the left gives the isomorphism in the middle by exactness.
\end{proof}

\begin{corollary}[Omanovi\'c]\label{cor:char-two-mw-pullback}
For every field $F$ of characteristic two and $m\geq1$, there is a cartesian square
\[
\begin{tikzcd}
K_m^{\mathrm{MW}}(F) \arrow[r]\arrow[d] & I^m(F) \arrow[d]\\
K_m^{\mathrm M}(F) \arrow[r] & I^m(F)/I^{m+1}(F)
\end{tikzcd}
\]
and an exact sequence
\[
0\longrightarrow I^{m+1}(F)\longrightarrow K_m^{\mathrm{MW}}(F)
 \longrightarrow K_m^{\mathrm M}(F)\longrightarrow0.
\]
The first arrow sends an $(m+1)$-fold Pfister form to the corresponding symbol multiplied by $\eta$.
\end{corollary}

\begin{proof}
We give the argument of \cite[Proposition 4.3 and Theorem 4.3.1]{Oma15}. The defining relations give $K_*^{\mathrm{MW}}/(\eta)=K_*^{\mathrm M}$. Since $\eta\mathfrak{h}=0$, multiplication by $\eta$ factors through $K_{m+1}^{\mathrm W}$, and its image is exactly the kernel of the map to $K_m^{\mathrm M}$. Under Proposition~\ref{prop:char-two-witt-comparison}, its composite with $K_m^{\mathrm{MW}}\to I^m$ is the inclusion $I^{m+1}\hookrightarrow I^m$. It is therefore injective, proving exactness. Given a compatible pair in the square, lift its Milnor component to $K_m^{\mathrm{MW}}$; the difference from the prescribed Witt component lies in $I^{m+1}$ and can be corrected using this injection. Uniqueness follows from the same injectivity.
\end{proof}

Lemma~\ref{lem:homogeneous-presentation} applies in every characteristic.  The results from Omanovi\'c's thesis proved above identify its Witt quotient with the powers of the fundamental ideal and give the pullback description needed for the local unit-symbol argument below.

\subsubsection*{The obstruction at a rational point}
Rogers and Schlichting establish a presentation of the bilinear Grothendieck--Witt ring by symbols and relations for local rings whose residue field is not $\mathbb F_2$, and they show by example that this presentation fails when the residue field is $\mathbb F_2$ \cite[Theorem 1.3 and Proposition 4.1]{RS24}.  Nicolas gives explicit additional relations for these Grothendieck--Witt groups \cite[Theorem 3.2]{Nic25}.  The following example shows that the same phenomenon obstructs the presentation $P_n$: over a henselian discrete valuation ring with residue field $\mathbb F_2$, the formal relations alone do not suffice.
\begin{proposition}\label{prop:char-two-formal-counterexample}
If $R=(\mathbb F_2[t]_{(t)})^h$, $F=\operatorname{Frac}(R)$, and $n\geq2$, then, with exactly the formal relations defining $P_n$, the element
\[
 x(1+t,\ldots,1+t)\in P_n(R)
\]
is nontrivial and becomes trivial in $P_n(F)$. Consequently $a_{\Nis}P_n$ over $\mathbb F_2$ is not $\A^1$-invariant.
\end{proposition}
\begin{proof}
Every unit of $R$ is congruent to $1$ modulo $t$. Define
\[
 \lambda:R^\times\longrightarrow\mathbb F_2,
 \qquad u\equiv1+\lambda(u)t\pmod{t^2}.
\]
Then $\lambda(uv)=\lambda(u)+\lambda(v)$ and $\lambda(1+t)=1$.  We claim that the following rule defines a homomorphism.
\begin{equation}\label{eq:char-two-symbol-detector}
\begin{aligned}
 x(u_1,\ldots,u_n)&\longmapsto\lambda(u_1)\cdots\lambda(u_n)\\
 P_n(R)&\longrightarrow(\mathbb F_2,+).
\end{aligned}
\end{equation}

If the last $n-1$ entries $\mathbf v=(v_2,\ldots,v_n)$ are fixed, this assignment sends $x(u,\mathbf v)$ to $\lambda(u)\prod_i\lambda(v_i)$. It is a homomorphism in $u$, so its degree-one defects vanish and all relations in $P_1(R)$ hold. The basepoint relations hold since $\lambda(1)=0$. To check the two-variable families, fix $W(s,z)$ and denote the two numbers $\lambda(s),\lambda(z)$ by $a,b$. An entry $cs^ez^f$ has image $\lambda(c)+e a+f b$, with exponents reduced modulo two. Thus the value of $W$ under \eqref{eq:char-two-symbol-detector} is a function of $(a,b)\in\mathbb F_2^2$. The free-reduction conditions make it zero on both axes. Every such function is of the form $d a b$, for a fixed $d\in\mathbb F_2$. It is therefore additive in each variable, so all the higher defects $W_r$, $r\geq1$, map to zero. The commutation, multiplication and hyperbolic relations follow. There are no Steinberg substitutions over $R$: if $a$ is a unit, $1-a$ is not a unit. This proves the claim, including the relations for every pointed word. The indicated element maps to $1$ and is nontrivial.

Over $F$, fix the last $n-2$ entries equal to $1+t$ and use the pointed word $W(s,z)=x(s,z,1+t,\ldots,1+t)$. The homogeneous field presentation gives a homomorphism $K_2^{\mathrm{MW}}(F)\to P_n(F)$ sending $[s][z]$ to $W(s,z)$. Equation~\eqref{eq:char-two-field-identities} makes $W(1+t,1+t)$ trivial.

Since $R$ is an essentially smooth henselian local ring, $P_n(R)$ is the value of $a_{\Nis}P_n$ at $R$.  The nonzero element just constructed violates generic injectivity. An $\A^1$-invariant Nisnevich sheaf of groups over a field is generically injective, including over finite fields \cite[Theorem 2.1 and Corollary 2.4]{Bac24}. Thus $a_{\Nis}P_n$ is not $\aone$-invariant.
\end{proof}

\begin{remark}\label{rem:char-two-unbounded-relations}
For fixed $n\geq2$, the number of additional relations required in Definition~\ref{def:intro-characteristic-two} is unbounded even if $\Spec R$ ranges over open subschemes of $\A^1_{\mathbb F_2}$.  Indeed, choose $m$ distinct irreducible polynomials $p_1,\ldots,p_m$ in $\mathbb F_2[t]$ with constant term $1$ and put $R=\mathbb F_2[t,1/(p_1\cdots p_m)]$.  Every unit of $R$ takes the value $1$ at $t=0$, so again there are no Steinberg substitutions.  The proof of Proposition~\ref{prop:char-two-formal-counterexample} thus applies with $\lambda=\operatorname{ord}_{p_i}\bmod 2$ in \eqref{eq:char-two-symbol-detector} for each $i$, giving a homomorphism
\[
\begin{aligned}
 x(u_1,\ldots,u_n)&\longmapsto\left(\prod_{j=1}^n\operatorname{ord}_{p_i}(u_j)\bmod 2\right)_{i=1}^m\\
 P_n(R)&\longrightarrow\mathbb F_2^m.
\end{aligned}
\]
As in the preceding proof, $x(p_i,\ldots,p_i)$ becomes trivial over $\mathbb F_2(t)$ since $[p_i]^2=0$ by \eqref{eq:char-two-field-identities}.  These elements map to the standard basis of $\mathbb F_2^m$.  Thus any set of normal generators of $\ker(P_n(R)\to\overline P_n(R))$ in $P_n(R)$ must map to a spanning set of $\mathbb F_2^m$ and hence contain at least $m$ elements.  Of course, this leaves open the possibility of describing the additional relations by finitely many families independent of $R$.
\end{remark}

\subsubsection*{Allowing all pointed substitutions}
The preceding obstruction persists even if we impose condition (1) of Lemma~\ref{lem:invariance}, which in characteristic different from two is equivalent to right orthogonality to the symbol map. To make this precise, start with $\FNis(\Gm[\wedge n])/R_0$, where $R_0$ imposes, for each fixed tuple $\mathbf v$ of the last $n-1$ entries, the relations of $P_1$ on the symbols $x(u,\mathbf v)$. At each successor stage, writing $G$ for the current quotient, impose the four families of Definition~\ref{def:intro-presentation} for every smooth $U$ and every pointed map $(\Gm\wedge\Gm)|_U\to G|_U$. At a limit stage, take the union of the preceding normal subsheaves of $\FNis(\Gm[\wedge n])$.  Work on a small skeleton of the smooth site, so the normal subsheaves of $\FNis(\Gm[\wedge n])$ form a set.  A strictly increasing chain of them cannot have length greater than the cardinality of that set; hence at some successor stage no new relation is added.  At that stage the quotient satisfies condition (1) of Lemma~\ref{lem:invariance}, and all later stages are unchanged.  If a quotient of $\FNis(\Gm[\wedge n])/R_0$ already satisfies all these relations, transfinite induction shows that the map to it kills each of the normal subsheaves constructed above.  Thus it factors uniquely through this universal quotient.  The proof of $\aone$-invariance in Lemma~\ref{lem:invariance} needs a constant $a$ such that $a$ and $1-a$ are units; over $\mathbb F_2$ no such constant exists, and the following proposition shows that the conclusion indeed fails.

\begin{proposition}\label{prop:char-two-substitution-counterexample}
Over $\mathbb F_2$ and for every $n\geq2$, the universal quotient of $\FNis(\Gm[\wedge n])/R_0$ satisfying condition (1) of Lemma~\ref{lem:invariance} is not generically injective, and hence is not $\A^1$-invariant.
\end{proposition}
\begin{proof}
The homomorphism \eqref{eq:char-two-symbol-detector} only uses the residue of a unit modulo $t^2$.  To see why the same argument works for arbitrary pointed maps, we evaluate units at points with values in the dual numbers.

\emph{A sheaf of functions.}  For a smooth $\mathbb F_2$-scheme $U$, put
\[
 G(U)=\operatorname{Map}\bigl(U(\mathbb F_2[\delta]/(\delta^2)),\mathbb F_2\bigr),
\]
with pointwise addition and pullback of functions.  We check that $G$ is a Nisnevich sheaf.  Given a Nisnevich cover of $U$ and a point
\[
 \xi\colon\Spec(\mathbb F_2[\delta]/(\delta^2))\longrightarrow U,
\]
we can lift the closed point to a member of the cover without extending its residue field.  Since the covering morphisms are \'etale, this lift extends uniquely to a lift of $\xi$.  Thus a compatible family of functions on the cover gives a value at $\xi$ by choosing any such lift.  Two choices give a point of the fiber product, so compatibility says precisely that the value is independent of the choice.

\emph{Checking the relations.}  Every unit of the dual numbers has the form $1+\delta a$ for a unique $a\in\mathbb F_2$, and
\[
 (1+\delta a)(1+\delta b)=1+\delta(a+b).
\]
Consider an arbitrary pointed map $W:(\Gm\wedge\Gm)|_U\to G|_U$.  By Yoneda, giving $W$ amounts to giving an element of $G(U\times\Gm\times\Gm)$ whose restriction along either unit section is zero.  Fix $\xi$ as above and evaluate this function at $(\xi,1+\delta a,1+\delta b)$.  Of the four possible pairs of units, only $(1+\delta,1+\delta)$ can give a nonzero value.  Consequently
\[
 W(\xi,1+\delta a,1+\delta b)=ab\,W(\xi,1+\delta,1+\delta).
\]
In particular, $W$ is additive in each of $a,b$, so multiplication of units in either variable goes over to addition and all the successive multiplication defects vanish.  This proves the multiplication and hyperbolic relations of Definition~\ref{def:intro-presentation}.  The values commute since $G$ is abelian.  Finally, if $u$ is a unit of the dual numbers, $1-u$ is never a unit.  Thus $\A^1\setminus\{0,1\}$ has no points with values in the dual numbers, and the Steinberg relation holds as well.

\emph{Detecting the section.}  For units $u_1,\ldots,u_n$ on $U$, write $u_i(\xi)=1+\delta a_i$.  The rule
\[
 (u_1,\ldots,u_n)\longmapsto\bigl(\xi\longmapsto a_1\cdots a_n\bigr)
\]
is compatible with pullback and gives zero if any $u_i=1$.  It thus defines a pointed map $\Gm[\wedge n]\to G$.  Under the induced homomorphism $\FNis(\Gm[\wedge n])\to G$, each pointed word in two variables in the symbols $x(u,\mathbf v)$, with $\mathbf v$ fixed, gives a pointed map of the kind just considered.  Thus the relations $R_0$ hold.  The image of $\FNis(\Gm[\wedge n])$ in $G$ inherits condition~(1) of Lemma~\ref{lem:invariance}, since the relations can be checked in $G$.  We therefore obtain a homomorphism from the universal quotient to $G$.

On $\A^1\setminus\{1\}$ consider the section $x(1+t,\ldots,1+t)$ of the universal quotient.  At the point given by $t=\delta$ its image in $G$ takes the value $1$, so the section is nontrivial.  In fact, its germ at $0$ is nontrivial since this point lifts to every Nisnevich neighborhood of $0$.

On the other hand, the universal quotient satisfies the relations for all pointed words, since each such word defines a pointed map.  Thus the calculation in Proposition~\ref{prop:char-two-formal-counterexample} applies over $\mathbb F_2(t)$.  With the last $n-2$ entries fixed at $1+t$, our symbol is the image of $[1+t]^2=0$ under the homomorphism sending $[a][b]$ to $x(a,b,1+t,\ldots,1+t)$.  The section is therefore generically trivial.  This proves the failure of generic injectivity and hence of $\aone$-invariance by \cite[Corollary~2.4]{Bac24}.
\end{proof}

\subsubsection*{Relations detected over fraction fields}
We now verify that relations over fraction fields specialize and that the resulting sheaf $a_{\Nis}\overline P_n$ is $\aone$-invariant.

\begin{proposition}\label{prop:generic-quotient-sheaf}
The assignment $\overline P_n$ is functorial on smooth $k$-schemes. Its Nisnevich sheafification is generically injective, and
\[
 a_{\Nis}\overline P_n(F)=P_n(F)
\]
for every finitely generated field extension $F/k$. Moreover, $a_{\Nis}P_n\to a_{\Nis}\overline P_n$ is the universal morphism from $a_{\Nis}P_n$ to a generically injective Nisnevich sheaf of groups.
\end{proposition}
\begin{proof}
Let $f:Y\to X$ be a morphism between smooth integral schemes, and let the generic point of $Y$ map to $x\in X$. Suppose a word in regular units on $X$ is trivial over $k(X)$. A generically trivial word in units of $\mathcal O_{X,x}$ reduces to the identity in $P_n(\kappa(x))$ (see Lemma~\ref{lem:generic-relations-specialize}); its image in $P_n(k(Y))$ is therefore trivial as well. Hence pullback of words descends to the stated images. Identities and composition follow from pullback of units. Products give the assertion on disconnected schemes.

Field values are unchanged: a finite word and its finite relations spread to an open subset of a smooth model, and a Nisnevich cover of a field has a section. In particular sheafification adds no generators or relations to the groups evaluated on fields. Now let a section of $a_{\Nis}\overline P_n(X)$ be generically trivial. On a Nisnevich cover it is represented by sections of $\overline P_n$. Each such section is trivial at the generic points of that cover, by the field identification just proved. By the definition as an image it is already trivial there as a section of the presheaf. The original section is consequently trivial by descent.

Finally, a morphism from $a_{\Nis}P_n$ to a generically injective sheaf kills every word that vanishes over the function field. It factors uniquely through the image presheaf and then through its sheafification. The natural map is an epimorphism: this can be checked on affine schemes, where every class in the image presheaf has a representative as a word in universal symbols.
\end{proof}

\begin{theorem}\label{thm:char-two-invariant-quotient}
If $k$ is a perfect field of characteristic two and $n\geq2$, then the sheaf $a_{\Nis}\overline P_n$ is $\A^1$-invariant and is the universal such quotient of $a_{\Nis}P_n$. Its field values are the groups $P_n(F)$, and it satisfies
\[
 \Gamma_3(a_{\Nis}\overline P_n)=1\quad(n\text{ even}),
 \qquad
 \Gamma_4(a_{\Nis}\overline P_n)=1\quad(n\text{ odd}).
\]
\end{theorem}
\begin{proof}
By Proposition~\ref{prop:generic-quotient-sheaf}, the sheaf $a_{\Nis}\overline P_n$ is generically injective and its value on a finitely generated field extension $F/k$ is $P_n(F)$.  The same identification holds for arbitrary extensions by passage to the filtered colimit over finitely generated subextensions, since each word and each relation involve only finitely many elements of the field.

\emph{The affine line over a field.}  Let $E/k$ be finitely generated.  We will show that every section of $a_{\Nis}\overline P_n$ over $\A^1_E$ is constant.  By generic injectivity we may identify such a section with its value $g\in P_n(E(t))$ at the generic point.  Indeed, since $k$ is perfect, we can choose a smooth integral model of $E$ and apply generic injectivity on the product of each nonempty open subset of this model with $\A^1$.  By Theorem~\ref{thm:formal-field-affine-exactness} it suffices to show that $\Theta_\pi(g)$ is constant for each monic irreducible $\pi\in E[t]$.

Fix such a $\pi$.  To compute $\Theta_\pi(g)$ we need a word in units near the corresponding closed point of $\A^1_E$.  The epimorphism $a_{\Nis}P_n\to a_{\Nis}\overline P_n$ of Proposition~\ref{prop:generic-quotient-sheaf} allows us to lift the section Nisnevich locally, and a lift is itself locally represented by a word in units.  We may do this on a smooth model as above and restrict the resulting cover to the generic fiber.  Choose a member $Y\to\A^1_E$ of this cover and a point $y$ over $(\pi)$ inducing an isomorphism $\kappa_\pi\cong\kappa(y)$.  Shrinking $Y$ about $y$, we may assume that $Y$ is integral.

Since $Y\to\A^1_E$ is \'etale, $\pi$ is also a uniformizer at $y$.  With this choice the leading term maps of Proposition~\ref{prop:formal-specialization} fit into a commutative square
\[
\begin{tikzcd}
 P_n(E(t)) \arrow[r] \arrow[d,"\Theta_\pi"'] & P_n(E(Y)) \arrow[d,"\Theta_{v_y}^{\pi}"] \\
 P_n(\kappa_\pi(T)) \arrow[r,equal] & P_n(\kappa_\pi(T)).
\end{tikzcd}
\]
Indeed, a unit $u$ at $(\pi)$ remains a unit at $y$ with the same residue, so both routes replace $u\pi^e$ by $\bar uT^e$.  The image of $g$ in $P_n(E(Y))$ is represented by our word in units at $y$.  All the exponents $e$ in this representative are zero.  Its leading term at $y$ is therefore constant.  As the bottom arrow is the identity, we conclude that
\[
 \Theta_\pi(g)\in P_n(\kappa_\pi).
\]
As this holds for every $\pi$, Theorem~\ref{thm:formal-field-affine-exactness} gives $g\in P_n(E)$.  The pullback of this element to $\A^1_E$ and our original section agree at the generic point and hence everywhere.

\emph{Passage to smooth schemes.}  Let $X$ be smooth and integral.  Write $p:X\times\A^1\to X$ for the projection and $i_0$ for the zero section.  Since $i_0^*p^*$ is the identity, it remains to show that every section $s$ over $X\times\A^1$ satisfies
\[
 s=p^*i_0^*s.
\]
The two sides agree on $\A^1_{k(X)}$ by the preceding calculation, since a constant section is determined by its value at zero.  In particular they agree at the generic point of $X\times\A^1$, so generic injectivity gives the desired equality.  Applying this argument on each component proves $\aone$-invariance.

\emph{The universal property and nilpotence.}  Every $\aone$-invariant Nisnevich sheaf of groups is generically injective \cite[Corollary~2.4]{Bac24}.  Thus any homomorphism from $a_{\Nis}P_n$ to such a sheaf factors uniquely through $a_{\Nis}\overline P_n$ by Proposition~\ref{prop:generic-quotient-sheaf}.  Since the latter is itself $\aone$-invariant, this proves the asserted universal property.

Finally, for $X$ smooth and integral we have an inclusion
\[
 a_{\Nis}\overline P_n(X)\longhookrightarrow P_n(k(X)).
\]
By Theorem~\ref{prop:formal-field-consequences} all commutators of weight three for even $n$, and of weight four for odd $n$, vanish in the group on the right.  They therefore vanish on sections over $X$, and again we may argue componentwise.  This gives the stated bounds on the lower central series of the sheaf.
\end{proof}

\subsubsection*{Local unit symbols}
We prove that unit symbols generate $\KMW_m$ by descending the finite fundamental-ideal filtration at each henselian local ring.

\begin{lemma}\label{lem:char-two-local-units}
Over a perfect field $k$ of characteristic two, the free abelian Nisnevich sheaf on $\Gm[\wedge m]$ maps epimorphically to $\KMW_m$, for every $m\geq1$.
\end{lemma}
\begin{proof}
It suffices to show that $\KMW_m(R)$ is generated by symbols in units of $R$ whenever $R$ is the henselization of a local ring of a smooth integral $k$-scheme $X$.  We first describe $\KMW_m$ by exact sequences whose remaining terms are Milnor $K$-theory and the powers of the fundamental ideal (Step~1).  Unit symbols generate Milnor $K$-theory of $R$, and the powers of the fundamental ideal vanish on $R$ in large degrees (Step~2).  Descending induction then shows that unit symbols generate the powers of the fundamental ideal (Step~3) and finally $\KMW_m$ itself (Step~4).

\emph{Step 1: exact sequences.}  The sheaves $\KMW_m$ and $\KM_m$ are strictly $\A^1$-invariant, and the inclusion of strictly $\aone$-invariant sheaves into abelian Nisnevich sheaves is exact \cite[Corollary 6.24]{Mor12}.  The cokernel of multiplication by $2$ on $\KMW_m$ is therefore strictly $\aone$-invariant.  Since $\mathfrak h=2$ in characteristic two, its value on a field $F$ is $K_m^{\mathrm W}(F)$, which is $I^m(F)$ by Proposition~\ref{prop:char-two-witt-comparison}.  We accordingly write
\[
 \I^m=\operatorname{coker}(2:\KMW_m\longrightarrow\KMW_m).
\]
As $2\eta=0$, multiplication by $\eta$ on Milnor--Witt $K$-theory factors through this cokernel.  We claim that the following sequences of sheaves are exact.
\begin{align}
0\longrightarrow\I^{m+1}&\longxrightarrow{\eta}\I^m
             \longrightarrow\KM_m/2\longrightarrow0,
                  \label{eq:char-two-ideal-filtration}\\
0\longrightarrow\I^{m+1}&\longxrightarrow{\eta}\KMW_m
             \longrightarrow\KM_m\longrightarrow0.
                  \label{eq:char-two-mw-sheaves}
\end{align}
On field values the first occurrence of $\eta$ is the inclusion $I^{m+1}(F)\subset I^m(F)$, and the first sequence is exact by Kato's theorem.  The second is the exact sequence of Corollary~\ref{cor:char-two-mw-pullback}.  To pass from fields to sheaves, observe that the kernels, images and cokernels of these maps are all strictly $\aone$-invariant.  A strictly $\aone$-invariant sheaf injects into its generic values, so it is zero if it vanishes on fields.  Applying this to the homology sheaves of the two sequences proves the claim.

\emph{Step 2: vanishing in large degrees.}  Put $F=\operatorname{Frac}(R)$ and $d=\dim X$.  We claim that
\begin{equation}\label{eq:char-two-local-finite-filtration}
                  \I^m(R)=0\qquad(m>d).
\end{equation}
By generic injectivity it suffices to show that $I^m(F)=0$.  Now $F$ is a filtered union of finite extensions $L$ of $k(X)$, so by Lemma~\ref{lem:char-two-pfister-symbols} we need only check that $[L:L^2]=2^d$.  In general, if $L/E$ is a finite extension of fields of characteristic two and $[E:E^2]$ is finite, then
\[
 [L:E][E:E^2]=[L:E^2]=[L:L^2][L^2:E^2]\qquad\text{and}\qquad [L^2:E^2]=[L:E],
\]
the latter because squaring identifies the extension $L/E$ with $L^2/E^2$.  Thus $[L:L^2]=[E:E^2]$.  Since $k$ is perfect, $k(X)$ is a finite extension of a purely transcendental extension $k(t_1,\ldots,t_d)$, which has degree $2^d$ over its subfield of squares.  Applying the preceding equality twice gives $[L:L^2]=2^d$, as required.

\emph{Step 3: the powers of the fundamental ideal.}  We show by descending induction on $m\geq1$ that $\I^m(R)$ is generated by the images of the symbols $[u_1]\cdots[u_m]$ with $u_i\in R^\times$.  For $m>d$ this is \eqref{eq:char-two-local-finite-filtration}.  Suppose that the assertion holds for $m+1$ and let $z\in\I^m(R)$.

Nisnevich covers of $\Spec R$ have sections, so evaluating the exact sequence \eqref{eq:char-two-ideal-filtration} on $R$ gives an exact sequence.  Moreover, unit symbols generate $\KM_m(R)$, and hence its quotient $(\KM_m/2)(R)$, since the map from the Milnor $K$-theory of $R$ to its improved Milnor $K$-theory is surjective and the latter is $\KM_m(R)$ (see Proposition~\ref{prop:kerz-comparison}).  We can thus choose a sum $z'$ of symbols of degree $m$ in units of $R$ having the same image as $z$ in $(\KM_m/2)(R)$.  By exactness $z-z'=\eta y$ for some $y\in\I^{m+1}(R)$, and by induction $y$ is a sum of symbols of degree $m+1$ in units of $R$.  Finally, the identity
\[
 \eta[u_1][u_2]\cdots[u_{m+1}]=\bigl([u_1u_2]-[u_1]-[u_2]\bigr)[u_3]\cdots[u_{m+1}]
\]
shows that $\eta y$ is a sum of symbols of degree $m$ in units of $R$.  The same is therefore true of $z$.

\emph{Step 4: Milnor--Witt $K$-theory.}  Let $z\in\KMW_m(R)$.  We repeat the argument of Step~3 with \eqref{eq:char-two-mw-sheaves} in place of \eqref{eq:char-two-ideal-filtration}.  Since unit symbols generate $\KM_m(R)$, there is a sum $z'$ of symbols in units of $R$ with the same image as $z$ in $\KM_m(R)$.  The difference $z-z'$ is the image under $\eta$ of an element of $\I^{m+1}(R)$, which is a sum of unit symbols by Step~3.  By the identity displayed above, $z-z'$ is a sum of symbols of degree $m$ in units of $R$.  This proves the asserted epimorphism over every essentially smooth henselian local ring.
\end{proof}

\subsubsection*{Strong invariance and comparison}
\begin{proof}[Proof of Theorem~\ref{thm:char-two-strong-comparison}]
By Theorem~\ref{thm:char-two-invariant-quotient}, $a_{\Nis}\overline P_n$ is $\aone$-invariant and has a finite lower central series. We use the induction of Proposition~\ref{prop:formal-comparison-criterion}. Each $\Gamma_i(a_{\Nis}\overline P_n)$ inherits $\aone$-invariance by restriction at zero. If $\Gamma_{i+1}(a_{\Nis}\overline P_n)$ is strongly invariant, Lemma~\ref{lem:quotient} makes $\mathbf{A}_i=\Gamma_i(a_{\Nis}\overline P_n)/\Gamma_{i+1}(a_{\Nis}\overline P_n)$ $\aone$-invariant and hence generically injective.

Right-nested commutators of $i$ symbols give an epimorphism $\FNis(\Gm[\wedge ni])\to \mathbf{A}_i$, using the symbol itself for $i=1$. On fields it factors through $K_{ni}^{\mathrm{MW}}$ by Theorem~\ref{prop:formal-field-consequences}. Over an essentially smooth henselian local ring, a word in $\ker(\FNis(\Gm[\wedge ni])\to\KMW_{ni})$ therefore vanishes in $\mathbf{A}_i$ by generic injectivity. Lemma~\ref{lem:char-two-local-units} gives an epimorphism
\[
 \KMW_{ni}\longtwoheadrightarrow \mathbf{A}_i.
\]
The abelian quotient criterion \cite[Proposition 2.8]{ABH24} makes $\mathbf{A}_i$ strictly invariant. Closure under extensions \cite[Lemma 3.1.14(2)]{AFH22} makes $\Gamma_i(a_{\Nis}\overline P_n)$ strongly invariant. Descending from the trivial last term proves strong invariance of $a_{\Nis}\overline P_n$.

The geometric identity $\FA(2)=\KMW_2$ gives $a_{\Nis}P_n\to\FA(n)$ by the proof of Proposition~\ref{prop:formal-canonical-comparison}. Generic injectivity of $\FA(n)$ factors this map through $a_{\Nis}\overline P_n$. The reverse map follows from strong invariance of $a_{\Nis}\overline P_n$ and the free universal property of $\FA(n)$. The composites fix the universal symbols, so are identities.

The field isomorphisms $P_n(F)^{\mathrm{ab}}=K_n^{\mathrm{MW}}(F)$ of Theorem~\ref{prop:formal-field-consequences} identify the strictly invariant quotient $\mathbf{A}_1$ with $\KMW_n$. Finally, $[\Gamma_2(a_{\Nis}\overline P_n),\Gamma_2(a_{\Nis}\overline P_n)]\subset\Gamma_4(a_{\Nis}\overline P_n)=1$, so the strongly invariant commutator subgroup-sheaf is abelian and hence strictly invariant \cite[Corollary 5.45]{Mor12}.
\end{proof}

\subsubsection*{Milnor--Witt symbols over local rings with infinite residue field}

To obtain a presentation in the Zariski topology we will need a little more than generation by unit symbols.  We give here the characteristic two counterpart of Corollary~\ref{cor:formal-regular-local}.

\begin{lemma}\label{lem:char-two-regular-local}
Suppose $X$ is a smooth integral scheme over a perfect field $k$ of characteristic two and $R=\mathcal O_{X,x}$ has infinite residue field.  For $m\geq1$ the canonical homomorphism
\[
 K_m^{\mathrm{MW},\mathrm{pre}}(R)\longxrightarrow{\ \sim\ }\KMW_m(R)
\]
is an isomorphism.  The conclusions of Lemma~\ref{lem:formal-local-presentation} and Corollary~\ref{cor:formal-regular-local} thus hold for $R$.
\end{lemma}
\begin{proof}
We compare the presented groups with the sections of the unramified sheaves by means of the exact sequences \eqref{eq:char-two-ideal-filtration} and \eqref{eq:char-two-mw-sheaves}.  As in the proof of Lemma~\ref{lem:char-two-local-units} we argue by descending induction, and for this we need to know that the presented groups modulo two vanish in degrees greater than $d=\dim X$.  After recording some identities (Step~1), we give a criterion for the vanishing of a symbol (Step~2) and use it to establish this bound (Step~3).  We then carry out the comparison (Step~4).

\emph{Step 1: identities in the presented ring.}  Since the residue field has more than two elements, Step~1 of the proof of Lemma~\ref{lem:formal-local-presentation} gives $[1]=0$, $[a]^2=0$ and $[a][b]=-[b][a]$ in $K_*^{\mathrm{MW},\mathrm{pre}}(R)$.  Here $\mathfrak h=2$, so $2\eta=0$ by the defining hyperbolic relation.  Steps~2 and~3 of that proof therefore apply verbatim and give the conclusions of Lemma~\ref{lem:formal-local-presentation} for $R$.  Those of Corollary~\ref{cor:formal-regular-local} will follow from the isomorphism in the statement.

As over a field, the quotient $K_*^{\mathrm{MW},\mathrm{pre}}(R)/2$ is commutative, and $[u^2]=2[u]+\eta[u]^2=0$ in this quotient for every unit $u$.  We work in it through the end of Step~3.

\emph{Step 2: a criterion for vanishing.}  Write $R^2\subset R$ for the subring of squares.  We claim that
\[
 [a_1]\cdots[a_j][c]=0
 \quad\text{if}\quad a_1,\ldots,a_j\in R^\times\text{ and }c\in R^\times\cap R^2[a_1,\ldots,a_j].
\]
We argue by induction on $j$.  For $j=0$ the unit $c$ is a square, and $[c]=0$ by Step~1.  Suppose $j\geq1$ and that the claim holds for $j-1$.  Since $a_j^2\in R^2$, we can write
\[
 c=y+a_jz,\qquad y,z\in R^2[a_1,\ldots,a_{j-1}].
\]

Suppose first that $y$ and $z$ are both units.  By induction the product $[a_1]\cdots[a_{j-1}]$ annihilates $[y]$ and $[z]$.  By the multiplication relation, in a product with $[a_1]\cdots[a_{j-1}]$ we may therefore multiply or divide any further entry by $y$ or $z$.  Since $c/y=1+a_jz/y$, we obtain
\[
 [a_1]\cdots[a_{j-1}][a_j][c]
   =[a_1]\cdots[a_{j-1}]\,[a_jz/y]\,[1+a_jz/y]=0,
\]
where the last equality is the Steinberg relation, as $-1=1$.

Otherwise exactly one of $y,z$ is a unit, since $c$ is.  We reduce to the case already treated by multiplying $c$ by a suitable unit.  As the residue field is infinite, we can choose a unit $b\in R^2$ such that $1+a_jb$ is again a unit.  Then
\[
 c(1+a_jb)=(y+a_j^2bz)+a_j(z+by),
\]
and both coefficients on the right belong to $R^2[a_1,\ldots,a_{j-1}]$.  They are units, since in the residue field one of the two summands in each of them vanishes and the other does not.  Thus the preceding case applies to $c(1+a_jb)$, and it also applies to $1+a_jb$, whose coefficients are $1$ and $b$.  Hence $[a_1]\cdots[a_j]$ annihilates $[c(1+a_jb)]$ and $[1+a_jb]$, and by the multiplication relation it annihilates $[c]$.

\emph{Step 3: vanishing in degrees greater than $d$.}  We claim that $K_m^{\mathrm{MW},\mathrm{pre}}(R)/2=0$ for $m>d$.  Since pure symbols generate in positive degrees by the multiplication relation, it suffices to show that
\[
 [a_1]\cdots[a_d][c]=0\qquad\text{for all }a_1,\ldots,a_d,c\in R^\times.
\]
Consider the span of $d\log a_1,\ldots,d\log a_d$ in the $d$-dimensional vector space $\Omega^1_{R/k}\otimes_R\kappa(x)$.  We argue by descending induction on its dimension.

If the dimension is $d$, then $a_1,\ldots,a_d$ are \'etale coordinates on a neighborhood of $x$.  The relative Frobenius of an \'etale morphism is an isomorphism \cite[Tag~0EBS]{Sta26}.  Since $k$ is perfect, applying this to the morphism to $\A^d$ given by the $a_i$ shows that $R=R^2[a_1,\ldots,a_d]$.  Every unit $c$ thus satisfies the hypothesis of the criterion in Step~2.

If the dimension is less than $d$, the forms $d\log a_i$ are linearly dependent, so we can choose an entry $u$ among the $a_i$ whose omission leaves the span unchanged.  Differentials of units generate $\Omega^1_{R/k}$, since we may replace a nonunit $f$ by $1+f$ without changing its differential.  Hence there is a unit $v$ for which $d\log v$ does not belong to the span.  Now $d\log(u/v)=d\log u-d\log v$ does not belong to it either.  Thus replacing $u$ by $v$ or by $u/v$ increases the dimension of the span by one.  Expanding
\[
 [u]=[v]+\langle v\rangle[u/v]
\]
in our symbol expresses it in terms of the two resulting symbols, both of which vanish by induction.  This proves the claim.

\emph{Step 4: comparison.}  We first collect the corresponding facts about the unramified sheaves.  The sequences \eqref{eq:char-two-ideal-filtration} and \eqref{eq:char-two-mw-sheaves} remain exact on evaluation at $R$, since Zariski and Nisnevich cohomology agree for strictly $\aone$-invariant sheaves \cite[Corollary~2.11]{Bac24}.  For the same reason $(\KM_m/2)(R)=\KM_m(R)/2$.  Moreover $\KM_m(R)\cong K_m^{\mathrm M}(R)$ by Proposition~\ref{prop:kerz-comparison}.  Finally, $\I^m(R)=0$ for $m>d$ by generic injectivity and Lemma~\ref{lem:char-two-pfister-symbols}, since $[k(X):k(X)^2]=2^d$.

We next show that $K_m^{\mathrm{MW},\mathrm{pre}}(R)/2\to\I^m(R)$ is an isomorphism for $m\geq1$ by descending induction on $m$.  For $m>d$ both groups vanish, by Step~3 and the preceding paragraph.  Suppose that the assertion holds for $m+1$.  Dividing the presented ring by $\eta$ gives ordinary Milnor $K$-theory, so we have a commutative diagram with exact rows
\[
\begin{tikzcd}
 & K_{m+1}^{\mathrm{MW},\mathrm{pre}}(R)/2 \arrow[r,"\eta"] \arrow[d,"\sim"] & K_m^{\mathrm{MW},\mathrm{pre}}(R)/2 \arrow[r] \arrow[d] & K_m^{\mathrm M}(R)/2 \arrow[r] \arrow[d,"\sim"] & 0\\
 0 \arrow[r] & \I^{m+1}(R) \arrow[r,"\eta"] & \I^m(R) \arrow[r] & (\KM_m/2)(R) \arrow[r] & 0.
\end{tikzcd}
\]
Since the left vertical arrow is an isomorphism and $\eta$ is injective in the bottom row, it is injective in the top row as well.  The five lemma now shows that the middle vertical arrow is an isomorphism.

It remains to remove the reduction modulo two.  As $2\eta=0$, multiplication by $\eta$ on the presented ring factors through its quotient by $2$, and we have an exact sequence
\[
 K_{m+1}^{\mathrm{MW},\mathrm{pre}}(R)/2\longxrightarrow{\eta}K_m^{\mathrm{MW},\mathrm{pre}}(R)
 \longrightarrow K_m^{\mathrm M}(R)\longrightarrow0.
\]
It maps to the sequence \eqref{eq:char-two-mw-sheaves} evaluated at $R$.  The maps on the outer terms are isomorphisms, by the preceding paragraph and Proposition~\ref{prop:kerz-comparison}.  The same argument as above therefore shows that $K_m^{\mathrm{MW},\mathrm{pre}}(R)\to\KMW_m(R)$ is an isomorphism for every $m\geq1$.
\end{proof}

\section{The case of characteristic three}\label{sec:characteristic-three}
To complete the proof of the Nisnevich presentation, it remains to establish Gersten injectivity for odd $n\geq3$ in characteristic three.  The argument of Section~\ref{sec:formal-completeness} used invertibility of $3$ in the proof of Proposition~\ref{prop:formal-henselian-odd}.  There we used Hensel's lemma to extract cube roots of principal units and thereby identified the third lower central subgroup over a henselian local ring with infinite residue field with its counterpart over the residue field.  In characteristic three this argument fails, and not merely for technical reasons: there are logarithmic symbols that reduce to zero over the residue field but are nonzero over the fraction field (see Remark~\ref{rem:characteristic-three-rigidity}).  This is an instance of a familiar phenomenon: rigidity for mod-$p$ symbols requires $p$ to be invertible, and at the residue characteristic, symbols of principal units are instead described by differential forms on the residue field, as in Bloch and Kato's analysis of the norm residue symbol \cite{BK86}.  We follow the same route and detect $\Gamma_3P_n$ through differential forms.

For every field $F$ of characteristic three and every odd $n\geq3$, we first show that the triple commutator gives an isomorphism $K_{3n}^{\mathrm M}(F)/3\cong\Gamma_3P_n(F)$ (Proposition~\ref{prop:char-three-triple-isomorphism}).  Proposition~\ref{prop:characteristic-three-local-kernel} applies this calculation to henselian local rings with infinite residue field.  We treat finite residue fields at the end of this section, where we complete the proof of Theorem~\ref{thm:formal-completeness}.  As a consequence, over a perfect field of characteristic three, $\Gamma_3\FA(n)\cong\KM_{3n}/3$; in all other characteristics, this identification is instead proved by realization (see Theorem~\ref{thm:triple-isomorphism}).  This sheaf is nonzero, so $\FA(n)$ has nilpotence class exactly three; on the other hand, the sections of $\Gamma_3\FA(n)$ vanish on every smooth scheme of dimension less than $3n$ (see Corollary~\ref{cor:characteristic-three-dimension}).  In other words, the third term of the lower central series cannot be seen on smooth schemes of small dimension.

The reader interested only in characteristics other than three may skip this section.  Recall that for a field $F$ and odd $n\geq3$ the triple commutator induces an epimorphism
\[
 K_{3n}^{\mathrm{MW}}(F)/3\longtwoheadrightarrow\Gamma_3P_n(F).
\]
Indeed, Theorem~\ref{prop:formal-field-consequences} gives the epimorphism from Milnor--Witt $K$-theory since $\Gamma_4P_n(F)=1$, and Step~2 of its proof shows that $\Gamma_3P_n(F)$ is killed by three.  We begin by observing that in characteristic three Milnor--Witt and Milnor $K$-theory agree modulo three.

\begin{lemma}\label{lem:char-three-milnor-comparison}
If $R$ is either a field of characteristic three or the henselization of a local ring with infinite residue field on a smooth scheme over a perfect field of characteristic three, then for $m\geq1$ the natural map
\[
 K_m^{\mathrm{MW}}(R)/3\longxrightarrow{\ \sim\ }K_m^{\mathrm M}(R)/3
\]
is an isomorphism.
\end{lemma}
\begin{proof}
The Milnor--Witt pullback square of \cite[Theorem 5.4]{GSZ16} identifies the kernel of $K_m^{\mathrm{MW}}(R)\to K_m^{\mathrm M}(R)$ with $I^{m+1}(R)$.  The form $\langle1,1,1,1\rangle$ is hyperbolic over $\mathbb F_3$, so $4W(R)=0$.  Multiplication by three is therefore an automorphism of $I^{m+1}(R)$, and the assertion follows by reducing modulo three.
\end{proof}

\subsubsection*{The cubic construction}
Suppose $F$ has characteristic three and $n\geq3$ is odd.  By Lemma~\ref{lem:char-three-milnor-comparison} and the Bloch--Gabber--Kato theorem \cite[Theorem~2.1]{BK86},\footnote{Tate asked whether, for a field $F$ and an integer $\ell$ invertible in $F$, the Galois symbol $K_2(F)/\ell\to H^2(F,\mu_\ell^{\otimes2})$ is an isomorphism, and he verified this for global fields \cite{Tat76}.  Bloch's note \cite{Blo74} on function fields of varieties sketched relations between Tate's question and the geometry of algebraic cycles.  These ideas led Bloch to a $K$-theoretic proof of Roitman's theorem \cite{Roi80} that for a smooth projective variety over an algebraically closed field the Albanese map induces an isomorphism on prime-to-characteristic torsion from the Chow group of zero-cycles of degree zero to the group of points of the Albanese variety.  Bloch reduces injectivity to the case of surfaces \cite[Theorem~4.2, especially p.~121]{Blo79}.  See also \cite[Lecture~5]{Blo80}.  At the characteristic, Galois cohomology with $\Z/p$-coefficients gives way to logarithmic differential forms.  In his class field theory for higher-dimensional local fields of characteristic $p$, Kato described $p$-torsion Galois cohomology by means of differential forms \cite{Kat80}, and in a paper from the 1980 Oberwolfach conference on algebraic $K$-theory he proved the surjectivity of the differential symbol onto logarithmic forms for every field of characteristic $p$ \cite[\S1]{Kat82b}.  In the same paper he remarks that bijectivity in degree one goes back to Cartier \cite[Ch.~II, \S6]{Cart58}, and that he had recently proved bijectivity in every degree in characteristic two, a fact ``related to the theory of symmetric bilinear forms in characteristic 2'' \cite[Remark~2]{Kat82b} (see the footnote in Section~\ref{sec:characteristic-two}).  In general, Bloch and Kato \cite[Theorem~2.1]{BK86} prove injectivity by the method of Bloch's work on torsion cycles \cite{Blo81} and record that Gabber proved the result independently.  How far the use of differential forms in characteristic $p$ was by then simply in the air, from Artin--Schreier theory and Cartier's work through Monsky--Washnitzer and crystalline cohomology to the de Rham--Witt complex of Bloch and Illusie, seems to warrant further historical study.  Thus the analogue of the norm residue isomorphism at the characteristic was available in all degrees a decade before the work of Voevodsky and Rost.  This is why the argument of this section needs only \cite{BK86}, while Section~\ref{sec:third-term} needs the full norm residue theorem.} the differential symbol
\begin{equation}\label{eq:char-three-differential-symbol}
\begin{aligned}
 \{u_1,\ldots,u_{3n}\}&\longmapsto d\log u_1\wedge\cdots\wedge d\log u_{3n}\\
 d\log\colon K_{3n}^{\mathrm M}(F)/3&\lhook\joinrel\longrightarrow\Omega^{3n}_{F/\mathbb F_3},
\end{aligned}
\end{equation}
already detects the whole source of the triple-commutator epimorphism.  Thus we need only realize the exterior product of three logarithmic $n$-forms, up to sign, by taking a triple commutator.

We first describe a universal group by generators and relations and then determine its lower central series by constructing an explicit group in which to evaluate the symbols.  We work with an arbitrary $F$-vector space $V$ in place of $\Omega^1_{F/\mathbb F_3}$, and among groups in which every element has cube one.  Every such group is nilpotent of class at most three, and its triple commutator is alternating in its three arguments.\footnote{The free Burnside group of exponent three on a set is the quotient of the free group on that set by the normal subgroup generated by the cubes of all its elements.  The nilpotence bound and the alternation of the triple commutator go back to Levi and van der Waerden \cite{LvW33}.  We recall the argument.  In such a group $(xy)^3=1$ gives $xyx=y^{-1}x^{-1}y^{-1}$, whence $x(yxy^{-1})=y^{-1}x^{-1}y=(yxy^{-1})x$.  Thus the normal closure of each element is abelian.  In particular a subgroup on $d$ generators is nilpotent of class at most $d$, since it is a product of $d$ abelian normal subgroups and an iterated commutator of these subgroups is trivial as soon as one occurs twice.  Now $[x,[x,y]]=1$ since $[x,y]$ belongs to the normal closure of $x$.  In the associated graded Lie ring this gives $[x,[x,z]]=0$ for $x$ of degree one and $z$ of any degree.  Polarizing in $x$ shows that the right-nested brackets of three and four elements of degree one are alternating.  By the Jacobi identity, $[[x,y],[z,w]]=2[x,[y,[z,w]]]$.  Interchanging the pairs $(x,y)$ and $(z,w)$ negates the left hand side and fixes the right hand side.  It follows that four times each such bracket is zero.  Since the fourth graded piece is killed by three and generated by these brackets, it vanishes.  For each finitely generated subgroup $H$ we thus have $\Gamma_4H=\Gamma_5H$, so all subsequent terms coincide with $\Gamma_4H$.  As we have already seen that $H$ is nilpotent, $\Gamma_4H=1$.  This gives the asserted bound for the whole group, and the alternation in degree three is therefore an identity in the group itself.}

Our model for the universal group is built from exterior powers of $V$.  We write exterior products by juxtaposition.  Consider first the following multiplication on $\bigwedge^n V\times\bigwedge^{2n}V\times\bigwedge^{3n}V$.
\[
 (a,u,x)(b,v,y)=(a+b,u+v+ab,x+y+av).
\]
We would like the term $av$ to account for the triple commutator.  This term, however, introduces a failure of associativity measured by the exterior triple product $abc$ of the first coordinates $a,b,c$ of three elements.  We therefore seek a symmetric correction $f(a,b)$, so as to leave the commutator unchanged, whose coboundary is $abc$.  It is here that we use the assumption that the characteristic is three.  Choose an ordered basis of $V$ and order the basis $e_I$ of $\bigwedge^n V$ by comparing the largest index at which two subsets differ, placing the subset containing that index last.  For $a=\sum_Ia_Ie_I$ and $b=\sum_Ib_Ie_I$, define
\begin{equation}\label{eq:cubic-factor}
\begin{aligned}
 (a,b)&\longmapsto\sum_{I<J<K}(a_I-b_I)(a_Jb_K-a_Kb_J)e_Ie_Je_K\\
 f\colon\bigwedge\nolimits^n V\times\bigwedge\nolimits^n V&\longrightarrow\bigwedge\nolimits^{3n}V.
\end{aligned}
\end{equation}
Terms with intersecting index sets are zero.\footnote{The polynomial $(a_I-b_I)(a_Jb_K-a_Kb_J)$ occurring in \eqref{eq:cubic-factor} also appears, up to a cyclic permutation of the coordinates, in Zassenhaus's example of a finite, commutative, nonassociative ``quasigroup'' with $81$ elements \cite[\S4, (20)]{Bol37}.  Bol's quasigroups, a term he adopted from Moufang, are what are now called Moufang loops.  The multiplicative structure of an alternative division ring gives such a loop, but nonassociative alternative division rings are necessarily infinite, and Zassenhaus's example was offered as a finite, and even commutative, alternative \cite[pp.~416--417]{Bol37}.  There too the associator is a determinant, that is, an exterior triple product \cite[(21)]{Bol37}, and Zassenhaus remarked that the construction can be carried out over any associative ring of characteristic three \cite[p.~427, footnote~11]{Bol37}.  Commutative Moufang loops of exponent three also arise in Manin's study of cubic hypersurfaces: classes of points modulo an admissible equivalence form such a loop \cite[Chapters~I--II]{Man86}.  Whether such a loop can fail to be associative was settled only recently, by Kanevsky, for a cubic surface over $\mathbb{Q}_3(\theta)$ with $\theta$ a primitive cube root of unity \cite{Kan23}.  Here three intervenes as the residue characteristic.  In our case, characteristic three appears exceptional only from the vantage point of an argument that is uniform elsewhere.  Within characteristic three, the construction is systematic.}  We use this correction in the multiplication
\begin{equation}\label{eq:cubic-group}
 (a,u,x)(b,v,y)=(a+b,u+v+ab,x+y+av+f(a,b))
\end{equation}
on the target of the following symbol map
\begin{equation}\label{eq:exterior-symbol}
\begin{aligned}
 (v_1,\ldots,v_n)&\longmapsto(v_1\cdots v_n,0,0)\\
 \upsilon\colon V^{\times n}&\longrightarrow\bigwedge\nolimits^n V\times\bigwedge\nolimits^{2n}V\times\bigwedge\nolimits^{3n}V.
\end{aligned}
\end{equation}

\begin{lemma}\label{lem:cubic-factor}
If $F$ is a field of characteristic three, $V$ is an $F$-vector space and $n\geq3$ is odd, then among groups in which every element has cube $1$ there is a universal group $G$ equipped with a map $\upsilon\colon V^{\times n}\to G$ satisfying the following conditions.
\begin{enumerate}[label=(\arabic*),noitemsep,topsep=1pt]
\item $\upsilon$ takes addition in each argument to multiplication and is trivial if two arguments coincide.
\item Multiplication of one argument by a scalar in $F$ may be transferred to any other argument.
\item Two symbols commute if they have an argument in common.
\end{enumerate}
In other words, any such map to another group of exponent dividing three factors uniquely through $\upsilon$ by a group homomorphism.  There are natural identifications
\[
 G/\Gamma_2G\cong\bigwedge^n V,\qquad
 \Gamma_2G/\Gamma_3G\cong\bigwedge^{2n}V,\qquad
 \Gamma_3G\cong\bigwedge^{3n}V
\]
under which a symbol gives the exterior product of its entries and a commutator or triple commutator of symbols gives twice the exterior product of their entries in the indicated order.

Moreover, \eqref{eq:cubic-group} is a group law, and $G$ may be identified with the resulting group, with universal symbol \eqref{eq:exterior-symbol}.  In these coordinates
\begin{equation}\label{eq:cubic-commutator}
 [(a,u,x),(b,v,y)]=(0,2ab,av-bu).
\end{equation}
Finally, $f(a,b)=0$ if $ab=0$ and each of $a,b,a+b$ is divisible in the exterior algebra by a product of two vectors.  The two vectors may differ for these three elements.
\end{lemma}
\begin{proof}
\emph{Step 1: upper bounds.}  Form $G$ by taking the free Burnside group of exponent three on $V^{\times n}$ and imposing the three families of relations in the statement.  This gives the universal property.  We first use the relations to bound the successive quotients of the lower central series and then use the explicit multiplication to show that these bounds are attained.

For $r=1,2,3$, take $r$ successive blocks of $n$ vectors and form the right-nested commutator of the corresponding symbols, taking just the symbol for $r=1$.  Its class in $\operatorname{gr}_rG$ is additive in all $rn$ entries by (1) and the commutator identities \eqref{eq:commutator-identities}.  It vanishes if two entries in a single block coincide.  If the equal entries lie in different blocks, we may bring these two blocks into the innermost commutator by the alternation of triple commutators recalled above and then apply (3).  Thus the map is alternating in all $rn$ entries.  By permuting entries we may likewise transfer a scalar between any two positions using (2), since $n\geq2$.  These are precisely the relations needed to factor through the additive group of the exterior power over $F$.  Since the symbols generate $G$, we obtain surjections
\[
 \bigwedge^{rn}_F V\longrightarrow\operatorname{gr}_rG,\qquad 1\leq r\leq3.
\]

\emph{Step 2: the group law.}  We next verify the group law \eqref{eq:cubic-group} directly on the product of the three exterior powers.  All expressions have finite support, so an infinite-dimensional $V$ causes no difficulty.  Multiplying three elements with first coordinates $a,b,c$ in the two possible ways and comparing the last coordinates, we see that associativity amounts to the identity
\begin{equation}\label{eq:cubic-cocycle}
 f(a,b)+f(a+b,c)-f(b,c)-f(a,b+c)=abc.
\end{equation}
For $I<J<K$, put $\ell(a)=a_I$ and $B(a,b)=a_Jb_K-a_Kb_J$.  The factor $(\ell(a)-\ell(b))B(a,b)$ in \eqref{eq:cubic-factor} contributes
\[
 \ell(a)B(b,c)-2\ell(b)B(c,a)+\ell(c)B(a,b)
\]
as the scalar multiplying $e_Ie_Je_K$ on the left.  Since $-2=1$, this is the expansion along the first column of the determinant with rows $(a_I,a_J,a_K)$, $(b_I,b_J,b_K)$ and $(c_I,c_J,c_K)$.  As $n$ is odd, summing these determinants times $e_Ie_Je_K$ gives $abc$.

The identity is $(0,0,0)$ and the inverse of $(a,u,x)$ is $(-a,-u,-x+au)$. Directly from the formula,
\[
 f(a,b)=f(b,a),\qquad f(a,-a)=0,\qquad
 f(a+b,-a)=-f(a,b).
\]
These identities give \eqref{eq:cubic-commutator} and hence
\[
 [(a,0,0),[(b,0,0),(c,0,0)]]=(0,0,2abc).
\]
Moreover, $a^2=0$ since $n$ is odd, and $f(a,a)=f(2a,a)=0$.  Thus the cube of $(a,u,x)$ is $(0,0,3x+3au)=(0,0,0)$.

\emph{Step 3: vanishing of $f$.}  To verify additivity of the proposed symbol we will need the vanishing assertion about $f$.  For $a\in\bigwedge^n V$ set
\[
 \mathcal D(a)=\sum_{I<J}a_Ia_Je_Ie_J,\qquad
 \mathcal B(a,b)=\sum_{I<J}a_Ib_Je_Ie_J.
\]
If $a$ is divisible by two vectors, then $\mathcal D(a)=0$. To check a coefficient, let $j$ be its largest basis index and write the restriction of $a$ to indices at most $j$ as $a_0+a_1e_j$. The corresponding coefficient of $\mathcal D(a)$ is the coefficient of $a_0a_1e_j$: the block containing $j$ is always the larger block. Write $a=st\alpha$. Then $a_0$ is divisible by the restrictions $s_0,t_0$, while every term of $a_1$ is divisible by at least one of $s_0,t_0$. Consequently $a_0a_1=0$.

Suppose now that $ab=0$ and that each of $a,b,a+b$ is divisible by a product of two vectors.  Apply this observation to all three forms. The identities
\[
 \mathcal D(a+b)-\mathcal D(a)-\mathcal D(b)=\mathcal B(a,b)+\mathcal B(b,a),\qquad
 ab=\mathcal B(a,b)-\mathcal B(b,a)
\]
give $\mathcal B(a,b)=\mathcal B(b,a)=0$, since two is invertible. The same holds after restriction to any initial segment of the ordered basis of $V$. Now consider a coefficient of $f(a,b)$ with largest index $j$, and write $a=a_0+a_1e_j$, $b=b_0+b_1e_j$ after restriction. The block containing $j$ is $K$ in \eqref{eq:cubic-factor}. Its contribution is the corresponding coefficient of
\[
 \bigl(\mathcal D(a_0)b_1-\mathcal B(a_0,b_0)a_1
       -\mathcal B(b_0,a_0)b_1+\mathcal D(b_0)a_1\bigr)e_j,
\]
which is zero by the preceding calculation.

\emph{Step 4: the symbol.}  We can now check the relations for \eqref{eq:exterior-symbol}.  For additivity, the two exterior products share $n-1\geq2$ vectors, so their product and their $f$-term vanish by the preceding calculation.  Repeated entries and scalar transfer are immediate from the exterior product, and symbols with a common entry commute by \eqref{eq:cubic-commutator}.  We thus have a homomorphism from $G$ to the group just constructed.

\emph{Step 5: comparison.}  In the latter group the commutator subgroup is the product of the last two factors and the third lower central subgroup is the last factor.  Indeed, the commutator formula gives the inclusions in one direction, and the commutators and triple commutators of symbols give all decomposable elements of the respective factors, since $2$ is invertible.  The image thus contains the last two factors and surjects onto the first, so the homomorphism is surjective.

Composing the three surjections above with the induced maps on graded pieces and projecting onto the corresponding factors gives multiplication by $1,2,2$, respectively.  Since these composites are isomorphisms and the first maps are surjective, both maps in each composite are isomorphisms.  The kernel of the homomorphism is therefore contained successively in $\Gamma_2G$, $\Gamma_3G$ and $\Gamma_4G=1$.  The descriptions on symbols and brackets show that the resulting identifications of the graded pieces are independent of the basis and natural in $V$.
\end{proof}

It remains to see what becomes of the two-variable relations of Definition~\ref{def:intro-presentation} under logarithmic differentiation.  Since we have yet to identify $a_{\Nis}P_n$ with $\FA(n)$, we check these relations directly using the coordinates of Lemma~\ref{lem:cubic-factor}.

\begin{lemma}\label{lem:cubic-pointed-words}
If a finite word in the symbols \eqref{eq:exterior-symbol} and their inverses, whose arguments are fixed vectors plus integer multiples of two vectors $s,t$, has value the identity whenever $s=0$ or $t=0$, then its value has the form
\begin{equation}\label{eq:cubic-pointed-word}
 W(s,t)=(\lambda st,\mu st,\nu st),
\end{equation}
where $\lambda,\mu,\nu$ are fixed exterior forms of degrees $n-2,2n-2,3n-2$, respectively. Moreover, it is additive in $s$ and $t$, and all its values commute.
\end{lemma}
\begin{proof}
Expanding each symbol by additivity in its arguments, and discarding the symbols in which $s$ or $t$ occurs twice, which are trivial, we obtain a product of symbols each of which involves neither variable, only $s$, only $t$, or both.  We again use Hall's collecting process (see Section~\ref{sec:specialization-affine-line}), this time grouping the factors according to the variables they involve.  Since the group has class at most three, the additional factors are commutators of two symbols or triple commutators; no longer brackets occur. Their formulas are
\[
 [\upsilon(\mathbf v),\upsilon(\mathbf w)]=(0,2\alpha\beta,0),
 \qquad
 [\upsilon(\mathbf v),[\upsilon(\mathbf w),\upsilon(\mathbf z)]]
                  =(0,0,2\alpha\beta\gamma),
\]
where $\alpha,\beta,\gamma$ are the corresponding exterior products. Such a bracket vanishes if $s$ or $t$ occurs twice, so a bracket introduced by collection involves exactly the variables present in its factors, and collection gives a product
\[
 W_\varnothing\,W_s(s)\,W_t(t)\,W_{s,t}(s,t).
\]
The last factor is a product of symbols and brackets in which each variable occurs exactly once. A symbol of this kind has first coordinate $\lambda_i st$ and other coordinates zero; a commutator has only second coordinate $\mu_i st$, and a triple commutator has only third coordinate $\nu_i st$. Their products have the form \eqref{eq:cubic-pointed-word}: cross products repeat $s,t$, and $f$ vanishes because its arguments and their sum share these two vectors. Evaluating successively at $(0,0)$, $(s,0)$ and $(0,t)$, we see that the first three factors are the identity, which gives \eqref{eq:cubic-pointed-word}.

For additivity in $s$, the first coordinates to be multiplied are $\lambda st$ and $\lambda s't$.  Their product is zero, and each of them, as well as their sum, is divisible by two vectors, so their $f$-term vanishes; the other cross product repeats $t$, and additivity follows from \eqref{eq:cubic-group}.  The argument in $t$ is identical.  Finally, we compute the commutator of two values using \eqref{eq:cubic-commutator}.  Its second coordinate is zero because $\lambda^2=0$, as $\lambda$ has odd degree, and its third coordinate is
\[
 (\lambda st)(\mu s't')-(\lambda s't')(\mu st)=0,
\]
as the two degree-two factors commute with $\lambda,\mu$ and with one another.  Hence the two values commute.
\end{proof}

\begin{proposition}\label{prop:char-three-triple-isomorphism}
For every field $F$ of characteristic three and every odd $n\geq3$, the triple-commutator epimorphism is an isomorphism
\[
 K_{3n}^{\mathrm M}(F)/3\longxrightarrow{\ \sim\ }\Gamma_3P_n(F).
\]
\end{proposition}
\begin{proof}
By Lemma~\ref{lem:char-three-milnor-comparison}, the triple-commutator epimorphism has source $K_{3n}^{\mathrm M}(F)/3$; denote it by $c_{n,F}$.  Choose an ordered basis of $V=\Omega^1_{F/\mathbb F_3}$ and use the group law of Lemma~\ref{lem:cubic-factor} on the product of exterior powers below.  We claim that the following rule defines a homomorphism.
\[
\begin{aligned}
 x(u_1,\ldots,u_n)&\longmapsto\upsilon(d\log u_1,\ldots,d\log u_n)\\
 P_n(F)&\longrightarrow\Omega^n_{F/\mathbb F_3}\times\Omega^{2n}_{F/\mathbb F_3}\times\Omega^{3n}_{F/\mathbb F_3}.
\end{aligned}
\]
We again use Proposition~\ref{prop:short-presentation}.  For a pointed word $W(a,b)$, logarithmic differentiation sends each entry $ca^eb^f$ to $d\log c+es+ft$, where $s=d\log a$ and $t=d\log b$.  The cancellations at $a=1$ and $b=1$ give the cancellations at $s=0$ and $t=0$ required in Lemma~\ref{lem:cubic-pointed-words}.  Thus $W(a,b)=(\lambda st,\mu st,\nu st)$, and these values commute.  The Steinberg relation follows from $d\log(1-a)=-a(1-a)^{-1}d\log a$.  Since $ts=-st$, additivity in $s$ gives $W(b,a)=W(a,b)^{-1}$.  As $d\log(-1)=0$, this is precisely $W(-1,b)W(-a,b)^{-1}$.

The resulting homomorphism sends the triple commutator of three symbols to twice their combined logarithmic differential, so its composite with $c_{n,F}$, followed by projection onto the third factor, is
\[
 K_{3n}^{\mathrm M}(F)/3\longxrightarrow{\ 2\,d\log\ }
                       \Omega^{3n}_{F/\mathbb F_3}.
\]
This map is injective by \eqref{eq:char-three-differential-symbol}, so $c_{n,F}$ is injective as well; since it is surjective by construction, it is an isomorphism.
\end{proof}

\subsubsection*{Gersten injectivity}
We now apply the field calculation to Gersten injectivity.  Over a henselian local ring with infinite residue field, the argument of Proposition~\ref{prop:formal-henselian-odd} reduces the question to the third lower central subgroup, and injectivity of the logarithmic symbol over the fraction field then finishes the proof.

\begin{proposition}\label{prop:characteristic-three-local-kernel}
If $k$ is a perfect field of characteristic three, $n\geq3$ is odd, and $R=\mathcal O_{X,x}^h$ for a smooth integral $k$-scheme $X$ with $k(x)$ infinite, then, writing $F=\operatorname{Frac}R$, there are natural epimorphisms
\[
 c_{n,R}:K_{3n}^{\mathrm M}(R)/3\longtwoheadrightarrow\Gamma_3P_n(R),
 \qquad
 c_{n,F}:K_{3n}^{\mathrm M}(F)/3\longtwoheadrightarrow\Gamma_3P_n(F).
\]
Both epimorphisms are isomorphisms, and the natural maps
\[
 K_{3n}^{\mathrm M}(R)/3\longrightarrow K_{3n}^{\mathrm M}(F)/3,
 \qquad P_n(R)\longrightarrow P_n(F)
\]
are injective. If, moreover, $\dim X<3n$, then $\Gamma_3P_n(R)=1$.
\end{proposition}
\begin{proof}
We first show that the kernel of $P_n(R)\to P_n(F)$ lies in $\Gamma_3P_n(R)$, using Step 1 of the proof of Proposition~\ref{prop:formal-henselian-odd}, which does not require three to be invertible.  A generically trivial element has zero Milnor--Witt image and reduces to the identity over the residue field (see Lemma~\ref{lem:generic-relations-specialize}).  Through the central extension with cocycle $ab$ (see Lemma~\ref{lem:milnor-witt-central-extension}), the lift of its class to $K_{2n}^{\mathrm{MW}}(R)$ lies in the kernel of multiplication by $\mathfrak{h}$, so by Lemma~\ref{lem:hyperbolic-kernel-rigidity} it comes from the coefficient field, where its commutator class is zero.  Hence
\[
 \ker\bigl(P_n(R)\longrightarrow P_n(F)\bigr)\subset\Gamma_3P_n(R),
\]
and Lemma~\ref{lem:formal-local-presentation} shows that $\Gamma_3P_n(R)$ is central and killed by three.

Since Lemma~\ref{lem:char-three-milnor-comparison} identifies the Milnor--Witt sources modulo three with the Milnor groups, the triple-commutator epimorphisms give $c_{n,R}$ and $c_{n,F}$, which send a pure symbol with three consecutive $n$-tuples $\mathbf a,\mathbf b,\mathbf c$ to
\[
 [x(\mathbf a),[x(\mathbf b),x(\mathbf c)]].
\]

To prove that $c_{n,R}$ is injective, we compare with the fraction field.  The sheaf $\KM_{3n}/3$ is strictly $\A^1$-invariant, as one sees by applying \cite[Corollary 6.24]{Mor12} to the cokernel of multiplication by three, and since evaluation at an essentially smooth henselian local ring is exact, its value at $R$ is $K_{3n}^{\mathrm M}(R)/3$; here the local Milnor comparison follows by taking the quotient by $\eta$ in \cite[Theorem 6.3]{GSZ16}.  By generic injectivity, $K_{3n}^{\mathrm M}(R)/3$ therefore injects into $K_{3n}^{\mathrm M}(F)/3$, as asserted.  As $c_{n,F}$ is an isomorphism by Proposition~\ref{prop:char-three-triple-isomorphism}, naturality shows that $c_{n,R}$ is injective, hence an isomorphism, and that $\Gamma_3P_n(R)\to\Gamma_3P_n(F)$ is injective.  Together with the inclusion of the first paragraph, this proves that $P_n(R)\to P_n(F)$ is injective.

For the last assertion, recall that the differential symbol \eqref{eq:char-three-differential-symbol} is injective.  Since $F$ is separable algebraic over $k(X)$ and $k$ is perfect, $\dim_F\Omega^1_{F/\mathbb F_3}=\dim X$, so the target vanishes when $\dim X<3n$.  The injectivity just proved then gives $K_{3n}^{\mathrm M}(R)/3=0$, and hence $\Gamma_3P_n(R)=1$.
\end{proof}

\begin{remark}\label{rem:characteristic-three-rigidity}
Reduction of the source of $c_{n,R}$ to the residue field is not generally injective in characteristic three. Take $k$ infinite and perfect and $R=k[t_1,\ldots,t_{3n}]_{(t_1,\ldots,t_{3n})}^h$. The symbol
\[
 \{1+t_1,\ldots,1+t_{3n}\}\in K_{3n}^{\mathrm M}(R)/3
\]
reduces to zero, but its differential symbol is $dt_1\wedge\cdots\wedge dt_{3n}/\prod_i(1+t_i)$, which is nonzero in the fraction field. The third lower central subgroup therefore cannot be controlled by residue-field rigidity in this characteristic. The exterior-algebra construction above instead detects it by the differential symbol.
\end{remark}

\subsubsection*{The comparison isomorphism in characteristic three}
\begin{proof}[Completion of the proof of Theorem~\ref{thm:formal-completeness}]
Let $k$ be perfect of characteristic three.  It remains to prove Gersten injectivity for odd $n\geq3$.  Proposition~\ref{prop:characteristic-three-local-kernel} treats the case of an infinite residue field.

For the remaining case of a finite residue field, let $R$ be a henselian smooth local ring and let $g\in P_n(R)$ become trivial over $F=\operatorname{Frac}R$.  By the comparison in degree $n$ of Step~3 of the proof of Proposition~\ref{prop:formal-finite-residue}, the image of $g$ in the abelianization is trivial.  Lift the class of $g$ in $\Gamma_2P_n(R)/\Gamma_3P_n(R)$ to $\alpha\in K_{2n}^{\mathrm{MW},\mathrm{pre}}(R)$.  Since the homomorphism to the central extension of Lemma~\ref{lem:milnor-witt-central-extension} kills $\Gamma_3P_n(R)$, the argument of Step~4 gives $\mathfrak h\alpha=0$ in $\KMW_{2n}(R)$.  As there, rigidity and the comparison in degree $2n$ give $\alpha=0$.  Thus $g\in\Gamma_3P_n(R)$.

The third lower central subgroup is an image of $K_{3n}^{\mathrm M}(R)/3$, which Theorem~\ref{thm:uniform-finite-milnor-comparison} and Proposition~\ref{prop:kerz-comparison}(3) identify with $(\KM_{3n}/3)(R)$ without a bound on the size of the residue field.  By generic injectivity, this group injects into $K_{3n}^{\mathrm M}(F)/3$, which is $\Gamma_3P_n(F)$ by Proposition~\ref{prop:char-three-triple-isomorphism}, and naturality gives $g=1$.

Hence $a_{\Nis}P_n$ is generically injective for every $n\geq2$.  For any finitely generated extension $E/k$, a section over $\A^1_E$ has constant leading term at every closed point by \eqref{eq:formal-dvr-image}, so its generic value is constant (see Theorem~\ref{thm:formal-field-affine-exactness}), and by generic injectivity the section itself is constant.  The two conditions of Lemma~\ref{lem:formal-local-tests} therefore hold, so $a_{\Nis}P_n$ is $\A^1$-invariant and hence isomorphic to $\FA(n)$ (see Proposition~\ref{prop:formal-comparison-criterion}), which completes the comparison in characteristic three.
\end{proof}

\subsubsection*{The third lower central subgroup}
Together with Propositions~\ref{prop:arbitrary-field} and~\ref{prop:low-degree-sheaf-comparison}, this completes the proof of Theorem~\ref{thm:intro-presentation}(1).  We can now read the calculation of Proposition~\ref{prop:char-three-triple-isomorphism} as a statement about $\FA(n)$ itself.

\begin{corollary}\label{cor:characteristic-three-dimension}
If $k$ is a perfect field of characteristic three and $n\geq3$ is odd, then the triple commutator induces isomorphisms
\[
 \KM_{3n}/3\longxrightarrow{\ \sim\ }\Gamma_3(a_{\Nis}P_n)
                   \longxrightarrow{\ \sim\ }\Gamma_3\FA(n)
\]
of strictly $\A^1$-invariant sheaves and a central extension
\[
 1\longrightarrow\KM_{3n}/3\longrightarrow\FA(n)
   \longrightarrow \FA(n)/\Gamma_3\FA(n)\longrightarrow1.
\]
The third lower central subgroup has trivial sections on every smooth $k$-scheme of dimension less than $3n$, but is nonzero. Thus $\FA(n)$ has nilpotence class exactly three.
\end{corollary}
\begin{proof}
By Theorem~\ref{thm:formal-completeness}, $a_{\Nis}P_n\cong\FA(n)$.  The triple-commutator epimorphism of Theorem~\ref{thm:comparison} onto $\Gamma_3\FA(n)$ factors through $\KM_{3n}/3$, since reduction modulo three identifies Milnor--Witt and Milnor $K$-theory in characteristic three (see Lemma~\ref{lem:char-three-milnor-comparison}).  Its source and target are strictly invariant, so by generic injectivity it suffices to check injectivity on fields, where it is the isomorphism of Proposition~\ref{prop:char-three-triple-isomorphism}.  Centrality follows from $\Gamma_4\FA(n)=1$.

For the dimension assertion, we may pass to the function field $F$ of each irreducible component.  Since $k$ is perfect, $\dim_F\Omega^1_{F/\mathbb F_3}=\operatorname{trdeg}_k F$, so injectivity of the differential symbol \eqref{eq:char-three-differential-symbol} shows that the sheaf has trivial sections in dimensions less than $3n$.  On the other hand, the symbol $\{t_1,\ldots,t_{3n}\}$ over $k(t_1,\ldots,t_{3n})$ has nonzero logarithmic differential, so the sheaf is nonzero.
\end{proof}

\section{The commutator subgroup-sheaf}
\label{sec:kernel}
Having established the Nisnevich presentations of Theorems~\ref{thm:intro-presentation}(1) and~\ref{thm:intro-characteristic-two}(1), we turn to the structure of $\FA(n)$.  We study the commutator subgroup-sheaf $\Gamma_2\FA(n)$, which is the kernel of the Hurewicz map $h:\FA(n)\to\KMW_n$, together with its filtration by the lower central series.  We fix $n\geq2$.  By Proposition~\ref{prop:arbitrary-field} it suffices to prove the following theorem over a perfect field, and we assume that $k$ is perfect in proving the results below from which we assemble it.  We use Theorem~\ref{thm:comparison} in characteristic different from two and Theorem~\ref{thm:char-two-strong-comparison} in characteristic two.

The Hurewicz map identifies the first graded piece with $\KMW_n$.  We ask to what extent the higher graded pieces are the Lie powers of $\KMW_n$.  The only possible discrepancy occurs in degree two, where the five-term exact sequence in $\aone$-homology describes the kernel of the comparison.

\begin{theorem}[The commutator subgroup-sheaf; cf.\ Theorems~\ref{thm:intro-central-series-even}(3) and~\ref{thm:intro-central-series-odd}(1), (4)]\label{thm:commutator-subgroup}
If $k$ is a field and $n\geq2$, then the following hold.
\begin{enumerate}
\item The commutator subgroup-sheaf $\Gamma_2\FA(n)$, which is the kernel of the Hurewicz map, is abelian and strictly $\aone$-invariant.  If $n$ is even, it is central and killed by $2$.  If $n$ is odd, then $\Gamma_3\FA(n)$ is central and killed by $3$, and both $\Gamma_3\FA(n)$ and $\Gamma_2\FA(n)/\Gamma_3\FA(n)$ are strictly $\aone$-invariant.
\item There is an exact sequence
\[
 \widetilde{\mathbf H}_1^{\aone}(\Gm[\wedge n])
 \longrightarrow\LieA_2(\KMW_n)
 \longrightarrow\operatorname{gr}_2\FA(n)
 \longrightarrow0.
\]
The first map is induced, after suspension, by the map $\Sigma\Gm[\wedge n]\to B\KMW_n$ classifying $h$.  Its image is killed by two.  The second map is the comparison \eqref{eq:intro-lie-comparison}.
\item If $n$ is odd, the comparison in degree two fits into a sequence of epimorphisms
\[
 \LieA_2(\KMW_n)\longtwoheadrightarrow\operatorname{gr}_2\FA(n)
 \overset{\kappa_n}{\longtwoheadrightarrow}\mathfrak h\KMW_{2n}\cong2\KM_{2n}.
\]
The composite sends $a\wedge b$ to $\mathfrak h ab$.  Its kernel is killed by two, so both maps become isomorphisms after inverting two.

The right-nested commutator of three universal symbols induces an isomorphism $\KM_{3n}/3\cong\Gamma_3\FA(n)$.  The Whitehead square gives a canonical splitting
\[
 \Gamma_2\FA(n)\cong\KM_{3n}/3\oplus\operatorname{gr}_2\FA(n).
\]
\end{enumerate}
\end{theorem}

We first compute the Lie powers in degrees at least three.  Only the third Lie power for odd $n$ can be nonzero.  In degree two we use the fact that symbols with the same last $n-2$ entries commute.  We then ask which further relations are imposed by the first map in (2).  For $n=2$ the entire Lie square maps to zero.  For $n\geq3$ we will see that the common entries already account for the entire image of the first map (see Theorem~\ref{thm:second-quotient}).  In characteristic two and for $n\geq3$ the comparison itself is an isomorphism (see Corollary~\ref{cor:char-two-magnus-witt}).

\subsubsection*{The central filtration of the kernel}
We begin by recording what the identification of the presented sheaf already gives about the commutator subgroup-sheaf and its filtration.

\begin{lemma}\label{lem:central-filtration}
If $k$ is a perfect field and $n\geq2$, then $\Gamma_2\FA(n)$ is abelian and strictly $\aone$-invariant.  If $n$ is even, then $\Gamma_3\FA(n)=1$, the subgroup $\Gamma_2\FA(n)$ is central and killed by two, and the commutator of two universal symbols induces an epimorphism
\[
 \KMW_{2n}/2\longtwoheadrightarrow \Gamma_2\FA(n).
\]
If $n$ is odd, then $\Gamma_4\FA(n)=1$, the subgroup $\Gamma_3\FA(n)$ is central and killed by three, and the commutators of universal symbols induce epimorphisms
\begin{equation}\label{eq:kernel-quotients}
 \begin{gathered}
 \KMW_{3n}/3\longtwoheadrightarrow\Gamma_3\FA(n),\\
 \KMW_{2n}\longtwoheadrightarrow\Gamma_2\FA(n)/\Gamma_3\FA(n).
 \end{gathered}
\end{equation}
\end{lemma}
\begin{proof}
Theorems~\ref{thm:comparison} and~\ref{thm:char-two-strong-comparison} identify the abelianization with $\KMW_n$, show that $\Gamma_2\FA(n)$ is abelian and strictly invariant, establish strict invariance of the lower central quotients and the nilpotence bounds, and show that iterated commutators of universal symbols induce epimorphisms $\KMW_{rn}\twoheadrightarrow\operatorname{gr}_r\FA(n)$.  For even $n$, exchanging the two blocks of $n$ entries preserves their product in Milnor--Witt $K$-theory and negates the commutator, so $\Gamma_2\FA(n)=\operatorname{gr}_2\FA(n)$ is killed by two; it is central since $\Gamma_3\FA(n)=1$.  For odd $n$, cyclically permuting three blocks preserves their product in Milnor--Witt $K$-theory, so the three terms of the Jacobi identity agree, and $\Gamma_3\FA(n)=\operatorname{gr}_3\FA(n)$ is killed by three; it is central since $\Gamma_4\FA(n)=1$.
\end{proof}

\subsubsection*{Lie powers of Milnor--Witt $K$-theory}
We now compute the Lie powers occurring in Theorems~\ref{thm:intro-central-series-even} and~\ref{thm:intro-central-series-odd}.  Writing $\mathcal L_r(\mathbf{A})$ for the ordinary Lie power sheaf, we have
\[
 \LieA_r(\mathbf{A})=H_0\bigl(L_{\aone}^{\mathrm{ab}}(\mathcal L_r(\mathbf{A})[0])\bigr).
\]
Over a perfect field this description follows from stable $\aone$-connectivity \cite[Theorem~6.22 and Definition~6.29]{Mor12}.  For $\mathbf{A}=\KMW_n$ it holds over any field by Proposition~\ref{prop:arbitrary-field}.

Recall that $\mathcal L_r(\mathbf{A})$ is generated by the right-nested brackets of length $r$, since Jacobi allows us to express an arbitrary bracket as a sum of such brackets.  Thus a homomorphism out of $\LieA_r(\mathbf{A})$ to a strictly $\aone$-invariant sheaf amounts to a multilinear operation on $\mathbf{A}$ for each bracketing, subject to alternation and Jacobi in the free Lie ring.  In particular, in degree three the presentation
\[
 \textstyle\bigwedge^3 A\longrightarrow A\otimes\bigwedge^2 A
 \longrightarrow\mathcal L_3(A)\longrightarrow0
\]
for abelian groups sends $x\wedge y\wedge z$ to the cyclic sum of $x\otimes(y\wedge z)$, and $x\otimes(y\wedge z)$ to $[x,[y,z]]$ \cite[(7-4) and Remark~7.1(i)]{BM11}.  The same presentation holds for ordinary sheaves, as one checks over henselian local rings.  We can now compute the Lie powers of Milnor--Witt $K$-theory in degrees at least three, and with them the triple commutator.

\begin{proposition}[cf.\ Theorems~\ref{thm:intro-central-series-even}(2) and~\ref{thm:intro-central-series-odd}(2), (3)]\label{cor:triple-milnor-factorization}
Over an arbitrary field and for odd $n\geq3$, the triple-commutator epimorphism factors as
\[
 \KMW_{3n}/3\longtwoheadrightarrow\KM_{3n}/3
 \longtwoheadrightarrow\Gamma_3\FA(n).
\]
For $n\geq2$ and $r\geq3$ we have
\[
 \LieA_r(\KMW_n)\cong
 \begin{cases}
 \KM_{3n}/3 & r=3\text{ and }n\text{ odd},\\
 0 & \text{otherwise}.
 \end{cases}
\]
In the first case the isomorphism sends $[x,[y,z]]$ to $\bar x\,\bar y\,\bar z$, where bars denote projection to Milnor $K$-theory modulo three.
\end{proposition}
\begin{proof}
By Proposition~\ref{prop:arbitrary-field} we may work over a perfect field.  We proceed in four steps: we show that multilinear maps out of $\KMW_n$ factor through products, and then treat even $n$, odd $n$ with $r\geq4$, and finally $r=3$ with $n$ odd.

\emph{Step 1: multilinear maps.}  For $r\geq2$, any multilinear map $T_r$ from $(\KMW_n)^r$ to a strictly $\aone$-invariant sheaf $\mathbf{M}$ has the form
\[
 T_r(x_1,\ldots,x_r)=w(x_1\cdots x_r)
\]
for a unique homomorphism $w:\KMW_{rn}\to \mathbf{M}$.  Indeed, evaluation on $r$ pure symbols gives a pointed map $\Gm[\wedge(rn)]\to \mathbf{M}$.  By \cite[Theorem~3.37]{Mor12}, which applies also in characteristic two, this map determines $w$.  The formula holds on all sections over fields by multilinearity, since pure symbols generate.  It therefore holds on smooth schemes by generic injectivity of $\mathbf{M}$.

\emph{Step 2: even $n$.}  Now take $T_r$ to be the value of a homomorphism $\LieA_r(\KMW_n)\to \mathbf{M}$ on a right-nested bracket of length $r\geq3$.  Cyclically permuting the last three blocks leaves their product unchanged, so Jacobi gives $3w=0$.  Interchanging the last two blocks multiplies the product by $\epsilon^{n^2}$ and negates the bracket.  Since products generate, $w$ kills $(1+\epsilon^{n^2})\KMW_{rn}$.  For even $n$ we deduce that $2w=0$ and thus $w=0$.

\emph{Step 3: odd $n$ and $r\geq4$.}  For odd $n$ every transposition of blocks therefore negates $T_r$.  If $r\geq4$, keep the first $r-4$ entries fixed and apply the following calculation to the last four entries.  Jacobi gives
\[
 [[a,b],[c,d]]=[a,[b,[c,d]]]-[b,[a,[c,d]]].
\]
The image of the right side, with the fixed outer brackets understood, is twice the corresponding value of $T_r$.  Exchanging the pairs $(a,b)$ and $(c,d)$ preserves this value, since the permutation is even, and negates the bracket on the left.  Thus $4T_r=0$.  Since $3T_r=0$ as well, the homomorphism vanishes.

\emph{Step 4: $r=3$ and $n$ odd.}  It remains to consider $r=3$ and $n$ odd.  The product modulo three is alternating by graded commutativity and satisfies Jacobi since cyclic permutations preserve it.  Thus it defines a map out of the third Lie power.  Conversely, $1+\epsilon^{n^2}=-\eta\rho$, so
\[
 w(\eta\rho\,\KMW_{3n})=0.
\]
For $z\in\KMW_{3n+1}$, the relation $\eta\mathfrak h=0$, where $\mathfrak h=2+\eta\rho$, now implies
\[
 0=w(\mathfrak h\eta z)
   =2w(\eta z)+w(\eta\rho\,\eta z)=2w(\eta z).
\]
Since $3w=0$, we obtain $w(\eta z)=0$.  In characteristic two this follows immediately from $\rho=0$ and $2\eta=0$ (see Lemma~\ref{lem:char-two-symbol-identities}).  The quotient of $\KMW_{3n}$ by the image of $\eta$ is $\KM_{3n}$, proving the universal property.

Since the lower central quotients are strictly invariant, the classical comparison over henselian local rings and the universal property of $\LieA_r$ give the epimorphisms \eqref{eq:intro-lie-comparison}.  For $n$ odd and $r=3$ the description of the third Lie power gives the asserted factorization.
\end{proof}

For $r\geq3$ it thus remains to establish injectivity for $r=3$ and $n$ odd.  In characteristic three this follows from Corollary~\ref{cor:characteristic-three-dimension} by base change (Proposition~\ref{prop:arbitrary-field}).  We treat the remaining characteristics in Theorem~\ref{thm:triple-isomorphism}.  We turn to the comparison in degree two.

\subsubsection*{Refined commutator epimorphisms}
Two universal symbols with the same last $n-2$ entries lie in a single abelian image of $\KMW_2$ and therefore commute.  In addition to antisymmetry, we may thus impose the following relation on the source of the commutator map.

\begin{proposition}[cf.\ Theorems~\ref{thm:intro-central-series-even}(3) and~\ref{thm:intro-central-series-odd}(4)]\label{prop:refined-commutators}
If $k$ is a field and $n\geq2$, then the commutator of two universal symbols induces an epimorphism
\begin{equation}\label{eq:refined-epimorphism}
 p_n:\frac{\KMW_{2n}}{(1+\epsilon^{n^2})\KMW_{2n}+\rho^{n-2}\KMW_{n+2}}
 \longtwoheadrightarrow\operatorname{gr}_2\FA(n).
\end{equation}
For $n=2$ both sides vanish.
\end{proposition}
\begin{proof}
Write $\gamma:\KMW_{2n}\twoheadrightarrow\Gamma_2\FA(n)/\Gamma_3\FA(n)$ for the commutator map. Exchanging its two blocks of $n$ entries multiplies the Milnor--Witt symbol by $\epsilon^{n^2}$, whereas exchanging the entries of a commutator changes its sign in this abelian quotient. Thus $\gamma$ kills $(1+\epsilon^{n^2})\KMW_{2n}$. This is $2\KMW_{2n}$ for even $n$, and $\eta\rho\,\KMW_{2n}$ for odd $n$.

To obtain the other relation, fix units $v_1,\ldots,v_{n-2}$. The two generators
\[
x(a,b,v_1,\ldots,v_{n-2}),\qquad
x(c,d,v_1,\ldots,v_{n-2})
\]
belong to the same abelian image of $\KMW_2$, so their commutator vanishes. In the corresponding Milnor--Witt symbol, move the two occurrences of each $v_i$ together and use $[v_i]^2=\rho[v_i]$. The factors of $\epsilon$ introduced by these permutations disappear because $\epsilon\rho=\rho$. For $n=2$ there is no permutation or repeated entry to consider. Hence
\[
\gamma \bigl(\rho^{n-2}[a][b][c][d][v_1]\cdots[v_{n-2}]\bigr)=0.
\]
Unit symbols generate $\KMW_{n+2}$, proving the required factorization. For the Milnor--Witt identities used here see \cite[Lemmas~3.5--3.7]{Mor12} and, in characteristic two, Lemma~\ref{lem:char-two-symbol-identities}. The source of $p_n$ is strictly invariant because it is a cokernel of morphisms of strictly invariant sheaves \cite[Corollary 6.24]{Mor12}.
\end{proof}

For odd $n$, the central extension of Lemma~\ref{lem:milnor-witt-central-extension} maps commutators back to Milnor--Witt $K$-theory.  Its image is described by the following lemma, which also identifies the commutator subgroup-sheaf of $\FA(1)$ (see Corollary~\ref{cor:degree-one-commutators}).

\begin{lemma}\label{lem:hyperbolic-image}
If $k$ is a perfect field of any characteristic and $m\geq1$, then the projection $\KMW_m\to\KM_m$ restricts to an isomorphism $\mathfrak h\KMW_m\cong2\KM_m$ of strictly $\aone$-invariant sheaves.  In particular, $\mathfrak h\KMW_m\cong\KM_m/{}_2\KM_m$, where ${}_2\KM_m$ denotes the $2$-torsion subsheaf.
\end{lemma}
\begin{proof}
Both sheaves are images of endomorphisms of strictly invariant sheaves, hence strictly invariant \cite[Corollary 6.24]{Mor12}, and the projection maps the first onto the second, since it sends $\mathfrak h x$ to twice the image of $x$.  Its kernel is a strictly invariant subsheaf of $\KMW_m$, so it vanishes if it vanishes on fields.  Over a field $F$, Milnor--Witt $K$-theory is the fiber product of $I^m(F)$ and $K^{\mathrm M}_m(F)$ over $I^m(F)/I^{m+1}(F)$ (see \cite{Mor04} if $\operatorname{char}F\ne2$, and Corollary~\ref{cor:char-two-mw-pullback} if $\operatorname{char}F=2$), and $\mathfrak h=1+\langle-1\rangle$ acts by zero on the first factor, since it is hyperbolic, and by $2$ on the second.  An element $\mathfrak h x$ whose image in $K^{\mathrm M}_m(F)$ vanishes therefore has both coordinates zero.
\end{proof}

\begin{proposition}[cf.\ Theorem~\ref{thm:intro-central-series-odd}(4)]\label{prop:odd-commutator-kernel}
If $k$ is a field and $n\geq3$ is odd, then the commutator of two universal symbols induces an epimorphism
\[
 \kappa_n:\Gamma_2\FA(n)/\Gamma_3\FA(n)\longtwoheadrightarrow\mathfrak h\KMW_{2n}\cong2\KM_{2n}
\]
such that $\kappa_np_n$ is multiplication by $\mathfrak h$.  The kernel of $\kappa_np_n$ is killed by $2$, and hence so are the kernels of $p_n$ and $\kappa_n$.  In particular,
\begin{equation}\label{eq:odd-commutators-away-two}
 (\KMW_{2n}/\eta\rho\KMW_{2n})[1/2]\cong(\Gamma_2\FA(n)/\Gamma_3\FA(n))[1/2]
 \cong\KM_{2n}[1/2].
\end{equation}
\end{proposition}
\begin{proof}
Evaluating the commutative diagram of Lemma~\ref{lem:milnor-witt-central-extension} on pairs of universal symbols, we obtain a homomorphism
\[
 \kappa_n:\Gamma_2\FA(n)/\Gamma_3\FA(n)\longrightarrow\KMW_{2n},
 \qquad \kappa_n\gamma=\mathfrak{h},
\]
where $\gamma$ is the commutator epimorphism.  Since $\gamma$ is an epimorphism, the image of $\kappa_n$ is $\mathfrak h\KMW_{2n}$, which is $2\KM_{2n}$ by Lemma~\ref{lem:hyperbolic-image}.  Multiplication by $\mathfrak h$ kills $\eta\rho\KMW_{2n}$ and $\rho^{n-2}\KMW_{n+2}$, because $\eta\mathfrak h=0$ and $\rho\mathfrak h=\rho+\langle-1\rangle\rho=0$; it therefore descends to the source of $p_n$ and induces $\kappa_np_n$.

If $x$ belongs to the kernel of $\kappa_np_n$, choose a local representative $a\in\KMW_{2n}$.  Then $\mathfrak h a=0$, so $2a=-\eta\rho a$ and $2x=0$.  Thus the kernel of $\kappa_np_n$ is killed by $2$.  It contains $\ker(p_n)$, and $p_n$ maps it onto $\ker(\kappa_n)$, so both are killed by $2$.  After inverting $2$, both maps are therefore isomorphisms.  Moreover $\mathfrak h\rho=0$ implies that $2\rho^{n-2}=-\eta\rho^{n-1}$ for $n\geq3$, so the relation involving $\rho^{n-2}$ in \eqref{eq:refined-epimorphism} is then redundant.  This gives \eqref{eq:odd-commutators-away-two}.
\end{proof}

\subsubsection*{The comparison in degree two and $\aone$-homology}
To identify the kernel of the comparison in degree two we use Morel's $\aone$-homology sheaves $\mathbf H_i^{\aone}(\mathscr X)$ of a space $\mathscr X$ \cite[Definition 6.29]{Mor12}, which are strictly $\aone$-invariant.  Three standard facts are relevant.  First, the suspension isomorphism identifies $\mathbf H_2^{\aone}(\Sigma\Gm[\wedge n])$ with $\widetilde{\mathbf H}_1^{\aone}(\Gm[\wedge n])$.  Second, an extension of strongly $\aone$-invariant sheaves of groups has a five-term exact sequence in $\aone$-homology \cite[Lemma 4.7]{ABH24}, whose last two terms are the strictly invariant abelianizations by Morel's Hurewicz theorem (see \cite[Remark 4.2]{ABH24}).\footnote{Applied to a free presentation of a group, the classical five-term exact sequence immediately yields Hopf's formula for its second homology.  The use of this sequence to study lower central series goes back to Stallings \cite{Sta65} and independently to Stammbach \cite[pp.~157--158 and \S III.2]{Sta66}.  The latter records that Stallings's paper appeared during the writing of his dissertation, for which, incidentally, Hopf was the second examiner.}  Third, as in Hopf's theorem \cite[p.~257 and \S2]{Hop42}, the second $\aone$-homology of a pointed connected space surjects onto that of the classifying space of its fundamental sheaf (see \cite[Remark 5.3]{ABH24}).  The one further input is a description of the second $\aone$-homology of the classifying space of a strictly invariant abelian sheaf, the analogue of the classical identification $H_2(BA)=\bigwedge^2A$ for an abelian group $A$, which we then make explicit for $\KMW_n$.  The map $\Gm[\wedge n]\to\KMW_n$ sending $(u_1,\ldots,u_n)$ to $[u_1]\cdots[u_n]$ is adjoint to a map $\Sigma\Gm[\wedge n]\to B\KMW_n$.

\begin{lemma}\label{lem:second-homology-BA}
If $k$ is a perfect field and $\mathbf{A}$ is a strictly $\aone$-invariant sheaf of abelian groups, then $\mathbf H_1^{\aone}(B\mathbf{A})\cong \mathbf{A}$, and $\mathbf H_2^{\aone}(B\mathbf{A})$ is the universal strictly $\aone$-invariant sheaf receiving an alternating bilinear pairing on $\mathbf{A}$.
\end{lemma}
\begin{proof}
For an abelian sheaf $\mathbf{A}$, the classical computation of the homology of a classifying space in degrees at most two holds over henselian local rings: the reduced chain complex of $B\mathbf{A}$ has homology $\mathbf{A}$ in degree one and $\bigwedge^2\mathbf{A}$ in degree two.  If $\mathbf{A}$ is strictly $\aone$-invariant, then $\aone$-localization does not change the first of these, and, by Morel's stable $\aone$-connectivity theorem \cite[Theorem 6.22]{Mor12}, it replaces the second by the universal strictly invariant sheaf receiving a morphism from $\bigwedge^2\mathbf{A}$.
\end{proof}

We write $\bigwedge^2_{\aone}\mathbf{A}$ for the sheaf of Lemma~\ref{lem:second-homology-BA}, the strictly invariant exterior square of $\mathbf{A}$.  For Milnor--Witt $K$-theory it can be computed explicitly.

\begin{corollary}\label{cor:second-homology-BKMW}
If $k$ is a field and $n\geq1$, then multiplication in Milnor--Witt $K$-theory induces an isomorphism
\begin{equation}\label{eq:abelian-classifying-second-homology}
\mathbf H_2^{\aone}(B\KMW_n)\cong\textstyle\bigwedge^2_{\aone}\KMW_n\cong
\displaystyle\frac{\KMW_{2n}}
 {(1+\epsilon^{n^2})\KMW_{2n}+\rho^n\KMW_n}.
\end{equation}
For $n\geq2$ the comparison in degree two factors through the source of $p_n$ in \eqref{eq:refined-epimorphism}.  The first epimorphism replaces $\rho^n\KMW_n$ in the denominator by $\rho^{n-2}\KMW_{n+2}$, and the second is $p_n$.
\end{corollary}
\begin{proof}
By Proposition~\ref{prop:arbitrary-field} we may again assume $k$ perfect.  The argument with pure symbols in the proof of Proposition~\ref{cor:triple-milnor-factorization} applies to bilinear maps and shows that $\KMW_{2n}$ is the universal strictly invariant sheaf receiving a bilinear pairing on $\KMW_n$.  Antisymmetry imposes $(1+\epsilon^{n^2})\KMW_{2n}$.  A pure degree-$n$ symbol $a$ satisfies $a^2=\rho^n a$, and after imposing antisymmetry the diagonals of sums are sums of these diagonals; together with Lemma~\ref{lem:second-homology-BA}, this gives \eqref{eq:abelian-classifying-second-homology}.  Since $\rho^n\KMW_n\subset\rho^{n-2}\KMW_{n+2}$, we obtain the asserted quotient map.  The calculation with repeated entries in Proposition~\ref{prop:refined-commutators} identifies $\rho^{n-2}\KMW_{n+2}$ with the subsheaf generated by the products of two pure symbols with the same last $n-2$ entries.  The composite sends the exterior product of any two symbols to the commutator of their lifts, as required.
\end{proof}

In characteristic two, $\rho=0$ and $\epsilon=-1$ by Lemma~\ref{lem:char-two-symbol-identities}.  Consequently
\[
 \LieA_2(\KMW_n)\cong
 \begin{cases}
 \KMW_{2n}/2 & n\text{ even},\\
 \KMW_{2n} & n\text{ odd}.
 \end{cases}
\]
For $n\geq3$ the additional relation in \eqref{eq:refined-epimorphism} is trivial, so the comparison in degree two is exactly $p_n$.

\begin{example}\label{ex:lie-square-n-two}
For $n=2$ the two epimorphisms of Corollary~\ref{cor:second-homology-BKMW} differ: $p_2$ is an isomorphism between zero sheaves, whereas $\LieA_2(\KMW_2)$ is nonzero.  Indeed, the quotient map to Milnor $K$-theory, followed by reduction modulo two, gives an epimorphism from the latter sheaf onto $\KM_4/(2\KM_4+\{-1,-1\}\KM_2)$ by \eqref{eq:abelian-classifying-second-homology}.  The fourth contraction of this quotient is $\Z/2$ by exactness of contraction \cite[Lemma~7.33]{Mor12}, since $(\KM_2)_{-4}=0$.
\end{example}

Recall that the defining relation of the surface group in the introduction, invisible upon abelianization, reappeared in second homology.  Here too we can use second homology to study relations among commutators.

\begin{proposition}\label{prop:commutator-kernel-homology}
If $k$ is a field and $n\geq2$, then the sequence of Theorem~\ref{thm:commutator-subgroup}(2) is exact.  Composing its first map with the quotient map of Corollary~\ref{cor:second-homology-BKMW} gives an exact sequence
\begin{equation}\label{eq:commutator-kernel-homology}
\widetilde{\mathbf H}_1^{\aone}(\Gm[\wedge n])
 \xrightarrow{\ \delta_n\ }
 \frac{\KMW_{2n}}{(1+\epsilon^{n^2})\KMW_{2n}+\rho^{n-2}\KMW_{n+2}}
 \xrightarrow{\ p_n\ }\operatorname{gr}_2\FA(n)\longrightarrow0,
\end{equation}
in which the image of $\delta_n$ is killed by two.
\end{proposition}
\begin{proof}
Apply the five-term exact sequence \cite[Lemma 4.7(2)]{ABH24} to the extension
\[
1\longrightarrow\Gamma_2\FA(n)\longrightarrow \FA(n)
 \longrightarrow \KMW_n\longrightarrow1.
\]
The quotient $\Gamma_2\FA(n)/\Gamma_3\FA(n)$ is strictly invariant and $\FA(n)$ acts trivially on it, so it represents the strictly invariant coinvariants occurring in that lemma.  The map on abelianizations is the identity of $\KMW_n$ (see Theorems~\ref{thm:comparison} and~\ref{thm:char-two-strong-comparison}).  We therefore obtain an exact sequence
\begin{equation}\label{eq:commutator-five-term}
\mathbf H_2^{\A^1}(B\FA(n))\longrightarrow
\mathbf H_2^{\A^1}(B\KMW_n)\longrightarrow
\Gamma_2\FA(n)/\Gamma_3\FA(n)\longrightarrow0.
\end{equation}
Under the identification $\mathbf H_2^{\aone}(B\KMW_n)\cong\LieA_2(\KMW_n)$ of Corollary~\ref{cor:second-homology-BKMW}, the middle map sends $a\wedge b$ to the commutator of lifts of $a$ and $b$.  It is therefore the comparison in degree two.  Since $\FA(n)$ is the fundamental sheaf of $\Sigma\Gm[\wedge n]$, the Hopf epimorphism \cite[Remark~5.3]{ABH24} gives
\[
 \widetilde{\mathbf H}_1^{\aone}(\Gm[\wedge n])
 \cong\mathbf H_2^{\aone}(\Sigma\Gm[\wedge n])
 \longtwoheadrightarrow\mathbf H_2^{\aone}(B\FA(n)).
\]
Substitution in \eqref{eq:commutator-five-term} gives the exact sequence of Theorem~\ref{thm:commutator-subgroup}(2).

For even $n$ the Lie square is killed by two.  For odd $n$ the composite of the comparison with $\kappa_n$ sends $a\wedge b$ to $\mathfrak h ab$ by Proposition~\ref{prop:odd-commutator-kernel}.  Projecting back to the Lie square by \eqref{eq:abelian-classifying-second-homology} gives $2(a\wedge b)$, since $\mathfrak h=2+\eta\rho$ and $\eta\rho$ acts trivially on this quotient.  Thus the kernel of the composite is killed by two.  Finally the comparison factors through $p_n$, so its kernel maps onto $\ker(p_n)$ under the epimorphism of Corollary~\ref{cor:second-homology-BKMW}.  This gives \eqref{eq:commutator-kernel-homology} and the assertion about $\im(\delta_n)$.
\end{proof}

\subsubsection*{The Whitehead square}
For odd $n$ we lift $p_n$ from $\operatorname{gr}_2\FA(n)$ to $\Gamma_2\FA(n)$ itself, using the Whitehead square of Section~\ref{sec:whitehead-central}.

\begin{proposition}[cf.\ Theorem~\ref{thm:intro-central-series-odd}(4)]\label{prop:odd-whitehead-image}
If $k$ is a field and $n\geq3$ is odd, then the Whitehead square induces a canonical section of $\Gamma_2\FA(n)\to\operatorname{gr}_2\FA(n)$ and hence a splitting of strictly $\aone$-invariant sheaves of abelian groups
\[
 \Gamma_2\FA(n)\cong\Gamma_3\FA(n)\oplus\operatorname{gr}_2\FA(n).
\]
\end{proposition}
\begin{proof}
The commutator of two universal symbols is a pointed map $\Gm[\wedge(2n)]\to \Gamma_2\FA(n)$.  Since $\Gamma_2\FA(n)$ is abelian and strictly invariant, the universal property of $\KMW_{2n}$ extends it uniquely to a homomorphism $\KMW_{2n}\to \Gamma_2\FA(n)$.  The relations of Proposition~\ref{prop:refined-commutators} hold already in $\Gamma_2\FA(n)$: commutator antisymmetry is exact there, and generators with a common $(n-2)$-tuple commute in $\FA(n)$.  Consequently the homomorphism from $\KMW_{2n}$ descends to a lift $\widetilde p_n$ of $p_n$, and the Whitehead map factors as
\[
 \FA(2n)\longrightarrow\KMW_{2n}\longrightarrow\Gamma_2\FA(n)
 \lhook\joinrel\longrightarrow\FA(n).
\]

If $a\in\ker(p_n)$, then $\widetilde p_n(a)\in \Gamma_3\FA(n)$.  Proposition~\ref{prop:odd-commutator-kernel} makes $a$, and hence its image, killed by $2$, while \eqref{eq:kernel-quotients} makes the image killed by $3$.  Thus $\widetilde p_n(a)=0$.  Conversely, $\ker(\widetilde p_n)\subseteq\ker(p_n)$ since $\widetilde p_n$ lifts $p_n$.  Proposition~\ref{prop:commutator-kernel-homology} identifies the common kernel with $\im(\delta_n)$.  The image of $\widetilde p_n$ maps isomorphically onto $\Gamma_2\FA(n)/\Gamma_3\FA(n)$, giving the stated splitting.  Conjugation can change an element of its second summand by an element of $\Gamma_3\FA(n)$.
\end{proof}

Conjugation also interacts with the splitting in a controlled way.  Since $\Gamma_2\FA(n)$ is abelian, conjugation on it factors canonically through $\KMW_n$, and for odd $n$ its deviation from the trivial action is measured by a pairing into $\Gamma_3\FA(n)$.

\begin{lemma}\label{lem:conjugation-pairing}
If $k$ is a field and $n\geq3$ is odd, then conjugation induces a biadditive map
\[
\begin{aligned}
 (h(g),\bar c)&\longmapsto[g,c]\\
 \KMW_n\times(\Gamma_2\FA(n)/\Gamma_3\FA(n))&\longrightarrow \Gamma_3\FA(n),
\end{aligned}
\]
which on symbols is the triple commutator appearing in the first map of \eqref{eq:kernel-quotients}.
\end{lemma}
\begin{proof}
The action of $\FA(n)$ on $\Gamma_3\FA(n)$ and on $\Gamma_2\FA(n)/\Gamma_3\FA(n)$ is trivial, so $[g,c]$ lies in $\Gamma_3\FA(n)$.  Independence of the lifts follows from $[\Gamma_2\FA(n),\Gamma_2\FA(n)]=1$ and centrality of $\Gamma_3\FA(n)$.  Biadditivity follows from the product expansions of commutators (see \eqref{eq:commutator-identities}) and centrality of the values.
\end{proof}

\begin{corollary}[cf.\ Theorem~\ref{thm:intro-central-series-odd}(4)]\label{cor:central-witt}
For any field and odd $n\geq3$, the inverse image of $\ker(\kappa_n)$ in $\Gamma_2\FA(n)$ is central in $\FA(n)$.  The Whitehead square identifies this inverse image canonically with
\[
 \Gamma_3\FA(n)\oplus\ker(\kappa_n).
\]
\end{corollary}
\begin{proof}
The conjugation pairing of Lemma~\ref{lem:conjugation-pairing} restricts to a biadditive map
\[
 \KMW_n\times\ker(\kappa_n)\longrightarrow\Gamma_3\FA(n).
\]
It vanishes since the second argument is killed by two and the target by three.  Now restrict the splitting of Proposition~\ref{prop:odd-whitehead-image}.
\end{proof}

\begin{proof}[Proof of Theorem~\ref{thm:commutator-subgroup}]
Part~(1) is Lemma~\ref{lem:central-filtration}, extended to arbitrary fields by Proposition~\ref{prop:arbitrary-field}.  Proposition~\ref{prop:commutator-kernel-homology} proves (2) and, together with Proposition~\ref{prop:odd-commutator-kernel}, gives the assertion about the composite in (3).  The identification of $\Gamma_3\FA(n)$ is Theorem~\ref{thm:triple-isomorphism}.  The splitting is Proposition~\ref{prop:odd-whitehead-image}.
\end{proof}

\subsubsection*{The comparison of Lie powers}
We conclude by explaining why the distinction in Remark~\ref{rem:lie-power-comparison} matters even for the Lie square.  We first recall where the comparison comes from.  As in the calculation of the first page of the Curtis spectral sequence, the starting point is the identification of the successive quotients of the lower central series of a free simplicial group with the Lie powers of its abelianization, taken degreewise.  In the construction of Morel one applies the Lie power to the simplicial abelian sheaf associated with a complex and then $\aone$-localizes the resulting space.  His Theorem~3.6 in \cite{Mor11} concerns complexes with homology concentrated in positive degrees.  Write $K$ for the functor sending a connective complex to the associated Eilenberg--Mac~Lane space.  In degree zero, for $C=\mathcal L_r(\mathbf{A})[0]$, the space $K(C)$ is simply $\mathcal L_r(\mathbf{A})$, viewed as a discrete space, and the map $K(C)\to K(L_{\aone}^{\mathrm{ab}}C)$ has $\aone$-local target.  It therefore induces
\[
 \mathrm{L}_{\mathrm{mot}}K(C)\longrightarrow K(L_{\aone}^{\mathrm{ab}}C).
\]
On connected components this gives the map of Remark~\ref{rem:lie-power-comparison}.  Its target is the universal strictly $\aone$-invariant sheaf receiving a homomorphism from its source.  Indeed, a strictly $\aone$-invariant sheaf is $\aone$-local as a discrete space, and $\aone$-localization preserves finite products.  The distinction is already familiar from Morel's example of the free abelian sheaf on $\Gm$, which is $\aone$-invariant but not strictly $\aone$-invariant \cite[Remarks~3.1 and~3.10]{Mor11}.

The Steinberg relation holds for products of Milnor--Witt symbols.  It need not hold for brackets of the same symbols after $\aone$-localization of spaces.

\begin{proposition}\label{prop:lie-power-comparison}
For any field $k$, $n\geq1$ and $r\geq2$, the map
\[
 \boldsymbol\pi_0^{\aone}(\mathcal L_r(\KMW_n))\longrightarrow\LieA_r(\KMW_n)
\]
has nontrivial kernel.
\end{proposition}
\begin{proof}
We proceed in four steps: we exhibit brackets that vanish in the target, construct a sheaf $\mathcal T_r$ of tensors of logarithmic forms, show that it is $\aone$-invariant, and use it to detect these brackets in the source.

\emph{Step 1: brackets vanishing in the target.}  Over $k(t,u_2,\ldots,u_n)$ consider the symbols
\[
 a=[t][u_2]\cdots[u_n],\qquad b=[1-t][u_2]\cdots[u_n].
\]
Since $ab=0$ by the Steinberg relation, the class of $a\wedge b$ vanishes in the strictly invariant exterior square by Corollary~\ref{cor:second-homology-BKMW}.  Likewise the right-nested bracket of $r-1$ copies of $a$ with $b$ vanishes in $\LieA_r(\KMW_n)$, since it factors through the product $a^{r-1}b$ by the multilinearity argument in the proof of Proposition~\ref{cor:triple-milnor-factorization}.  That argument applies also for $n=1$.

\emph{Step 2: tensors of logarithmic forms.}  To see that these brackets survive in the source, we use logarithmic differentials, taking tensor products over $k$.  For $U$ smooth over $k$ let $V(U)$ be the $k$-linear span in $\Gamma(U,\Omega^n_{U/k})$ of the forms $d\log a_1\wedge\cdots\wedge d\log a_n$ with $a_i$ units on $U$.  Write $\mathcal T_r$ for the Nisnevich sheaf associated with $U\mapsto V(U)^{\otimes_k r}$.  On integral schemes its sections inject into the value at the generic point.  Indeed, sheafification does not change values at fields, and on each integral member of a Nisnevich cover tensors of regular forms inject into tensors of rational forms.

\emph{Step 3: $\aone$-invariance.}  We claim that $\mathcal T_r$ is $\aone$-invariant.  Let $F=k(U)$ and let $z$ be the value of a section on $U\times\A^1_s$ at the generic point.  Apply arbitrary $k$-linear functionals on $\Omega^n_{F(s)/k}$ to all but one factor of $z$.  The resulting $n$-form is regular on $\A^1_F$.  Indeed, near each finite point pass to an \'etale neighborhood on which the section is represented by a tensor of regular forms.  The functionals extend to the rational forms on this neighborhood since differentials inject under separable algebraic extension.  Thus the form is regular there, and regularity descends by faithful flatness.

At infinity the form has at most a logarithmic pole.  Indeed, writing each argument as a power of $s^{-1}$ times a unit, $d\log(s^{-1})$ occurs at most once in each wedge.  In the decomposition
\[
 \Omega^n_{F[s]/k}=\Omega^n_{F/k}[s]\oplus ds\wedge\Omega^{n-1}_{F/k}[s]
\]
the first component is therefore constant and the second zero, since $ds=-s^2d(s^{-1})$.  Applying this to each factor shows that $z\in(\Omega^n_{F/k})^{\otimes_k r}$, as one sees by extending a basis of $\Omega^n_{F/k}$ to one of $\Omega^n_{F(s)/k}$.  The two pullbacks to $U\times\aone\times\aone$ thus agree generically and hence everywhere.  Setting one coordinate equal to zero proves the claim.

\emph{Step 4: detection.}  Logarithmic differentiation gives a homomorphism $\KMW_n\to\mathcal T_1$.  Indeed, unit symbols generate Nisnevich locally by Lemmas~\ref{lem:units} and~\ref{lem:char-two-local-units} and base change from the prime field.  Relations can be checked on rational forms, where the map factors through Milnor $K$-theory by multilinearity and the Steinberg relation.  Taking commutators in the tensor algebra gives a map $\mathcal L_r(\KMW_n)\to\mathcal T_r$ which factors through $\boldsymbol\pi_0^{\aone}(\mathcal L_r(\KMW_n))$ by the claim.

The images $\alpha$ and $\beta$ of $a$ and $b$ are linearly independent over $k$, since $\alpha\ne0$ and $\beta=-t(1-t)^{-1}\alpha$.  Thus $a\wedge b$ maps to the nonzero tensor $\alpha\otimes\beta-\beta\otimes\alpha$.  More generally, in the iterated commutator the word $\alpha^{\otimes(r-1)}\otimes\beta$ has coefficient one in every characteristic.
\end{proof}

\section{The second lower central quotient and the Witt ring}\label{sec:witt-commutators}

Fix $n\geq3$.  In Section~\ref{sec:kernel} we saw that two universal symbols with the same last $n-2$ entries commute.  Indeed, fixing these entries and allowing the first two to vary gives a homomorphism from $\FA(2)$, which is abelian.  Does this observation account for all the relations among commutators beyond those already imposed in forming the second Lie power of $\KMW_n$?

Recall from Proposition~\ref{prop:refined-commutators} that sending the class of $[a_1]\cdots[a_{2n}]$ to the class of the commutator $[x(a_1,\ldots,a_n),x(a_{n+1},\ldots,a_{2n})]$ gives an epimorphism $p_n$.  By Corollary~\ref{cor:second-homology-BKMW}, imposing the relations just described on the second Lie power gives precisely the source of $p_n$.  Our main goal in this section is to prove the following result.

\begin{theorem}[cf.\ Theorems~\ref{thm:intro-central-series-even}(3) and~\ref{thm:intro-central-series-odd}(4)]\label{thm:second-quotient}
For $n\geq3$ and any field $k$, the commutator of two universal symbols induces an isomorphism
\[
 p_n:\frac{\KMW_{2n}}{(1+\epsilon^{n^2})\KMW_{2n}+\rho^{n-2}\KMW_{n+2}}
 \longxrightarrow{\ \sim\ }\operatorname{gr}_2\FA(n).
\]
In characteristic two this gives
\[
 \operatorname{gr}_2\FA(n)\cong
 \begin{cases}
 \KMW_{2n}/2\cong\I^{2n},&n\text{ even},\\
 \KMW_{2n},&n\text{ odd}.
 \end{cases}
\]
Moreover, if $k$ has characteristic two and $n$ is odd, the kernel of the epimorphism $\kappa_n:\operatorname{gr}_2\FA(n)\to2\KM_{2n}$ of Proposition~\ref{prop:odd-commutator-kernel} is $\I^{2n+1}$.
\end{theorem}

\subsubsection*{Outline of the proof}
For odd $n$, the central extension of Lemma~\ref{lem:milnor-witt-central-extension} detects the product of two symbols multiplied by $\mathfrak h$.  In particular, it loses all multiples of $\eta$.  For even $n$, the extension is abelian.  We construct a different central extension in which the commutator of two symbols is the differential of a product.  In characteristic two we can thus recover the image of the product in the Witt ring.  Together with the image in Milnor $K$-theory for odd $n$, this suffices to prove the theorem in characteristic two.

Over an arbitrary field, introducing one indeterminate allows us to recover the image in $W(F)/2W(F)$ after one contraction.  We pause to explain how this variant of the construction already detects nontrivial commutators, independently of the computation of the second quotient.

In characteristic different from two we return to the source of the relations.  By \eqref{eq:commutator-kernel-homology}, the kernel of $p_n$ is the image of a homomorphism $\delta_n$ from $\widetilde{\mathbf H}^{\aone}_1(\Gm[\wedge n])$, and this image is killed by two.  We first show that we may take coefficients modulo two in the source while retaining all the elements killed by two in the target.  The point is that fixing all but two entries also gives generators for this homology group with coefficients modulo two (Theorem~\ref{thm:weight-two-generation}).  On each such family the pairing that gives rise to $\delta_n$ vanishes, precisely because we have imposed the relation in question.  We explain how to use the generation assertion before proving it.

By Proposition~\ref{prop:arbitrary-field} we may work over a perfect field.  The sheaves occurring in $p_n$ are strictly $\aone$-invariant, so we can check injectivity on finitely generated extension fields.  Over such a field $F$ we have $\FA(n)(F)=P_n(F)$ by Theorems~\ref{thm:formal-completeness} and~\ref{thm:char-two-strong-comparison}.  Indeed, the extra relations in characteristic two impose no further relations over a field.  Since Nisnevich covers of a field split, we can likewise compute the second lower central quotient on $F$ by taking the corresponding quotient of $P_n(F)$.

\subsubsection*{Logarithmic differentials and symmetric bilinear forms}
Suppose first that $F$ has characteristic two.  We would like to recover the image of a product of symbols in the Witt ring.  Recall that logarithmic differentiation gives a homomorphism
\[
\begin{aligned}
 a&\longmapsto\frac{da}{a}\\
 d\log\colon F^\times&\longrightarrow\Omega^1_{F/\mathbb F_2}.
\end{aligned}
\]
By Kato's theorem \cite{Kat82}, for $m\geq1$ we have
\[
 K_m^{\mathrm M}(F)/2\cong I^m(F)/I^{m+1}(F)
 \lhook\joinrel\longrightarrow\Omega^m_{F/\mathbb F_2}
\]
where the symbol $\{a_1,\ldots,a_m\}$ corresponds to the class of the bilinear Pfister form $\langle\!\langle a_1,\ldots,a_m\rangle\!\rangle$ and the latter maps to $d\log a_1\wedge\cdots\wedge d\log a_m$.\footnote{Over a field of characteristic different from two, Milnor asked whether sending a symbol to the class of the corresponding Pfister form induces an isomorphism $K_m^{\mathrm M}(F)/2\to I^m(F)/I^{m+1}(F)$ \cite[Question~4.3]{Mil70}.  This is the Milnor conjecture on quadratic forms, proved by Orlov, Vishik and Voevodsky \cite[\S4.1]{OVV07}.}  In characteristic three, logarithmic differentials detected the whole group $K^{\mathrm M}_{3n}(F)/3$ from which we obtained triple commutators (see Proposition~\ref{prop:char-three-triple-isomorphism}).  Here, taking $m=2n$, we see that they detect the product only modulo $I^{2n+1}(F)$.  We want to recover the product in $I^{2n}(F)$ itself, and for odd $n$ it is precisely the contribution of $I^{2n+1}(F)$ that we have yet to account for.

To see how to lift the differential symbol, recall the description of differentials by means of the ideal of the diagonal.  Regard $A=F\otimes_{F^2}F$ as an $F$-algebra via its first factor, and let $J$ be the kernel of multiplication $A\to F$.  Then
\[
\begin{aligned}
 1\otimes a-a\otimes1&\longmapsto da\\
 J/J^2&\longxrightarrow{\ \sim\ }\Omega^1_{F/F^2}=\Omega^1_{F/\mathbb F_2}.
\end{aligned}
\]
In particular, $d\log$ lifts to the map
\[
\begin{aligned}
 a&\longmapsto(a^{-1}\otimes1)(1\otimes a-a\otimes1)=1+a^{-1}\otimes a\\
 L\colon F^\times&\longrightarrow J.
\end{aligned}
\]
Retaining this lift has the following advantage.  The identity $L(ab)=L(a)+L(b)+L(a)L(b)$ is just the multiplication formula for one-fold Pfister forms.  In fact, this observation extends to the entire Witt ring.

\begin{lemma}\label{lem:bilinear-tensor}
There is an injective ring homomorphism
\[
\begin{aligned}
 \langle a\rangle&\longmapsto a^{-1}\otimes a\\
 \theta\colon W(F)&\longrightarrow F\otimes_{F^2}F.
\end{aligned}
\]
It carries $I^m(F)$ into $J^m$ and induces Kato's differential symbol on the associated graded rings under the identification $J^m/J^{m+1}\cong\Omega^m_{F/\mathbb F_2}$.  Its composite with the universal $F$-derivation $d:A\to\Omega^1_{A/F}$ is injective on $I(F)$.
\end{lemma}
\begin{proof}
For a Gram matrix $B$ put $\theta(B)=\sum_i(B^{-1})_{ii}\otimes B_{ii}$.  Under the change of basis $B\mapsto T^tBT$ the diagonal entries become $\sum_j T_{ji}^2 B_{jj}$ and those of the inverse become $\sum_\ell (T^{-1})_{i\ell}^2(B^{-1})_{\ell\ell}$.  Since the squares lie in $F^2$, we may move the factors $(T^{-1})_{i\ell}^2$ to the second tensor factor.  As squaring is additive in characteristic two, summing over $i$ gives
\[
 \theta(T^tBT)=\sum_{j,\ell}(B^{-1})_{\ell\ell}\otimes\Bigl(\sum_iT_{ji}(T^{-1})_{i\ell}\Bigr)^2B_{jj}.
\]
The inner sum is the $(j,\ell)$ entry of $TT^{-1}$, so $\theta(T^tBT)=\theta(B)$, and $\theta$ is independent of the choice of basis.  The formula respects orthogonal sums and tensor products.  For a metabolic form we may take
\[
 B=\begin{pmatrix}0&C\\ C^t&D\end{pmatrix}
\]
with $C$ invertible.  The lower right block of $B^{-1}$ is zero, so $\theta(B)=0$.  Every nonzero Witt class has an anisotropic representative, necessarily diagonalizable.  Its diagonal entries $a_i$ are linearly independent over $F^2$ by anisotropy, whence $\sum_i a_i^{-1}\otimes a_i\ne0$.

Since multiplication $A\to F$ sends $a^{-1}\otimes a$ to $1$, it sends $\theta(B)$ to the rank modulo two by additivity.  Thus $\theta(I(F))\subset J$ and $\theta(I^m(F))\subset J^m$.  Choose a $2$-basis $(b_i)$ of $F$.  The elements $X_i=1\otimes b_i-b_i\otimes1$ identify $A$ with $F[X_i]/(X_i^2)$, since the squarefree monomials form an $F$-basis.  In particular every element of $J$ has square zero, and multiplication induces an isomorphism
\[
 \bigwedge\nolimits_F^m(J/J^2)\longxrightarrow{\ \sim\ }J^m/J^{m+1}
\]
as one sees on these monomials.  Since $\theta(\langle\!\langle a\rangle\!\rangle)=L(a)$, the assertion about the associated graded rings follows by taking products.  Finally the $dX_i$ freely generate $\Omega^1_{A/F}$.  Differentiating the squarefree monomials gives $\ker d=F\otimes1$, which meets $J$ trivially.
\end{proof}

\subsubsection*{The universal quotient in which the symbols have square one}
Still assuming that $F$ has characteristic two, recall that the additive group of $I^n(F)$ is generated by $n$-fold Pfister forms and is killed by two.  We may therefore ask what remains of $P_n(F)$ if we require each generating symbol to have square one.  In the cubic construction of Lemma~\ref{lem:cubic-factor} we required every element of the group to have cube one.  Here it matters that we require only the generators to have square one, since imposing this condition on every element would force the group to be abelian.

\begin{proposition}\label{prop:quadratic-symbol-quotient}
If $F$ has characteristic two and $n\geq3$, then the quotient of $P_n(F)$ obtained by imposing the relations
\[
 x(a_1,\ldots,a_n)^2=1,\qquad a_1,\ldots,a_n\in F^\times,
\]
is a central extension of $I^n(F)$ by $I^{2n}(F)$.  The extension is natural in $F$.  A symbol maps to the corresponding bilinear Pfister form and the commutator of lifts of $x,y\in I^n(F)$ is $xy\in I^{2n}(F)$.  Squaring lifts gives a quadratic refinement
\[
 q_n:I^n(F)\longrightarrow I^{2n}(F),\qquad
 q_n(x+y)=q_n(x)+q_n(y)+xy,
\]
which vanishes on $n$-fold Pfister forms.
\end{proposition}
To prove the proposition, we first construct a central extension in which to evaluate the symbols.  We would like to realize multiplication of Pfister forms by taking commutators.  Simply using multiplication as a cocycle gives an abelian extension, since multiplication in the Witt ring is commutative.  Lemma~\ref{lem:bilinear-tensor} suggests a way around this difficulty.  We may just as well recover the differential of the product, and the Leibniz rule tells us how to do this.

We give the construction in slightly greater generality since we will use it again over fields of arbitrary characteristic.  The idea is to use the $2$-cocycle $(a,b)\mapsto b\,da$, where $d$ is a derivation.  In characteristic two, the commutator in the resulting extension is given by $b\,da-a\,db=d(ab)$.

\begin{lemma}\label{lem:derivation-words}
Let $A$ be a commutative $\mathbb F_2$-algebra, $M$ an $A$-module and $d:A\to M$ a derivation.  Give $A\times M$ the group law
\[
 (a,u)(b,v)=(a+b,u+v+b\,da).
\]
Suppose $F$ is a field, $n\geq3$, $J\subset A$ is an ideal such that $z^2=0$ for every $z\in J$, and $L:F^\times\to J$ satisfies
\[
 L(ab)=L(a)+L(b)+L(a)L(b),\qquad L(-1)=0,\qquad L(a)L(1-a)=0,
\]
the last identity for $a\ne1$.  Then there is a homomorphism
\[
\begin{aligned}
 x(a_1,\ldots,a_n)&\longmapsto\left(\prod_{i=1}^n L(a_i),0\right)\\
 P_n(F)&\longrightarrow A\times M.
\end{aligned}
\]
The image of every symbol has square one.  The commutator of two consecutive blocks of $n$ entries maps to $(0,d(\prod_{i=1}^{2n}L(a_i)))$.
\end{lemma}
\begin{proof}
We first observe that the map
\[
\begin{aligned}
 (z_1,\ldots,z_n)&\longmapsto(z_1\cdots z_n,0)\\
 J^{\times n}&\longrightarrow A\times M
\end{aligned}
\]
carries addition in each argument to multiplication in the extension.  Indeed, if $p$ is the product of the other $n-1$ entries, then $p^2=p\,dp=0$ since $n-1\geq2$.  Thus $py\,d(px)=0$ for $x,y\in J$.  In particular each such symbol is its own inverse.

We now use Hall's collecting process as in Section~\ref{sec:specialization-affine-line}, grouping the factors of a pointed word $W(s,t)$ according to the variables they involve.  Put $S=L(s)$ and $T=L(t)$.  Since $1+L$ is multiplicative with values in $1+J$, we have $L(1)=0$ and
\[
 L(as^it^j)=1+(1+L(a))(1+S)^i(1+T)^j.
\]
As $S^2=T^2=0$, each entry is a sum of terms involving neither variable, just $S$, just $T$, or both.  Expand each symbol by the additivity just proved.  A term in which a variable occurs twice gives the identity.  Collecting gives a product
\[
 W_\varnothing\,W_s(s)\,W_t(t)\,W_{s,t}(s,t).
\]
The only additional factors are central commutators $(0,d(ab))$, where $a,b$ are the first coordinates of the factors being interchanged.  These too are trivial if a variable occurs twice in $ab$.  Setting successively $(s,t)=(1,1)$, $t=1$ and $s=1$ shows by pointedness that the first three factors are trivial.

The last factor is a product of elements of the form $(cST,0)$ and $(0,d(bST))$, with $c\in J^{n-2}\subset J$ and $b\in A$ independent of $s,t$.  Indeed, at least $n-2$ entries in a symbol contribute constant factors in $J$.  Since $ST\,d(ST)=0$, these elements multiply by addition of coordinates.  We have thus shown that
\[
 W(s,t)=\Phi(L(s)L(t)),\qquad \Phi(z)=(cz,d(bz))
\]
for fixed $c\in J$ and $b\in A$.

We may now use the presentation of Proposition~\ref{prop:short-presentation}.  The values of $\Phi$ on $J$ commute since $c^2=0$, and each has square one since $cz\,d(cz)=0$ for $z\in J$.  The Steinberg relation follows from $L(a)L(1-a)=0$.  Finally, $L(-1)=0$ gives $L(-a)=L(a)$, so
\[
 W(b,a)=W(a,b)=W(-1,b)W(-a,b)^{-1}.
\]
This proves the interchange relation.  The basepoint relation follows from $L(1)=0$, and the commutator formula above gives the last assertion.
\end{proof}

\begin{proof}[Proof of Proposition~\ref{prop:quadratic-symbol-quotient}]
Write $Q$ for the quotient of $P_n(F)$ in the statement.  We first bound the successive quotients of the lower central series using the presentation.  Theorem~\ref{prop:formal-field-consequences} and Proposition~\ref{prop:char-two-witt-comparison} identify
\[
 Q^{\mathrm{ab}}=K_n^{\mathrm{MW}}(F)/2\cong I^n(F),
\]
since the pure symbols generate and $\mathfrak h=2$.  For even $n$ we already have $\Gamma_3Q=1$.  For odd $n$ the field calculation gives $\Gamma_4Q=1$ and $3\Gamma_3Q=0$ (see Step~2 of the proof of Theorem~\ref{prop:formal-field-consequences}).  Indeed, cyclically permuting three blocks of symbols is an even permutation of the entries, so the three terms in the Jacobi identity coincide.  The triple commutator is then trilinear on $Q^{\mathrm{ab}}$, so its values are also killed by two.  Thus in either case $\Gamma_2Q$ is central and, by bilinearity of the commutator, killed by two.  The commutator epimorphism of the same theorem therefore induces a surjection
\[
 I^{2n}(F)\cong K_{2n}^{\mathrm{MW}}(F)/2\longtwoheadrightarrow\Gamma_2Q.
\]

To see that no further relations hold, take $A=F\otimes_{F^2}F$, $J$ the ideal of the diagonal and $L(a)=1+a^{-1}\otimes a$ as above.  We have $L(-1)=0$ and $L(a)L(1-a)=0$, since $1\otimes a-a\otimes1$ is unchanged on replacing $a$ by $1-a$ and has square zero.  Apply Lemma~\ref{lem:derivation-words} with the universal $F$-derivation of $A$.  Since the images of the symbols have square one, the homomorphism factors uniquely through $Q$.  On commutators the composite
\[
 I^{2n}(F)\longtwoheadrightarrow\Gamma_2Q\longrightarrow\Omega^1_{A/F}
\]
sends $\langle\!\langle a_1,\ldots,a_{2n}\rangle\!\rangle$ to $d(\prod_i L(a_i))$.  Thus it is $d\theta$ on $I^{2n}(F)$ and is injective by Lemma~\ref{lem:bilinear-tensor}.  This proves the asserted identification of $\Gamma_2Q$, and the formula for the commutator follows by bilinearity.

The square of a lift of $x\in I^n(F)$ belongs to $\Gamma_2Q$ and is independent of the lift since $\Gamma_2Q$ is central and killed by two.  The formula for the square of a product gives the displayed identity, and an $n$-fold Pfister form lifts to a generating symbol.  The construction is natural in $F$ since both identifications are specified on symbols.
\end{proof}

\begin{proof}[Proof of Theorem~\ref{thm:second-quotient} in characteristic two]
Write $Q$ for the quotient in Proposition~\ref{prop:quadratic-symbol-quotient}.  By that proposition the composite
\[
 K_{2n}^{\mathrm{MW}}(F)\longrightarrow
 \operatorname{gr}_2P_n(F)\longrightarrow\Gamma_2Q\cong I^{2n}(F)
\]
is the quotient map by $\mathfrak h$, as we see on pure symbols.  For even $n$ this proves the assertion since the source of $p_n$ is already $K_{2n}^{\mathrm{MW}}(F)/2\cong I^{2n}(F)$.

For odd $n$, $\rho=0$ and the source of $p_n$ is $K_{2n}^{\mathrm{MW}}(F)$.  We also have $\kappa_np_n=2$ by Proposition~\ref{prop:odd-commutator-kernel}, since $\mathfrak h=2$.  As $K^{\mathrm M}_{2n}(F)$ has no $2$-torsion by Izhboldin's theorem \cite{Izh91}, every element of $\ker(p_n)$ has zero image in $K^{\mathrm M}_{2n}(F)$.  The quotient maps to $K^{\mathrm M}_{2n}(F)$ and $I^{2n}(F)$ are jointly injective by Corollary~\ref{cor:char-two-mw-pullback}, which proves the assertion.  The same corollary identifies the kernel of multiplication by two with $I^{2n+1}(F)$, since $2I(F)=0$.
\end{proof}

The calculation just made supplies the degree-two comparison needed for the analogue of the Magnus--Witt theorem in characteristic two.  Combined with the vanishing results of Section~\ref{sec:kernel} and the identification of the third lower central subgroup in Section~\ref{sec:third-term}, it accounts for every degree.

\begin{corollary}[cf.\ Theorems~\ref{thm:intro-central-series-even} and~\ref{thm:intro-central-series-odd}]\label{cor:char-two-magnus-witt}
If $k$ has characteristic two and $n\geq3$, then the comparison maps \eqref{eq:intro-lie-comparison} are isomorphisms in every degree.
\end{corollary}
\begin{proof}
By Corollary~\ref{cor:second-homology-BKMW} the comparison \eqref{eq:intro-lie-comparison} in degree two is $p_n$, which is an isomorphism by Theorem~\ref{thm:second-quotient} in characteristic two.  In degree one the assertion follows from the identification of the abelianization by $h$.  In degrees $r\geq3$ both sides vanish by Theorem~\ref{thm:commutator-subgroup}(1) and Proposition~\ref{cor:triple-milnor-factorization}, except when $r=3$ and $n$ is odd.  In that case the comparison is the isomorphism of Theorem~\ref{thm:triple-isomorphism}.
\end{proof}

\subsubsection*{Detecting commutators in the Witt ring}
We now allow $F$ to have arbitrary characteristic.  We first explain why passing to $F(t)$ helps recover the image in the Witt ring of a product of symbols from the corresponding commutator.  Contraction allows us to put $t$ in just one of the two symbols.  The commutator in the extension of Lemma~\ref{lem:derivation-words} is the differential of a product.  If we can arrange that $t$ contributes a factor $\xi$ with $d\xi=1$ and that all the other entries are constant for $d$, differentiation simply removes the factor $\xi$.  What remains should be the product of the one-fold Pfister forms associated with the other entries.

To do this, we work in the Witt ring $W(F)$ modulo two.  Indeed, the condition $L(-1)=0$ in Lemma~\ref{lem:derivation-words} requires us to identify $\langle-1\rangle$ with $\langle1\rangle$; since $\langle-1\rangle=-\langle1\rangle$ in $W(F)$, this amounts to reducing modulo two.  As in Proposition~\ref{prop:formal-specialization}, we write each entry as $ut^e$ and retain both the exponent $e$ and the residue of the unit $u$ at $t=0$.

\begin{proposition}\label{prop:contracted-witt-projection}
For $n\geq3$ the composite
\[
 K^{\mathrm{MW}}_{2n-1}(F)\longrightarrow I^{2n-1}(F)
       \longrightarrow W(F)/2W(F)
\]
factors through the contracted commutator map $K^{\mathrm{MW}}_{2n-1}(F)\twoheadrightarrow(\operatorname{gr}_2\FA(n))_{-1}(F)$ obtained from \eqref{eq:refined-epimorphism}.
\end{proposition}
\begin{proof}
Put $R=W(F)/2W(F)$ and $A=R[\xi]/(\xi^2)$.  Take $J$ to be the ideal generated by the image of $I(F)$ and $\xi$.  Since $\langle a\rangle^2=1$, every element of $J$ has square zero.  Lemma~\ref{lem:derivation-words} requires a derivation $d:A\to M$; take $M=A$ and let $d$ be the $R$-linear derivation of $A$ with $d\xi=1$, i.e., $d=\partial/\partial\xi$.  This is well-defined on the quotient by $\xi^2$, since $d(\xi^2)=2\xi=0$ in $A$, and it kills $R$, so that entries other than the contraction variable are constant for $d$.  For the $t$-adic valuation $v$ on $F(t)$, set
\[
 1+L(ut^e)=\langle\bar u\rangle(1+\xi)^e,\qquad u\in F[t]_{(t)}^\times,\quad e\in\Z.
\]
This defines a multiplicative map to $1+J$, and $L(-1)=0$ since $\langle-1\rangle=-1=1$ in $R$.  If $v(a)>0$ or $v(1-a)>0$, one of $L(1-a),L(a)$ is zero.  If $v(a)<0$, the two values coincide and their product again vanishes.  When both valuations are zero the assertion is the Steinberg relation for the residues in the Witt ring.

Restrict a section of $(\operatorname{gr}_2\FA(n))_{-1}(F)$ to the generic point of $\Gm\times\Spec F$, apply Lemma~\ref{lem:derivation-words} over $F(t)$, and take the constant coefficient in $\xi$.  Under the identification $(\KMW_{2n})_{-1}\cong\KMW_{2n-1}$ given by $[t]\alpha\mapsto\alpha$, a pure symbol $[a_1]\cdots[a_{2n-1}]$ is represented before contraction by $[t][a_1]\cdots[a_{2n-1}]$.  Its commutator therefore gives
\[
 \frac{\partial}{\partial\xi}
 \left(\xi\prod_{i=1}^{2n-1}(1+\langle a_i\rangle)\right)
 =\langle\!\langle a_1,\ldots,a_{2n-1}\rangle\!\rangle
 \quad\text{in }R.
\]
Indeed, $L(t)=\xi$ while $L(a)=1+\langle a\rangle$ for $a\in F^\times$.  This proves the factorization on generators.  Notice that if $t$ occurred in both symbols the product would contain $\xi^2$ and the calculation would give zero.  We will encounter precisely this distinction in Section~\ref{sec:contractions}.
\end{proof}

\begin{corollary}\label{cor:witt-nonvanishing}
Over any field, if $n\geq4$ is even, the nilpotence class of $\FA(n)$ is exactly two.  If $n\geq3$ is odd, even $(\ker\kappa_n)_{-1}$ is nonzero.
\end{corollary}
\begin{proof}
Let $F=k(\sqrt{-1})(a_1,\ldots,a_m)$ with the $a_i$ algebraically independent.  Then $2W(F)=0$ and $\langle\!\langle a_1,\ldots,a_m\rangle\!\rangle$ is anisotropic.  Indeed, we may adjoin one variable $a$ at a time and pass to Laurent series in $a$.  By \cite[Lemma~19.5]{EKM08}, if a form $\varphi$ is anisotropic over the coefficient field, then $\varphi\perp\langle-a\rangle\varphi$ is anisotropic over the Laurent series field.

Taking $m=2n-1$ in Proposition~\ref{prop:contracted-witt-projection} gives a nonzero commutator after one contraction.  This proves the even-degree assertion by the upper bound of Theorem~\ref{thm:comparison} and its characteristic-two counterpart, Theorem~\ref{thm:char-two-strong-comparison}.  For odd $n$ take $m=2n$ and use instead
\[
 \eta[a_1]\cdots[a_{2n}]\in K^{\mathrm{MW}}_{2n-1}(F).
\]
Its image in $W(F)$ is again the indicated Pfister form up to sign, so it gives a nonzero class under $(p_n)_{-1}$.  Its image under $(\kappa_n)_{-1}$ vanishes because $\mathfrak h\eta=0$.
\end{proof}

\subsubsection*{Passing to homology with coefficients modulo two}
Let us return to the proof of Theorem~\ref{thm:second-quotient} in characteristic different from two.  To determine the kernel of $p_n$ we must compute the image of $\delta_n$ in \eqref{eq:commutator-kernel-homology}.  Since this image is killed by two, it is tempting to reduce everything modulo two.  However, an element of order two in the target may itself be divisible by two.  We would therefore like to pass to homology with coefficients modulo two in the source while retaining the entire subgroup of elements killed by two in the target.

Recall that $\delta_n$ is induced by multiplication on the exterior square of $\KMW_n$.  The following observation about alternating pairings will allow us to make the desired passage to coefficients modulo two.

\begin{lemma}\label{lem:alternating-bar}
Suppose $A$ and $D$ are abelian groups and $\psi:A\times A\to D$ is an alternating bilinear map.  Write $E$ for the central extension with underlying set $A\times D$ and product
\[
 (a,s)(b,t)=(a+b,s+t+\psi(a,b)).
\]
There is a natural homomorphism $\bar p$ making the following diagram commute, where the top row is induced by the projection to $A$ and the pairing $\psi$, the left vertical arrow is reduction and $D[2]=\ker(2:D\to D)$.
\[
\begin{tikzcd}
 H_2(BE,\Z)\arrow[r]\arrow[d] & H_2(BA,\Z)=\bigwedge^2 A\arrow[r] & D\\
 H_2(BE,\mathbb F_2)\arrow[rr,"\bar p"'] && D[2]\arrow[u,hook]
\end{tikzcd}
\]
\end{lemma}
\begin{proof}
Write $\operatorname{pr}:E\to A$ for the projection and $p:\bigwedge^2 A\to D$ for the homomorphism induced by $\psi$.  For a group $G$, let $\mathrm{Bar}_*(G)$ be the normalized integral bar complex, so that $\partial[x|y]=[y]-[xy]+[x]$ on $2$-chains.  The pairing and the second coordinate on $E$ define homomorphisms on chains, given on generators by
\[
\begin{aligned}
 [a|b]&\longmapsto\psi(a,b) &\qquad [(a,t)]&\longmapsto t\\
 \Psi\colon\mathrm{Bar}_2(A)&\longrightarrow D, & \sigma\colon\mathrm{Bar}_1(E)&\longrightarrow D.
\end{aligned}
\]
These are well-defined on normalized chains since $\psi(a,0)=\psi(0,b)=0$ and the identity of $E$ is $(0,0)$.  The product in $E$ gives $\sigma\partial=-\Psi\operatorname{pr}_*$.  Since $\psi$ is bilinear it is a $2$-cocycle, so $\Psi$ vanishes on boundaries.  On cycles $\Psi$ induces $2p$, since $a\wedge b$ is represented by $[a|b]-[b|a]$ and $\psi$ is alternating.  In particular $p\operatorname{pr}_*$ takes values in $D[2]$.  To extend it to homology modulo two we must also account for chains whose boundary is twice a $1$-chain.

Lift a cycle modulo two to an integral chain $c$ with $\partial c=2u$.  The class $a$ of $\operatorname{pr}_*u$ in $H_1(BA,\Z)=A$ is killed by two.  Choose a chain $d$ with $\partial d=\operatorname{pr}_*u-[a]$.  Since $\partial[a|a]=2[a]$, we can define the desired map by the following rule.
\[
\begin{aligned}
 \bar c&\longmapsto p\bigl(\operatorname{pr}_*c-2d-[a|a]\bigr)+\Psi(d)+\sigma(u)\\
 \bar p\colon H_2(BE,\mathbb F_2)&\longrightarrow D[2].
\end{aligned}
\]
Indeed, the argument of $p$ is a cycle, and doubling the expression gives $\Psi(\operatorname{pr}_*c)+2\sigma(u)=0$.  Replacing $d$ by $d+z$ for a cycle $z$ changes the expression by $-2p(z)+\Psi(z)=0$.  Replacing $c$ by $c+2e$, we may replace $u$ by $u+\partial e$ and $d$ by $d+\operatorname{pr}_*e$.  The change is $\Psi(\operatorname{pr}_*e)+\sigma(\partial e)=0$.  Adding an integral boundary to $c$ has no effect.

For two such chains with associated elements $a,b\in A[2]$, we may take $d+d'+[a|b]$ for their sum.  The additional cycle in the argument of $p$ is
\[
 [a|a]+[b|b]-[a+b|a+b]-2[a|b].
\]
Its class is $a\wedge b$.  By naturality it suffices to check this for the two generators of $(\Z/2)^2$.  In this case the integral second homology is cyclic of order two, and the cocycle $((i,j),(r,s))\mapsto is$ modulo two evaluates to one on the displayed cycle.  Thus the two extra terms in the formula for $\bar p$ sum to $2\psi(a,b)=0$.  This proves additivity.  The construction is natural with respect to homomorphisms of $A$ and $D$ preserving the pairing, since it is independent of the choices.  For an integral cycle we may take $u=d=0$.
\end{proof}

We apply Lemma~\ref{lem:alternating-bar} to the alternating pairing of Corollary~\ref{cor:second-homology-BKMW}.  Recall from \eqref{eq:commutator-kernel-homology} that $\delta_n$ takes values in the source of $p_n$.

\begin{corollary}\label{cor:delta-mod-two}
Suppose $n\geq3$.  There is a homomorphism $\bar\delta_n$ making the following square commute, where the left vertical arrow is reduction modulo two.
\begin{equation}\label{eq:delta-mod-two}
\begin{tikzcd}
 \widetilde{\mathbf H}_1^{\aone}(\Gm[\wedge n])\arrow[r,"\delta_n"]\arrow[d]&
 \dfrac{\KMW_{2n}}{(1+\epsilon^{n^2})\KMW_{2n}+\rho^{n-2}\KMW_{n+2}}\\
 \widetilde{\mathbf H}_1^{\aone}(\Gm[\wedge n];\mathbb F_2)\arrow[r,"\bar\delta_n"']&
 \left(\dfrac{\KMW_{2n}}{(1+\epsilon^{n^2})\KMW_{2n}+\rho^{n-2}\KMW_{n+2}}\right)[2]\arrow[u,hook]
\end{tikzcd}
\end{equation}
\end{corollary}
\begin{proof}
We would like to apply Lemma~\ref{lem:alternating-bar} to the pairing on $\KMW_n$ given by multiplication.  The lemma concerns groups and their ordinary homology, whereas $\delta_n$ is defined using sheaves and $\aone$-homology.  We first form the relevant central extension of sheaves (Step~1) and sheafify the square of the lemma (Step~2).  We then explain how to pass from ordinary homology to $\aone$-homology, first in the lowest degree in which a complex has homology (Step~3) and then for the bar complex in question (Step~4).  Finally we compare the result with $\delta_n$ (Step~5).

By Proposition~\ref{prop:arbitrary-field}, the sheaves and maps in \eqref{eq:commutator-kernel-homology} and the change of coefficients in $\aone$-homology are pulled back from the prime field.  We may therefore carry out the construction over that field, which is perfect.

\emph{Step 1: the central extension.}  Write $\mathbf{D}$ for the source of $p_n$.  For each smooth $U$ we have the alternating pairing
\[
\begin{aligned}
 (a,b)&\longmapsto \text{the image of }ab\\
 \KMW_n(U)\times\KMW_n(U)&\longrightarrow\mathbf{D}(U)
\end{aligned}
\]
of Corollary~\ref{cor:second-homology-BKMW}.  The group law of Lemma~\ref{lem:alternating-bar} on $\KMW_n(U)\times\mathbf{D}(U)$ is compatible with restriction, so these groups are the sections of a central extension $\mathbf{E}$ of $\KMW_n$ by $\mathbf{D}$.  It is strongly $\aone$-invariant since strongly invariant sheaves of groups are closed under extensions \cite[Lemma 3.1.14(2)]{AFH22}.

\emph{Step 2: ordinary homology.}  By naturality in Lemma~\ref{lem:alternating-bar}, the homomorphisms
\[
 H_2(B(\mathbf{E}(U)),\mathbb F_2)\xrightarrow{\ \bar p\ }\mathbf{D}(U)[2]
\]
are compatible with restriction, as are the other maps in the square of that lemma.  Since Nisnevich sheafification is exact, sheafifying gives a commutative square relating the ordinary homology sheaves of $B\mathbf{E}$ with integral coefficients and with coefficients modulo two to $\mathbf{D}$ and $\mathbf{D}[2]$, respectively.

\emph{Step 3: $\aone$-homology in the lowest degree.}  We use the same argument as Morel in the proof of \cite[Theorem~6.35]{Mor12}.  Suppose a complex of Nisnevich sheaves of abelian groups has no homology below degree $j$.  We claim that in degree $j$ its $\aone$-homology sheaf is the universal strictly $\aone$-invariant sheaf receiving a morphism from its ordinary homology sheaf.

Indeed, by stable $\aone$-connectivity \cite[Theorem~6.22 and Corollary~6.23]{Mor12}, the localized complex still has no homology below degree $j$, and its homology sheaves are strictly $\aone$-invariant.  Let $\mathbf{M}$ be a strictly $\aone$-invariant sheaf placed in degree $j$.  For either complex, giving a morphism to $\mathbf{M}$ in the derived category amounts to giving a morphism to $\mathbf{M}$ from its $j$th homology sheaf.  Since $\mathbf{M}$ is $\aone$-local, localization induces a bijection between these two sets of morphisms, which proves the claim.

\emph{Step 4: the bar complex of $\mathbf{E}$.}  We would like to apply Step~3 with $j=2$, but the reduced bar complex of $\mathbf{E}$ already has homology in degree one.  As in Lemma~\ref{lem:second-homology-BA}, the point is that this first homology sheaf is strictly $\aone$-invariant, for both choices of coefficients.

With integral coefficients the first homology sheaf is the abelianization of $\mathbf{E}$.  The commutator of $(a,s)$ and $(b,t)$ is $(0,2ab)$ since the pairing is alternating.  As products generate $\mathbf{D}$ locally, we have $[\mathbf{E},\mathbf{E}]=2\mathbf{D}$, and $H_1(B\mathbf{E},\Z)$ is an extension of $\KMW_n$ by $\mathbf{D}/2$.  With coefficients modulo two we must also divide by squares.  Since $(a,s)^2=(2a,2s)$, the sheaf $H_1(B\mathbf{E},\mathbb F_2)$ is an extension of $\KMW_n/2$ by $\mathbf{D}/2$.  The outer terms of both extensions are strictly $\aone$-invariant, being cokernels of maps of such sheaves \cite[Corollary~6.24]{Mor12}, and hence so are the extensions themselves.

For either choice of coefficients, write $C$ for the reduced bar complex of $\mathbf{E}$ and consider the truncation triangle
\[
 \tau_{\geq2}C\longrightarrow C\longrightarrow\Sigma H_1(C)\longrightarrow\Sigma\tau_{\geq2}C.
\]
Its third term is $\aone$-local by what we have just shown, so localization does not change it.  As it has homology only in degree one, the map $\tau_{\geq2}C\to C$ induces an isomorphism on second homology both before and after $\aone$-localization.  Applying Step~3 to $\tau_{\geq2}C$, we conclude that the second $\aone$-homology sheaf of $B\mathbf{E}$ is the universal strictly $\aone$-invariant sheaf receiving a morphism from its ordinary second homology sheaf.

The targets $\mathbf{D}$ and $\mathbf{D}[2]$ of the two horizontal maps in the square of Step~2 are strictly $\aone$-invariant.  These maps therefore factor uniquely through second $\aone$-homology.  By uniqueness the resulting maps still commute with reduction modulo two.

\emph{Step 5: comparison with $\delta_n$.}  The pointed symbol map $\Gm[\wedge n]\to \KMW_n$ lifts to $\mathbf{E}$ by taking the second coordinate to be zero.  Thus the map $\Sigma\Gm[\wedge n]\to B\KMW_n$ used to define $\delta_n$ factors through $B\mathbf{E}$.  Precomposing the square obtained in Step~4 with the maps on second $\aone$-homology induced by $\Sigma\Gm[\wedge n]\to B\mathbf{E}$ and applying the suspension isomorphism, we obtain the square \eqref{eq:delta-mod-two}, whose lower arrow is by definition $\bar\delta_n$.

It remains to identify its upper arrow.  The composite across the top of the diagram in Lemma~\ref{lem:alternating-bar} is induced by the projection to $B\KMW_n$ followed by multiplication on the exterior square.  By Proposition~\ref{prop:commutator-kernel-homology}, precomposing with the map induced by $\Sigma\Gm[\wedge n]\to B\mathbf{E}$ gives $\delta_n$.
\end{proof}

\subsubsection*{Generation by fixing all but two entries}
The commutativity of two universal symbols with the same last $n-2$ entries accounts for the relation $\rho^{n-2}\KMW_{n+2}=0$ in the source of $p_n$.  We must still explain why imposing this relation suffices to make $\delta_n$ in \eqref{eq:commutator-kernel-homology} vanish.  Having passed to coefficients modulo two in Corollary~\ref{cor:delta-mod-two}, we can do so rather directly: the homology group itself is generated by fixing all but two entries.\footnote{Compare \cite[Lemma~5.9 and Proposition~5.10]{Du26b}, where the same generation assertion is obtained, also using the stabilization theorem of \cite{ABH26}.}

\begin{theorem}\label{thm:weight-two-generation}
Suppose $k$ is a perfect field of characteristic different from two, $F/k$ is a finitely generated extension and $n\geq3$.  For $\mathbf t=(t_1,\ldots,t_{n-2})\in(F^\times)^{n-2}$, consider the pointed map
\[
\begin{aligned}
 (a,b)&\longmapsto(a,b,t_1,\ldots,t_{n-2})\\
 i_{\mathbf t}\colon\Gm[\wedge 2]&\longrightarrow\Gm[\wedge n]
\end{aligned}
\]
over $F$.  Then the homomorphism
\[
 \bigoplus_{\mathbf t\in(F^\times)^{n-2}}
 \widetilde{\mathbf H}^{\aone}_1(\Gm[\wedge 2];\mathbb F_2)(F)
 \xrightarrow{\ \sum (i_{\mathbf t})_*\ }
 \widetilde{\mathbf H}^{\aone}_1(\Gm[\wedge n];\mathbb F_2)(F)
\]
is surjective.
\end{theorem}

As usual, we may take the $t_i$ to be units on a common smooth model of $F$ after shrinking it.  Thus the homomorphisms in the statement are defined by taking the filtered colimit over such models.  In particular, we do not require $F$ to be perfect.  Before proving Theorem~\ref{thm:weight-two-generation}, let us see why it settles the question about commutators.

\begin{proof}[Proof of Theorem~\ref{thm:second-quotient} assuming Theorem~\ref{thm:weight-two-generation}]
It remains to treat the case of characteristic different from two.  By Proposition~\ref{prop:arbitrary-field} we may work over the prime field.  By \eqref{eq:commutator-kernel-homology} and Corollary~\ref{cor:delta-mod-two} it suffices to show that $\bar\delta_n$ vanishes.  Since its target is strictly $\aone$-invariant, we may check vanishing over finitely generated extension fields.  By Theorem~\ref{thm:weight-two-generation} we need only compute $\bar\delta_n(i_{\mathbf t})_*$.

As in the proof of Corollary~\ref{cor:delta-mod-two}, write $\mathbf{D}$ for the source of $p_n$ and $\mathbf E$ for the central extension of $\KMW_n$ by $\mathbf D$ defined by multiplication.  Work over a smooth model on which the $t_i$ are units and put $u=[t_1]\cdots[t_{n-2}]$.  Appending $\mathbf t$ induces right multiplication by $u$ on Milnor--Witt symbols.  For $a,b$ in $\KMW_2$ we have
\[
 (au)(bu)=ab\rho^{n-2}u=0\quad\text{in }\mathbf{D},
\]
since $[t_i]^2=\rho[t_i]$ and $\epsilon\rho=\rho$.  Thus the lift of the symbol with last entries $\mathbf t$ used in Corollary~\ref{cor:delta-mod-two} factors as
\[
\begin{aligned}
 (x,y)&\longmapsto [x][y]&&\longmapsto ([x][y]u,0)\\
 \Gm[\wedge 2]&\longrightarrow\KMW_2&&\longrightarrow\mathbf E,
\end{aligned}
\]
where the second arrow is a \emph{homomorphism}.  Indeed, it is induced by the map from the zero pairing on $\KMW_2$ with values in $0$ to the pairing on $\KMW_n$ with values in $\mathbf{D}$.  Naturality in Lemma~\ref{lem:alternating-bar} now gives the commutative square
\[
\begin{tikzcd}
 \mathbf H^{\aone}_2(B\KMW_2;\mathbb F_2)\arrow[r]\arrow[d] &
 \mathbf H^{\aone}_2(B\mathbf E;\mathbb F_2)\arrow[d,"\bar p"]\\
 0\arrow[r]&\mathbf D[2].
\end{tikzcd}
\]
Here we pass to $\aone$-homology as in Corollary~\ref{cor:delta-mod-two}, observing that the first homology on the left is $\KMW_2/2$.  Precomposing with the homomorphism induced by $\Sigma\Gm[\wedge2]\to B\KMW_2$ adjoint to the symbol map and passing to the generic point gives $\bar\delta_n(i_{\mathbf t})_*=0$.
\end{proof}

\subsubsection*{From $\aone$-homology to the first stable stem}
To prove a generation statement of the form appearing in Theorem~\ref{thm:weight-two-generation}, we pass to the stable motivic homotopy category.  The advantage of doing so is that appending a unit then amounts to multiplication by an element of $\KMW_1$.

To fix conventions, we write $\mathbf1$ for the motivic sphere spectrum and refer to $\boldsymbol\pi_{i+j,j}\mathbf1$ as the $i$th stable stem in weight $j$.  Thus Morel's computation of the zeroth stable stem gives $\boldsymbol\pi_{-j,-j}\mathbf1\cong\KMW_j$, and multiplication by the class of a unit lowers the weight by one while preserving the stem.  For a spectrum $E$ write $E/2$ for the cofiber of multiplication by two.  We will only use the action of $\mathbf1$ on $\mathbf1/2$.

We will show that in the first stable stem with coefficients modulo two every class in weight $-n$ is a sum of products of classes in weight $-2$ with $n-2$ units.  It is worth emphasizing that, locally at two, we obtain the generators in weight zero by applying the stabilization theorem of \cite{ABH26} to the unstable computation of $\boldsymbol\pi_3^{\aone}(\A^3\setminus0)$ in joint work with Fasel \cite{AF15}.  These generators arise from two more instances of the Hopf construction of Section~\ref{sec:geometry}.  Passing to the other weights will involve the annihilators of two very simple Pfister forms.  For the proof of Theorem~\ref{thm:second-quotient} we need only this generation assertion.\footnote{The form of the first stable motivic stem in weight zero was conjectured by Morel (private communication).  The computations of \cite{AF15} led Fasel and the author to an unstable version of the conjecture (see \cite[Conjecture~7 and Remark~8]{AF13}), and the author spoke about these questions at Harvard in the fall of 2012 (see \cite[\S1.3]{OO14}).  After inverting the characteristic exponent, Ormsby and {\O}stv{\ae}r confirmed Morel's conjecture over fields of characteristic different from two and three and cohomological dimension at most two \cite{OO14}, and the general case is due to R\"ondigs, Spitzweck and {\O}stv{\ae}r \cite{RSO19}.  At the time the absence of a Freudenthal theorem for $\mathbb P^1$-suspension made it difficult to pass between the stable and unstable statements, a problem rectified by the stabilization results of \cite{ABH26}.}

We begin by comparing $S^1$-stabilization and $\mathbb P^1$-stabilization, paying particular attention to the case of two units.

\begin{lemma}\label{lem:weight-two-stabilization}
Suppose $k$ is perfect of characteristic exponent $e$ and $j\geq2$.  After inverting $e$ the stabilization map
\[
 \boldsymbol\pi_1(\Sigma^\infty_{S^1}\Gm[\wedge j])
 \longrightarrow \boldsymbol\pi_{1-j,-j}\mathbf1
\]
is an isomorphism for $j\geq3$ and an epimorphism for $j=2$.  The same assertions hold upon taking the cofiber of multiplication by two on both spectra.
\end{lemma}
\begin{proof}
Consider the telescope $X$ of the degree $e$ map on the simplicial sphere factor of $\Sigma^j\Gm[\wedge j]=S^{2j,j}$.  In the terminology of \cite[Definition~3.1.3]{ABH26}, $X$ belongs to $O(S^{2j,j})$, since this class contains $S^{2j,j}$ and is closed under colimits \cite[Lemma~3.1.6 and Example~3.1.13]{ABH26}.  In particular $X$ is $(j-1)$-connected.  Its $S^1$-suspension spectrum is obtained by inverting $e$, so the homotopy sheaves of $X$ are uniquely $e$-divisible \cite[Proposition~2.2.17]{ABH26}.  By the $\mathbb P^1$-suspension theorem \cite[Theorems~6.2.1 and~6.3.3]{ABH26}, the fiber of
\[
 X\longrightarrow\Omega^\infty\Sigma^\infty X
\]
belongs to $O(S^{4j-1,2j})$ and is therefore $(2j-2)$-connected \cite[Lemma~3.1.19]{ABH26}.

In degree $j+1$ this gives an isomorphism if $j\geq3$ and an epimorphism if $j=2$.  The map factors through $S^1$-stabilization, which is an isomorphism in this degree when $j\geq3$ by simplicial Freudenthal \cite[Theorem~6.61]{Mor12}.  For $j=2$ the surjectivity of the composite already suffices.  Desuspending $j$ times gives the assertion.  In degree $j$ both stabilizations give isomorphisms, identifying the zeroth homotopy sheaves after desuspension with $\KMW_j[1/e]$.  The assertion with coefficients now follows from the exact sequences for multiplication by two.
\end{proof}

The Hurewicz homomorphism
\[
 \boldsymbol\pi_1\bigl((\Sigma^\infty_{S^1}\Gm[\wedge j])/2\bigr)
 \longrightarrow\widetilde{\mathbf H}^{\aone}_1(\Gm[\wedge j];\mathbb F_2)
\]
is surjective.  Indeed, the cofiber of the unit $\mathbb S\to H\Z$ of ordinary spectra is $2$-connective.  Smashing with the simplicial suspension spectrum of $\Gm[\wedge j]$, taking the cofiber of two and applying $\aone$-localization preserve this bound \cite[Theorem~6.22]{Mor12}.  The same argument gives surjectivity with integral coefficients.\footnote{It is perhaps striking that the Hopf map $\eta$ is already visible in $\aone$-homology.  Indeed, by \eqref{eq:ordered-hopf} and suspension it induces the nonzero homomorphism $\KMW_2\to\widetilde{\mathbf H}^{\aone}_0(\Gm)\cong\KMW_1$ sending $[a][b]$ to $[ab]-[a]-[b]$.  On the other hand, the multiples of the simplicial Hopf map constitute precisely the kernel of the integral $S^1$-stable Hurewicz homomorphism in degree one.  Indeed, the unit extends to a map from the cofiber of the stable simplicial Hopf map to $H\Z$.  The cofiber of this extension is $3$-connective, so the argument just given applies.  We pursue this observation in a separate note \cite{Aso26}.}

Suppose henceforth that $k$ is perfect of characteristic different from two.  We may work locally at the prime two throughout the proof of Theorem~\ref{thm:weight-two-generation}.  Indeed, the homotopy groups of a cofiber of two are extensions of groups killed by two, and the homology groups in question are killed by two.  In particular, the characteristic exponent is invertible.  To keep track of the two stabilization maps, put $u=[t_1]\cdots[t_{n-2}]$.  Evaluating at $F$, we have a commutative diagram
\[
\begin{tikzcd}[column sep=small]
 \pi_{-1,-2}(\mathbf1/2)
 \arrow[d,"{-}\cdot u"']&
 \pi_1\bigl((\Sigma^\infty_{S^1}\Gm[\wedge2])/2\bigr)
 \arrow[l,two heads]\arrow[r,two heads]\arrow[d,"(i_{\mathbf t})_*"]&
 \widetilde{\mathbf H}^{\aone}_1(\Gm[\wedge2];\mathbb F_2)\arrow[d,"(i_{\mathbf t})_*"]\\
 \pi_{1-n,-n}(\mathbf1/2)&
 \pi_1\bigl((\Sigma^\infty_{S^1}\Gm[\wedge n])/2\bigr)
 \arrow[l,"\sim"']\arrow[r,two heads]&
 \widetilde{\mathbf H}^{\aone}_1(\Gm[\wedge n];\mathbb F_2).
\end{tikzcd}
\]
Indeed, the stable class of the pointed map $S^0\to\Gm$ given by $t_i$ is $[t_i]$.  Thus to prove generation on the right it suffices to prove generation on the left.  Notice where we have used $n\geq3$.  We need injectivity of stabilization in the bottom row, but only surjectivity in the top row.

\subsubsection*{Two more Hopf constructions}
Recall that the Hopf construction applied to multiplication on $\Gm$ gives $\eta$.  Apply the same construction to multiplication on the simplicial circle (modeled by the simplicial abelian group $B\Z$) and on $\mathrm{SL}_2\simeq\A^2\setminus0$, respectively.  We obtain maps
\[
 \eta_{\mathrm{top}}:S^{3,0}\longrightarrow S^{2,0},
 \qquad
 \nu:S^{7,4}\longrightarrow S^{4,2}.
\]
The former is the classical Hopf map viewed as a map of constant simplicial sheaves.  We use the same notation for their stabilizations.  Both have homotopy degree one, but their weights are $0$ and $2$, respectively.  We will use the calculation of \cite{AF15} to show that these two maps generate in weight zero, and then explain how to pass from weight zero to all weights.

\begin{lemma}\label{lem:hopf-weight-zero}
Over a perfect field of characteristic different from two, locally at two, the homomorphism
\[
 \KMW_2\oplus\KMW_0\xrightarrow{\ (\nu,\eta_{\mathrm{top}})\ }
 \boldsymbol\pi_{1,0}\mathbf1
\]
is surjective.
\end{lemma}
\begin{proof}
\emph{The stabilization of $\A^3\setminus0$.}  Suppose first that $k$ is infinite.  The map
\[
 S^{5,3}\simeq\A^3\setminus0\simeq\mathrm{SL}_4/\mathrm{Sp}_4
 \longrightarrow\mathrm{GL}/\mathrm{Sp}
 \simeq\Omega^\infty\Sigma^{5,3}\mathrm{KQ}
\]
to the space representing hermitian $K$-theory \cite[Theorem~8.4]{ST15} induces an isomorphism on $\boldsymbol\pi_2^{\aone}$ and an exact sequence
\[
 \KMW_5\longrightarrow\boldsymbol\pi_3^{\aone}(\A^3\setminus0)
 \longrightarrow\mathbf{GW}_4^3\longrightarrow0
\]
by \cite[Proposition~4.2.2 and proof of Theorem~4.3.1]{AF15}.  The first arrow is induced by the connecting map $S^{8,5}\to S^{5,3}$ of \cite[\S5.2]{AF15}.  Write $\alpha\in\pi_{3,2}\mathbf1(k)$ for its stabilization.

By simplicial Freudenthal the map on $\boldsymbol\pi_3^{\aone}$ to the $S^1$-stable group is surjective.  By Lemma~\ref{lem:weight-two-stabilization} with $j=3$ the latter is already $\boldsymbol\pi_{-2,-3}\mathbf1$.  Contracting three times therefore gives an exact sequence
\begin{equation}\label{eq:hopf-weight-zero}
 \KMW_2\xrightarrow{\ \alpha\ }\boldsymbol\pi_{1,0}\mathbf1
 \longrightarrow\mathbf{GW}_1^0\longrightarrow0.
\end{equation}
Indeed, the map to hermitian $K$-theory factors through stabilization by adjunction, and contraction is exact.  The desuspended adjoint $\mathbf1\to\mathrm{KQ}$ is given by an element of $GW(k)_{(2)}$.  This element is a unit since the map on $\boldsymbol\pi_2^{\aone}$ above, contracted three times, is multiplication by this element on $\mathbf{GW}_{(2)}$ and is an isomorphism.

\emph{The simplicial Hopf map.}  We check that the image of $\eta_{\mathrm{top}}$ generates the last term of \eqref{eq:hopf-weight-zero} over $\mathbf{GW}_{(2)}$.  By the preceding observation we may use the unit of $\mathrm{KQ}$ to make this calculation.  In the group completion of a symmetric monoidal groupoid, multiplication by the stable Hopf map takes an object $V$ to the class of the automorphism interchanging the summands of $V\oplus V$ \cite[\S3, Propositions~3.3--3.4]{JO12}.  Apply this observation to symmetric bilinear spaces over a field with orthogonal sum \cite[\S7, Lemma~7.4, Proposition~7.6 and proof of Proposition~7.7]{HJNY22}.  Interchanging the two copies of $\langle a/2\rangle$ is reflection in the vector $(1,-1)$ of norm $a$.  Every reflection is the orthogonal sum of $-1$ on such a line and an identity, so its class is obtained in this fashion.  The assertion follows from the Cartan--Dieudonn\'e theorem since the classes of orthogonal automorphisms generate $GW_1^0$.

\emph{The Hopf map of $\mathrm{SL}_2$.}  By \cite[Proposition~5.2.1]{AF15} the connecting map generates $[S^{8,5},S^{5,3}]_{\aone,*}$ over $GW(k)$.  In particular $\Sigma^{1,1}\nu$ is a multiple of that map by some $a\in GW(k)$.  It suffices to see that $a$ has odd rank.  Indeed, any element of odd rank is a unit in $GW(k)_{(2)}$.  To see this, diagonalize the forms occurring in it and consider the finite subgroup of square classes generated by their entries.  The group ring of this elementary abelian $2$-group over $\Z_{(2)}$ is local, as one sees by reduction modulo two, and an element of odd augmentation is a unit.

We recall why $\Sigma^{1,1}\nu$ is not divisible by two even over an algebraic closure, where the rank identifies the Grothendieck--Witt ring with $\Z$.  The argument is the direct motivic analog of the classical computation of the Hopf invariant of $S^7\to S^4$ by identifying its mapping cone with the quaternionic projective plane.

Panin and Walter's $\mathrm{HP}^n$ parametrizes nondegenerate planes in a symplectic space of dimension $2n+2$.  Let $U$ be the tautological rank two bundle on $\mathrm{HP}^1\cong Q_4\simeq S^{4,2}$.  Its symplectic frame bundle is the geometric Hopf map $Q_7\to Q_4$ (see \cite[Example~4.3.1]{ADF17}).  Indeed, $Q_7$ parametrizes pairs $(v,w)$ in $\A^4$ with symplectic pairing $1$.  Sending a frame to its first vector in the plane it spans gives an affine line bundle over the complement of the zero section in $U$.  Forgetting the plane as well gives an affine $3$-space bundle $Q_7\to\A^4\setminus0$.

To compare this description with the Hopf construction, put $G=\mathrm{SL}_2$.  As in the proof of Proposition~\ref{prop:degree-one-schreier}, the join projection $G*G\to\Sigma G$ is the Hopf construction on $(g,h)\mapsto g^{-1}h$, so up to inversion in the first factor it is $\nu$.  Consider the classifying maps of the two $G$-torsors
\[
 \Sigma G\longrightarrow BG\longleftarrow\mathrm{HP}^1.
\]
Their $\aone$-homotopy fibers are $G*G$ and $Q_7$, respectively, by \cite[Theorem~2.3.3]{AWW17} since $G$ is $\aone$-connected.  Both fibers are equivalent to $S^{7,4}$, which is $\aone$-$2$-connected.  Thus both maps induce isomorphisms on $\boldsymbol\pi_2^{\aone}$ and, contracting twice, bijections on $[S^{4,2},-]_{\aone,*}$ \cite[Theorem~6.13]{Mor12}.  Since both sources are equivalent to $S^{4,2}$, each classifying map lifts through the other.  By uniqueness up to homotopy the lifts are inverse equivalences, and comparison of the fibers identifies the two Hopf maps.

The affine line bundle above thus identifies the cofiber of $\nu$ with the Thom space of $U$.  By Panin and Walter this is $\mathrm{HP}^2$ \cite[Theorem~7.5 and diagram~(7.5)]{PW23} (see also \cite[Proposition~3.3.2]{AF14v1}).  Under this identification the zero section corresponds to the inclusion $\mathrm{HP}^1\subset\mathrm{HP}^2$.  Their quaternionic projective bundle theorem \cite[Theorem~8.1]{PW22} gives
\[
 \mathrm{CH}^*(\mathrm{HP}^2)\cong\Z[x]/(x^3),
\]
where $x$ is the second Chern class of the tautological bundle, of bidegree $(4,2)$ in motivic cohomology.  We use the same letter for its reduction modulo two.

Thus $\mathrm{Sq}^4(x)=x^2\ne0$ by \cite[\S9, especially Lemma~9.8]{Voe03ops}.  This operation commutes with $\Gm$-suspension.  If $\Sigma^{1,1}\nu$ were twice a map $f$, precomposing $f$ by the simplicial degree two map on its source would induce a map from the cofiber of $\Sigma^{1,1}\nu$ to that of $f$, the identity on the bottom sphere and of degree two on the top sphere.  In reduced cohomology with coefficients modulo two, restriction to the bottom sphere is an isomorphism in bidegree $(5,3)$ and collapse of the bottom sphere induces an isomorphism in bidegree $(9,5)$, by the cofiber sequences.  Thus the suspended class would be pulled back from the cofiber of $f$, while pullback in bidegree $(9,5)$ would be zero, contradicting naturality of $\mathrm{Sq}^4$.  This proves the odd rank assertion, so we may replace $\alpha$ by $\nu$ in \eqref{eq:hopf-weight-zero}.

\emph{Finite base fields.}  We have used the infinitude hypothesis in appealing to \cite{AF15}.  For $k$ finite, pass to the union of the extensions of $k$ of degrees $3^r$, $r\geq0$.  For any finitely generated $F/k$, an expression for a class over the compositum descends to a finite stage $L/F$ of odd degree by continuity \cite[Lemmas~A.2 and~A.7]{Hoy15}.  Transfer along $L/F$ commutes with multiplication by the two Hopf maps, since both are defined over $k$.  The composite of restriction and transfer is multiplication by the trace form \cite[Theorem~1.9]{Hoy14}, a unit locally at two by the odd rank observation above.  This proves surjectivity over $F$.
\end{proof}

\subsubsection*{From weight zero to all weights}
One might worry that the three contractions used to obtain \eqref{eq:hopf-weight-zero} have lost some information.  Indeed, $\boldsymbol\pi_{1-n,-n}\mathbf1$ also maps to the sheaf of motivic cohomology in bidegree $(n-1,n)$, a contribution invisible in weight zero.  We first separate off precisely this part of the calculation.

Recall that a motivic spectrum is called \emph{effective} if it belongs to the localizing subcategory of $\mathrm{SH}(k)$ generated by the suspension spectra $\Sigma^\infty U_+$ of smooth schemes $U$.  Thus we allow arbitrary simplicial suspensions and desuspensions in forming this subcategory.  Smashing with $\Gm$ preserves it, as one sees by writing $U_+\wedge\Gm$ as a cofiber.  Desuspension by $\Gm$ need not preserve it.

The effective homotopy $t$-structure is particularly useful for the question at hand.  An effective spectrum $E$ is $d$-connective for this $t$-structure if $\boldsymbol\pi_{i,0}E=0$ for $i<d$.  In the ordinary homotopy $t$-structure on $\mathrm{SH}(k)$ we require $\boldsymbol\pi_{i+b,b}E=0$ for $i<d$ and \emph{every} $b\in\Z$.  The former condition implies the latter for an effective spectrum \cite[Proposition~4]{Bac17}.  Indeed, the effectively $d$-connective spectra are generated under colimits and extensions by $\Sigma^i\Sigma^\infty U_+$ for $i\geq d$.  Each of these generators is $d$-connective in $\mathrm{SH}(k)$ by stable $\aone$-connectivity, and the latter connectivity bound is preserved by colimits and extensions.

The inclusion of effective spectra has a right adjoint $f_0$.  Thus the \emph{effective cover} $f_0E\to E$ is universal among maps from effective spectra to $E$.  The functor $f_0$ is $t$-exact from the ordinary to the effective homotopy $t$-structure \cite[Proposition~4(3)]{Bac17}.

Write $H\widetilde{\Z}$ and $H_\mu\Z$ for the spectra representing Milnor--Witt and ordinary motivic cohomology.  By definition $H\widetilde{\Z}$ is the effective cover of the zeroth homotopy module $\KMW_*$ of the sphere, viewed as an object of the ordinary heart \cite[pp.~1134--1135, notation preceding Lemma~12]{Bac17}.  Since the sphere is itself effective and connective, applying $f_0$ to $\mathbf1\to\tau_{\leq0}\mathbf1$ identifies $\mathbf1\to H\widetilde{\Z}$ with the zeroth truncation in the effective homotopy $t$-structure.

\begin{lemma}\label{lem:effective-hopf-generation}
Locally at two, for every $j\geq2$, there is an exact sequence
\[
 \KMW_{j+2}\oplus\KMW_j
 \xrightarrow{\ (\nu,\eta_{\mathrm{top}})\ }
 \boldsymbol\pi_{1-j,-j}\mathbf1
 \longrightarrow\boldsymbol\pi_{1-j,-j}H\widetilde{\Z}
 \longrightarrow0.
\]
The sequence remains exact on replacing the last two spectra by their cofibers of two and composing the first arrow with reduction.
\end{lemma}
\begin{proof}
Put $C=\operatorname{fib}(\mathbf1\to H\widetilde{\Z})$.  The spectrum $C$ is effectively $1$-connective and $\boldsymbol\pi_{1,0}C\to\boldsymbol\pi_{1,0}\mathbf1$ is an isomorphism.  Both $S^{3,2}$ and $S^{1,0}$ are effectively $1$-connective.  Hence the two stable Hopf maps lift uniquely up to homotopy to $C$, by the universal property of the truncation.  Consider the cofiber sequence of effective spectra
\[
 S^{3,2}\vee S^{1,0}\xrightarrow{\ (\nu,\eta_{\mathrm{top}})\ } C
 \longrightarrow\operatorname{cofib}(\nu,\eta_{\mathrm{top}}).
\]
In weight zero the map on first homotopy sheaves is exactly the epimorphism of Lemma~\ref{lem:hopf-weight-zero}.  Since both source and target are effectively $1$-connective, the cofiber is effectively $2$-connective.  By the preceding discussion it is therefore $2$-connective in $\mathrm{SH}(k)$.  Applying $\boldsymbol\pi_{1-j,-j}$ now gives an epimorphism
\[
 \KMW_{j+2}\oplus\KMW_j\longtwoheadrightarrow
 \boldsymbol\pi_{1-j,-j}C
\]
in every weight under consideration.  Since $C$ is $1$-connective in $\mathrm{SH}(k)$, its defining fiber sequence gives the asserted exact sequence.

Taking cofibers of two preserves the fiber sequence, and $\boldsymbol\pi_{-j,-j}C=0$ gives
$\boldsymbol\pi_{1-j,-j}(C/2)=(\boldsymbol\pi_{1-j,-j}C)/2$.  This proves the assertion with coefficients.
\end{proof}

In particular, if $j=n$ the contribution of the two Hopf maps is generated by products from weight $-2$.  For example,
\[
 \nu[a_1]\cdots[a_{n+2}]
   =\bigl(\nu[a_1][a_2][a_3][a_4]\bigr)[a_5]\cdots[a_{n+2}],
\]
and for $\eta_{\mathrm{top}}$ we retain the first two entries instead of four.  It remains to prove the same generation assertion for Milnor--Witt motivic cohomology with coefficients modulo two.

\subsubsection*{Generation in Milnor--Witt motivic cohomology}
The corresponding assertion in ordinary motivic cohomology is immediate.  Indeed, multiplication by the class $\tau$ of $-1$ in $H^{0,1}(F,\mathbb F_2)$ identifies $K_{j-1}^{\mathrm M}(F)/2$ with $H^{j-1,j}(F,\mathbb F_2)$ \cite[Corollary~7.5 and Theorem~7.8]{Voe03}.  Thus one could even start with $\tau$ in weight $-1$.  The difficulty in doing this in Milnor--Witt motivic cohomology is that the integral Bockstein of $\tau$ is $-1\in F^\times$, whereas its evident lift $\rho=[-1]$ in $K_1^{\mathrm{MW}}(F)$ need not be killed by two.  We will see that allowing one more entry suffices.

\begin{lemma}\label{lem:mw-weight-two-generation}
If $j\geq2$, every element of $\boldsymbol\pi_{1-j,-j}(H\widetilde{\Z}/2)(F)$ is a sum of products of elements of $\boldsymbol\pi_{-1,-2}(H\widetilde{\Z}/2)(F)$ with $j-2$ unit symbols.
\end{lemma}
\begin{proof}
By \cite[Theorem~17]{Bac17}, the map $H\widetilde{\Z}\to H_\mu\Z$ induces the quotient map from Milnor--Witt to Milnor $K$-theory on zeroth homotopy modules and an isomorphism on first homotopy modules.  Consequently the square
\begin{equation}\label{eq:mw-boundary-pullback}
\begin{tikzcd}[column sep=large]
 \boldsymbol\pi_{1-j,-j}(H\widetilde{\Z}/2)(F)\arrow[r,"\partial"]\arrow[d]&
 K_j^{\mathrm{MW}}(F)[2]\arrow[d]\\
 H^{j-1,j}(F,\mathbb F_2)\arrow[r,"\beta"']&K_j^{\mathrm M}(F)[2]
\end{tikzcd}
\end{equation}
is Cartesian.  Indeed, both horizontal arrows are surjective by the coefficient sequences, and the map on their kernels is the reduction modulo two of the isomorphism on first homotopy modules.  All these maps commute with right multiplication by unit symbols, acting by their Milnor images in the bottom row.

\emph{The ordinary motivic classes that lift.}  Write an element of the upper left group as a pair $(\tau y,t)$, where $y\in K_{j-1}^{\mathrm M}(F)/2$ and $t\in K_j^{\mathrm{MW}}(F)[2]$.  If $\widetilde y$ is any integral Milnor lift of $y$, the two projections of $t$ satisfy
\[
 t_{\mathrm M}=\beta(\tau y)=\{-1\}\widetilde y,\qquad
 t_{\mathrm W}\bmod I^{j+1}(F)=\{-1\}y
\]
by the weight one coefficient sequence and the fiber product description of Milnor--Witt $K$-theory \cite[Th\'eor\`eme~5.3 and Corollaire~5.4]{Mor04}.  Here and below we use $I^j(F)/I^{j+1}(F)\cong K_j^{\mathrm M}(F)/2$.  Since multiplication by two on the powers of $I$ induces multiplication by $\{-1\}$ on the associated graded \cite[Fact~5.15]{EKM08}, the equality $2t_{\mathrm W}=0$ implies
\[
 \{-1,-1\}y=0\quad\text{in }K_{j+1}^{\mathrm M}(F)/2.
\]

This last condition is also sufficient, and the proof explains the generation assertion.  Apply \cite[Theorem~41.3]{EKM08} to the two-fold Pfister form $\langle1,1\rangle^{\otimes2}$.  Its annihilator in positive degrees of the graded Witt ring is generated in degree one.  We can therefore write
\[
 y=\sum_i\{w_i\}\bar u_i,\qquad \{-1,-1,w_i\}=0\pmod 2,
\]
where $\bar u_i$ is the reduction of the Milnor image of a product $u_i$ of $j-2$ unit symbols.  Now $2\rho[w_i]=0$ in $K_2^{\mathrm{MW}}(F)$.  Indeed, its image in $K_2^{\mathrm M}(F)$ vanishes and its image in $W(F)$ is, up to sign, the three-fold Pfister form $\langle1,1\rangle^{\otimes2}\otimes\langle1,-w_i\rangle$.  This form belongs to $I^4(F)$, hence is hyperbolic by the Arason--Pfister Hauptsatz \cite[Theorem~23.7]{EKM08}.  Thus
\[
 \bigl(\tau\{w_i\},\rho[w_i]\bigr)
 \in\boldsymbol\pi_{-1,-2}(H\widetilde{\Z}/2)(F)
\]
by \eqref{eq:mw-boundary-pullback} with $j=2$.  Multiplying these classes by the $u_i$ and adding gives a lift of $\tau y$ of the required form.

\emph{The ambiguity in the lift.}  Subtracting the lift just constructed leaves a pair $(0,t')$.  Since $t'$ has trivial image in Milnor $K$-theory, such pairs identify with $I^{j+1}(F)[2]$.  Apply \cite[Theorem~41.3]{EKM08} once more, this time in the Witt ring itself to the one-fold Pfister form $\langle1,1\rangle$.  Its annihilator consists precisely of the classes killed by two.  Consequently
\[
 I^{j+1}(F)[2]=I^{j}(F)\cdot I(F)[2]
             =I^{j-2}(F)\cdot I^3(F)[2].
\]
The last factor is exactly the group of pairs with first coordinate zero for $j=2$.  Since the images in $W(F)$ of products of $j-2$ unit symbols generate $I^{j-2}(F)$ for $j>2$, this proves the assertion.  For $j=2$ there is nothing to prove.
\end{proof}

\begin{proof}[Proof of Theorem~\ref{thm:weight-two-generation}]
Take a class in $\pi_{1-n,-n}(\mathbf1/2)(F)$.  By Lemma~\ref{lem:mw-weight-two-generation} its image in Milnor--Witt motivic cohomology is a sum of products of classes in weight $-2$ with $n-2$ unit symbols.  Lift each of the classes in weight $-2$ to $\pi_{-1,-2}(\mathbf1/2)(F)$ by Lemma~\ref{lem:effective-hopf-generation} with $j=2$.  Subtract the sum of their products with the same symbols.  By that lemma with $j=n$ the difference is a sum of multiples of $\nu$ and $\eta_{\mathrm{top}}$, which we have already seen are products of the required form.  The diagram following Lemma~\ref{lem:weight-two-stabilization} now proves the theorem.
\end{proof}

This completes the proof of Theorem~\ref{thm:second-quotient}.  Thus, by Corollary~\ref{cor:second-homology-BKMW}, the image of the first map in Theorem~\ref{thm:commutator-subgroup}(2) is generated by wedges of symbols with the same last $n-2$ entries.  It is the composite $\delta_n$ of Proposition~\ref{prop:commutator-kernel-homology}, obtained by killing these classes, that vanishes.

Exactness of contraction \cite[Lemma~7.33]{Mor12}, \cite[Proposition~3.1.18]{AFH22} gives, for every $q\geq0$,
\begin{equation}\label{eq:contracted-commutator-isomorphism}
 (p_n)_{-q}:
 \frac{\KMW_{2n-q}}{(1+\epsilon^{n^2})\KMW_{2n-q}+\rho^{n-2}\KMW_{n+2-q}}
 \xrightarrow{\ \sim\ }(\operatorname{gr}_2\FA(n))_{-q}.
\end{equation}

\subsubsection*{The case of three units}
Let us return to the comparison with the tensor algebra discussed in Remark~\ref{rem:tensor-comparison}.  We have already seen that for odd $n\geq3$ the kernel of $\kappa_n$ is nontrivial.  This kernel measures what is lost in passing to the tensor algebra.  For $n=3$, the fact that one common entry suffices to make two universal symbols commute allows us to describe it entirely in terms of the fundamental ideal of the Witt ring.

\begin{corollary}[cf.\ Theorem~\ref{thm:intro-central-series-odd}(4)]\label{thm:p-three}
Over any field the commutator map $p_3$ and its first contraction induce isomorphisms
\[
\begin{aligned}
 p_3:\KMW_6/\rho\KMW_5&\xrightarrow{\ \sim\ }\operatorname{gr}_2\FA(3),\\
 (p_3)_{-1}:\KMW_5/\rho\KMW_4&\xrightarrow{\ \sim\ }(\operatorname{gr}_2\FA(3))_{-1}.
\end{aligned}
\]
There is a short exact sequence
\[
 0\longrightarrow\I^7/2\I^6\longrightarrow
 \operatorname{gr}_2\FA(3)\xrightarrow{\ \kappa_3\ }2\KM_6\longrightarrow0.
\]
\end{corollary}
\begin{proof}
For $n=3$ we have $1+\epsilon=-\eta\rho$, so both isomorphisms follow from \eqref{eq:contracted-commutator-isomorphism} with $q=0,1$.  By Proposition~\ref{prop:odd-commutator-kernel}, $\kappa_3p_3$ is induced by twice the quotient map $\KMW_6\to\KM_6$.  In characteristic two the short exact sequence follows from Theorem~\ref{thm:second-quotient}, since $2\I=0$.

For a field $F$ of characteristic different from two, the map to $W(F)/2W(F)$ identifies
\begin{equation}\label{eq:witt-kernel-three}
 \ker\left(\frac{K^{\mathrm{MW}}_6(F)}{\rho K^{\mathrm{MW}}_5(F)}\longrightarrow 2K_6^{\mathrm M}(F)\right)
 \ \cong\ I^7(F)/2I^6(F)\ \subset\ W(F)/2W(F).
\end{equation}
Indeed, the kernel of multiplication by two on $K^{\mathrm M}_6(F)$ is the image of the integral Bockstein
\[
 \beta:H^{5,6}(F,\Z/2)\longrightarrow H^{6,6}(F,\Z)=K^{\mathrm M}_6(F).
\]
Let $\tau\in H^{0,1}(F,\Z/2)$ correspond to $-1\in\mu_2(F)$.  By \cite[Corollary~7.5 and Theorem~7.8]{Voe03}, multiplication by $\tau$ identifies $K^{\mathrm M}_5(F)/2$ with $H^{5,6}(F,\Z/2)$, since it identifies the corresponding \'etale twists.  For integral $y\in K^{\mathrm M}_5(F)$ we have $\beta(\tau\bar y)=\beta(\tau)y=\{-1\}y$ by the weight-one coefficient sequence.  Thus the kernel is $\{-1\}K^{\mathrm M}_5(F)$.

Given a class on the left of \eqref{eq:witt-kernel-three}, we may therefore subtract $\rho$ times a lift of a Milnor class of degree five to make its image in $K^{\mathrm M}_6(F)$ zero.  The fiber product description \cite[Corollaire 5.4]{Mor04} identifies the resulting representatives with $I^7(F)$.  The intersection with the multiples of $\rho$ projects into $I^7(F)\cap 2W(F)=2I^6(F)$ by \cite[Theorem 41.7]{EKM08}.  Conversely, multiplication by $\eta\rho$ is zero on Milnor $K$-theory and acts by $-2$ on the image in $W(F)$, giving the reverse inclusion.
\end{proof}

\subsubsection*{A quadratic refinement of multiplication}
Suppose $k$ is perfect of characteristic different from two.  The composite of the homomorphism in Corollary~\ref{cor:delta-mod-two} with the map to the Witt sheaf modulo two admits an amusing alternative description.  In characteristic two, squaring in the universal quotient of Proposition~\ref{prop:quadratic-symbol-quotient} gave a quadratic refinement of multiplication on $I^n(F)$.  In characteristic different from two, exterior powers of symmetric bilinear forms furnish such a refinement.  The connection with homology comes from the fact that a map out of the second homology of an elementary abelian $2$-group with coefficients modulo two is specified by a quadratic map.  Its polarization describes the restriction to integral homology.

We have already seen in the proof of Theorem~\ref{thm:second-quotient} that $\bar\delta_n$ vanishes.  What is of interest here is the homomorphism on second homology \emph{before} precomposition with the map induced by $\Sigma\Gm[\wedge n]\to B\KMW_n$, adjoint to the symbol map.

Identify $\I$ with the rank-zero ideal in $\mathbf{GW}$ by taking the unique lift of rank zero.  Over a field $F$ this identifies $I(F)$ with the rank-zero ideal of $GW(F)$.  Write $\lambda^2$ for the second exterior power on virtual forms.  The operation in the first part of the following proposition is the second operation of Garrel \cite[Proposition~2.2]{Gar20}.  We recall the calculation.

\begin{proposition}\label{prop:quadratic-witt}
\begin{enumerate}
\item For $n\geq1$ the operation
\[
\begin{aligned}
 x&\longmapsto\lambda^2(x)-2^{n-1}x\\
 q_n\colon\I^n&\longrightarrow\I^{2n}
\end{aligned}
\]
vanishes on $n$-fold Pfister forms and satisfies
\[
 q_n(x+y)=q_n(x)+q_n(y)+xy.
\]
If $-1$ is a square and $n\geq2$, all these operations are restrictions of the same divided square on $\I$.
\item For $n\geq3$, $q_n$ induces a quadratic map on the images of these ideals in the Witt sheaf modulo two
\[
 \I^n/2\I^{n-1}\longrightarrow\I^{2n}/2\I^{2n-1}.
\]
For the multiplication pairing on these images, the central extension of Lemma~\ref{lem:alternating-bar} splits by $v\mapsto(v,q_n(v))$.  Restriction of $\bar p$ along this section sends the class of $[v|v]$ to $q_n(v)$.  The resulting homomorphism on second $\aone$-homology gives the composite of $\bar\delta_n$ with the map to $\I^{2n}/2\I^{2n-1}$ upon precomposition with the map induced by $\Sigma\Gm[\wedge n]\to B\KMW_n\to B(\I^n/2\I^{n-1})$.
\end{enumerate}
\end{proposition}
\begin{proof}
\emph{(1)}  It suffices to work over fields, since exterior powers of rank-zero lifts are natural on the Grothendieck--Witt sheaf and membership in $\I^{2n}$ can be checked at generic points.  The polarization identity follows from the exterior power formula for a sum.  For an $n$-fold Pfister form $\varphi$ over $F$, put $m=2^{n-1}$.  The rank-zero lift of its Witt class is $x=\varphi-m\mathfrak h$.  Index the diagonal entries of $\varphi$ by $(\Z/2)^n$, so that multiplication of entries up to squares corresponds to addition of indices.  Each nonzero index is the sum of two distinct indices in exactly $m$ unordered ways.  Thus $\lambda^2(\varphi)=m(\varphi-1)$.  Since $\lambda^2(\mathfrak h)=\langle-1\rangle$ and $\mathfrak h^2=2\mathfrak h$, we have
\[
 \lambda^2(m\mathfrak h)=m\langle-1\rangle+\binom m2\mathfrak h^2=m^2\mathfrak h-m.
\]
As $x$ has rank zero, $x\mathfrak h=0$.  Applying the sum formula to $\varphi=x+m\mathfrak h$ gives $\lambda^2(x)=m(\varphi-1)-(m^2\mathfrak h-m)=mx$.
Thus $q_n$ vanishes on $n$-fold Pfister forms.  Since these forms additively generate $I^n(F)$, the polarization identity and the equality $q_n(-x)=x^2-q_n(x)$ show that $q_n$ takes values in $I^{2n}(F)$.  If $-1$ is a square then $2\I=0$, and the last assertion follows from \cite[Corollary 3.1]{Tot23}.

\emph{(2)}  Write $\overline{\I}^j=\I^j/2\I^{j-1}$ for the image of $\I^j$ in the Witt sheaf modulo two \cite[Theorem 41.7]{EKM08}.  If $z$ is a section of $\I^{n-1}$, then $q_n(2z)=2(\lambda^2(z)-2^{n-1}z)+z^2$ vanishes in the Witt sheaf modulo two, since the square of an even-dimensional form vanishes there.  The cross term with $2z$ likewise vanishes.

Since $\overline{\I}^n$ is a sheaf of $\mathbb F_2$-vector spaces, the ordinary second homology sheaf of $B\overline{\I}^n$ with $\mathbb F_2$-coefficients represents quadratic maps out of $\overline{\I}^n$.  Indeed, over henselian local rings the reduced diagonal identifies $H_2(B\overline{\I}^n;\mathbb F_2)$ with the symmetric tensors in $\overline{\I}^n\otimes_{\mathbb F_2}\overline{\I}^n$.  For a basis $(e_i)$, the K\"unneth formula gives the basis
\[
 e_i\otimes e_i,\qquad e_i\otimes e_j+e_j\otimes e_i\quad(i<j).
\]
These are the images of the degree-two classes of the factors $B(\Z/2)$ and of the products of distinct degree-one classes.  The homomorphism associated with $q_n$ sends $v\otimes v$ to $q_n(v)$ and $v\otimes w+w\otimes v$ to $vw$.  The second formula describes its composite with reduction from integral homology.

This homomorphism extends to $\widetilde{\mathbf H}^{\aone}_2(B\overline{\I}^n;\mathbb F_2)\to\overline{\I}^{2n}$.  Indeed, the first homology sheaf of the reduced complex is $\overline{\I}^n$, which is strictly $\aone$-invariant.  Truncating off $(\overline{\I}^n)[1]$ before localization therefore leaves the second homology after localization unchanged.  Stable $\aone$-connectivity \cite[Theorem 6.22]{Mor12} now gives the universal strictly invariant quotient in degree two, as in Lemma~\ref{lem:second-homology-BA}.

To compare the two constructions, map the two entries of the extension in the proof of Corollary~\ref{cor:delta-mod-two} to $\overline{\I}^n$ and $\overline{\I}^{2n}$, respectively.  This is well-defined on the second entry since $\rho$ has image $\pm2$ in the Witt ring and $n-2\geq1$.  For the resulting pairing $(v,w)\mapsto vw$ on $\overline{\I}^n$, the extension of Lemma~\ref{lem:alternating-bar} has a section
\[
\begin{aligned}
 v&\longmapsto(v,q_n(v))\\
 \overline{\I}^n&\longrightarrow\overline{\I}^n\times\overline{\I}^{2n}
\end{aligned}
\]
which is a homomorphism by the polarization identity.  Since $q_n$ vanishes on Pfister forms, this section carries the image in $\overline{\I}^n$ of a pure symbol to the image of its lift with second coordinate zero.  By naturality of Lemma~\ref{lem:alternating-bar} it therefore suffices to compute the restriction of $\bar p$ along this section.  Over a henselian local ring, $v\otimes v$ is represented by $[v|v]$.  Taking $c=[(v,q_n(v))|(v,q_n(v))]$ in the proof of the lemma gives $u=[(v,q_n(v))]$, $a=v$ and $d=0$, whence $\bar p(\bar c)=q_n(v)$.  The tensors $v\otimes v$ generate the symmetric tensors by polarization, so this identifies the two homomorphisms on second homology.

Finally, precompose with the map on second $\aone$-homology induced by
\[
 \Sigma\Gm[\wedge n]\longrightarrow B\KMW_n\longrightarrow B\overline{\I}^n.
\]
By the suspension isomorphism and the construction in Corollary~\ref{cor:delta-mod-two} we obtain the composite of $\bar\delta_n$ with the map to $\overline{\I}^{2n}$, as asserted.
\end{proof}

\section{Complex and \'etale realization}\label{sec:realization}
In this section we use realization to study the lower central series of $\FA(n)$.  The spheres $\Sigma\Gm[\wedge n]$ realize over $\mathbb C$ to simply connected spheres, so comparison of fundamental groups tells us nothing.  However, after contraction we can compare commutators of universal symbols with Whitehead products in the higher homotopy groups of spheres.  For odd $n\geq3$ we saw in Corollary~\ref{cor:characteristic-three-dimension} that the nilpotence class is three in characteristic three.  In the remaining characteristics the classical calculation of the triple Whitehead product gives the same lower bound.  We will also see what is lost in making this comparison.

\subsubsection*{Contractions and Whitehead products}
We first identify the contracted sections of $\FA(n)$ with motivic homotopy classes of maps between spheres, so that commutators of universal symbols become Whitehead products.  Let $k$ be a field, and write $\iota_{n+1,n}$ for the identity map of $\Sigma\Gm[\wedge n]=S^{n+1,n}$.  For $r\geq2$, the right-nested Whitehead product of $r$ copies of $\iota_{n+1,n}$ is a map $\Sigma\Gm[\wedge rn]\to\Sigma\Gm[\wedge n]$.

\begin{proposition}\label{prop:realization-commutators}
For $n\geq1$ and $q\geq0$ there is a natural isomorphism
\[
 (\FA(n))_{-q}(k)\cong [\Sigma\Gm[\wedge q],\Sigma\Gm[\wedge n]]_{\A^1,*}.
\]
For $r\geq2$ and $q=rn$, the section corresponding to the right-nested Whitehead product of $r$ copies of $\iota_{n+1,n}$ belongs to $(\Gamma_r\FA(n))_{-rn}(k)$ and is the right-nested commutator of $r$ universal symbols.
\end{proposition}
\begin{proof}
The simplicial suspension $\Sigma\Gm[\wedge n]$ is locally connected, hence $\aone$-connected by the unstable $\aone$-connectivity theorem \cite[Theorem~6.38]{Mor12}.  Morel's contraction theorem identifies $\boldsymbol\pi_1^{\A^1}(\Omega_{\Gm}^q\Sigma\Gm[\wedge n])$ with $(\FA(n))_{-q}$ \cite[Theorem~6.13]{Mor12}; see also \cite[Theorem~3.1.19]{AFH22}.  Evaluation at $k$ and adjunction give the asserted isomorphism.

The canonical map $\Sigma\Gm[\wedge n]\to B\FA(n)$ to the first Postnikov section is adjoint to the universal symbol.  By naturality of Whitehead products and the adjunction argument of Lemma~\ref{lem:iterated-whitehead}, which works over any field, the composite with this Whitehead product therefore corresponds to the right-nested commutator of $r$ universal symbols.  This commutator takes values in $\Gamma_r\FA(n)$ and becomes trivial on setting any of the $rn$ entries equal to $1$, as required.
\end{proof}

\subsubsection*{Complex and \'etale realization}
For an embedding $k\hookrightarrow\mathbb C$, complex realization takes $\Gm$ to $S^1$ and $\Sigma\Gm[\wedge n]$ to $S^{n+1}$.  To make the same comparison over an arbitrary field we use geometric \'etale realization.  The only input we need is that it carries motivic spheres to completed topological spheres, compatibly with the smash products and suspensions out of which Whitehead products are built.

Let $K$ be an algebraic closure, and let $\ell$ be a prime different from $\operatorname{char}k$. Write $\operatorname{Et}_\ell$ for geometric $\ell$-complete \'etale realization, obtained by base change to $K$ followed by the realization of \cite[Theorem 6]{Isa04}. Fix a compatible system of primitive $\ell$-power roots of unity in $K$ to identify $\Z_\ell(1)$ with $\Z_\ell$.

\begin{lemma}\label{lem:etale-spheres}
There are equivalences
\[
 \operatorname{Et}_\ell(\Gm)\simeq(S^1)^\wedge_\ell,
 \qquad
 \operatorname{Et}_\ell(\Sigma\Gm[\wedge n])\simeq(S^{n+1})^\wedge_\ell,
\]
with compatible identifications for smash products and suspensions. Here $(-)^\wedge_\ell$ denotes $\ell$-completion; all homotopy colimits in the target are taken in the $\ell$-complete category.
\end{lemma}
\begin{proof}
The Artin--Grothendieck comparison theorem \cite[Expos\'e XVI, Th\'eor\`eme 4.1]{SGA4III} identifies \'etale realization over $\mathbb C$ with completed complex realization.  For $\Gm$ over an arbitrary algebraically closed field $K$ of characteristic zero, we may compare $K$ and $\mathbb C$ with $\overline{\mathbb Q}$, since \'etale cohomology with $\Z/\ell$ coefficients is unchanged by extension of algebraically closed fields \cite[Tag 0A58]{Sta26}.  For $\Gm$ in positive characteristic, comparison through the Witt vectors of $K$ gives the same completed circle; see \cite[\S2.1, discussion preceding Lemma 2.1.14]{AFH25}. For products of tori, the natural product comparison is an equivalence after $\ell$-completion. Indeed, the K\"unneth isomorphism with $\Z/\ell$ coefficients \cite[Tag 0F1P]{Sta26} identifies the cohomology of the two pro-spaces, which is the weak-equivalence criterion in the cohomological model structure of \cite[\S2]{Isa04}. The derived left Quillen realization preserves homotopy colimits in that model structure.  The equivalences follow by forming the relevant homotopy colimits.
\end{proof}

\begin{proposition}\label{prop:etale-commutators}
For $n\geq1$ and $q\geq0$, an embedding $k\hookrightarrow\mathbb C$ gives a comparison homomorphism
\begin{equation}\label{eq:contracted-realization}
 (\FA(n))_{-q}(k)\longrightarrow \pi_{q+1}(S^{n+1}),
\end{equation}
and over any field $k$ geometric \'etale realization gives comparison homomorphisms
\begin{equation}\label{eq:etale-contracted-realization}
 (\FA(n))_{-q}(k)\longrightarrow\pi_{q+1}\bigl((S^{n+1})^\wedge_\ell\bigr)
 \qquad(\ell\ne\operatorname{char}k).
\end{equation}
For $r\geq2$ and $q=rn$, the first map sends the section defined by the right-nested $r$-fold Whitehead product of $\iota_{n+1,n}$ to the right-nested $r$-fold Whitehead product of $\iota_{n+1}$, and the second sends it to the $\ell$-completion of this product.  Over $\mathbb C$ the second map agrees with the first followed by completion if we use the roots $\exp(2\pi i/\ell^j)$ in the above identifications.
\end{proposition}
\begin{proof}
Apply the two realization functors to the maps in Proposition~\ref{prop:realization-commutators}.  Both preserve the suspension cogroup structure, so the comparison maps are homomorphisms.  Complex realization preserves smash products, suspensions and generalized Whitehead products \cite[\S3.3]{MV99}, \cite[Construction~4.1.1]{AWW17}.

For \'etale realization we explain why the comparison in Lemma~\ref{lem:etale-spheres} also identifies the Whitehead products.  The generalized Whitehead map is constructed from the join $A*B$, modeled by the homotopy pushout of $A\leftarrow A\times B\to B$, and the inclusions into $\Sigma A\vee\Sigma B$. Here $A,B$ are smash powers of $\Gm$. These smash powers and their products are finite homotopy colimits of products of tori. The product comparisons of Lemma~\ref{lem:etale-spheres}, together with preservation of homotopy colimits, identify this entire diagram after $\ell$-completion with its topological counterpart. In particular, they identify the attaching map. Iterating the construction gives the same conclusion for nested brackets. Thus the iterated bracket of $\iota_{n+1,n}$ realizes to the iterated bracket of the identity on the completed sphere. The comparison over $\mathbb C$ follows from the natural Artin--Grothendieck comparison, applied to the tori and their suspensions in this construction.
\end{proof}

\subsubsection*{Classical Whitehead products and homotopy nilpotency}
The relevant invariant of the loop space is its homotopy nilpotency class: the least $c$ for which the $(c+1)$-fold commutator map $(\Omega S^{n+1})^{c+1}\to\Omega S^{n+1}$ is null-homotopic.  We write $\iota$ for the identity of $S^{n+1}$.  The following classical facts are collected in \cite[III, \S1, (1.1)]{Bau81}.

\begin{proposition}[Adams, Liulevicius, Snaith, Berstein--Ganea]\label{prop:classical-whitehead}
For $n\geq2$, the orders of the Whitehead square and the triple Whitehead product of $\iota$, and the homotopy nilpotency class of $\Omega S^{n+1}$, are as follows:
\[
\begin{array}{c|c|c|c}
 n\geq2 & \operatorname{ord}[\iota,\iota]
 & \operatorname{ord}[\iota,[\iota,\iota]]
 & \operatorname{nil}(\Omega S^{n+1})\\ \hline
 2,6 & 1 & 1 & 1\\
 n\text{ even},\ n\ne2,6 & 2 & 1 & 2\\
 n\text{ odd} & \infty & 3 & 3
\end{array}
\]
Here order $1$ denotes the zero class.  All brackets of at least four copies of $\iota$ vanish.
\end{proposition}

The homotopy nilpotency classes follow from Snaith's upper bounds \cite[Corollary 2.4]{Sna76} and the lower bound of Berstein and Ganea by iterated Whitehead products \cite[Theorem 4.6]{BG61}.  The vanishing of longer brackets follows from the loop-space nilpotency bounds in \cite[Corollary 2.4(a),(b)]{Sna76}, since an $(r+1)$-fold Whitehead product of the identity is adjoint to an $(r+1)$-fold commutator in the loop space.

Both the exceptions and the sharpness in this table are Hopf invariant one phenomena.  For odd $q$, the commutator map of $\Omega S^q$ is null-homotopic precisely when the Whitehead square $[\iota_q,\iota_q]$ vanishes, that is, when $S^q$ is an $H$-space; the Hopf construction then produces a map $S^{2q+1}\to S^{q+1}$ of Hopf invariant one, and by Adams's solution of the Hopf invariant one problem this happens only for $q=1$, $3$ and $7$ \cite{Ada60}.

There is a corresponding assertion at an odd prime $p$.  Recall that the Steenrod reduced power $\mathcal P^m$ raises degree by $2m(p-1)$.  For $m\geq1$, given a map $f:S^{q+2m(p-1)-1}\to S^q$, choose generators $x$ and $y$ of the bottom and top reduced cohomology groups of its mapping cone with coefficients in $\mathbb F_p$.  The mod-$p$ Hopf invariant in question is the coefficient of $y$ in $\mathcal P^m x$.  If this coefficient is nonzero we may choose $y$ so that it is one.  Since all products of positive-degree operations act trivially on the reduced cohomology of a two-cell complex, the Adem relations already imply that a nonzero invariant requires $m$ to be a power of $p$.  The odd-primary Hopf invariant one theorem asserts that only $m=1$ is possible \cite[Theorem~5]{Liu60}, \cite[Theorem~1.2.1]{Liu62}.\footnote{Liulevicius factors the cyclic reduced powers $\mathcal P^{p^r}$, $r\geq1$, through secondary operations.  See \cite{SY61} for the independent argument of Shimada and Yamanoshita.  Adams and Atiyah subsequently gave a proof at odd primes using operations in complex $K$-theory \cite[\S4]{AA66}.}

For $m\geq2$, the Jacobi identity gives $3[\iota_{2m},[\iota_{2m},\iota_{2m}]]=0$ in $\pi_{6m-2}(S^{2m})$.  If this triple Whitehead product vanished, a construction of Nakaoka and Toda \cite{NT54} would produce a two-cell complex $S^{2m+1}\cup e^{6m+1}$ on which $\mathcal P^m$ is nonzero.  Taking $p=3$ and $q=2m+1$ above rules this out.  Thus the triple Whitehead product has order exactly three \cite[Theorem~6]{Liu60}, \cite[Theorem~1.2.2]{Liu62}.

\subsubsection*{The nilpotence class and the contracted lower central quotients}
To pass from realization to the contracted lower central quotients, we use an observation from joint work with Wickelgren and Williams \cite[Lemma~5.1.3(1) and the proof of Lemma~5.1.5(1)]{AWW17}.

\begin{lemma}\label{lem:contracted-cyclic}
If $\mathbf{M}$ is a strictly $\aone$-invariant sheaf of abelian groups over an algebraically closed field $K$ and $d\geq1$, then the universal property of $\KMW_d$ gives
\[
\begin{aligned}
 f&\longmapsto f_{-d}(1)\\
 \operatorname{Hom}(\KMW_d,\mathbf{M})&\longxrightarrow{\ \sim\ }\mathbf{M}_{-d}(K),
\end{aligned}
\]
where $f_{-d}$ is the $d$-fold contraction of $f$ and $1\in GW(K)$.  If, moreover, $\KMW_d\to \mathbf{M}$ is an epimorphism and $\mathbf{M}\ne0$, then $\mathbf{M}_{-d}(K)$ is a nonzero cyclic group generated by the image of $1$ under the contracted epimorphism.
\end{lemma}
\begin{proof}
The description of the identification follows by evaluating on the universal symbol.  For an epimorphism, exactness of contraction \cite[Lemma~7.33]{Mor12} and evaluation at a field show that $\mathbf{M}_{-d}(K)$ is a quotient of $(\KMW_d)_{-d}(K)=GW(K)=\Z$, generated by the image of $1$.  If $\mathbf{M}_{-d}(K)$ were zero, the given homomorphism would correspond to zero and hence be zero, contradicting surjectivity onto $\mathbf{M}\ne0$.
\end{proof}

\begin{corollary}[cf.\ Theorems~\ref{thm:intro-central-series-even}(1) and~\ref{thm:intro-central-series-odd}(1)]\label{cor:realization-sharpness}
Over every field $k$, $\FA(2)$ is abelian, and $\FA(n)$ has nilpotence class exactly two for even $n\geq4$ and exactly three for odd $n\geq3$.  Over an algebraically closed field $K$, the right-nested commutators induce isomorphisms
\[
 \begin{aligned}
 (\Gamma_2\FA(n)/\Gamma_3\FA(n))_{-2n}(K)&\cong\Z,
       &&n\text{ odd},\ n\geq3,\\
 (\Gamma_2\FA(n))_{-2n}(K)&\cong\Z/2,
       &&n\text{ even},\ n\geq4,\\
 (\Gamma_3\FA(n))_{-3n}(K)&\cong\Z/3,
       &&n\text{ odd},\ n\geq3.
 \end{aligned}
\]
In each case $\Gamma_r\FA(n)$ is formed before contraction.  The generators are represented by $[\iota_{n+1,n},\iota_{n+1,n}]$ in the first two cases and $[\iota_{n+1,n},[\iota_{n+1,n},\iota_{n+1,n}]]$ in the third.  In the second case, if $n\ne6$ and $\operatorname{char}K\ne2$, $2$-complete \'etale realization identifies $\Z/2$ with the subgroup generated by the completed Whitehead square.  In the third case, if $\operatorname{char}K\ne3$, $3$-complete \'etale realization identifies $\Z/3$ with the subgroup generated by the completed triple bracket.
\end{corollary}
\begin{proof}
The assertion in even degrees follows from $\FA(2)\cong\KMW_2$ and Corollary~\ref{cor:witt-nonvanishing}.  In odd degrees the upper bound is Theorem~\ref{thm:comparison} together with Theorem~\ref{thm:char-two-strong-comparison} and Proposition~\ref{prop:arbitrary-field}.  The triple bracket has order three and remains nonzero after $3$-completion.  Thus Proposition~\ref{prop:etale-commutators} gives the lower bound away from characteristic three.  In characteristic three the lower bound is Corollary~\ref{cor:characteristic-three-dimension}, which shows that $\Gamma_3\FA(n)\cong\KM_{3n}/3$ is nonzero over every perfect field, together with base change (see Proposition~\ref{prop:arbitrary-field}).

We now work over $K$.  For odd $n\geq3$ the composite
\[
 \KMW_{2n}\longtwoheadrightarrow\operatorname{gr}_2\FA(n)
 \xrightarrow{\ \kappa_n\ }\mathfrak h\KMW_{2n}\lhook\joinrel\longrightarrow\KMW_{2n}
\]
is multiplication by $\mathfrak h$ by Proposition~\ref{prop:odd-commutator-kernel}.  After $2n$ contractions and evaluation at $K$ this is multiplication by two on $\Z$.  Thus the image of $1$ under the first map has infinite order and generates the contracted quotient, giving the first isomorphism.

For even $n\geq4$ and odd $n\geq3$, respectively, we have epimorphisms
\[
 \KMW_{2n}/2\longtwoheadrightarrow\Gamma_2\FA(n),
 \qquad
 \KM_{3n}/3\longtwoheadrightarrow\Gamma_3\FA(n)
\]
by Proposition~\ref{prop:refined-commutators} and Proposition~\ref{cor:triple-milnor-factorization}.  Both targets are nonzero by the nilpotence classes just established.  Applying Lemma~\ref{lem:contracted-cyclic} to the composites with the projections from $\KMW_{2n}$ and $\KMW_{3n}$ gives nonzero cyclic groups killed by two and three, respectively.  Proposition~\ref{prop:realization-commutators} identifies the generators, and the assertions about realization follow from Propositions~\ref{prop:etale-commutators} and~\ref{prop:classical-whitehead}.
\end{proof}

\begin{remark}\label{rem:realization-n-six}
For $n=6$ the realized sphere is $S^7$, which is an $H$-space via multiplication of unit octonions\footnote{One might ask whether some octonionic structure is also responsible for the behavior of $\FA(6)$.  It cannot be the usual geometric one.  The split octonions do give an $H$-space, namely the norm-one quadric $Q_7=\{\sum_{i=1}^4x_iy_i=1\}$, but its motivic homotopy type is that of $\A^4\setminus0\simeq S^3\wedge\Gm[\wedge4]$, while $\Sigma\Gm[\wedge6]$ admits no $H$-space structure at all, since its $\aone$-fundamental sheaf of groups $\FA(6)$ is nonabelian.  Whether some less direct construction relates the case $n=6$ to the octonions, we do not know.}; Whitehead products into an $H$-space vanish, so $[\iota_7,\iota_7]=0$.  Thus the generator of $(\Gamma_2\FA(6))_{-12}(K)\cong\Z/2$ is invisible under this comparison.  The same reasoning applies to $S^3$ for $n=2$, but there $\FA(2)=\KMW_2$ is abelian in any case. By Adams's solution of the Hopf invariant one problem, $S^1$, $S^3$, and $S^7$ are the only positive-dimensional spheres that are $H$-spaces \cite{Ada60}; this is why $n=2,6$ are the exceptional even cases for realization.  Motivically, the exceptionality of the octonions disappears: for every even $n\geq4$, including $n=6$, the commutator of two universal symbols is nontrivial and $\FA(n)$ has nilpotence class exactly two (see Corollary~\ref{cor:witt-nonvanishing}), so the commutator behaves uniformly in $n$, as the Whitehead square of the identity would if there were no Hopf invariant one elements.  Only $n=2$ remains special, and for a geometric reason: $\Sigma\Gm[\wedge2]\simeq\A^2\setminus0\simeq\mathrm{SL}_2$ is a group.
\end{remark}

Even when geometric \'etale realization detects the triple Whitehead product, we have only detected the universal commutator after $3n$ contractions.  We next take up the question of how to detect its values on tuples of units over a given field.

\section{The third lower central subgroup away from characteristic three}\label{sec:third-term}
For odd $n\geq3$, grouping the entries of a pure symbol into three consecutive $n$-tuples gives an epimorphism
\[
\begin{aligned}
 \{u_1,\ldots,u_{3n}\}&\longmapsto [x(\mathbf a),[x(\mathbf b),x(\mathbf c)]]\\
 c_n\colon\KM_{3n}/3&\longtwoheadrightarrow\Gamma_3\FA(n)
\end{aligned}
\]
over every field, where $(u_1,\ldots,u_{3n})=(\mathbf a,\mathbf b,\mathbf c)$ (see Proposition~\ref{cor:triple-milnor-factorization}).  In characteristic three, logarithmic differentials show that $c_n$ is an isomorphism (see Corollary~\ref{cor:characteristic-three-dimension}).  In this section, we show the same thing in every other characteristic by means of \'etale realization.

\begin{theorem}[cf.\ Theorem~\ref{thm:intro-central-series-odd}(3)]\label{thm:triple-isomorphism}
If $k$ is a field and $n\geq3$ is odd, then $c_n:\KM_{3n}/3\to\Gamma_3\FA(n)$ is an isomorphism of strictly $\A^1$-invariant sheaves, and there is a central extension
\[
 1\longrightarrow\KM_{3n}/3\longrightarrow\FA(n)
   \longrightarrow \FA(n)/\Gamma_3\FA(n)\longrightarrow1.
\]
\end{theorem}

It suffices to check injectivity on sections over fields $F$ of characteristic different from three.  The geometric realization of Section~\ref{sec:realization} factors through passage to a separable closure of $F$, over which Milnor $K$-theory modulo three vanishes in positive degrees.  Thus, while we detected the triple commutator after contraction in Corollary~\ref{cor:realization-sharpness}, to detect it over $F$ itself we will have to keep track of the Galois action on the realized sphere.

\subsubsection*{Outline of the proof}
The argument has four steps.
\begin{enumerate}
\item \emph{Realization with its Galois action.}  Kummer theory gives a homomorphism from $\FA(n)(F)$ to the fundamental group of the continuous homotopy fixed points of any Postnikov truncation of the $3$-completed sphere $S^{n+1}$ (see Lemma~\ref{lem:continuous-kummer-realization}).  At the $(3n+1)$st Postnikov stage, the image of the triple commutator of three universal symbols is represented by the Galois symbol of their entries, with coefficients in the subgroup generated by the triple Whitehead product (see Lemma~\ref{lem:realized-triple-commutator}).  By the norm residue theorem the Galois symbol of a nonzero element is nonzero, and it remains to see that the resulting class survives in the homotopy fixed points.
\item \emph{Changing coefficients.}  The class might vanish on extending coefficients to the whole homotopy group of the sphere.  To exclude this we map $\Omega S^{n+1}$ to the fiber of a self-map of $S^{n+1}$ of degree three if the triple Whitehead product is not divisible by three, and of degree nine if it is.  The topological input is that it is never divisible by nine (see Proposition~\ref{prop:whitehead-divisibility}).
\item \emph{Excluding boundaries.}  The class might also be a boundary from a lower stage of the Postnikov tower.  Using inversion in one coordinate, we reduce to lifting certain cohomology classes through the tower (see Lemma~\ref{lem:postnikov-detection}).  These classes are built from Galois symbols, which lift since they are pulled back from groups of small cohomological dimension; for coefficients modulo nine we also need transfers (see Proposition~\ref{prop:cyclotomic-lifts}).
\item \emph{Detection.}  Finally we combine these ingredients.  Example~\ref{ex:triple-n-five} treats $n=5$, the first case requiring degree nine, and the proof of Theorem~\ref{thm:triple-isomorphism} follows.
\end{enumerate}
We carry out the first step after recalling what we need about homotopy fixed points and Galois cohomology.  We then turn to the third step, which is independent of the choice of degree, before returning to the second.  At the end of the section we use Theorem~\ref{thm:triple-isomorphism} to prove the Zariski comparison (see Theorem~\ref{thm:zariski-comparison}).

\subsubsection*{Continuous homotopy fixed points}

Recall that the $\infty$-category of profinite spaces is the pro-category of $\pi$-finite spaces, i.e., truncated spaces with finitely many components and finite homotopy groups at every base point; see, e.g., \cite{BHH17}.

For a profinite group $G$, by a \emph{profinite $G$-space} we mean a profinite space over $BG$.  We write $Y$ for its fiber over the base point of $BG$ and $EG\times_G Y\to BG$ for the given map, the \emph{Borel construction}.  Thus to specify a continuous $G$-action on $Y$ is to give such a map together with an identification of its fiber with $Y$.  The \emph{continuous homotopy fixed points} of $Y$ form the space of sections
\[
 Y^{hG}=\operatorname{Map}_{/BG}(BG,EG\times_G Y).
\]
A pointing over $BG$ is a section of $EG\times_G Y\to BG$ and thus gives a base point of $Y^{hG}$.  We write $\tau_{\leq t}Y$ for the $t$th Postnikov truncation over $BG$ and call the fiber of $\tau_{\leq t}Y\to\tau_{\leq t-1}Y$ over the base section the $t$th Postnikov layer.

\subsubsection*{Galois cohomology and Galois symbols}

Let $F$ be a field of characteristic different from three, fix a separable closure $F^{\mathrm s}$, and write $G_F=\operatorname{Gal}(F^{\mathrm s}/F)$.  The action of $G_F$ on the $3^r$th roots of unity $\mu_{3^r}(F^{\mathrm s})$ for varying $r$ defines the cyclotomic character $\chi:G_F\to\Z_3^\times$.  Write $\Z_3(1)=\lim_r\mu_{3^r}(F^{\mathrm s})$, with transition maps given by cubing.  For a $\Z_3$-module $M$ on which $G_F$ acts continuously and an integer $j$, write $M(j)$ for $M$ with the action twisted by $\chi^j$; thus $\mathbb F_3(j)=\mu_3^{\otimes j}$, with negative tensor powers interpreted by duality.  We write $H^i(F,M)$ for the continuous cohomology $H^i(G_F,M)$.

For $r\geq1$ the map $\Gm\to\Gm$, $y\mapsto y^{3^r}$, is finite \'etale.  Its fiber over $u\in F^\times$ is the $\mu_{3^r}$-torsor $y^{3^r}=u$.  Choosing roots $u^{1/3^r}\in F^{\mathrm s}$ compatible under cubing gives the \emph{Kummer cocycle}
\[
\begin{aligned}
 \sigma&\longmapsto\bigl(\sigma(u^{1/3^r})/u^{1/3^r}\bigr)_r\\
 G_F&\longrightarrow\Z_3(1).
\end{aligned}
\]
Equivalently, the cocycle gives a section of $B(\Z_3(1)\rtimes G_F)\to BG_F$, i.e., a continuous homotopy fixed point of $B\Z_3(1)$.  By Kummer theory, reduction of this cocycle modulo three represents the image of $u$ under the isomorphism $F^\times/F^{\times3}\cong H^1(F,\mu_3)$.  We call this image the \emph{Kummer class} of $u$.  The cup product of the Kummer classes of $u_1,\ldots,u_d$ is their \emph{Galois symbol}, i.e., the image of $\{u_1,\ldots,u_d\}$ under the norm residue map.  In degree $3n$ we denote this map by $\operatorname{nr}:K^{\mathrm M}_{3n}(F)/3\to H^{3n}(F,\mathbb F_3(3n))$.

\subsubsection*{Realization of the triple commutator}

By Lemma~\ref{lem:etale-spheres}, choosing compatible primitive roots of unity $\zeta_{3^r}\in F^{\mathrm s}$ gives equivalences of the underlying spaces
\[
 (B\Z_3(1))^{\wedge n}\simeq(S^n)^\wedge_3,
 \qquad
 \Sigma(B\Z_3(1))^{\wedge n}\simeq(S^{n+1})^\wedge_3,
\]
where the smash products and suspension are formed in $3$-complete spaces.  In the remainder of this section we suppress the $3$-completion of spheres except where we compare completion with localization.  We equip $S^n$ and $S^{n+1}$ with the actions of $G_F$ given by the models on the left.  Since $G_F$ acts on each factor through the cyclotomic character, $\sigma\in G_F$ acts on either sphere by a map of degree $\chi(\sigma)^n$.  The maps $y\mapsto y^{3^r}$ give a direct construction of the homomorphism we need (compare \cite[Theorem~4.36]{CE18}).

\begin{lemma}\label{lem:continuous-kummer-realization}
For every $t\geq1$ there is a homomorphism
\[
 \FA(n)(F)\longrightarrow\pi_1((\tau_{\leq t}S^{n+1})^{hG_F})
\]
compatible with the maps of the Postnikov tower.  Each Kummer cocycle of a unit $u_i$ gives a section of $B\Z_3(1)$ over $BG_F$, or equivalently a pointed map from the constant $S^0$ over $BG_F$.  Smashing these $n$ maps, suspending and truncating the target gives a pointed map from $S^1$ over $BG_F$, i.e., a loop representing the image of $x(u_1,\ldots,u_n)$.
\end{lemma}

We now compute the effect of the homomorphism of Lemma~\ref{lem:continuous-kummer-realization} on triple commutators.  Under adjunction, the triple commutator of loops corresponds to the triple Whitehead product.  Write
\[
 \omega_n=[\iota_{n+1},[\iota_{n+1},\iota_{n+1}]]\in\pi_{3n+1}S^{n+1}
\]
for the triple Whitehead product of the identity, which has order three by Proposition~\ref{prop:classical-whitehead} (see also \cite{Liu62,GM04}).  By trilinearity, a map of degree $a$ multiplies $\omega_n$ by $a^3$.  Thus the subgroup generated by $\omega_n$ is a copy of $\mathbb F_3(3n)$ as a Galois module.  Write $\iota_\omega:\mathbb F_3(3n)\to\pi_{3n+1}S^{n+1}$ for the map sending $\zeta_3^{\otimes 3n}$ to $\omega_n$.

The fiber of $\tau_{\leq 3n+1}S^{n+1}\to\tau_{\leq 3n}S^{n+1}$ is the Eilenberg--Mac~Lane space $K(\pi_{3n+1}S^{n+1},3n+1)$.  The identification
\[
 \pi_1(K(\pi_{3n+1}S^{n+1},3n+1)^{hG_F})\cong H^{3n}(F,\pi_{3n+1}S^{n+1})
\]
recalled in Proposition~\ref{prop:continuous-hfp}(2) below allows us to write the map induced by inclusion of this fiber as the lower right arrow in the following diagram.

\begin{lemma}\label{lem:realized-triple-commutator}
The triple commutator of the three universal symbols is given, after realization, by the Galois symbol of the $3n$ entries with coefficients in the subgroup generated by $\omega_n$.  More precisely, the following diagram commutes, where the right vertical map is the restriction of the homomorphism of Lemma~\ref{lem:continuous-kummer-realization} for $t=3n+1$.
\[
\begin{tikzcd}
 K^{\mathrm M}_{3n}(F)/3\arrow[rr,"c_n"]\arrow[d,"\operatorname{nr}"'] && \Gamma_3\FA(n)(F)\arrow[d,"\text{realization}"]\\
 H^{3n}(F,\mathbb F_3(3n))\arrow[r,"(\iota_\omega)_*"] & H^{3n}(F,\pi_{3n+1}S^{n+1})\arrow[r] & \pi_1((\tau_{\leq 3n+1}S^{n+1})^{hG_F}).
\end{tikzcd}
\]
\end{lemma}

By the norm residue theorem of Voevodsky and Rost \cite[Theorem~6.16]{Voe11}, $\operatorname{nr}$ is an isomorphism.\footnote{Milnor defined the map from $K^{\mathrm M}_n(F)/2$ to Galois cohomology in \cite[\S6, p.~340]{Mil70} and remarked ``I do not know of any examples for which the homomorphism $h=h_F$ fails to be bijective''.  Tate treated the degree-two case for global fields (see the footnote in Section~\ref{sec:characteristic-three}).  Merkurjev proved that the degree-two map is an isomorphism for $\ell=2$ \cite{Mer81}, using Suslin's computations for the function field of a conic.  Merkurjev and Suslin then proved it for every $\ell$ invertible in $F$ \cite{MS82}.  By their account, Merkurjev's work had shown that Severi--Brauer varieties must play a central role, and the key new input was the computation of their $K$-cohomology \cite[p.~307 of the translation]{MS82}.  In degree three with $\ell=2$ the result was obtained by Merkurjev and Suslin \cite{MS90} and independently by Rost \cite{Ros86}.  For the explicit statement see \cite[Theorem~C(c)]{Ros88}.  The general statement, in every degree and for every $\ell$ invertible in $F$, was formulated by Kato \cite[p.~608]{Kat80}.  Bloch \cite[p.~5.12]{Blo80} asked whether the algebra $\bigoplus_r H^r(F,\mu_\ell^{\otimes r})$ is generated in degree one.  This is precisely the question of surjectivity of the norm residue homomorphism in all degrees.  For both formulations see \cite[Preface]{HW19}.  Suslin and Voevodsky named the general statement the Bloch--Kato conjecture and deduced from it the Beilinson--Lichtenbaum conjecture \cite{SV00}.  Voevodsky proved the case $\ell=2$, which is Milnor's conjecture \cite{Voe03}; the general case, usually called the Voevodsky--Rost theorem, combines Voevodsky's work \cite{Voe11} with Rost's construction of norm varieties \cite{Ros02}.  A detailed account, including Rost's contributions, is given in \cite{HW19}.}  To prove injectivity of $c_n(F)$ it therefore suffices to prove injectivity of the composite along the bottom row.  There are two questions, one for each arrow.  Does a nonzero Galois cohomology class remain nonzero on extending coefficients from the subgroup generated by $\omega_n$ to the whole homotopy group?  If so, can it nevertheless be a boundary from the preceding Postnikov stage?  These are the questions of the second and third steps of the outline.

\subsubsection*{Postnikov towers and continuous homotopy fixed points}

Before proving Lemmas~\ref{lem:continuous-kummer-realization} and~\ref{lem:realized-triple-commutator}, we recall some facts about continuous homotopy fixed points in the sense of Quick.\footnote{Artin and Mazur \cite{AM69} associated to a scheme a pro-object in the homotopy category of spaces.  Friedlander's rigidification \cite{Fri82} yields a pro-object in simplicial sets.  One of Quick's motivations for studying continuous homotopy fixed points was the interpretation of Grothendieck's section conjecture in these terms \cite[Introduction]{Qui11}.  Quick works with simplicial profinite sets with a continuous $G$-action and computes homotopy fixed points by taking continuous $G$-equivariant maps from $EG$ to a fibrant replacement \cite[Definition~2.14]{Qui11}.  By work of Barnea, Harpaz and Horel \cite[Corollary~7.4.9]{BHH17}, Quick's model structure on simplicial profinite sets presents the $\infty$-category of profinite spaces.  Thus Quick's Quillen equivalence \cite[Corollary~2.11]{Qui11} identifies his construction with the space of sections over $BG$, a description he also takes as a definition in \cite[Definition~2.6 and the discussion following it]{Qui15}.}

For example, if $X$ is a geometrically connected variety over $F$, Quick models the geometric \'etale homotopy type with its continuous $G_F$-action by taking the limit of the \'etale homotopy types of $X_L$ over finite Galois extensions $L/F$.  Its Borel construction is equivalent to the \'etale homotopy type of $X$ over $BG_F$, the \'etale homotopy type of $\Spec F$ \cite[Lemma~3.3 and Theorem~3.5]{Qui11}.  Thus a rational point of $X$ gives a continuous homotopy fixed point of the geometric \'etale homotopy type \cite[\S3, (8)]{Qui11}.

We take $G$ to be an arbitrary profinite group since in lifting Galois symbols we will have occasion to consider groups other than $G_F$.

\begin{proposition}\label{prop:continuous-hfp}
\begin{enumerate}[label=(\arabic*),noitemsep,topsep=1pt]
\item Continuous homotopy fixed points preserve limits and, in particular, fiber sequences.
\item If $M$ is a profinite $G$-module and $t\geq1$, then
\[
 \pi_i(K(M,t)^{hG})\cong H^{t-i}(G,M)\qquad(0\leq i\leq t)
\]
and the higher homotopy groups vanish.
\item If $Y$ is a simply connected pointed profinite $G$-space and $t\geq2$, then the map from its $t$th Postnikov truncation to the preceding one is classified by a pointed map $k_t$ over $BG$.  More precisely, we have a fiber sequence over $BG$
\[
\begin{tikzcd}
 K(\pi_tY,t)\arrow[r] & \tau_{\leq t}Y\arrow[r] & \tau_{\leq t-1}Y\arrow[r,"k_t"] & K(\pi_tY,t+1).
\end{tikzcd}
\]
For $0\leq i\leq t$ there is consequently an exact sequence
\[
\begin{aligned}
 \pi_{i+1}((\tau_{\leq t-1}Y)^{hG}) &\xrightarrow{\partial} H^{t-i}(G,\pi_tY)\longrightarrow \pi_i((\tau_{\leq t}Y)^{hG})\\
 &\longrightarrow \pi_i((\tau_{\leq t-1}Y)^{hG})\xrightarrow{\partial} H^{t+1-i}(G,\pi_tY).
\end{aligned}
\]
The boundaries are induced by $k_t^{hG}$ and are homomorphisms in positive homotopy degrees.  For $i=0$ the sequence ends in pointed sets.
\item The exact sequence is natural in $Y$ and compatible with restriction along any continuous homomorphism $H\to G$.  Under the identification in (2), restriction agrees with restriction in continuous cohomology.
\end{enumerate}
\end{proposition}
\begin{proof}
Taking the space of sections amounts to mapping out of $BG$ over $BG$ and hence preserves limits, proving (1).  For (2), the space of sections is computed by continuous cochains on $G$ with values in $M$ \cite[Proposition~2.15]{Qui11}, \cite[Lemma~3.18]{Qui13}.

To prove (3) we first check that we can form the Postnikov tower in the $\infty$-topos of pyknotic spaces, i.e., hypersheaves of spaces on compact Hausdorff spaces for the topology generated by finite jointly surjective families \cite[Definition~2.2.3]{BH19}.  We then construct the $k$-invariant over $BG$ to retain the action of $G$ on the coefficients.

\emph{Step 1: truncations.}  The fully faithful embedding of profinite spaces in pyknotic spaces \cite[Example~3.3.10]{BH19} preserves limits.  Moreover, a levelwise effective epimorphism of $\pi$-finite spaces gives a cover for the topology defining this embedding \cite[Proposition~13.4.3 and Corollary~13.4.10]{BGH20}.  Applying this observation also to the successive diagonals shows that maps whose fibers are $(m-1)$-connected at each level remain $m$-connective \cite[Proposition~6.5.1.18]{Lur09}.  Thus the map to the levelwise $m$-truncation remains $(m+1)$-connective, and its target is $m$-truncated since limits preserve $m$-truncated objects.  The same argument applies over $BG$, with truncations taken relative to the base.

\emph{Step 2: the $k$-invariant.}  Recall that a $t$-gerbe over a base is a map that is both $t$-connective and $t$-truncated.  For $t\geq2$ its \emph{band} is the sheaf of abelian groups on the base whose pullback is the relative $t$th homotopy sheaf \cite[Definition~7.2.2.20 and the discussion following it]{Lur09}.  In particular, $\tau_{\leq t}Y\to\tau_{\leq t-1}Y$ is a $t$-gerbe.  We claim that its band is pulled back from $BG$.

Indeed, the structure map of $\tau_{\leq t-1}Y$ to $BG$ is $2$-connective, i.e., its fibers are simply connected.  We can check this after pullback along the effective epimorphism $*\to BG$, where we recover the truncation of the simply connected space $Y$ in degree $t-1$.  By \cite[Lemma~7.2.1.13]{Lur09}, pullback along this structure map is an equivalence on discrete objects and hence on sheaves of abelian groups.  Its inverse is restriction along the base section, which identifies the band with the pullback of $\pi_tY$ with its given $G$-action.

By \cite[Theorem~7.2.2.26(2)]{Lur09} our gerbe is therefore the pullback of the zero section of $K(\pi_tY,t+1)$ along a map $k_t$ over $BG$.  The base section of $\tau_{\leq t}Y$ trivializes the gerbe over the base section of $\tau_{\leq t-1}Y$, making $k_t$ pointed.  The Eilenberg--Mac~Lane object over $BG$ is itself profinite, as one sees by writing $\pi_tY$ as a limit of finite $G$-modules.  Full faithfulness now gives the asserted fiber sequence over $BG$.

Applying (1) and (2) gives the exact sequence.  In particular, the boundary on $\pi_1$ is a homomorphism even when its source is nonabelian.  Naturality follows from functoriality of the Postnikov tower.  Pullback along $BH\to BG$ gives restriction of sections and induces the usual restriction on cochains, proving (4).
\end{proof}

If $Y$ is as in Proposition~\ref{prop:continuous-hfp}(3) and has only finitely many nonzero homotopy groups, its Postnikov tower is finite and therefore gives a convergent descent spectral sequence
\[
 E_2^{s,t}=H^s(G,\pi_tY)\Longrightarrow\pi_{t-s}(Y^{hG})
 \qquad(0\leq s\leq t).
\]
We will work directly with the exact sequences in Proposition~\ref{prop:continuous-hfp}.

\subsubsection*{From units to the triple Whitehead product}

\begin{proof}[Proof of Lemma~\ref{lem:continuous-kummer-realization}]
We construct the map for each $r$ using the torsor $y^{3^r}=u$, check that the resulting presheaves are $\aone$-local, and then identify their limit at $F$ with continuous homotopy fixed points.

\emph{Step 1: the target for a fixed $r$.}  On the small \'etale site of $F$ form the pointed space
\[
 \tau_{\leq t}\Sigma(B\mu_{3^r})^{\wedge n}.
\]
It becomes constant over $F(\mu_{3^r})$.  Its geometric fiber is simply connected and has finite $3$-primary homotopy groups.  Indeed, before truncation its reduced integral homology is finite and $3$-primary in each degree by the K\"unneth formula, so the assertion follows from Serre's theorem modulo a class of abelian groups \cite{Ser53}.

\emph{Step 2: $\aone$-locality.}  For a smooth $F$-scheme $U$, consider the space of sections
\[
 U\longmapsto R\Gamma_{\mathrm{\acute et}}\bigl(U,\tau_{\leq t}\Sigma(B\mu_{3^r})^{\wedge n}\bigr).
\]
Here $R\Gamma_{\mathrm{\acute et}}$ denotes derived sections on the small \'etale site of $U$.  This presheaf satisfies \'etale descent, hence Nisnevich descent.  It is also $\aone$-invariant.  Indeed, the Postnikov tower expresses these spaces of sections successively as fibers of maps to spaces of sections of Eilenberg--Mac~Lane objects.  On the latter the assertion is precisely homotopy invariance of \'etale cohomology with finite locally constant coefficients of order invertible in $F$ \cite[Expos\'e~XV, Corollaire~2.2]{SGA4III}.  Thus the presheaf is $\aone$-local.

\emph{Step 3: the map defined by the torsor.}  The torsor $y^{3^r}=u$, pointed by $y=1$ over $u=1$, gives a pointed map from $\Gm$ to $B\mu_{3^r}$ on the big \'etale site.  Taking the $n$-fold smash product, suspending and truncating gives a map from $\Sigma\Gm[\wedge n]$ to the preceding presheaf.  These maps are compatible as $r$ varies, by cubing the chosen roots.  Take the inverse limit of the presheaves, which is again $\aone$-local.  This passage to the limit takes place before taking homotopy groups.

\emph{Step 4: the value at $F$.}  We identify the value of this limit at $F$.  For a locally constant truncated space as above, \'etale sections over $F$ are continuous homotopy fixed points of the geometric fiber.  Indeed, descent over the finite Galois extensions over which the space becomes constant gives the continuous cochains on $G_F$ with values in that fiber.  Equivalently, these are maps over $BG_F$ from $BG_F$ to the Borel construction \cite[Corollary~2.11]{Qui11}.  For a truncated target only a finite part of the cosimplicial diagram is needed in each degree, so continuous cochains can be computed by passage through finite quotients.

\emph{Step 5: the profinite model.}  As $r$ varies, the geometric fibers of the spaces in Step~1 form a model for $\tau_{\leq t}S^{n+1}$ in profinite spaces \cite[Corollaries~7.3.8 and~7.4.9]{BHH17}.  To see this, write $B\Z_3(1)$ as the system of the $B\mu_{3^r}(F^{\mathrm s})$.  Finite products are formed levelwise, and the diagonal system is cofinal in the product of the $n$ indexing systems.  Mapping the pointed colimits defining the smash product and suspension into a truncated space with finite $3$-primary homotopy groups turns these colimits into finite limits, which commute with the filtered colimit over $r$ of the mapping spaces.  For a $t$-truncated target one can truncate the source at $t$ at each stage.  This also recovers the geometric comparison of Lemma~\ref{lem:etale-spheres} with its Galois action.  Indeed, on geometric cohomology modulo three the transition maps between the classifying spaces of the cyclic groups preserve the degree-one generator and kill the polynomial generator in degree two.  Over $F^{\mathrm s}$ the torsor $y^3=u$ gives a generator of $H^1_{\mathrm{\acute et}}(\Gm,\mu_3)$, so the comparison is an isomorphism on cohomology, also for products by K\"unneth.  All the comparison maps commute with the action on the roots of unity.  Since continuous homotopy fixed points preserve limits (Proposition~\ref{prop:continuous-hfp}(1)), the value at $F$ is therefore $(\tau_{\leq t}S^{n+1})^{hG_F}$.

\emph{Step 6: conclusion.}  Since the target is motivically local, the map from $\Sigma\Gm[\wedge n]$ factors through $\mathrm{L}_{\mathrm{mot}}\Sigma\Gm[\wedge n]$.  Nisnevich covers of $\Spec F$ split, so applying $\pi_1$ at $F$ to the resulting map gives the asserted homomorphism.  Trivializing each torsor over $F^{\mathrm s}$ by a compatible system of roots gives exactly the Kummer cocycles of the statement.
\end{proof}

\begin{proof}[Proof of Lemma~\ref{lem:realized-triple-commutator}]
Both composites in the diagram are homomorphisms, so it suffices to treat a pure symbol.  By Lemma~\ref{lem:continuous-kummer-realization} each block of $n$ units gives a loop by suspending the smash product of the corresponding sections.  The commutator of two loops is adjoint to their Whitehead product, so the triple commutator on a pure symbol factors through the suspended smash product of the $3n$ sections followed by $\omega_n$.  All the wedge and join constructions involved are compatible with the Galois action, as in the proof of Proposition~\ref{prop:etale-commutators}.

The composite of the triple Whitehead product with $\tau_{\leq 3n}S^{n+1}$ is canonically null-homotopic over $BG_F$.  Indeed, the source $\Sigma(B\Z_3(1))^{\wedge 3n}$ has $3n$-connected fibers, as we see by pulling back along $*\to BG_F$ (compare the proof of Proposition~\ref{prop:continuous-hfp}(3)).  Its relative $3n$th truncation is therefore the base point over $BG_F$, so the space of pointed maps over $BG_F$ to $\tau_{\leq 3n}S^{n+1}$ is contractible.  The resulting lift to the last fiber represents $\omega_n$.

On each factor $B\Z_3(1)$ reduction $\Z_3(1)\to\mathbb F_3(1)$ gives a class in degree one.  The external product of these $3n$ classes generates the first nonzero reduced cohomology group of $(B\Z_3(1))^{\wedge 3n}$ with coefficients in $\mathbb F_3(3n)$.  Pullback along the tuple of Kummer cocycles gives the cup product of the Kummer classes in the given order.  Suspension and the coefficient map $\iota_\omega$ give precisely the asserted class.
\end{proof}

\subsubsection*{Boundaries in the Postnikov tower}

By Proposition~\ref{prop:continuous-hfp}(3), with $i=1$ and $t=3n+1$, the kernel of the last arrow in Lemma~\ref{lem:realized-triple-commutator} is the image of the boundary from $\pi_2((\tau_{\leq 3n}S^{n+1})^{hG_F})$.  To see that a given loop is nontrivial we will use the connecting map from $\Omega S^{n+1}$ to the fiber of a pointed self-map of $S^{n+1}$ over $BG_F$.  Taking the $3n$th Postnikov truncation and then homotopy fixed points gives a map from $(\Omega\tau_{\leq 3n+1}S^{n+1})^{hG_F}$ to the homotopy fixed points of the truncated fiber.  It suffices to show that our loop maps to a component different from that of the base point.

Inversion on one of the $n$ factors $B\Z_3(1)$ acts on $S^{n+1}$ by a map of degree $-1$, hence on $\omega_n$ by $-1$.  For an involution $\theta$ on an abelian group $M$ in which two is invertible, write $M^\pm=\ker(\theta\mp1)$.  The projections $(1\pm\theta)/2$ give a splitting $M=M^+\oplus M^-$.  The following lemma explains why we need only lift classes with coefficients in the summands $(\pi_tY)^-$ of the preceding layers, even though the fundamental groups of the homotopy fixed point spaces need not be abelian.

\begin{lemma}\label{lem:postnikov-detection}
Suppose $G$ is a profinite group, $Y$ is a simply connected pointed profinite $G$-space with finite $3$-primary homotopy groups and a pointed involution $\theta$ over $BG$, and $\ell\geq2$.  If for each $2\leq t<\ell$ the image of
\[
 H^{t-1}(G,(\pi_tY)^-)\longrightarrow\pi_1((\tau_{\leq t}Y)^{hG})
\]
lifts to $\pi_1((\tau_{\leq \ell}Y)^{hG})$, then the only class in $H^\ell(G,(\pi_\ell Y)^-)$ mapping to the component of the base section in $\pi_0((\tau_{\leq \ell}Y)^{hG})$ is zero.
\end{lemma}
\begin{proof}
By Proposition~\ref{prop:continuous-hfp}(3) it suffices to show that the boundary
\[
 \pi_1((\tau_{\leq \ell-1}Y)^{hG})\longrightarrow H^\ell(G,\pi_\ell Y)
\]
followed by projection to $H^\ell(G,(\pi_\ell Y)^-)$ vanishes.  Denote this composite by $\partial^-$.  It is a homomorphism and $\partial^-\theta=-\partial^-$.  Let $K_t$ be the kernel of projection from the source to $\pi_1((\tau_{\leq t}Y)^{hG})$.  Then $K_{\ell-1}=1$ and $K_1$ is the whole group.

Suppose $\partial^-$ vanishes on $K_t$ and take $\gamma\in K_{t-1}$.  Its image at stage $t$ comes from a class $z^++z^-$ in $H^{t-1}(G,\pi_tY)$.  By hypothesis the image of $z^-$ at stage $t$ lifts to an element $\delta$ at stage $\ell$.  Write $\bar\delta$ for its image at stage $\ell-1$ and put $\gamma'=\gamma\bar\delta^{-1}$.  Since $\bar\delta$ lifts to stage $\ell$, we have $\partial\bar\delta=0$ and hence $\partial^-(\gamma')=\partial^-(\gamma)$.  The image of $\gamma'$ at stage $t$ now comes from $z^+$ and is therefore fixed by $\theta$.  Thus $\gamma'\theta(\gamma')^{-1}\in K_t$, whence
\[
 0=\partial^-(\gamma'\theta(\gamma')^{-1})=2\partial^-(\gamma')=2\partial^-(\gamma).
\]
Since two is invertible, descending induction proves the assertion.
\end{proof}

\subsubsection*{Lifting Galois symbols}

For the duration of this argument suppose that $F$ contains the cube roots of unity, i.e., $\mu_3\subset F$.  Then $\chi$ takes values in $U=1+3\Z_3$ and all the twists $\mathbb F_3(j)$ are trivial.  By surjectivity of the norm residue map in degree $d$, every class in $H^d(F,\mathbb F_3(j))$ is a sum of Galois symbols multiplied by a fixed generator of $\mathbb F_3(j-d)$.  Galois symbols are universal in the following sense.  For $d\geq1$, put
\[
 \mathcal G_d=\Z_3(1)^d\rtimes U,
\]
where $U$ acts on each factor by multiplication.  The $i$th coordinate gives a cocycle $((z_1,\ldots,z_d),u)\mapsto z_i$ with values in $\Z_3(1)$, on which $\mathcal G_d$ acts via $U$.  By the Hochschild--Serre spectral sequence, the $3$-cohomological dimension $\operatorname{cd}_3\mathcal G_d$ is $d+1$ \cite[Chapter I]{SerreGC}.  If $u_1,\ldots,u_d\in F^\times$, then the Kummer cocycles of the $u_i$, together with $\chi$, define a continuous homomorphism $\varphi:G_F\to\mathcal G_d$ whose composite with the projection to $U$ is $\chi$.  The cup product of the reductions modulo three of the coordinate cocycles pulls back along $\varphi$ to the Galois symbol of $u_1,\ldots,u_d$.

Let $Y$ be a simply connected pointed profinite $U$-space with finite $3$-primary homotopy groups, viewed as a $G_F$-space by means of $\chi$.  Over any other field of the same characteristic containing $\mu_3$ we may likewise restrict the action along its cyclotomic character.  The following observation explains the utility of writing a cohomology class as a sum of symbols.

\begin{lemma}\label{lem:symbols-lift}
Suppose $2\leq t\leq \ell$, $d=t-1$, and $M\subset\pi_tY$ is a $U$-submodule.  If $z\in H^d(F,M)$ is pulled back from $H^d(\mathcal G_d,M)$ along a homomorphism $\varphi$ as above, then its image in $\pi_1((\tau_{\leq t}Y)^{hG_F})$ lifts to $\pi_1((\tau_{\leq \ell}Y)^{hG_F})$.  The lift may be taken in the fiber over the base section at stage $t-1$.
\end{lemma}
\begin{proof}
Restrict the $U$-action on $Y$ along $\mathcal G_d\to U$.  By Proposition~\ref{prop:continuous-hfp}(2), the class over $\mathcal G_d$ gives an element of $\pi_1(K(\pi_tY,t)^{h\mathcal G_d})$.  By Proposition~\ref{prop:continuous-hfp}(3), the obstruction to lifting the loop from stage $j-1$ to stage $j$ belongs to $H^j(\mathcal G_d,\pi_jY)$, which vanishes for $j>t=d+1$.  This argument applies to the whole tower of fibers over stage $t-1$, so restriction along $\varphi$ gives the required lift by Proposition~\ref{prop:continuous-hfp}(4).  If $\mu_9\subset F$, the same proof works with $1+9\Z_3$ in place of $U$ in the semidirect product.
\end{proof}

Thus when $M$ is killed by three and $U$ acts trivially on it, all classes lift, by surjectivity of the norm residue map and the fact that the maps on fundamental groups are homomorphisms.  For coefficients modulo nine we will also encounter corestrictions of symbols.  To lift these it suffices to have transfers through the first few stages of the tower.

For $2\leq t\leq j$, write
\[
 \tau_{[t,j]}Y=\operatorname{hofib}\bigl(\tau_{\leq j}Y\longrightarrow\tau_{\leq t-1}Y\bigr)
\]
for the part of the Postnikov tower of $Y$ in degrees $t$ through $j$.

\begin{lemma}\label{lem:postnikov-transfer}
If $L/F$ is a finite separable extension and $2\leq t\leq j\leq2t-2$, then there are transfers
\[
 \pi_1((\tau_{[t,j]}Y)^{hG_L})\longrightarrow\pi_1((\tau_{[t,j]}Y)^{hG_F})
\]
compatible with projection down the tower.  At $j=t$ the transfer is corestriction on $H^{t-1}(-,\pi_tY)$.
\end{lemma}
\begin{proof}
Give the wedge and product of copies of $\tau_{[t,j]}Y$ indexed by $G_F/G_L$ the diagonal action of $G_F$, permuting the factors and acting on each copy.  There are pointed maps over $BG_F$
\[
 \prod_{G_F/G_L} \tau_{[t,j]}Y \longleftarrow
 \tau_{\leq j}\Bigl(\bigvee_{G_F/G_L} \tau_{[t,j]}Y\Bigr)
 \xrightarrow{\ \mathrm{fold}\ }\tau_{[t,j]}Y.
\]

The left arrow is an equivalence.  Indeed, $\tau_{[t,j]}Y$ is $(t-1)$-connected.  For two summands the fiber of the inclusion of the wedge in the product is the join of their loop spaces, which is $(2t-2)$-connected.  Induction gives the assertion for any finite number of summands.  We may check this after forgetting the action and before profinite completion.  Indeed, the truncated spaces $\tau_{[t,j]}Y$ and their finite products have finite homotopy groups, and mapping the wedge into any truncated space with finite homotopy groups computes the same product of pointed mapping spaces before and after completion \cite[Corollaries~7.3.8 and~7.4.9]{BHH17}.

Projection to the factor indexed by the identity coset identifies the $G_F$-homotopy fixed points of the product with the $G_L$-homotopy fixed points of $\tau_{[t,j]}Y$.  Indeed, the other factors are obtained by translation, so this is the adjunction between restriction and coinduction.  Applying continuous homotopy fixed points to the diagram, inverting the left arrow and taking $\pi_1$ gives the required homomorphism.  The construction is natural under projection since both arrows are induced by the inclusions of summands and the identity on each summand.

For $j=t$ we have $\tau_{[t,t]}Y\simeq K(\pi_tY,t)$.  Addition on this Eilenberg--Mac~Lane space restricts to the fold map on the wedge, so it is exactly the map out of the product just constructed.  On cohomology this is Shapiro's isomorphism followed by the sum over cosets, i.e., corestriction \cite[Chapter~I, \S2]{SerreGC}.
\end{proof}

\begin{proposition}\label{prop:cyclotomic-lifts}
Suppose $2\leq t<\ell$ and $M\subset\pi_tY$ is a $U$-submodule on which $u\in U$ acts by multiplication by $u^r$ for some integer $r$.  If $3M=0$, or if $9M=0$ and $t\geq4$, then the image of
\[
 H^{t-1}(F,M)\longrightarrow\pi_1((\tau_{\leq t}Y)^{hG_F})
\]
lifts to $\pi_1((\tau_{\leq \ell}Y)^{hG_F})$.
\end{proposition}
\begin{proof}
Put $d=t-1$.  Since the action is scalar we can treat the cyclic summands of $M$ separately.  The case of order three follows from Lemma~\ref{lem:symbols-lift} as explained above.  It remains to treat $M=(\Z/9)(r)$, so $t\geq4$.  Consider the coefficient sequence
\[
 0\longrightarrow\mathbb F_3(r)\longrightarrow(\Z/9)(r)
 \longrightarrow\mathbb F_3(r)\longrightarrow0,
\]
where in our chosen coordinates the first map sends $1$ to $3$ and the second is reduction modulo three.  Classes in the image of the first map on $H^d$ lift by the case of order three.  By exactness we need only account for the reductions modulo three of the remaining classes.

\emph{Products of Kummer classes.} For $a\in L^\times$ over a field $L$ of characteristic different from three, write $[a]_q\in H^1(L,\mu_q)$ for its Kummer class, where $q=3$ or $9$.  With twist $d$ every product $[a_1]_3\cdots[a_d]_3$ lifts to $[a_1]_9\cdots[a_d]_9$.  By surjectivity of the norm residue map these products account for all of $H^d(F,\mathbb F_3(d))$.  The coordinate cocycles on $\mathcal G_d$ give these products modulo nine as well, with their twists.  Thus Lemma~\ref{lem:symbols-lift} applies whenever $3$ divides $r-d$, since then $u^r=u^d$ modulo nine for $u\in U$.  If $\mu_9\subset F$ we may use $1+9\Z_3$ instead, and the same argument works for every $r$.

\emph{Corestrictions.} Suppose now that $3\nmid r-d$ and that $L=F(\zeta_9)$ is cubic, with $\zeta_9^3=\zeta_3$.  Modulo the image of $H^d(F,\mathbb F_3(r))$, $H^d(F,(\Z/9)(r))$ is generated by
\[
 \operatorname{cor}_{L/F}\bigl(\zeta_9^{\otimes(r-d)}[v]_9[a_1]_9\cdots[a_{d-1}]_9\bigr),
 \qquad v\in L^\times,\quad a_i\in F^\times .
\]
Indeed, use $\zeta_3$ to identify twists modulo three.  The connecting map for reduction modulo three with twist $r$ is cup product, up to sign, with $(r-d)[\zeta_3]_3$.  To see this, write each class as a sum of products with twist $d$ times $\zeta_3^{\otimes(r-d)}$.  The products lift, and taking the coboundary of the lift $\zeta_9^{\otimes(r-d)}$ gives the asserted factor.  By \cite[Corollary~13 and its proof]{Pos05}, the annihilator of $[\zeta_3]_3$ is generated as an ideal by the classes $[N_{L/F}v]_3$ with $v\in L^\times$.  The restriction on degrees of extensions in that result is vacuous here as it concerns extensions of degree $e$ with $1<e\leq 3/2$.  The projection formula shows that the displayed corestrictions lift these products of norms with symbols, which proves the assertion by exactness.

\emph{Lifting the corestrictions.} Choose a nonzero coefficient $c$ of $v$ in the basis $1,\zeta_9,\zeta_9^2$ and split $[v]_9=[c]_9+[v/c]_9$.  Each resulting corestriction is defined over a subfield $F_0$ generated by at most $d+1$ elements over the prime field with $\mu_3$ adjoined.  Indeed, $v/c$ requires at most two coefficients besides the $d-1$ units, and the scalar term requires at most $d$ elements in all.  Corestriction for $F_0(\mu_9)/F_0$ commutes with restriction to $F$, and $\operatorname{cd}_3F_0\leq d+3$ \cite[Chapter~II]{SerreGC}.

Take $j=\min(\ell,d+3)$.  Since $d+3=t+2\leq2t-2$, we can apply Lemma~\ref{lem:postnikov-transfer} through stage $j$.  Over $F_0(\mu_9)$ lift the product inside the corestriction from $\tau_{[t,t]}Y$ to $\tau_{[t,j]}Y$ by Lemma~\ref{lem:symbols-lift} and transfer this lift to $F_0$.  Its projection to $\tau_{[t,t]}Y$ represents the required corestriction.  If $j<\ell$, the remaining obstructions lie in $H^i(F_0,\pi_iY)$ with $i>d+3$ and hence vanish.  Mapping the resulting lift into $\tau_{\leq \ell}Y$ and restricting to $F$ finishes the proof.
\end{proof}

\subsubsection*{Choosing the degree of a self-map of the sphere}
We again allow $F$ to be any field of characteristic different from three.  Let $\lambda$ be a positive power of three.  Raising one factor of $(B\Z_3(1))^{\wedge n}$ to the $\lambda$th power gives a self-map of $S^n$ of degree $\lambda$.  Write $S^n\{\lambda\}$ for the fiber of this map and $S^{n+1}\{\lambda\}$ for the fiber of its suspension.  Inversion in a different coordinate commutes with both maps and gives an involution of each fiber.  It is with respect to this involution that we take the summands $(-)^\pm$ below.  Both constructions commute with the action of $u\in\Z_3^\times$ by multiplication by $u$ on all $n$ factors, which gives a map of degree $u^n$ on either sphere.  We collect the facts about spheres that we will need.

\begin{proposition}\label{prop:whitehead-divisibility}
If $n\geq3$ is odd, then the triple Whitehead product $\omega_n\in\pi_{3n+1}S^{n+1}$ has order three and is not divisible by nine, and if it is divisible by three, then $n\equiv5\pmod6$.  Moreover, if $\lambda=3$ when $\omega_n$ is not divisible by three and $\lambda=9$ otherwise, then the following hold.
\begin{enumerate}[label=(\arabic*),noitemsep,topsep=1pt]
\item $S^{n+1}\{\lambda\}$ is $(n-1)$-connected and its homotopy groups through degree $3n$ are finite $3$-groups.
\item For $t\leq 3n$, $(\pi_tS^{n+1}\{\lambda\})^-$ is killed by $\lambda$, and $u\in\Z_3^\times$ acts on it by multiplication by $u^n$.
\item Under $\pi_{3n+1}S^{n+1}\to\pi_{3n}S^{n+1}\{\lambda\}$ the image of $\omega_n$ is $\lambda/3$ times a generator of a $\Z_3^\times$-equivariant cyclic direct summand of order $\lambda$ in $(\pi_{3n}S^{n+1}\{\lambda\})^-$.
\end{enumerate}
\end{proposition}
Once we have adjoined $\mu_3$, part~(2) permits us to lift classes with coefficients in $(\pi_tS^{n+1}\{\lambda\})^-$ for $t<3n$ by Proposition~\ref{prop:cyclotomic-lifts}.  Part~(3) explains the choice of degree.  If $\omega_n$ is divisible by three, passing to the fiber of the degree-three map would kill the very class we wish to detect.

\subsubsection*{The homotopy of the realized sphere}
We recall Serre's splitting of the loop space of an even-dimensional sphere at an odd prime \cite[Chapter~IV]{Ser53}.  For $n$ odd, multiplication of loops gives an equivalence
\[
 \Omega S^{n+1}\simeq S^n\times\Omega S^{2n+1},
\]
where the first factor is included by the suspension map $S^n\to\Omega S^{n+1}$ and the second by looping the Whitehead square $[\iota_{n+1},\iota_{n+1}]:S^{2n+1}\to S^{n+1}$.  To see this, recall that the James construction identifies $H_*(\Omega S^{n+1},\mathbb F_3)$ with the tensor algebra on a class $x$ of degree $n$ \cite{Jam55}.  The generator from the first factor maps to $x$, and that from the second maps, up to sign, to the graded commutator $[x,x]=2x^2$ \cite{Sam53}.  Thus the powers of the latter and their products with $x$ account for the even and odd powers of $x$, respectively.  This gives an isomorphism in homology modulo three and hence an equivalence after $3$-completion.  On homotopy groups we obtain
\[
 \pi_{t-1}S^n\oplus\pi_tS^{2n+1}\xrightarrow{\sim}\pi_tS^{n+1},
 \qquad
 (\alpha,\beta)\longmapsto\Sigma\alpha+[\iota_{n+1},\iota_{n+1}]\circ\beta.
\]
We will also use the fact that $S^n$ admits a homotopy commutative multiplication for which every degree map preserves multiplication up to homotopy (compare \cite{Ada61}, \cite[(1.3), Example~(1)]{Hus84}).  Indeed, the obstruction to extending the fold map from $S^n\vee S^n$ to the product is $[\iota_n,\iota_n]$, which vanishes since $n$ is odd and two is invertible.  Since the product is obtained from the wedge by attaching a $2n$-cell, the extensions relative to the wedge form a torsor under $\pi_{2n}S^n$.  Here we may compute maps into the completed sphere using the ordinary spheres in the source.  Interchanging the two factors acts on differences of extensions by $-1$, its degree on the smash product.  Thus there is a unique symmetric homotopy class of extensions, obtained by adding to any extension half the difference between its transpose and itself.  The same uniqueness applied to the fold map followed by a self-map $f$ shows that applying $f$ before or after multiplication gives homotopic maps.

In particular, adding two self-maps using this multiplication adds their degrees and adds the induced maps on homotopy groups.  Thus a map of degree $a\in\Z_3$ acts by multiplication by $a$ on $\pi_*S^n$.  Indeed, on $\pi_nS^n$ this is the definition of degree, and on each higher group we may reduce $a$ modulo the exponent of that finite $3$-group.

\begin{lemma}\label{lem:sphere-eigenspaces}
If $t\leq 3n+1$ and $f$ is a self-map of $S^{n+1}$ of degree $a\in\Z_3$ that is the suspension of a self-map of $S^n$, then $f$ acts on the first summand of $\pi_tS^{n+1}$ by multiplication by $a$ and on the second by multiplication by $a^2$.  In particular, if $f$ has degree $-1$, then the two summands are the summands on which $f$ acts by $-1$ and $1$, and $G_F$ acts on them through $\chi^n$ and $\chi^{2n}$, respectively.
\end{lemma}
\begin{proof}
On the first summand, $f\circ\Sigma\alpha$ is the suspension of the composite of $\alpha$ with a self-map of $S^n$ of degree $a$, which is $a\alpha$.  On the second summand, bilinearity of Whitehead products gives $f\circ[\iota_{n+1},\iota_{n+1}]=a^2[\iota_{n+1},\iota_{n+1}]$.  Since $t\leq 3n+1\leq 4n$, every class $\beta\in\pi_tS^{2n+1}$ is a suspension by the Freudenthal suspension theorem, and composition with $\beta$ is therefore additive.  Hence $f\circ[\iota_{n+1},\iota_{n+1}]\circ\beta=a^2([\iota_{n+1},\iota_{n+1}]\circ\beta)$.  The last assertion follows because $\sigma\in G_F$ acts by a map of degree $\chi(\sigma)^n$, which is the suspension of a self-map of $S^n$.
\end{proof}

Since inversion acts by $-1$ on $\omega_n$, Lemma~\ref{lem:sphere-eigenspaces} shows that $\omega_n$ lies in the suspension summand.

\subsubsection*{Toda's fibrations and the double suspension}
Write $n=2m-1$, so that $m\geq2$.  Since suspension is split injective, $\omega_n$ is uniquely the suspension of a class $s_m\in\pi_{6m-3}S^{2m-1}$ and the two classes have the same divisibility.  Now the suspension of a Whitehead product is trivial, so $s_m$ is killed by double suspension.  It is for this reason that Toda's analysis of the double suspension is relevant here.  We work for the moment with spheres localized at three.  The groups in which $s_m$ and $\omega_n$ lie are finite before localization, so that localization and completion at three give the same groups \cite{Ser53,BK72}.

Recall that $J_r(X)$ is the subspace of the James construction consisting of words of length at most $r$.  For any $m\geq1$ and after localization at an odd prime $p$, Toda's two fiber sequences take the form \cite{Tod56}, \cite[(2.1.8)]{Tod03}
\begin{equation}\label{eq:toda-fibrations}
\begin{aligned}
 J_{p-1}(S^{2m})&\longrightarrow\Omega S^{2m+1}\xrightarrow{h_p}\Omega S^{2mp+1},\\
 S^{2m-1}&\longrightarrow\Omega J_{p-1}(S^{2m})\xrightarrow{T_p}\Omega S^{2mp-1}.
\end{aligned}
\end{equation}
Here $h_p$ is the James--Hopf map and $T_p$ is Toda's map (see also \cite{Gra85}).  In particular, the double suspension admits the factorization
\[
 E^2:S^{2m-1}\longrightarrow\Omega J_{p-1}(S^{2m})\longrightarrow\Omega^2 S^{2m+1},
\]
where the first map is the fiber inclusion in the second sequence and the second map is the loop of the fiber inclusion in the first.

Following Toda, write $Q_2^{2m-1}$ for the fiber of $E^2$.  Its homotopy exact sequence is the double EHP sequence \cite[(2.1.3)]{Tod03}
\begin{equation}\label{eq:toda-double-ehp}
 \pi_{i+3}S^{2m+1}\xrightarrow{H}\pi_i Q_2^{2m-1}\xrightarrow{P}
 \pi_i S^{2m-1}\xrightarrow{E^2}\pi_{i+2}S^{2m+1}.
\end{equation}
Thus $P$ is induced by the fiber inclusion and Toda's Hopf invariant $H$ is the boundary map.  Taking the fibers of the two maps whose composite is $E^2$ gives a fiber sequence
\[
 \Omega^2 S^{2mp-1}\longrightarrow Q_2^{2m-1}\longrightarrow
 \Omega^3 S^{2mp+1}\longrightarrow\Omega S^{2mp-1}.
\]
Precomposing the last map with $\Omega E^2:\Omega S^{2mp-1}\to\Omega^3 S^{2mp+1}$ induces multiplication by $p$ on homotopy groups \cite[(2.1.9), Theorem~2.2 and Lemma~2.1]{Tod03}.

We need just two homotopy groups of $Q_2^{2m-1}$ at $p=3$.  Write $(\pi_j^S)_{(3)}$ for the $j$th stable homotopy group of spheres (the $j$-stem) localized at three.  In degrees $6m-3+j$, $0\leq j\leq3$, the sphere groups in the last sequence are in the stable range by Freudenthal, even for $m=1$.  Thus we have an exact sequence
\[
 (\pi_j^S)_{(3)}\xrightarrow{3}(\pi_j^S)_{(3)}
 \longrightarrow\pi_{6m-3+j}Q_2^{2m-1}
 \longrightarrow(\pi_{j-1}^S)_{(3)}.
\]
Taking $j=0$ and $3$ gives $\pi_{6m-3}Q_2^{2m-1}\cong\pi_{6m}Q_2^{2m-1}\cong\Z/3$, since the stable $2$-stem vanishes at three and the $3$-stem at three is $\Z/3$ (compare \cite[Proposition~2.1]{Tod03}).

\subsubsection*{The divisibility of the triple Whitehead product}
The two maps we use belong to successive double EHP sequences.  Indeed, applying \eqref{eq:toda-double-ehp} first with $m$ and then with $m-1$ gives
\[
 \pi_{6m-3}Q_2^{2m-1}\xrightarrow{P}
 \pi_{6m-3}S^{2m-1}\xrightarrow{H}
 \pi_{6m-6}Q_2^{2m-3}.
\]
The group on the left has order three and its image under $P$ contains $s_m\neq0$.  Consequently $s_m$ generates the kernel of double suspension.  This is also the kernel of stabilization, since all subsequent double suspensions in this stem are isomorphisms \cite[Theorem~2.1]{Tod03}.  The group on the right also has order three, by the calculation with $j=3$ and $m$ replaced by $m-1$.  Thus a nonzero value of $H(s_m)$ precludes divisibility by three.

\begin{lemma}\label{lem:whitehead-not-divisible}
If $n\not\equiv5\pmod6$, then $\omega_n$ is not divisible by $3$.
\end{lemma}
\begin{proof}
In Toda's notation the generator on the left is $A_0(2m-1)$.  His calculation \cite[(4.1.5) and Propositions~4.4--4.5]{Tod03} gives
\[
 H P(A_0(2m-1))=m\,a_1(2m-3),
\]
where $a_1(2m-3)$ generates the group on the right (see also \cite[\S7, preceding Proposition~7.8]{GHMTW13}).  Since $P(A_0(2m-1))=\pm s_m$ and our hypothesis says precisely that $3\nmid m$, the assertion follows.
\end{proof}

\subsubsection*{The case \texorpdfstring{$n\equiv5\pmod6$}{n = 5 mod 6}}
It remains to consider the case where $\omega_n$ is divisible by three.  Selick's reformulation of the Arf invariant problem \cite[Theorem~1.1]{Sel83} identifies this divisibility with the existence of a mod-three element of Arf invariant one in stem $4m-2$.\footnote{This is the odd-primary counterpart of the relation between divisibility of the Whitehead square by two and the Kervaire invariant problem recalled in Remark~\ref{rem:intro-second-quotient}.  Here $\mathcal A$ denotes the mod-$p$ Steenrod algebra, and bidegree $(s,t)$ in the Adams spectral sequence contributes to the $(t-s)$-stem.  At an odd prime $p$, the candidates for elements of Arf invariant one are detected by the classes $b_j\in\operatorname{Ext}^{2,2(p-1)p^{j+1}}_{\mathcal A}(\mathbb F_p,\mathbb F_p)$ in the mod-$p$ Adams spectral sequence.  The first, $b_0$, detects a stable homotopy class denoted by $\beta_1$, which for $p=3$ lies in the $10$-stem and accounts for the case $n=5$.  Toda showed that $b_1$ supports a nonzero differential for every odd prime \cite{Tod67}, and Ravenel showed that no $b_j$ with $j\geq1$ survives when $p\geq5$ \cite{Rav78}.  None of these results is used below: the argument only needs that $\omega_n$ is never divisible by nine.}  For $n=5$, this element is $\beta_1$, and $\pi_{16}(S^6)_{(3)}=\Z/9$ (see Example~\ref{ex:triple-n-five}).  In this case, the image of $\omega_n$ in the fiber of the self-map of degree three vanishes, and we must use degree nine.  We next show that degree nine always suffices.

\begin{remark}
The mod-three Hopf invariant one problem asks whether $s_m$ vanishes, while the Arf invariant one problem in Selick's sense asks whether $s_m$ is divisible by three \cite[p.~432 and Theorem~1.1]{Sel83}.  In both cases one asks for a nonzero Steenrod reduced power $\mathcal P^m$ from the bottom to the top class of a mapping cone.  The latter problem allows a third cell, with a nonzero Bockstein between the upper cells, i.e., the connecting homomorphism for $\Z/3\to\Z/9\to\Z/3$ is nonzero there.  Divisibility by nine would allow this Bockstein to vanish, and we will see that the argument establishing the odd-primary Hopf invariant one theorem can then be adapted to this situation.
\end{remark}

\begin{lemma}\label{lem:height-one-uniform}
The desuspension $s_m\in\pi_{6m-3}(S^{2m-1})_{(3)}$ of $\omega_n$ is not divisible by nine.
\end{lemma}
\begin{proof}
\emph{Lifting to the James construction.}  Write $P^j(a)=S^{j-1}\cup_a e^j$ for the mod-$a$ Moore space with top cell in dimension $j$.  Suppose $9x=s_m$.  Since $E^2s_m=0$, the class $E^2x$ extends to a map
\[
 u_9:P^{6m-2}(9)\longrightarrow\Omega^2S^{2m+1}.
\]
Precompose with the map $P^{6m-2}(3)\to P^{6m-2}(9)$ of degree three on the bottom cell and degree one on the quotient sphere, induced by the equality $9\cdot1=3\cdot3$.  The composite $u_3$ extends $E^2(3x)$.

Looping the first sequence in \eqref{eq:toda-fibrations} at $p=3$ gives
\[
 \Omega J_2(S^{2m})\longrightarrow\Omega^2S^{2m+1}\longrightarrow\Omega^2S^{6m+1}.
\]
The last space is $(6m-2)$-connected, so $u_3$ lifts to $\Omega J_2(S^{2m})$.  The composite of this lift with $T_3:\Omega J_2(S^{2m})\to\Omega S^{6m-1}$ is nontrivial.  Otherwise, by the second sequence in \eqref{eq:toda-fibrations}, $u_3$ would lift further to $S^{2m-1}$.  The restriction to the bottom sphere would differ from $3x$ by an element of the kernel of $E^2$.  It would be killed by three, since it extends across $P^{6m-2}(3)$.  As this kernel is generated by $s_m$ and killed by three, we would have $9x=0$, a contradiction.

\emph{The reduced power on the cone.}  We recall how Selick passes from this nontrivial composite to a cohomology operation \cite[proof of Theorem~1.1, pp.~433--435]{Sel83}.  Since $\Omega S^{6m-1}$ is $(6m-3)$-connected with bottom homotopy group $\Z_{(3)}$, maps to it from $P^{6m-2}(3)$ are detected on mod-three homology in degree $6m-2$.  Indeed, the group of such maps is $H^{6m-2}(P^{6m-2}(3),\Z_{(3)})\cong\Z/3$, and reduction modulo three is injective.  Thus the lift itself is nonzero on this homology group.  For its adjoint
\[
 P^{6m-1}(3)\longrightarrow J_2(S^{2m}),
\]
Selick's calculation of the cup product in the cone gives $z^3\neq0$ in degree $6m$, where $z$ is the bottom class of degree $2m$.  The instability formula gives $\mathcal P^m z=z^3$.  Suspending and applying the evaluation map $\Sigma J_2(S^{2m})\to S^{2m+1}$ gives a map from the suspended cone to the cone of the double adjoint of $u_3$ inducing isomorphisms on the bottom and top cohomology groups.  Since reduced powers commute with suspension, we obtain a nonzero operation
\[
 \mathcal P^m:\widetilde H^{2m+1}(-,\mathbb F_3)\longrightarrow
 \widetilde H^{6m+1}(-,\mathbb F_3)
\]
on the latter cone.  The map to the corresponding cone for $u_9$ is the identity on the target sphere and has degree one on the top quotient.  Thus the same operation is nonzero there as well.

\emph{The Adams differential on the Hopf invariant one classes.}  Desuspending the double adjoint of $u_9$ stably by $2m+1$ gives a map
\[
 f:S^{4m-2}\cup_9 e^{4m-1}\longrightarrow S^0
\]
whose cone has a nonzero $\mathcal P^m$ from degree zero to degree $4m$.  Thus $f$ has mod-three Adams filtration exactly one.  Indeed, it induces zero on mod-three cohomology for degree reasons.  If its filtration were at least two we could factor it as $f=ba$ with both maps inducing zero on mod-three cohomology.  The induced map from the cone of $a$ to the cone of $f$ would then pull the bottom class back to zero and the top class back to a nonzero class, contrary to naturality of $\mathcal P^m$.

Recall that in the mod-three Adams spectral sequence for the sphere the filtration-one classes are dual to the indecomposables of the Steenrod algebra, i.e., the positive-degree operations modulo sums of composites of positive-degree operations.  They are $a_0$, dual to the Bockstein, in stem zero, and $h_j$, dual to $\mathcal P^{3^j}$, in stem $4\cdot3^j-1$ for $j\geq0$.  In this language the odd-primary Hopf invariant one theorem of Liulevicius and Shimada--Yamanoshita gives, up to a unit,
\[
 d_2(h_j)=a_0b_{j-1}\neq0\qquad(j\geq1)
\]
\cite{Liu62,SY61}, \cite[Theorems~1.2.13--1.2.14]{Rav04}.  Here $b_{j-1}$ is the class in bidegree $(2,4\cdot3^j)$.

To apply this differential, observe that the only possible operation between the two cells in the source of $f$ is the Bockstein.  It vanishes because the attaching degree is divisible by nine, so the bottom class lifts to cohomology modulo nine.  Thus the mod-three cohomology of the source splits over the Steenrod algebra as the sum of the cohomologies of the two spheres.  Since the Adams $E_2$-term is computed by $\operatorname{Ext}$ over this algebra, collapse to the top cell induces a split injection on $E_2$ for maps into the sphere spectrum, in every bidegree.  A filtration-one class detecting $f$ must therefore come from one of the sphere stems $4m-2$ and $4m-1$.  The first is positive and even, so contributes nothing.  The second can contribute only the pullback of $h_j$ with $m=3^j$.  As $m>1$, we have $j\geq1$.  By naturality and injectivity on $E_2$ the pullback still supports a nonzero $d_2$, so it cannot detect $f$.
\end{proof}

\subsubsection*{Homotopy groups of the fiber of a degree map}
We return to $3$-completed spheres.  By split injectivity of suspension, Lemma~\ref{lem:height-one-uniform} implies that $\omega_n$ is not divisible by nine.  Take $\lambda$ as in Proposition~\ref{prop:whitehead-divisibility}.  The suspension map $S^n\to\Omega S^{n+1}$ intertwines the degree map on $S^n$ with the loop of its suspension.  We thus have a map of fiber sequences
\[
\begin{tikzcd}
 S^n\{\lambda\}\arrow[r]\arrow[d] & S^n\arrow[r,"\lambda"]\arrow[d] & S^n\arrow[d]\\
 \Omega S^{n+1}\{\lambda\}\arrow[r] & \Omega S^{n+1}\arrow[r,"\Omega\lambda"] & \Omega S^{n+1},
\end{tikzcd}
\]
compatible with the Galois action and with inversion in another coordinate, which commutes with the degree map.  For a homotopy group $M$ of the sphere write $M/\lambda$ and ${}_\lambda M$ for the cokernel and kernel, respectively, of the endomorphism induced by the degree map.  The long exact sequence of the bottom row gives short exact sequences
\[
 0\longrightarrow\pi_{t+1}S^{n+1}/\lambda\longrightarrow\pi_tS^{n+1}\{\lambda\}\longrightarrow{}_\lambda\pi_tS^{n+1}\longrightarrow0,
\]
compatible with both actions.  Since $\pi_tS^{n+1}$ vanishes for $t\leq n$, the space $S^{n+1}\{\lambda\}$ is $(n-1)$-connected.  Moreover, by Lemma~\ref{lem:sphere-eigenspaces}, the degree map acts on the two summands of $\pi_tS^{n+1}$ by multiplication by $\lambda$ and $\lambda^2$, respectively, for $t\leq 3n+1$.  Since these groups are finitely generated $\Z_3$-modules, both the kernel and cokernel are finite $3$-groups.  This proves Proposition~\ref{prop:whitehead-divisibility}(1).

\begin{lemma}\label{lem:odd-sphere-degree-fiber}
The homotopy groups of $S^n\{\lambda\}$ are killed by $\lambda$, and an endomorphism of $S^n$ of degree $a\in\Z_3$, applied at both ends of the degree map, acts on them by multiplication by $a$.  In particular, $u\in\Z_3^\times$ acts on $\pi_*S^n\{\lambda\}$ by multiplication by $u^n$.
\end{lemma}
\begin{proof}
We use the multiplication on $S^n$ described before Lemma~\ref{lem:sphere-eigenspaces}, which the degree map preserves up to homotopy.  Choosing such a homotopy gives a multiplication on the fiber.  A homotopy commutative square from $S^n\xrightarrow{\lambda}S^n$ to itself likewise induces a self-map of the fiber.  For prescribed degrees on the two vertical arrows, the homotopy class of such a square is unique if it exists, since the ambiguity in the choice of homotopy is a quotient of $\pi_1\operatorname{Map}_*(S^n,S^n)=\pi_{n+1}S^n=0$.  Restricting the multiplication to each axis, this also verifies the unit identities on the fiber.  For $a\in\Z_3$, a map of degree $a$ at both ends gives such a square since the two composites have the same degree.  Using the diagonal and the multiplication to add two such squares adds their degrees at both ends and adds the induced maps on the homotopy groups of the fiber.  By uniqueness, the latter maps thus depend additively on $a$.

For $a=\lambda$, the square factors through $S^n\xrightarrow{\mathrm{id}}S^n$, whose fiber is contractible.  Since degree one acts by the identity, additivity shows that $\lambda$ kills the homotopy groups of the fiber.  The action therefore factors through $\Z_3/\lambda\Z_3$.  Every class has an integer representative, so degree $a$ acts by multiplication by $a$.  In particular, $u$ acts by the scalar $u^n$.
\end{proof}

\begin{proof}[Proof of Proposition~\ref{prop:whitehead-divisibility}]
The assertion about the order of $\omega_n$ was recalled before Lemma~\ref{lem:realized-triple-commutator}.  Lemmas~\ref{lem:whitehead-not-divisible} and~\ref{lem:height-one-uniform} give the divisibility assertions, and we verified (1) before Lemma~\ref{lem:odd-sphere-degree-fiber}.  For (2), compare the exact sequences for the fibers of the two degree maps.  On the kernels and cokernels, suspension identifies the terms for $S^n$ with the summands for $S^{n+1}$ on which inversion acts by $-1$, by Lemma~\ref{lem:sphere-eigenspaces}.  Since taking these direct summands is exact, the five lemma gives equivariant isomorphisms
\[
 \pi_{t-1}S^n\{\lambda\}\longxrightarrow{\sim}(\pi_tS^{n+1}\{\lambda\})^-,\qquad n\leq t\leq 3n.
\]
Now apply Lemma~\ref{lem:odd-sphere-degree-fiber}.

On $(\pi_{3n+1}S^{n+1})^-$ the degree map is multiplication by $\lambda$.  Thus $\omega_n$ survives in the cokernel and its image in $(\pi_{3n}S^{n+1}\{\lambda\})^-$ has order three and is divisible by $\lambda/3$.  By (2) this group is killed by $\lambda$, so the image is $\lambda/3$ times an element of order $\lambda$.  Such an element generates a direct summand, as one sees by projecting onto a cyclic factor on which it has order $\lambda$.  Since the action is scalar the splitting is equivariant, proving (3).
\end{proof}

\subsubsection*{Detection of the triple commutator}
We now apply the preceding arguments to $\tau_{\leq 3n}S^{n+1}\{\lambda\}$.  We may assume $\mu_3\subset F$.  Indeed, restriction to $F(\mu_3)$ is injective on mod-three Milnor $K$-theory, since the composite with the norm is multiplication by the degree, which is at most two, and $c_n$ is compatible with base change.

The connecting map $\Omega S^{n+1}\to S^{n+1}\{\lambda\}$ induces the following map of Postnikov towers.  The left vertical arrow is induced by the quotient $\pi_{3n+1}S^{n+1}\to\pi_{3n+1}S^{n+1}/\lambda$ followed by the inclusion of this cokernel in $\pi_{3n}S^{n+1}\{\lambda\}$.
\[
\begin{tikzcd}
 K(\pi_{3n+1}S^{n+1},3n)\arrow[r]\arrow[d] & \Omega\tau_{\leq 3n+1}S^{n+1}\arrow[r]\arrow[d] & \Omega\tau_{\leq 3n}S^{n+1}\arrow[d]\\
 K(\pi_{3n}S^{n+1}\{\lambda\},3n)\arrow[r] & \tau_{\leq 3n}S^{n+1}\{\lambda\}\arrow[r] & \tau_{\leq 3n-1}S^{n+1}\{\lambda\}.
\end{tikzcd}
\]
Let $x\in K^{\mathrm M}_{3n}(F)/3$.  Apply $(-)^{hG_F}$ to the diagram and pass to components.  By Lemma~\ref{lem:realized-triple-commutator}, to compute the image of the realization of $c_n(x)$ in the middle term of the lower row, we first change the coefficients of $\operatorname{nr}(x)$ by the composite
\[
 \mathbb F_3(3n)\xrightarrow{\iota_\omega}\pi_{3n+1}S^{n+1}
 \longrightarrow\pi_{3n}S^{n+1}\{\lambda\}
\]
and then apply the lower left horizontal map.  We illustrate both steps in the first case requiring degree nine.

\begin{example}\label{ex:triple-n-five}
We show directly that $c_5(F)$ is injective, which illustrates the case $n\equiv5\pmod6$ of the argument in its smallest instance.  Let $n=5$ and assume that $\mu_3\subset F$.  We first give the nonzero homotopy groups of $S^6$ through degree $16$ as abstract groups, recording the sign by which inversion acts in each degree.
\[
\begin{array}{c|cccccc}
 t&6&9&11&13&14&16\\ \hline
 \pi_tS^6&\Z_3&\mathbb F_3&\Z_3&\mathbb F_3&\mathbb F_3&\Z/9\\
 \text{sign}&-&-&+&-&+&-
\end{array}
\]
Here we have used \cite[Chapters XIII--XIV]{Tod62}.  In degrees $11$ and $14$, the groups are generated by the Whitehead square $[\iota_6,\iota_6]$ and by its composite with the suspended generator of the stable $3$-stem, on which a map of degree $a$ acts by $a^2$.  The remaining groups lie in the suspension summand, on which a map of degree $a$ acts by $a$ (see Lemma~\ref{lem:sphere-eigenspaces}).  The class $\omega_5$ has order three in $\pi_{16}S^6\cong(\Z/9)(5)$.  Choose a generator whose triple is $\omega_5$.  Thus $\lambda=9$.  In this case, nondivisibility by nine (see Proposition~\ref{prop:whitehead-divisibility}) also follows from the exponent theorem of Cohen, Moore and Neisendorfer, since nine kills the $3$-primary homotopy groups of $S^5$, from which $\omega_5$ desuspends (see \cite[Theorem 2.3]{Tod03}).

The exact sequences for the fiber of the degree-nine map now give the following groups with their Galois actions for $s\leq15$.  Recall that the action on each copy of $\mathbb F_3$ is trivial since $\mu_3\subset F$.
\[
\begin{array}{c|cccccccc}
 s&5&8&9&10&12&13&14&15\\ \hline
 (\pi_sS^6\{9\})^-&(\Z/9)(5)&\mathbb F_3&\mathbb F_3&0&\mathbb F_3&\mathbb F_3&0&(\Z/9)(5)\\
 (\pi_sS^6\{9\})^+&0&0&0&(\Z/81)(10)&0&\mathbb F_3&\mathbb F_3&0
\end{array}
\]
For instance, $(\pi_{10}S^6\{9\})^+=\pi_{11}S^6/(81\cdot\pi_{11}S^6)$, since the degree-nine map acts by $9^2$ on the Whitehead square, while $\sigma\in G_F$ acts by $\chi(\sigma)^{10}$.  By Lemma~\ref{lem:realized-triple-commutator}, the realization of $c_5(x)$ maps to the component represented by the image of $\operatorname{nr}(x)$ under
\[
  H^{15}(F,\mathbb F_3(15))\longrightarrow H^{15}(F,(\Z/9)(5)),
\]
where the coefficient inclusion sends $1$ to $3$ in the chosen coordinates.  Since $\mu_3\subset F$, the twists $5$ and $14$ agree modulo nine, so products of Kummer classes lift all classes in $H^{14}(F,\mathbb F_3(5))$ to $H^{14}(F,(\Z/9)(5))$.  The coefficient exact sequence therefore shows that the displayed map is injective.  Thus if $x\neq0$, the image of $\operatorname{nr}(x)$ is nonzero.  It remains to check that this image cannot be a boundary from $\pi_1((\tau_{\leq14}S^6\{9\})^{hG_F})$.

By Lemma~\ref{lem:postnikov-detection} it suffices, for each $s<15$, to lift the loops coming from $H^{s-1}(F,(\pi_sS^6\{9\})^-)$ from stage $s$ to stage $15$.  In this example we can do so without using the transfer of Lemma~\ref{lem:postnikov-transfer}.

\begin{itemize}
\item \emph{Coefficients modulo three} ($s=8,9,12,13$).  Such a class has degree $d=s-1$ and is a sum of Galois symbols, each pulled back from $\mathcal G_d$, whose cohomological dimension is $d+1=s$.  Every obstruction to lifting it lies in some $H^j$ with $j>s$, which vanishes on $\mathcal G_d$ (see Lemma~\ref{lem:symbols-lift}).
\item \emph{Coefficients modulo nine} ($s=5$).  If $\mu_9\subset F$, then $H^4(F,(\Z/9)(5))$ is generated by the classes $\zeta_9[a_1]_9\cdots[a_4]_9$ with $a_i\in F^\times$, where a choice of primitive ninth root of unity $\zeta_9$ accounts for the fifth twist.  These classes lift as before.  Otherwise $L=F(\zeta_9)$ is a cubic extension, and besides the images of classes with coefficients modulo three, which lift as before, $H^4(F,(\Z/9)(5))$ is generated by the classes $\operatorname{cor}_{L/F}(\zeta_9[v]_9[a_1]_9[a_2]_9[a_3]_9)$ with $v\in L^\times$ and $a_i\in F^\times$ \cite[Corollary 13]{Pos05}.  Choose a nonzero coefficient $c$ of $v$ in the basis $1,\zeta_9,\zeta_9^2$ and put $w=v/c$.  Splitting $[v]_9=[c]_9+[w]_9$ writes each generator as a sum of classes defined over fields generated by at most five elements over the prime field with $\mu_3$ adjoined (see the proof of Proposition~\ref{prop:cyclotomic-lifts}).  These fields have $3$-cohomological dimension at most $7$, whereas the first obstruction lies on the layer $s=8$, in $H^8$.  Hence these classes lift as well.
\end{itemize}

Thus $c_5(F)$ is injective.  In general, a higher Postnikov layer of exponent nine may be followed by another nonzero layer within the next two degrees.  It is to lift through these two degrees that we used the transfer in Proposition~\ref{prop:cyclotomic-lifts}.
\end{example}

\begin{proof}[Proof of Theorem~\ref{thm:triple-isomorphism}]
\emph{Reduction to the bottom row of Lemma~\ref{lem:realized-triple-commutator}.}  By Proposition~\ref{cor:triple-milnor-factorization} we already know that $c_n$ is an epimorphism onto $\Gamma_3\FA(n)$.  Thus it remains to prove injectivity.

By Proposition~\ref{prop:arbitrary-field} we may assume that $k$ is perfect, and in characteristic three the assertion is Corollary~\ref{cor:characteristic-three-dimension}.  We therefore suppose that $k$ has characteristic different from three.  Since sections of $\KM_{3n}/3$ over a smooth integral $k$-scheme inject into the group of sections over its generic point \cite[Theorem~2.27]{Mor12}, it suffices to check injectivity of $c_n(F)$ for finitely generated field extensions $F/k$.  By Proposition~\ref{prop:arbitrary-field}, formation of $\FA(n)$ and its lower central series commutes with extension of the base field, so we may work over $F$ itself.  As explained before Example~\ref{ex:triple-n-five}, we may further assume that $\mu_3\subset F$.

Returning to the diagram in Lemma~\ref{lem:realized-triple-commutator}, we claim that it suffices to prove injectivity of the composite along the bottom row
\[
 H^{3n}(F,\mathbb F_3(3n))\xrightarrow{(\iota_\omega)_*}
 H^{3n}(F,\pi_{3n+1}S^{n+1})\longrightarrow
 \pi_1((\tau_{\leq 3n+1}S^{n+1})^{hG_F}).
\]
Indeed, if $c_n(x)=1$, then commutativity of the diagram shows that $\operatorname{nr}(x)$ maps to the trivial loop.  Injectivity of the displayed composite would imply $\operatorname{nr}(x)=0$, whence $x=0$ by injectivity of the norm residue map in degree $3n$ \cite[Theorem~6.16]{Voe11}.

Fix a nonzero class $\alpha\in H^{3n}(F,\mathbb F_3(3n))$ and choose $\lambda$ as in Proposition~\ref{prop:whitehead-divisibility}.  We will detect the image of $\alpha$ by mapping $\Omega S^{n+1}$ to $S^{n+1}\{\lambda\}$.  By the diagram of Postnikov towers above, it suffices to answer two questions.  Does changing coefficients to $\pi_{3n}S^{n+1}\{\lambda\}$ preserve our nonzero class?  If so, does the resulting class give a nontrivial component after taking homotopy fixed points?

\emph{Changing coefficients.}  By Proposition~\ref{prop:whitehead-divisibility}(3), the image of $\omega_n$ is $\lambda/3$ times a generator of a Galois-equivariant direct summand of order $\lambda$ in $(\pi_{3n}S^{n+1}\{\lambda\})^-$.  Thus it suffices to show that the inclusion
\[
 \mathbb F_3(3n)\longrightarrow(\Z/\lambda)(n)
\]
taking a generator to $\lambda/3$ times a generator induces an injection on $H^{3n}$.  For $\lambda=3$ the inclusion is an isomorphism.  For $\lambda=9$ we use the exact sequence
\[
 0\longrightarrow\mathbb F_3(n)\longrightarrow(\Z/9)(n)
 \longrightarrow\mathbb F_3(n)\longrightarrow0,
\]
where $\mathbb F_3(3n)\cong\mathbb F_3(n)$.  By exactness, it suffices to show that reduction modulo three
\[
 H^{3n-1}(F,(\Z/9)(n))\longrightarrow H^{3n-1}(F,\mathbb F_3(n))
\]
is surjective.

Now $n\equiv5\pmod6$ by Proposition~\ref{prop:whitehead-divisibility}, so $3$ divides $(3n-1)-n$.  Since $\chi$ takes values in $1+3\Z_3$, the twists $n$ and $3n-1$ agree modulo nine.  With twist $3n-1$ every mod-three class is a sum of Galois symbols, which lift by taking the same products of Kummer classes modulo nine.  Thus in either case the image of $\alpha$ in $H^{3n}(F,(\pi_{3n}S^{n+1}\{\lambda\})^-)$ is nonzero.

\emph{Passing to components.}  We apply Lemma~\ref{lem:postnikov-detection} to $\tau_{\leq 3n}S^{n+1}\{\lambda\}$ with $\ell=3n$.  By Proposition~\ref{prop:whitehead-divisibility}(1)--(2), the first possible nonzero layer is in degree $n$, and for $n\leq t<3n$ the group $(\pi_tS^{n+1}\{\lambda\})^-$ is killed by $\lambda$ and $u\in U$ acts on it by multiplication by $u^n$.  If $\lambda=9$, then $t\geq n\geq5$.  Thus in both cases Proposition~\ref{prop:cyclotomic-lifts} supplies the lifts required by the lemma on every preceding layer.

Consequently our class gives a nontrivial component of $(\tau_{\leq 3n}S^{n+1}\{\lambda\})^{hG_F}$.  The loop to which $\alpha$ maps in the bottom row of Lemma~\ref{lem:realized-triple-commutator} is therefore nontrivial.  Thus the bottom composite is injective.  It follows that $c_n(F)$ is injective, first when $\mu_3\subset F$ and then, by restriction, over every $F$ of characteristic different from three.  This proves that $c_n$ is an isomorphism.  The extension is central since $\Gamma_4\FA(n)=1$ by Theorems~\ref{thm:comparison} and~\ref{thm:char-two-strong-comparison}.

In fact, this extension does not split.  A splitting would exhibit $\FA(n)$ as the product of a central subgroup and a group of nilpotence class at most two, contrary to the nonvanishing of $\Gamma_3\FA(n)\cong\KM_{3n}/3$.  Indeed, successive tame residues take $\{t_1,\ldots,t_{3n}\}$ over $k(t_1,\ldots,t_{3n})$ to $\pm1$ modulo three.
\end{proof}

\begin{remark}\label{rem:triple-inputs}
Let us record where we use the norm residue isomorphism \cite[Theorem~6.16]{Voe11}.  In degree $3n$ we use only {\em injectivity}, to conclude that a nonzero $x$ has nonzero Galois symbol.  In lower degrees we use {\em surjectivity}, since we must account for every class that could give rise to a boundary, even though we started with a symbol.  When $\omega_n$ is divisible by three we also use surjectivity in degree $3n-1$ to change coefficients on the top layer.  Moreover, the description of the annihilator of a Kummer class used in the transfer argument itself appeals to the norm residue isomorphism \cite[Corollary~13 and its proof]{Pos05}.  In contrast, in characteristic three we used only injectivity of the differential symbol to detect triple commutators over fields (see Proposition~\ref{prop:char-three-triple-isomorphism}).

One might try to reverse the argument.  Indeed, the calculation on symbols in Lemma~\ref{lem:realized-triple-commutator} uses neither direction of the norm residue theorem.  Thus an independent proof that the composite of $c_n(F)$ with realization through Postnikov stage $3n+1$ is injective would prove injectivity of the norm residue map in degree $3n$.  This would also give injectivity in smaller degrees over $F$ if we knew the assertion over purely transcendental extensions of $F$.  Indeed, if a class of degree $d<3n$ has trivial Galois symbol, so does its product with $\{t_1,\ldots,t_{3n-d}\}$ over $F(t_1,\ldots,t_{3n-d})$, and successive tame residues recover the original class up to sign.  Even an independent computation of $\Gamma_3\FA(n)$ by means of $c_n$ would still leave us to prove that realization is injective on this subgroup.  Nor does detection of Milnor symbols address surjectivity, which concerns arbitrary Galois cohomology classes.

On the topological side, the argument uses continuous \'etale realization together with its Galois action \cite{CE18,Qui11,Isa04}, the nonvanishing of the triple Whitehead product \cite{Liu62}, and Toda's calculation of the Hopf invariant of its desuspension, which uses his double EHP sequence and the exact sequences associated with Toda's fibrations \cite{Tod56,Tod03} (see also \cite{Gra84,Gra85}).  If $n\equiv5\pmod6$, the proof also uses a bound on the divisibility of the triple Whitehead product, which rests on Selick's analysis of the double suspension \cite{Sel83} and on the odd-primary Hopf invariant one theorem.  For comparison, the earlier sections use the norm residue isomorphism at the prime two \cite{Voe03}, through the Milnor conjecture on quadratic forms that it implies \cite{OVV07}: Morel uses the latter to describe Milnor--Witt $K$-theory of a field as a fiber product of Milnor $K$-theory and the powers of the fundamental ideal \cite{Mor04}, and this description underlies the fundamental exact sequence relating Milnor--Witt and Milnor $K$-theory.  Theorem~\ref{thm:triple-isomorphism} supplies the identification of the third graded piece in Theorems~\ref{thm:intro-central-series-odd} and~\ref{thm:commutator-subgroup} and in the computations of maps between motivic spheres in Section~\ref{sec:contractions}.  Neither the Nisnevich presentation nor the upper bounds on the nilpotence class depend on the realization argument of this section.  In characteristic three, however, we used the calculation of $\Gamma_3P_n(F)$ over fields in Proposition~\ref{prop:char-three-triple-isomorphism} to establish Gersten injectivity for odd $n\geq3$.
\end{remark}

\begin{remark}\label{rem:motivic-power-operations}
One could imagine running Liulevicius's argument, or a variant of it, directly in motivic homotopy theory.  Classically, the nonvanishing of the triple Whitehead product rests on the observation that its vanishing would produce a two-cell complex on which a reduced power operation is nonzero, and Voevodsky's reduced power operations in motivic cohomology \cite{Voe03ops} provide the corresponding operations.  One might then hope to detect triple commutators over a field without passing through realization at all.  We have preferred realization because Whitehead products were first studied in topology, and realization keeps the classical triple product in view; whether to work instead with motivic power operations is a matter of taste.  Du has since taken a route of this kind, using motivic reduced power operations away from characteristic three and, in characteristic three, a vanishing theorem for cup cubes deduced from the computation of motivic Eilenberg--Mac~Lane spaces at the characteristic by Bachmann and Hopkins \cite{BH26} \cite[Proposition~5.6]{Du26b}; the arithmetic input is the same in either case: the norm residue isomorphism at the prime three, or its counterpart at the characteristic.
\end{remark}

\subsubsection*{The Zariski comparison}

We can now return to the presentations of Theorems~\ref{thm:intro-presentation} and~\ref{thm:intro-characteristic-two}.  Over an infinite field, knowing the successive quotients of the lower central series allows us to dispense with henselization altogether.

\begin{theorem}\label{thm:zariski-comparison}
If $k$ is an infinite field and $n\geq1$, then the universal symbol induces isomorphisms
\[
 a_{\mathrm{Zar}}P_n\longxrightarrow{\ \sim\ }a_{\Nis}P_n
 \longxrightarrow{\ \sim\ }\FA(n).
\]
In particular, in characteristic two the additional relations of Definition~\ref{def:intro-characteristic-two} already hold Zariski locally.
\end{theorem}
\begin{proof}
We first work over a perfect field, possibly finite.  Let $R$ be the local ring of a smooth integral scheme over this field and suppose $R$ contains an infinite field.  We will show that $P_n(R)\to\FA(n)(R)$ is an isomorphism.  Since $R$ is local, these are the values at $R$ of $a_{\mathrm{Zar}}P_n$ and $\FA(n)$, respectively.

By Corollary~\ref{cor:formal-regular-local} and its proof when $2$ is invertible, and Lemma~\ref{lem:char-two-regular-local} in characteristic two, the presented Milnor--Witt groups over $R$ agree in positive degrees with the sections of the unramified sheaves.  This settles $n=2$.  For $n=1$, the collection of words in the proof of Proposition~\ref{prop:low-degree-sheaf-comparison} gives
\[
 K_2^{\mathrm{MW},\mathrm{pre}}(R)\times R^\times
 \longtwoheadrightarrow P_1(R)\longrightarrow\FA(1)(R),
\]
where the group on the left has multiplication law \eqref{eq:degree-one-law}.  Indeed, the factor set is central by Lemma~\ref{lem:one-variable-from-two} and satisfies the homogeneous relations of degree two.  The composite is an isomorphism by Proposition~\ref{prop:degree-one-schreier} and the comparison just recalled.

Suppose then that $n\geq3$.  We compare the lower central series of $P_n(R)$ with the filtration of $\FA(n)(R)$ by the subgroups $(\Gamma_i\FA(n))(R)$.  The successive quotients of the latter filtration are $(\operatorname{gr}_i\FA(n))(R)$.  Indeed, the kernels $\Gamma_{i+1}\FA(n)$ are strictly $\aone$-invariant by Theorem~\ref{thm:commutator-subgroup}, so their first Nisnevich cohomology over $R$ vanishes \cite[Corollary~2.11]{Bac24}.  For the same reason, the cokernels of maps of strictly $\aone$-invariant sheaves occurring below may be computed on $R$, since their kernels and images are again strictly $\aone$-invariant \cite[Corollary~6.24]{Mor12}.

In degree one the comparison identifies both quotients with $\KMW_n(R)$ by the local calculation above and Theorems~\ref{thm:comparison} and~\ref{thm:char-two-strong-comparison}.  In degree two we have
\[
 \frac{\KMW_{2n}(R)}
 {(1+\epsilon^{n^2})\KMW_{2n}(R)+\rho^{n-2}\KMW_{n+2}(R)}
 \longtwoheadrightarrow\operatorname{gr}_2 P_n(R)
 \longrightarrow(\operatorname{gr}_2\FA(n))(R).
\]
Indeed, the commutator epimorphism of Corollary~\ref{cor:formal-regular-local} and Lemma~\ref{lem:char-two-regular-local} factors through the indicated quotient by the argument of Proposition~\ref{prop:refined-commutators}.  Interchanging the two blocks of entries changes the sign of the commutator, and two generators whose last $n-2$ entries agree commute by the first family of relations in Definition~\ref{def:intro-presentation}.  Applying $[a]^2=\rho[a]$ to each repeated pair and varying the remaining $n+2$ entries gives the second relation.  The composite is the isomorphism of Theorem~\ref{thm:second-quotient} evaluated on $R$.

For even $n$ this finishes the proof over $R$.  For odd $n$ there is one more comparison
\[
 K_{3n}^{\mathrm M}(R)/3\longtwoheadrightarrow\Gamma_3P_n(R)
 \longrightarrow(\Gamma_3\FA(n))(R).
\]
To see the factorization on the left, interchange the two inner blocks of a triple commutator as in Proposition~\ref{cor:triple-milnor-factorization}.  The map from $\KMW_{3n}(R)$ kills multiples of $1+\epsilon=-\eta\rho$.  Since $\eta(2+\eta\rho)=0$, the images of multiples of $\eta$ are killed by two.  They are also killed by three by Lemmas~\ref{lem:formal-local-presentation} and~\ref{lem:char-two-regular-local}, and hence vanish.  Taking the quotient by $\eta$ gives ordinary Milnor $K$-theory, which agrees with $\KM_{3n}(R)$ by Proposition~\ref{prop:kerz-comparison}.  The composite is thus the isomorphism of Theorem~\ref{thm:triple-isomorphism} evaluated on $R$.  The comparison is therefore an isomorphism on successive quotients and hence on the groups themselves.

Finally suppose $k$ is infinite and imperfect of characteristic $p$.  Fix an element of $k$ transcendental over $\mathbb F_p$ and write $k$ as the filtered union of its finitely generated subfields containing this element.  Descend a smooth affine neighborhood of the point in question to such a subfield and take the local rings at the images of the point over all larger finitely generated subfields.  Each of these rings contains an infinite field and is essentially smooth over $\mathbb F_p$, as one sees by spreading out over a smooth model of the subfield.  Their filtered colimit is the given local ring.  The comparison on this ring is the filtered colimit of the comparisons over $\mathbb F_p$ just proved, by Proposition~\ref{prop:arbitrary-field} and its proof.  This proves the assertion for the local rings of all smooth $k$-schemes.  Nisnevich sheafification gives the second isomorphism.
\end{proof}

\section{Maps between motivic spheres}\label{sec:contractions}
One of the striking consequences of Morel's computation of the first nonvanishing $\aone$-homotopy sheaf of a motivic sphere is the description of its endomorphisms.  More generally, for $m\geq2$ and $q,n\geq1$ one has
\[
 [\Sigma^m\Gm[\wedge q],\Sigma^m\Gm[\wedge n]]_{\aone,*}
 \cong K^{\mathrm{MW}}_{n-q}(k)
\]
\cite[Corollary~6.43]{Mor12}.  Taking $q=n$ gives the motivic Brouwer degree with values in $GW(k)$.  

This leaves the case $m = 1$ open, and the results established so far allow us to analyze this in detail.  Indeed, by Morel's contraction theorem \cite[Theorem~6.13]{Mor12} (see also Proposition~\ref{prop:realization-commutators}) the group we want to compute is
\[
 [\Sigma\Gm[\wedge q],\Sigma\Gm[\wedge n]]_{\aone,*}
 \cong (\FA(n))_{-q}(k).
\]
The identity, the suspended Hopf map, the Whitehead square and the triple Whitehead product have sources corresponding to $q=n,n+1,2n$ and $3n$, respectively.  We use the group law coming from suspension of the source, also when discussing endomorphisms.

For $n=1$, Morel's computations show that contraction can destroy the nonabelian structure entirely: although $\FA(1)$ is a nonabelian central extension of $\Gm$ by $\KMW_2$, its contraction $(\FA(1))_{-1}\cong\Z\oplus\KMW_1$ is abelian \cite[Corollary~7.34]{Mor12}, and on sections over $k$ this is his description of $[\mathbb P^1,\mathbb P^1]_{\aone,*}$.  On the other hand, $\Gamma_2\FA(1)\cong\mathfrak h\KMW_2$ by Corollary~\ref{cor:degree-one-commutators}, as Choudhury and Hogadi already observed over fields \cite[Remark~4.2, p.~187]{CH22}.  Exactness of contraction therefore gives $(\Gamma_2\FA(1))_{-1}\cong\mathfrak h\KMW_1\ne0$.  Thus contraction need not commute with $\aone$-abelianization.  The following result summarizes what we can say in general.

\begin{theorem}[cf.\ Theorem~\ref{thm:intro-endomorphisms}]\label{thm:maps-between-spheres}
If $k$ is a field and $q\geq1$, then the following hold.
\begin{enumerate}
\item In the two lowest degrees one has
\[
\begin{aligned}
 {}[\Sigma\Gm[\wedge q],\mathbb P^1]_{\aone,*}
 &\cong\begin{cases}
 \Z\oplus K^{\mathrm{MW}}_1(k)&q=1,\\
 K^{\mathrm{MW}}_{2-q}(k)&q\geq2,
 \end{cases}\\
 {}[\Sigma\Gm[\wedge q],\Sigma\Gm[\wedge 2]]_{\aone,*}
 &\cong K^{\mathrm{MW}}_{2-q}(k).
\end{aligned}
\]
\item For $n\geq3$ simplicial suspension gives a central extension
\[
 1\longrightarrow(\Gamma_2\FA(n))_{-q}(k)
 \longrightarrow [\Sigma\Gm[\wedge q],\Sigma\Gm[\wedge n]]_{\aone,*}
 \xrightarrow{\ \Sigma\ } K^{\mathrm{MW}}_{n-q}(k)\longrightarrow1.
\]
The kernel is given by
\[
 (\Gamma_2\FA(n))_{-q}(k)\cong
 \begin{cases}
 (\operatorname{gr}_2\FA(n))_{-q}(k)&n\text{ even},\\
 (\operatorname{gr}_2\FA(n))_{-q}(k)\oplus K^{\mathrm M}_{3n-q}(k)/3&n\text{ odd}.
 \end{cases}
\]
Here $K^{\mathrm M}_j=0$ for $j<0$.  The Whitehead square gives the first summand and the triple Whitehead product gives the second.  For every $q\geq1$ we have
\[
 (\operatorname{gr}_2\FA(n))_{-q}(k)\cong
 \frac{K^{\mathrm{MW}}_{2n-q}(k)}
 {(1+\epsilon^{n^2})K^{\mathrm{MW}}_{2n-q}(k)+\rho^{n-2}K^{\mathrm{MW}}_{n+2-q}(k)}.
\]
In characteristic two the quotient simplifies to $K^{\mathrm{MW}}_{2n-q}(k)/2$ for even $n$ and $K^{\mathrm{MW}}_{2n-q}(k)$ for odd $n$.
\item If $n\geq3$ and either $q\geq n-2$ or $\operatorname{char}k=2$, then the extension splits canonically as a direct sum of abelian groups.  In particular, for $n\geq3$ one has
\[
 [\Sigma\Gm[\wedge n],\Sigma\Gm[\wedge n]]_{\aone,*}
 \cong GW(k)\oplus(\Gamma_2\FA(n))_{-n}(k),
\]
with projection to $GW(k)$ given by the degree of the suspension.
\item If $n\geq3$, then the abelianization of the first contraction is
\[
 \bigl((\FA(n))_{-1}\bigr)^{\mathrm{ab}}\cong\KMW_{n-1}\oplus
 \begin{cases}
 \KMW_{2n-1}/(2\KMW_{2n-1}+\rho\KMW_{2n-2})&n\text{ even},\\
 \KMW_{2n-1}/\rho\KMW_{2n-2}\oplus\KM_{3n-1}/3&n\text{ odd},
 \end{cases}
\]
where the summands other than $\KMW_{n-1}$ are contributed by the Whitehead square and the triple Whitehead product.
\end{enumerate}
\end{theorem}

Before giving the proof, let us spell out the answer for $n=3$.  Although $\FA(3)$ has nilpotence class three, every positive contraction is abelian.  What is perhaps more striking is that all three lower central quotients contribute to the description of this family of abelian groups.  Du determines which contractions of $\FA(n)$ are abelian \cite[Theorems~4.1 and~5.13]{Du26b}.

\begin{corollary}\label{cor:small-contractions}
Over any field $k$ and for every $q\geq1$ there is a natural isomorphism of abelian groups
\[
 [\Sigma\Gm[\wedge q],\Sigma\Gm[\wedge 3]]_{\aone,*}
 \cong K^{\mathrm{MW}}_{3-q}(k)
 \oplus\frac{K^{\mathrm{MW}}_{6-q}(k)}{\rho K^{\mathrm{MW}}_{5-q}(k)}
 \oplus K^{\mathrm M}_{9-q}(k)/3.
\]
In particular, the group of pointed endomorphisms is
\[
 [\Sigma\Gm[\wedge 3],\Sigma\Gm[\wedge 3]]_{\aone,*}
 \cong GW(k)\oplus
 \frac{K^{\mathrm{MW}}_3(k)}{\rho K^{\mathrm{MW}}_2(k)}
 \oplus K^{\mathrm M}_6(k)/3.
\]
Projection to the first summand is the degree of the suspension, and the identity corresponds to $(\langle1\rangle,0,0)$.  For $q\geq7$ the middle summand is $W(k)/2W(k)$.
\end{corollary}

\subsubsection*{Suspension and the Hurewicz map}
As usual we work over a perfect field and use Proposition~\ref{prop:arbitrary-field} to pass from the prime field to an arbitrary field.  For $n\geq2$ the suspension homomorphism in the theorem is the $q$-fold contraction of the Hurewicz map $h:\FA(n)\to\KMW_n$ evaluated at $k$.  Indeed, before contraction the suspension homomorphism
\[
 \FA(n)\longrightarrow\boldsymbol\pi_2^{\aone}(\Sigma^2\Gm[\wedge n])
 \cong\KMW_n
\]
takes the universal symbol to the Milnor--Witt symbol by Morel's identification of the fundamental class of the sphere \cite[Theorem~6.40]{Mor12}.  This characterizes $h$.  Adjunction identifies the induced homomorphism after contraction with suspension of maps, taking the new simplicial suspension coordinate first.

In particular, the multiplication defect of the universal symbol gives a lift of $\eta$ itself.  Indeed,
\[
 x(ab,\mathbf u)x(a,\mathbf u)^{-1}x(b,\mathbf u)^{-1}
\]
is trivial when any of its $n+1$ entries is $1$, so it gives a map $\Sigma\Gm[\wedge(n+1)]\to\Sigma\Gm[\wedge n]$ in the pointed $\aone$-homotopy category.  Its image under $h$ is $\eta[a][b][u_1]\cdots[u_{n-1}]$.  Contracting in order, with the convention $[t]\alpha\mapsto\alpha$, gives $\eta\in K_{-1}^{\mathrm{MW}}(k)$.

\subsubsection*{The first contraction}
Recall that $(\FA(n))_{-1}(U)$ is the kernel of evaluation at $t=1$ on $\FA(n)(U\times\Gm)$.  Contraction is exact on strongly invariant sheaves \cite[Lemma~7.33]{Mor12}, \cite[Proposition~3.1.18]{AFH22}.

The commutator defines a pointed map $\Gm[\wedge(2n)]\to \Gamma_2\FA(n)$: it is the identity if any coordinate in either block is $1$.  Since $\Gamma_2\FA(n)$ is abelian and strictly invariant, the universal property of $\KMW_{2n}$ gives a unique homomorphism
\[
\begin{aligned}
 {}[u_1]\cdots[u_{2n}]&\longmapsto [x(u_1,\ldots,u_n),x(u_{n+1},\ldots,u_{2n})]\\
 w_n\colon\KMW_{2n}&\longrightarrow \Gamma_2\FA(n).
\end{aligned}
\]
Its composite with projection to $\operatorname{gr}_2\FA(n)$ is the commutator map of Proposition~\ref{prop:refined-commutators}.  For odd $n$ it takes values in the summand specified by the Whitehead square in Proposition~\ref{prop:odd-whitehead-image}.  Likewise, the pointed triple commutator induces a homomorphism $\KMW_{3n}\to\Gamma_3\FA(n)$, the composite of the projection $\KMW_{3n}\to\KM_{3n}/3$ with $c_n$; we again denote it by $c_n$.

\begin{proposition}\label{prop:first-contraction}
For $n\geq2$, the subgroup $(\Gamma_2\FA(n))_{-1}$ is central in $(\FA(n))_{-1}$. The commutator subgroup-sheaf is
\begin{equation}\label{eq:contracted-commutator}
 [(\FA(n))_{-1},(\FA(n))_{-1}]=\im\left(
 \KMW_{2n-2}\longxrightarrow{\ \rho\ }\KMW_{2n-1}
       \longxrightarrow{\ (w_n)_{-1}\ }(\Gamma_2\FA(n))_{-1}\right).
\end{equation}
It is strictly invariant. The abelianization is strictly invariant and has a splitting
\begin{equation}\label{eq:contracted-abelianization}
 \bigl((\FA(n))_{-1}\bigr)^{\mathrm{ab}}\cong\KMW_{n-1}
                   \oplus\bigl((\Gamma_2\FA(n))_{-1}/\im((w_n)_{-1}\rho)\bigr).
\end{equation}
The splitting is specified by placing the contraction parameter in the first coordinate of the symbol generators. In particular, $(\FA(n))_{-1}$ has nilpotence class at most two.
\end{proposition}
\begin{proof}
\emph{The contracted kernel.} Exactness gives
\[
 1\longrightarrow(\Gamma_2\FA(n))_{-1}\longrightarrow (\FA(n))_{-1}
    \longrightarrow\KMW_{n-1}\longrightarrow1.
\]
For even $n$, $\Gamma_2\FA(n)$ is central before contraction.  For odd $n$, conjugation is described by the biadditive pairing of Lemma~\ref{lem:conjugation-pairing}.  Precomposing the second entry with $\KMW_{2n}\twoheadrightarrow\Gamma_2\FA(n)/\Gamma_3\FA(n)$ gives the triple-commutator homomorphism $c_n$ defined above.  By Proposition~\ref{cor:triple-milnor-factorization}, this homomorphism kills the image of $\eta$. Since $(2+\eta\rho)\rho=0$ in Milnor--Witt $K$-theory, $2c_n(\rho z)=0$. Also $3\Gamma_3\FA(n)=0$, and hence
\begin{equation}\label{eq:triple-rho-vanishing}
 c_n(\rho z)=0.
\end{equation}

Let $g\in(\FA(n))_{-1}$ and $v\in(\Gamma_2\FA(n))_{-1}$.  Write $a\in\KMW_{n-1}$ for the image of $g$ and lift the image of $v$ in $(\Gamma_2\FA(n)/\Gamma_3\FA(n))_{-1}$ locally to $b\in\KMW_{2n-1}$.  The identifications of contractions of Milnor--Witt sheaves send these elements to $[t]a$ and $[t]b$ on $U\times\Gm$.  The conjugation pairing therefore gives
\[
 [g,v]=(c_n)_{-1}(\rho ab)=0.
\]
Indeed, $[t]^2=[t]\rho$; the factors of $\epsilon=-\langle-1\rangle$ introduced by moving $t$ past the other entries disappear because $\epsilon\rho=\rho$. Two choices of $b$ have images under $(w_n)_{-1}$ differing by a section of the central subgroup $(\Gamma_3\FA(n))_{-1}$, so the calculation is independent of the lift.  This proves centrality of $(\Gamma_2\FA(n))_{-1}$.  Since the quotient $\KMW_{n-1}$ is abelian, $(\FA(n))_{-1}$ consequently has nilpotence class at most two.

\emph{Commutators of lifted symbols.} For $\mathbf u=(u_1,\ldots,u_{n-1})$ put $s_{\mathbf u}(t)=x(t,u_1,\ldots,u_{n-1})$. This is a section of $(\FA(n))_{-1}$ because $x(1,\mathbf u)=1$. If $a=[u_1]\cdots[u_{n-1}]$ and $b=[v_1]\cdots[v_{n-1}]$, then
\[
 [s_{\mathbf u}(t),s_{\mathbf v}(t)]
       =w_n([t]a[t]b)=w_n([t]\rho ab).
\]
Consequently
\begin{equation}\label{eq:contracted-symbol-commutator}
 [s_{\mathbf u},s_{\mathbf v}]=(w_n)_{-1}(\rho ab).
\end{equation}
As above, the factors of $\epsilon$ disappear because $\epsilon\rho=\rho$; the identities used here are \cite[Lemmas 3.5--3.7]{Mor12}.

\emph{Generation of the commutator subgroup-sheaf.} The images of the $s_{\mathbf u}$ generate $\KMW_{n-1}$ by Lemmas~\ref{lem:units} and \ref{lem:char-two-local-units}. Thus locally every section of $(\FA(n))_{-1}$ is a product of these sections and a section of $(\Gamma_2\FA(n))_{-1}$. The latter is central, and commutators are bimultiplicative in a group of class at most two.  All commutators are therefore products of \eqref{eq:contracted-symbol-commutator}. Conversely, every pure symbol of degree $2n-2$ is a product of two pure symbols of degree $n-1$, so each generator of the image in \eqref{eq:contracted-commutator} is such a commutator. This proves equality as Nisnevich subgroup sheaves. The source and target of the map in \eqref{eq:contracted-commutator} are strictly invariant, so its image and the quotient $(\Gamma_2\FA(n))_{-1}/\im((w_n)_{-1}\rho)$ are strictly invariant \cite[Corollary 6.24]{Mor12}.

\emph{Splitting the abelianization.} We now have an exact sequence of abelian sheaves
\[
 0\longrightarrow (\Gamma_2\FA(n))_{-1}/\im((w_n)_{-1}\rho)\longrightarrow
 \bigl((\FA(n))_{-1}\bigr)^{\mathrm{ab}}\longrightarrow\KMW_{n-1}\longrightarrow0.
\]
Closure under extensions makes its middle term strongly invariant, and hence strictly invariant. The pointed map
\[
\begin{aligned}
 \mathbf u&\longmapsto\overline{s_{\mathbf u}}\\
 \Gm[\wedge (n-1)]&\longrightarrow \bigl((\FA(n))_{-1}\bigr)^{\mathrm{ab}}
\end{aligned}
\]
therefore extends uniquely to a homomorphism $\KMW_{n-1}\to \bigl((\FA(n))_{-1}\bigr)^{\mathrm{ab}}$. Its composite with the quotient map is the identity on pure symbols, hence the identity. This proves \eqref{eq:contracted-abelianization}.
\end{proof}

\begin{proof}[Proof of Theorem~\ref{thm:maps-between-spheres}]
We proceed in four steps, following the four parts of the theorem.

\emph{Step 1: low degrees.}  For $n=1$ we have $\Sigma\Gm\simeq\mathbb P^1$, and Morel identifies $(\FA(1))_{-1}$ with $\Z\oplus\KMW_1$ \cite[Corollary~7.34]{Mor12}.  Since the contraction of the constant sheaf $\Z$ is zero, this gives the first formula.  The second follows from $\FA(2)=\KMW_2$.

\emph{Step 2: the extension.}  For $n\geq3$, contract the central extension of Proposition~\ref{prop:first-contraction} a further $q-1$ times.  Centrality is preserved since each contraction is a subgroup of the group of sections over a product with $\Gm$.  Evaluation at $k$ is exact, and the interpretation of $h$ above identifies the resulting map with suspension.  The description of its kernel follows from Proposition~\ref{prop:odd-whitehead-image} and Theorem~\ref{thm:triple-isomorphism} in odd degree and from $\Gamma_3\FA(n)=1$ in even degree.  The calculation of the first summand follows by contracting the isomorphism of Theorem~\ref{thm:second-quotient} $q$ times.

\emph{Step 3: the splitting.}  To see why the extension splits, first assume $1\leq q\leq n-2$.  The pointed map
\[
\begin{aligned}
 (u_1,\ldots,u_{n-q})&\longmapsto x(t_1,\ldots,t_q,u_1,\ldots,u_{n-q})\\
 \Gm[\wedge (n-q)]&\longrightarrow(\FA(n))_{-q}
\end{aligned}
\]
lifts the Milnor--Witt symbol $[u_1]\cdots[u_{n-q}]$, where $t_1,\ldots,t_q$ are the contraction variables.  For two such lifts, with Milnor--Witt symbols $a$ and $b$, the calculation of \eqref{eq:contracted-symbol-commutator} gives the commutator
\[
 (w_n)_{-q}(\rho^q ab).
\]
Indeed, each $t_i$ occurs twice, so $[t_i]^2=[t_i]\rho$ gives one factor of $\rho$ for each contraction.  The lifts generate modulo the central kernel since pure symbols generate $\KMW_{n-q}$ locally.

In characteristic two $\rho=0$.  For $q=n-2$ the commutator vanishes over every field, since the two lifts have $n-2$ entries in common (see Propositions~\ref{prop:refined-commutators} and~\ref{prop:odd-whitehead-image}).  In either case the contracted sheaf is abelian and strictly $\aone$-invariant, being an extension of strictly invariant sheaves.  The displayed rule on symbols therefore extends uniquely to a section from $\KMW_{n-q}$ by its universal property.  Contracting the splitting for $q=n-2$ gives the asserted splittings for all larger $q$.  In particular the section for $q=n$ takes $\langle1\rangle$ to the class of the universal symbol in all $n$ variables, i.e., to the identity.  Taking $q=n$ in part (2), and using $1+\epsilon^{n^2}=2$ for even $n$ and $1+\epsilon=-\eta\rho$ for odd $n$, now gives Theorem~\ref{thm:intro-endomorphisms}.

\emph{Step 4: the abelianization of the first contraction.}  By Proposition~\ref{prop:first-contraction} and the splitting of Proposition~\ref{prop:odd-whitehead-image}, whose second summand contains the image of $w_n$, the abelianization is the sum of $\KMW_{n-1}$, of $(\Gamma_3\FA(n))_{-1}=\KM_{3n-1}/3$ for odd $n$ (see Theorem~\ref{thm:triple-isomorphism}), and of the quotient of $(\operatorname{gr}_2\FA(n))_{-1}$ by the image of $\rho\KMW_{2n-2}$.  By Theorem~\ref{thm:second-quotient}, the relations in this last summand are given by the images of $1+\epsilon^{n^2}$ and $\rho^{n-2}$ in degree $2n-1$, together with the image of $\rho$.  The latter contains the image of $\rho^{n-2}$ and, for odd $n$, also that of $1+\epsilon=-\eta\rho$.  For even $n$ we have $1+\epsilon^{n^2}=2$.  This gives (4).
\end{proof}

\begin{proof}[Proof of Corollary~\ref{cor:small-contractions}]
For $n=3$ the splitting just constructed already applies with $q=1$.  Corollary~\ref{thm:p-three} computes the contribution of the Whitehead square and Theorem~\ref{thm:triple-isomorphism} that of the triple Whitehead product.  Thus, as strictly $\aone$-invariant sheaves of abelian groups,
\[
 (\FA(3))_{-1}\cong\KMW_2\oplus
 \frac{\KMW_5}{\rho\KMW_4}\oplus\KM_8/3.
\]
Contracting a further $q-1$ times and evaluating at $k$ gives the formula.  In negative degrees multiplication by powers of $\eta$ identifies Milnor--Witt $K$-theory with the Witt group.  Under these identifications multiplication by $\rho$ acts by $\eta\rho=-2$ in the Witt ring, giving the assertion for $q\geq7$.
\end{proof}

\subsubsection*{Composition of endomorphisms}
We now describe composition under the identification of Theorem~\ref{thm:intro-endomorphisms}.  With the group law coming from suspension of the source, $f\circ(g+h)=f\circ g+f\circ h$.  That the other distributive law can fail is, of course, a classical feature of composition products in homotopy theory.\footnote{See already Hilton's analysis of the effect of pinching a sphere onto a wedge of two spheres \cite[pp.~165--166, (6.1) and the proof of Lemma~6.5]{Hil55}.  Composing with a map out of the wedge expresses the failure of distributivity in terms of Whitehead products.}  What is perhaps striking here is that we encounter this phenomenon among self-maps of a single sphere.

\begin{proposition}\label{prop:composition-endomorphisms}
If $k$ is a field and $n\geq3$, then, in the coordinates of Theorem~\ref{thm:intro-endomorphisms}, composition of pointed endomorphisms of $\Sigma\Gm[\wedge n]$ is given by the following formulas.
\begin{enumerate}
\item If $n$ is even, then
\[
 (a,b)\circ(d,e)=(ad,db+a^2e)=(ad,db+\operatorname{rk}(a)e).
\]
Thus the endomorphism ring is a split square-zero extension of $GW(k)$ by the summand contributed by the Whitehead square.  The left action is via the rank and the right action is by Milnor--Witt multiplication.
\item If $n$ is odd, then
\[
 (a,b,c)\circ(d,e,f)=
 (ad,db+a^2e,\bar d c+\bar a^3 f+\bar a\bar b\bar e),
\]
where $\bar a^3=\bar a$.  Here bars denote projection to Milnor $K$-theory modulo three, i.e., the rank modulo three in degree zero.
\end{enumerate}
\end{proposition}

\begin{proof}
By naturality of the contraction isomorphism \cite[Theorem~6.13]{Mor12}, postcomposition by a pointed endomorphism $f$ amounts to applying the homomorphism $f_*$ of $\FA(n)$ to the corresponding element of $(\FA(n))_{-n}(k)$.  We compute this homomorphism on the three summands in turn, omitting the third when $n$ is even.  Write $a,b,c$ for the coordinates of $f$ and $s(d)$ for the lift of $d\in GW(k)$ given by the splitting in Step~3 of the proof of Theorem~\ref{thm:maps-between-spheres}.

\emph{Step 1: the degree summand.}  We show that $f\circ s(d)=df$, with scalar multiplication taken in each summand.  By additivity it suffices to take $d=\langle u\rangle$.  Writing $\mathbf t=(t_1,\ldots,t_n)$ and $\mathbf t'=(t_1,\ldots,t_{n-1})$, the lift of $\langle u\rangle$ is represented by
\[
 x(\mathbf t',ut_n)x(\mathbf t',u)^{-1},
\]
since $[ut_n]-[u]=\langle u\rangle[t_n]$ and the splitting was obtained by contracting the section on symbols.  Applying $f_*$ gives the same difference of evaluations on $f$.  Since the contraction variables occur first in each symbol, the same identity in Milnor--Witt $K$-theory multiplies each coefficient by $\langle u\rangle$, as asserted.

\emph{Step 2: the Whitehead square.}  Write $\alpha=[t_1]\cdots[t_n]$ and let $\beta$ be the symbol of a second $n$-tuple of units.  Denote by $s(a)(\mathbf t)$ the value of the lift on the universal symbol, and similarly for the second tuple.  We show that the commutator of these two values is
\[
 w_n(a^2\alpha\beta).
\]
Indeed, expand both lifts using the formula of Step~1 for one-dimensional forms and the identities \eqref{eq:commutator-identities}.  Every triple commutator in this expansion involves two symbols from the same tuple, hence has a repeated entry among their first $n-1$ coordinates.  It therefore vanishes by Theorem~\ref{thm:triple-isomorphism} in odd degree, since Milnor symbols modulo three are alternating, and $\Gamma_3\FA(n)=1$ in even degree.  The remaining commutators give the asserted formula by bilinearity of multiplication in Milnor--Witt $K$-theory.

For even $n$ the image of $w_n$ is central, so this computes $f_*$ on the second summand.  Since $\langle u\rangle^2=1$, we have $a^2\equiv\operatorname{rk}(a)\pmod{2GW(k)}$, and the summand is killed by two.  This proves (1).

\emph{Step 3: the correction for odd $n$.}  For odd $n$ we must also commute each lift past the contribution of the Whitehead square in the other variable.  In the first variable this contribution is $w_n(\alpha b)$, where we use any representative of $b$ in $K^{\mathrm{MW}}_n(k)$.  The third summand is central and $\Gamma_2\FA(n)$ is abelian.  Thus by Lemma~\ref{lem:conjugation-pairing} the two additional terms, viewed in $\KM_{3n}/3$ by Theorem~\ref{thm:triple-isomorphism}, are
\[
 \bar a\bar \alpha\bar \beta\bar b-\bar a\bar \beta\bar \alpha\bar b
 =2\bar a\bar \alpha\bar \beta\bar b.
\]
Consequently $f_*$ takes $w_n(\alpha\beta)$ to the sum of $w_n(a^2\alpha\beta)$ and this triple commutator.  Taking a representative of $e$ in place of $\beta$ by additivity and contracting in the $n$ variables of $\alpha$ gives the contribution $2\bar a\bar e\bar b$ to the last coordinate, and $2\bar a\bar e\bar b=\bar a\bar b\bar e$ since $\bar e\bar b=-\bar b\bar e$ in odd degree $n$ and $-2\equiv1\pmod 3$.  Both $\bar b$ and $\bar e$ are well-defined since $\eta$ and $\rho$ vanish under projection to Milnor $K$-theory modulo three.

\emph{Step 4: the third summand.}  The triple commutator depends only on the images of its three arguments under $h$, on which $f_*$ acts by multiplication by $a$.  It follows that $f_*$ acts on the third summand by $\bar a^3$, which equals $\bar a$ since $\bar a\in\Z/3$.  This proves (2).
\end{proof}

For odd $n$, the formula of Proposition~\ref{prop:composition-endomorphisms}(2) shows that the pointed endomorphisms of $\Sigma\Gm[\wedge n]$ in general form only a near-ring: a set with two operations satisfying the axioms of a ring, except that $(f+g)\circ h=f\circ h+g\circ h$ may fail.\footnote{The failure of distributivity for composition of self-maps of suspensions was already explicitly discussed in the language of near-rings by Curjel \cite[\S5, p.~134]{Curjel63}.  Observe that precomposition with a suspension always distributes over addition.}  The following corollary determines exactly when the endomorphisms form a ring.

\begin{corollary}\label{cor:endomorphism-near-ring}
If $k$ is a field and $n\geq3$ is odd, then the near-ring of pointed endomorphisms of $\Sigma\Gm[\wedge n]$ is a ring if and only if the summand contributed by the Whitehead square in Theorem~\ref{thm:intro-endomorphisms} is killed by two.
\end{corollary}
\begin{proof}
If $\iota$ is the identity and $w=(0,b,0)$, then
\[
 (2\iota)\circ w=4w,\qquad \iota\circ w+\iota\circ w=2w,
\]
so distributivity forces $2w=0$.  Conversely, suppose that $2w=0$ for all such $w$.  Projection to Milnor $K$-theory modulo three kills $\eta\rho K^{\mathrm{MW}}_n(k)$, and it kills $\rho^{n-2}K^{\mathrm{MW}}_2(k)$ since $\{-1\}$ is killed by two, so $K^{\mathrm M}_n(k)/3$ is a quotient of this summand.  It is therefore killed by both two and three, and hence vanishes.  Thus $\bar b=\bar e=0$ in Proposition~\ref{prop:composition-endomorphisms}(2), and $K^{\mathrm M}_{2n}(k)/3$ vanishes as well, since it is generated by products of two symbols of length $n$.  The composition formula then reduces to $(a,b)\circ(d,e)=(ad,db+a^2e)$, and since the summand is killed by two, $(a_1+a_2)^2e=a_1^2e+a_2^2e$, so it is distributive in both variables.
\end{proof}

For example, the near-ring is not a ring when $k=\mathbb C(t_1,\ldots,t_n)$: we can take $b$ to be the class of $[t_1]\cdots[t_n]$.  Indeed, the summand maps onto $K^{\mathrm M}_n(k)/\{-1\}^{n-2}K^{\mathrm M}_2(k)$, and the successive residues at $t_1,\ldots,t_n$ of the symbol $\{t_1,\ldots,t_n\}$ representing the image of $b$ give $1\in\Z$, whereas the same residues vanish on $\{-1\}^{n-2}K^{\mathrm M}_2(k)$ since this subgroup is killed by two.  Thus $w$ has infinite order and distributivity fails.

For even $n$ the two actions in Proposition~\ref{prop:composition-endomorphisms}(1) can differ.  For example, over $\mathbb C(u,t_1,\ldots,t_n)$ take $a=\langle u\rangle$ and let $e$ be the class of $[t_1]\cdots[t_n]$.  The map to the Witt ring kills both $2$ and $\rho$ over this field and takes $(a-1)e$ to the class of the anisotropic Pfister form $\langle\!\langle u,t_1,\ldots,t_n\rangle\!\rangle$ (see the proof of Corollary~\ref{cor:witt-nonvanishing}).  Thus the endomorphism ring need not be commutative.

For odd $n\geq3$, composition also produces a central extension of the kind that we have used throughout to detect commutators.  The Brouwer degree of a pointed endomorphism is its component in $GW(k)$, and the endomorphisms of Brouwer degree $1$ are invertible under composition.\footnote{Of course, for an ordinary sphere of positive dimension, the identity is the only pointed homotopy class of degree one.  For more general spaces, the subgroup of homotopy classes of self-equivalences inducing the identity on homology has itself been the subject of considerable investigation.  See, e.g., \cite{AM98}.}

\begin{corollary}\label{cor:degree-one-equivalences}
If $k$ is a field and $n\geq3$ is odd, then the pointed self-equivalences of $\Sigma\Gm[\wedge n]$ of Brouwer degree $1$ form a group under composition, with multiplication
\[
 (1,b,c)\circ(1,e,f)=(1,\,b+e,\,c+f+\bar b\bar e)
\]
in the coordinates of Theorem~\ref{thm:intro-endomorphisms}.  This group is a central extension of the summand contributed by the Whitehead square by the summand $K^{\mathrm M}_{2n}(k)/3=(\Gamma_3\FA(n))_{-n}(k)$ contributed by the triple Whitehead product, with factor set $(b,e)\mapsto\bar b\bar e$.  Its commutator subgroup is precisely $K^{\mathrm M}_{2n}(k)/3$.  In particular, the group has nilpotence class two if $K^{\mathrm M}_{2n}(k)/3\ne0$ and is abelian otherwise.
\end{corollary}
\begin{proof}
Setting $a=d=1$ in Proposition~\ref{prop:composition-endomorphisms}(2) gives the displayed formula, since $\bar 1=1$.  Graded commutativity of Milnor $K$-theory gives $\bar e\bar b=-\bar b\bar e$ in odd degree $n$, and in particular $2\bar b^2=0$, so $\bar b^2=0$ modulo three.  Thus $(1,-b,-c)$ is a two-sided inverse of $(1,b,c)$, and these endomorphisms form a group.  The elements $(1,0,c)$ form a central subgroup isomorphic to $K^{\mathrm M}_{2n}(k)/3$, and the quotient is the additive group of the Whitehead-square summand; the displayed formula exhibits $(b,e)\mapsto\bar b\bar e$ as the factor set.  The identification of $K^{\mathrm M}_{2n}(k)/3$ with $(\Gamma_3\FA(n))_{-n}(k)$ follows from Theorem~\ref{thm:triple-isomorphism} and exactness of contraction \cite[Lemma~7.33]{Mor12}.

The commutator of $(1,b,c)$ and $(1,e,f)$ is
\[
 (1,\,0,\,\bar b\bar e-\bar e\bar b)=(1,\,0,\,2\bar b\bar e).
\]
The projection of the Whitehead-square summand to $K^{\mathrm M}_n(k)/3$ is surjective (see the proof of Corollary~\ref{cor:endomorphism-near-ring}), and $K^{\mathrm M}_{2n}(k)/3$ is generated by products of two symbols of length $n$.  Since two is invertible modulo three, the commutators generate the central subgroup, which is therefore the commutator subgroup.
\end{proof}

For example, take $k=\mathbb C(t_1,\ldots,t_{2n})$, and let $b$ and $e$ be the classes of $[t_1]\cdots[t_n]$ and $[t_{n+1}]\cdots[t_{2n}]$.  The commutator of $(1,b,0)$ and $(1,e,0)$ is $(1,0,2\{t_1,\ldots,t_{2n}\})$, which is nonzero since the successive residues at $t_1,\ldots,t_{2n}$ of $\{t_1,\ldots,t_{2n}\}$ give a unit in $\Z/3$.  Thus the group of degree-one self-equivalences is not abelian.  By contrast, over $\mathbb C(t_1,\ldots,t_n)$, where the near-ring of endomorphisms fails to be a ring, the group of degree-one self-equivalences is abelian.  Indeed, the $3$-cohomological dimension of this field is $n<2n$, so $K^{\mathrm M}_{2n}(k)/3$ vanishes by the norm residue isomorphism.  The same argument shows that the group of degree-one self-equivalences is abelian over number fields.  Over a finite field, $K^{\mathrm M}_j(k)=0$ for $j\geq2$ by \cite[Example~1.5]{Mil70}.

\subsubsection*{Realization of the contractions of $\FA(3)$}
Over an algebraically closed field, the Whitehead square gives a nonzero map $\Sigma\Gm[\wedge q]\to\Sigma\Gm[\wedge 3]$ for every $q\geq6$.  We can now say exactly which of these maps, and of the other generators for $q\geq7$, survive realization.

\begin{corollary}\label{cor:three-realization}
If $K$ is algebraically closed and $q\geq7$, then
\[
 [\Sigma\Gm[\wedge q],\Sigma\Gm[\wedge 3]]_{\aone,*}=(\FA(3))_{-q}(K)\cong
 \begin{cases}
 (\Z/2)^2\oplus\Z/3 & q=9,\\
 (\Z/2)^2 & q\ne9.
 \end{cases}
\]
Over $\mathbb C$ the image of the realization map $[\Sigma\Gm[\wedge q],\Sigma\Gm[\wedge 3]]_{\aone,*}\to\pi_{q+1}(S^4)$ of \eqref{eq:contracted-realization} is cyclic of order two for $q=7,8$, cyclic of order three for $q=9$, and zero for $q\geq10$.  The first two images are generated by the Whitehead square composed with one and two suspended Hopf maps, respectively, and the third by the triple Whitehead product.  For $\ell\ne\operatorname{char}K$ the image under geometric $\ell$-complete \'etale realization is the $\ell$-primary part of the indicated group, with the same generators after completion.
\end{corollary}
\begin{proof}
Apply Corollary~\ref{cor:small-contractions}, using $W(K)=\Z/2$ and $K_j^{\mathrm M}(K)/3=0$ for $j>0$.  To see what happens to generators, let
\[
 H_j=\widehat\eta\wedge\mathrm{id}_{\Gm[\wedge(j-1)]}:\Sigma\Gm[\wedge(j+1)]\longrightarrow\Sigma\Gm[\wedge j]
\]
with $\widehat\eta$ as in Proposition~\ref{prop:hopf-formula}.  Precomposition with $H_j$ gives the three factors in the order of \eqref{eq:ordered-hopf}.  After applying the Hurewicz map this replaces $[ab]-[a]-[b]$ by $\eta[a][b]$.  Thus the composite $H_m\cdots H_{q-1}$ has Hurewicz image $\eta^{q-m}$ for $m=3,6$.  Taking $m=3$ gives a lift of the generator of the first summand.  Taking $m=6$ and composing with the Whitehead square $[\iota_{4,3},\iota_{4,3}]$ gives the generator of the second, since the Whitehead square factors through $w_3$.  For $q=9$ the remaining generator is the triple Whitehead product $[\iota_{4,3},[\iota_{4,3},\iota_{4,3}]]$.

Write $\eta_j:S^{j+1}\to S^j$ for the suspended classical Hopf map and $\eta_j^r=\eta_j\cdots\eta_{j+r-1}$.  The join description in Proposition~\ref{prop:hopf-formula} identifies the realization of $H_j$ with $\eta_{j+1}$ up to sign.  The same holds after $\ell$-completion by the comparison for products of tori in Proposition~\ref{prop:etale-commutators}, since multiplication and inversion realize to multiplication and inversion on the completed circle.  The first two representatives therefore realize, up to sign, to
\[
 \eta_4^{q-3},\qquad
 [\iota_4,\iota_4]\eta_7^{q-6}=\pm[\iota_4,\eta_4^{q-6}].
\]
By \cite[Lemma~1.2(2), (2.1), (2.2) and the calculation following (2.2)]{GM04}, $[\iota_4,\eta_4^r]$ has order two for $r=1,2$, and $\eta_4^3=2E\nu'$ belongs to the Gottlieb group, i.e., $[\iota_4,\eta_4^3]=0$.  Consequently the second representative realizes to zero for $q\geq9$.  Also $\eta_4^4=2E\nu'\eta_7=0$ since $\eta_7$ is a suspension of order two.  Thus the chosen lift of the first generator always realizes to zero in this range.  The triple product has order three by Corollary~\ref{cor:realization-sharpness} and its proof.
\end{proof}

\appendix
\section{Milnor \texorpdfstring{$K$}{K}-theory over local rings}\label{sec:local-milnor}

In the proof that $a_{\Nis}P_n\to\FA(n)$ is an isomorphism, we encounter two descriptions of Milnor $K$-theory over local rings.  The relations we impose on words give rise to ordinary Milnor $K$-theory, defined by symbols in units subject to multilinearity and the Steinberg relation.  On the other hand, to appeal to Gersten injectivity we use the description of the unramified sheaf in terms of improved Milnor $K$-theory.  It is not clear \emph{a priori} that these descriptions agree.  The difficulty arises already at the henselization of the local ring of a closed point of a smooth scheme over a finite field of odd characteristic.

\begin{definition}[Improved Milnor $K$-theory]\label{def:improved-milnor}
Let $R$ be a commutative local ring with maximal ideal $\mathfrak m_R$.  Write
\[
R(t_1,\ldots,t_s)=R[t_1,\ldots,t_s]_{\mathfrak m_R R[t_1,\ldots,t_s]},
\]
i.e., we invert the polynomials having at least one unit coefficient.  The two substitutions $t\mapsto t_i$, $i=1,2$, induce homomorphisms $\iota_i$ on ordinary Milnor $K$-groups.  Following Kerz \cite[\S1, pp.~178--179, proof of Theorem~7]{Ker10}, we define
\[
\widehat K^{\mathrm M}_m(R)=
\ker\left(K^{\mathrm M}_m(R(t))
  \xrightarrow{\ \iota_1-\iota_2\ } K^{\mathrm M}_m(R(t_1,t_2))\right).
\]
The inclusion of the constants $R\hookrightarrow R(t)$ induces the comparison homomorphism $K^{\mathrm M}_m(R)\to\widehat K^{\mathrm M}_m(R)$.
\end{definition}

\begin{proposition}[Kerz]\label{prop:kerz-comparison}
If $R$ is a local ring and $m\geq0$, then the comparison $K^{\mathrm M}_m(R)\to\widehat K^{\mathrm M}_m(R)$ has the following properties.
\begin{enumerate}
\item It is surjective, with no restriction on the residue field \cite[Theorem~13]{Ker10}.
\item There is a constant $M_m$, depending only on $m$, such that it is an isomorphism whenever the residue field has more than $M_m$ elements \cite[Proposition~10(5)]{Ker10}.
\item If $R$ is regular and contains a field, then $\widehat K^{\mathrm M}_m(R)$ injects into $K^{\mathrm M}_m(\operatorname{Frac}R)$ and identifies with the sections $\KM_m(R)$ of the unramified sheaf \cite[Proposition~10(8)]{Ker10}, \cite[Proposition~4.2.8(8)]{Ker08}.  If the residue field has more than $M_m$ elements, this is the Gersten conjecture for ordinary Milnor $K$-theory \cite[Theorems 6.1 and 7.1]{Ker09}.
\end{enumerate}
\end{proposition}

Our main goal in this appendix is to remove the bound on the size of the residue field in Proposition~\ref{prop:kerz-comparison}(2) in the case of interest to us.

\begin{theorem}\label{thm:uniform-finite-milnor-comparison}
If $R$ is a henselian local ring of odd prime characteristic with finite residue field, then the comparison homomorphism
\[
K_m^{\mathrm M}(R)\longrightarrow\widehat K_m^{\mathrm M}(R)
\]
is an isomorphism for every $m\geq0$.
\end{theorem}

\subsubsection*{Outline of the proof}
Fix $m$.  By Hensel's lemma we may lift the residue field to a subfield of $R$.  By successively adjoining quadratic extensions of this field we can make the residue field as large as we please.  If no nonzero class in ordinary Milnor $K$-theory becomes zero in the course of doing this, then injectivity of the comparison over the larger ring implies injectivity over $R$.  Surjectivity is already part of Proposition~\ref{prop:kerz-comparison}.

Let us indicate why passage to a quadratic extension induces an injection.  In degree two we can appeal to the transfer in Quillen $K$-theory, once we know that ordinary Milnor $K_2$ agrees with Quillen $K_2$ and that we can divide uniquely by two.  In higher degrees we use the fact that every symbol can be written using only units congruent to $1$ modulo the maximal ideal.  Each such unit in the extension is uniquely a product of one fixed by conjugation and one taken to its inverse.  We will see that any two units of the latter kind give a symbol defined over $R$.  Thus we can try to bring symbols back to $R$ by pairing these entries.  A calculation in degree four shows that the choice of pairing gives the expected signs, and a calculation in degree three shows that this procedure respects the Steinberg relations.

We conclude with two applications to Milnor--Witt $K$-theory, concerning generation by symbols in units and the kernel of multiplication by the hyperbolic plane.

\subsubsection*{The local comparison in degree two}
The comparison in degree two is the starting point for the arguments below.  For local rings with more than five residue-field elements it follows from \cite[Theorem 8.4 and Corollary 8.5]{vdK77}.\footnote{Matsumoto's presentation of $K_2$ of a field \cite{Mat69} was extended to local rings in stages.  Stein and Dennis showed that $K_2$ of a semi-local ring is generated by Steinberg symbols \cite{SD73}.  When units are scarce, the natural generators are instead the Dennis--Stein symbols $\langle a,b\rangle$, defined whenever $1+ab$ is a unit, and van der Kallen, Maazen and Stienstra showed that these symbols, subject to three families of relations, present $K_2$ of every local ring \cite{vdKMS75}.  For residue fields with more than five elements, van der Kallen showed that Matsumoto's presentation by Steinberg symbols persists \cite{vdK77}; Kolster's presentation removes the bound, apart from the residue field $\mathbb F_2$, at the cost of the additional skew-symmetry relation \cite{Kol85}.  In higher degrees, the defects of ordinary Milnor $K$-theory over small residue fields led Gabber, in a 1998 letter to Kahn, to introduce what is now called improved Milnor $K$-theory, which Kerz then developed \cite{Ker10} in connection with his proof of the Gersten conjecture for Milnor $K$-theory \cite{Ker09}.} Kolster's presentation gives the following statement, including residue fields $\mathbb F_3$ and $\mathbb F_5$.

\begin{proposition}\label{prop:local-degree-two-comparison}
If $R$ is a commutative local ring with $2\in R^\times$, then the comparison homomorphism \[ K_2^{\mathrm M}(R)\longrightarrow K_2(R) \] from ordinary Milnor $K$-theory to Quillen $K$-theory is an isomorphism.
\end{proposition}
\begin{proof}
For a commutative local ring whose residue field is different from $\mathbb F_2$, Kolster's presentation identifies $K_2(R)$ with the abelian group on unit symbols subject to bilinearity, the Steinberg relations, and skew-symmetry \cite[Corollary 3.3, p.~187; relations (V1)--(V3), p.~179]{Kol85}.  Since $2$ is invertible, it suffices to derive skew-symmetry in ordinary Milnor $K_2$.

If $u,1-u$ are units, the identity $-u=(1-u)/(1-u^{-1})$ and the Steinberg relations give $\{u,-u\}=\{-u,u\}=0$.  If $1-u$ is not a unit, locality and invertibility of $2$ imply that $1+u$ is a unit, so the same calculation applied to $-u$ gives both identities.  Expanding $\{uv,-uv\}=0$ by bilinearity now gives \[ \{u,v\}+\{v,u\}=0. \] Thus the additional relation in Kolster's presentation already holds in $K_2^{\mathrm M}(R)$, proving the assertion.
\end{proof}

\subsubsection*{Coefficient fields and principal units}
A section of the residue homomorphism $R\to\kappa$ identifies $\kappa$ with a subfield of $R$, called a \emph{coefficient field}.  We recall a slightly more general existence result since we use it also when $\kappa$ is infinite.

\begin{lemma}\label{lem:coefficient-field}
If $k$ is perfect and $R$ is a henselian local $k$-algebra whose residue field $\kappa$ is finitely generated over $k$, then the residue map admits a $k$-algebra section $\kappa\to R$.
\end{lemma}
\begin{proof}
Choose a separating transcendence basis of $\kappa/k$ and lift its elements to $R$.  Every nonzero polynomial in the lifts has nonzero residue and is a unit, so the lifts embed the corresponding rational function field in $R$.  The remaining residue extension is finite separable.  Lift a primitive element using its minimal polynomial and Hensel's lemma; the derivative has nonzero residue.  This extends the rational function field to the required copy of $\kappa$ in $R$.
\end{proof}

\begin{lemma}\label{lem:relative-milnor-divisible}
Suppose $R$ is a henselian local ring in which $2$ is invertible and fix a coefficient field $\kappa\subset R$.  Write $U=1+\mathfrak m_R$ for the group of \emph{principal units}.
\begin{enumerate}
\item For every $j\geq1$ and every positive integer $\ell$ invertible in $R$, multiplication by $\ell$ is an isomorphism on
\[
\ker\bigl(K_j^{\mathrm M}(R)\longrightarrow K_j^{\mathrm M}(\kappa)\bigr).
\]
\item If $\kappa$ is finite and $j\geq2$, this kernel is all of $K_j^{\mathrm M}(R)$.  In these degrees, ordinary Milnor $K$-theory is the exterior algebra on $U$ modulo the relations
\[
 v\wedge w=0\qquad\text{whenever}\qquad
 cv+(1-c)w=1
 \quad\text{for some }c\in\kappa\setminus\{0,1\}.
\]
\end{enumerate}
\end{lemma}
\begin{proof}
\emph{(1)}  For $u\in U$, the polynomial $X^\ell-u$ has the simple root $1$ modulo $\mathfrak m_R$.  Hensel's lemma therefore makes the $\ell$th-power map an automorphism of $U$.  The splitting $R^\times=\kappa^\times\times U$ proves the assertion in degree one.

For degree two, let $K(R,\mathfrak m_R)$ be the fiber of $K(R)\to K(\kappa)$.  Gabber rigidity gives $K(R,\mathfrak m_R)/\ell=0$, so multiplication by $\ell$ is an equivalence on this fiber \cite{Gab92}.\footnote{Suslin \cite{Sus83} proved invariance of algebraic $K$-theory with finite coefficients, of order invertible in the fields in question, under extensions of algebraically closed fields.  Gillet and Thomason \cite{GT84} studied the corresponding rigidity question for strict henselizations at smooth points.  Gabber's formulation for henselian pairs allows us, in particular, to treat finite residue fields.}  The coefficient field splits the map of spectra, identifying the second homotopy group of the fiber with $\ker(K_2(R)\to K_2(\kappa))$.  Proposition~\ref{prop:local-degree-two-comparison} identifies this kernel with the relative Milnor group in degree two.

To pass to higher degrees, use the splitting $R^\times=\kappa^\times\times U$ to write the kernel of
\[
(R^\times)^{\otimes j}\longrightarrow(\kappa^\times)^{\otimes j}
\]
as the direct sum of the tensor products with at least one factor $U$.  This kernel is uniquely $\ell$-divisible.  In degree two its quotient by the Steinberg relations lying in the kernel is the relative Milnor group just considered.  Thus the subgroup of relations in the kernel is itself closed under division by $\ell$.

Now subtract from each Steinberg tensor $a\otimes(1-a)$ the lift of its reduction.  The difference is a relation in the kernel in degree two.  It follows that in degree $j$ the relations in the kernel are generated by tensors containing such a difference and tensors containing both a constant Steinberg relation and a factor from $U$.  Indeed, the remaining tensors are constant and reduction is injective on the constant summand.  We may divide by $\ell$ in the difference in the first case and in the factor $U$ in the second.  Thus the relations in the kernel are closed under division by $\ell$ in every degree, as required.

\emph{(2)}  Suppose now that $\kappa$ is finite.  We have $K_j^{\mathrm M}(\kappa)=0$ for $j\geq2$ \cite[Example~1.5]{Mil70}.  Moreover, $|\kappa^\times|$ annihilates $\kappa^\times$ and acts invertibly on $U$, so all mixed tensors vanish.  If $a,1-a\in R^\times$, write
\[
a=cv,\qquad 1-a=(1-c)w,\qquad c\in\kappa\setminus\{0,1\},\quad v,w\in U.
\]
Then $a\otimes(1-a)=c\otimes(1-c)+v\otimes w$.  Subtracting the constant Steinberg relation gives precisely the relations on principal units in the statement, initially in the tensor algebra.  Finally $\{v,v\}=\{v,-1\}=0$ for $v\in U$ by the proof of Proposition~\ref{prop:local-degree-two-comparison} and the vanishing of mixed tensors.  Thus we may equally well start with the exterior algebra.
\end{proof}

\subsubsection*{Enlarging the residue field}
Let $R$ be as in Theorem~\ref{thm:uniform-finite-milnor-comparison}.  Choose a coefficient field $\kappa\subset R$ by Lemma~\ref{lem:coefficient-field} and let $\kappa'/\kappa$ be a quadratic extension.  Then $S=R\otimes_\kappa\kappa'$ is finite étale over $R$, local with residue field $\kappa'$, and again henselian.  Write $\tau$ for conjugation and $N(a)=a\tau(a)$ for the norm of a unit $a$ of $S$.

\begin{lemma}\label{lem:norm-one-pairing}
\begin{enumerate}
\item Restriction identifies $K_2^{\mathrm M}(R)$ with the subgroup of $K_2^{\mathrm M}(S)$ fixed by conjugation.
\item If $v,w\in S^\times$ have norm one, then $\{v,w\}$ is the restriction of a single symbol in $K_2^{\mathrm M}(R)$.  In particular, its unique preimage has square zero in $K_4^{\mathrm M}(R)$.
\end{enumerate}
\end{lemma}
\begin{proof}
\emph{(1)}  Identify ordinary Milnor and Quillen $K$-theory in degree two by Proposition~\ref{prop:local-degree-two-comparison}.  Restriction of scalars gives a transfer $\operatorname{Tr}$ satisfying
\[
\operatorname{Tr}\circ\operatorname{res}=2,\qquad
\operatorname{res}\circ\operatorname{Tr}=1+\tau.
\]
Indeed, the corresponding composite functors on projective modules are the direct sum of two identity functors and the direct sum of the identity and conjugation, respectively, by $S\otimes_RS\cong S\times S$ and additivity \cite[IV.6.3.2 and V, Theorem~1.2]{Wei13}.  Both groups are uniquely two-divisible by Lemma~\ref{lem:relative-milnor-divisible}.  Thus $\operatorname{Tr}/2$ gives the inverse on invariants.

\emph{(2)}  Since $\{v^{-1},w^{-1}\}=\{v,w\}$, part (1) gives a unique preimage, which we denote by $c(v,w)$.  We claim that if $1,v,w$ have distinct residues, then
\begin{equation}\label{eq:norm-one-symbol}
 c(v,w)=-\left\{N\left(\frac{1-v}{1-w}\right),N\left(\frac{v-w}{1-w}\right)\right\}.
\end{equation}
We may always arrange this condition on the residues.  Indeed, multiplying either entry by a constant of norm one does not change the symbol, by Lemma~\ref{lem:relative-milnor-divisible}(2) and its proof, and the norm-one subgroup of $\kappa'^\times$ has order $|\kappa|+1\geq4$.

To check \eqref{eq:norm-one-symbol}, put
\[
 a=\frac{1-v}{1-w},\qquad b=\frac{v-w}{1-w}.
\]
These are units with $a+b=1$, and
\[
 \tau a=\frac wv a,\qquad \tau b=\frac bv,\qquad
 v=\frac b{\tau b},\qquad w=\frac{(\tau a)b}{a(\tau b)}.
\]
Expanding the last two expressions and using the Steinberg relations for $a,b$ and $\tau a,\tau b$ gives, in $K_2^{\mathrm M}(S)$,
\begin{align*}
\{v,w\}&=\{b,\tau a\}+\{\tau b,a\},\\
\{N(a),N(b)\}&=\{a,\tau b\}+\{\tau a,b\}=-\{v,w\}.
\end{align*}
This proves \eqref{eq:norm-one-symbol} by injectivity in degree two.  Reversing the two entries absorbs the minus sign.  The square of this symbol vanishes over $R$ by Lemma~\ref{lem:relative-milnor-divisible}(2).
\end{proof}

\begin{proposition}\label{prop:quadratic-milnor-restriction}
Let $R$ be a henselian local ring of odd prime characteristic with finite residue field $\kappa$, and fix a section $\kappa\to R$ of the residue map.  For any quadratic extension $\kappa'/\kappa$, restriction
\[
 K_j^{\mathrm M}(R)\longrightarrow K_j^{\mathrm M}(R\otimes_\kappa\kappa')
\]
is injective for every $j\geq0$.
\end{proposition}
\begin{proof}
In degrees zero and one the assertion follows immediately from the descriptions by $\Z$ and by units, respectively.  For $j\geq2$ we construct an additive left inverse to restriction.  As above, write $S=R\otimes_\kappa\kappa'$.

\emph{Pairing units of norm one.}  Write $U$ for the principal units of $R$ and $V$ for the principal units of $S$ of norm one.  The group of principal units of $S$, written additively, splits as $U\oplus V$ by means of the projections $(1+\tau)/2$ and $(1-\tau)/2$.  In multiplicative notation these take a principal unit $a$ to the unique principal square roots of $a\tau a$ and $a/(\tau a)$, respectively.

By Lemma~\ref{lem:relative-milnor-divisible}(2) we can start with the exterior power $\bigwedge^j(U\oplus V)$.  We send a product with an odd number of entries in $V$ to zero.  On products with $2s$ entries in $V$ we use the rule
\[
 u_1\wedge\cdots\wedge u_{j-2s}\wedge v_1\wedge\cdots\wedge v_{2s}
 \longmapsto
 \{u_1,\ldots,u_{j-2s}\}\prod_{i=1}^s c(v_{2i-1},v_{2i})\ \in K_j^{\mathrm M}(R),
\]
where the empty symbol is $1$.  Here $c(v,w)$ is the unique preimage of $\{v,w\}$ in Lemma~\ref{lem:norm-one-pairing}.  By uniqueness it is bilinear and alternating.  The displayed product is alternating even in entries belonging to different pairs.  Indeed, expanding $c(v,w+z)^2=0$ and using $c(v,w)^2=c(v,z)^2=0$ gives
\[
 2c(v,w)c(v,z)=0.
\]
Since we can divide by two in $K_4^{\mathrm M}(R)$, the product vanishes whenever an entry occurs in two pairs.  This gives the required homomorphism on the exterior power.

\emph{The Steinberg relations.}  Let $a$ and $b=1-a$ be units of $S$.  Write $u+v$ and $u'+v'$ for their principal-unit parts in $U\oplus V$, obtained by dividing each unit by the lift of its residue.  We must show that our homomorphism kills all products of
\[
 (u+v)\wedge(u'+v')
  =(u\wedge u'+v\wedge v')+(u\wedge v'-u'\wedge v)
\]
with $j-2$ further entries in $U$ or $V$.  If the number of further entries in $V$ is even, only the first parenthesis contributes.  Its contribution is zero since
\[
 \{u,u'\}+c(v,v')=0\quad\text{in } K_2^{\mathrm M}(R).
\]
Indeed, after restriction the left-hand side is the part of $\{a,b\}=0$ fixed by conjugation, and restriction is injective in degree two.  If the number is odd, only the second parenthesis contributes.  Pairing all but one of the further entries in $V$, we see that it suffices to prove
\begin{equation}\label{eq:quadratic-cubic-expression}
 \{u\}\,c(v',w)-\{u'\}\,c(v,w)=0\quad\text{in }K_3^{\mathrm M}(R),\qquad w\in V.
\end{equation}

\emph{The calculation in degree three.}  We may suppose that the residue of $a$ lies outside $\kappa$.  Indeed, write $r(a)$ for the exterior product of the principal-unit parts of $a$ and $1-a$.  If the residue of $a$ lies in $\kappa$, choose $d\in\kappa'\setminus\kappa$.  Expanding the exterior products gives the five-term identity
\[
 r(a)-r(d)+r(d/a)
 -r\left(\frac{d(1-a)}{a(1-d)}\right)
 +r\left(\frac{1-a}{1-d}\right)=0.
\]
All the arguments and their complements are units.  The last three arguments have residues outside $\kappa$, and $r(d)=0$ since $d$ is constant.  Thus the relations with residue outside $\kappa$ generate all the relations we have to check.

Put
\[
 N_a=N(a),\qquad N_b=N(b),\qquad x=a/(\tau a),\qquad y=b/(\tau b).
\]
By the formulas for the projections onto $U$ and $V$, four times the left-hand side of \eqref{eq:quadratic-cubic-expression} is
\[
 \{N_a\}\,c(y,w)-\{N_b\}\,c(x,w).
\]
Indeed, the principal-unit parts of $N_a,N_b,x,y$ are $2u,2u',2v,2v'$, respectively, in additive notation, and the constant factors make no contribution.

The residues of $1,x,y$ are distinct since $a$ and $\tau a$ have distinct residues and $b=1-a$.  As the norm-one subgroup of $\kappa'^\times$ has at least four elements, we can multiply $w$ by a norm-one constant with residue distinct from these three.  This leaves both symbols unchanged and makes $1-w$, $x-w$ and $y-w$ units.  Put
\[
 h=\frac{a-w\tau a}{1-w},\qquad C=\frac{N(\tau a-a)}{N(1-w)}.
\]
Conjugation fixes $h$, so $h\in R$, and $h,1-h,C$ are units by the choices just made.  Formula \eqref{eq:norm-one-symbol} gives
\[
 c(x,w)=-\{C/N_a,h^2/N_a\},\qquad
 c(y,w)=-\{C/N_b,(1-h)^2/N_b\}.
\]
Indeed, the second norm in \eqref{eq:norm-one-symbol} is the norm of $h/(\tau a)$ or $(1-h)/(\tau b)$, respectively.  Since $a+\tau a=1+N_a-N_b$, we have
\[
 C=(h-a)(h-\tau a)=N_a(1-h)+N_bh-h(1-h).
\]
Expanding the symbols and using $\{h,1-h\}=0$ now gives
\[
 \{N_a\}\,c(y,w)-\{N_b\}\,c(x,w)
 =-2\left\{\frac{N_a}{h},\frac{N_b}{1-h},\frac C{h(1-h)}\right\}.
\]
Changing the sign of the last entry does not change the symbol, since $-1$ is a constant.  With this change the three entries sum to one.

To see that a symbol $\{\alpha,\beta,\gamma\}$ in these units vanishes when $\alpha+\beta+\gamma=1$, observe that at least one pairwise sum is a unit.  Otherwise the three nonzero residues would be pairwise negatives, which is impossible in odd characteristic.  After permuting the entries we may assume that $\alpha+\beta$ is a unit.  The Steinberg relation for $\alpha/(\alpha+\beta)$ gives
\[
 \{\alpha,\beta\}=\{\alpha+\beta,\beta/\alpha\}.
\]
Multiplying by $\{\gamma\}$ gives zero since $\alpha+\beta=1-\gamma$.  This proves \eqref{eq:quadratic-cubic-expression} since multiplication by four is invertible in $K_3^{\mathrm M}(R)$.

The homomorphism on the exterior power therefore descends to $K_j^{\mathrm M}(S)$.  On symbols in principal units of $R$ the formula with $s=0$ returns the original symbol.  These symbols generate $K_j^{\mathrm M}(R)$, which proves the assertion.
\end{proof}

\begin{proof}[Proof of Theorem~\ref{thm:uniform-finite-milnor-comparison}]
Choose a coefficient field $\kappa\subset R$ and a tower of quadratic extensions $\kappa=\kappa_0\subset\kappa_1\subset\cdots$.  Put $R_r=R\otimes_\kappa\kappa_r$.  For fixed $m$ choose $r$ so large that $|\kappa_r|>M_m$ in Proposition~\ref{prop:kerz-comparison}(2).  Consider the commutative square
\[
\begin{tikzcd}
 K_m^{\mathrm M}(R) \arrow[r] \arrow[d] &
 \widehat K_m^{\mathrm M}(R) \arrow[d] \\
 K_m^{\mathrm M}(R_r) \arrow[r,"\sim"'] &
 \widehat K_m^{\mathrm M}(R_r).
\end{tikzcd}
\]
The left vertical arrow is injective by repeated application of Proposition~\ref{prop:quadratic-milnor-restriction}.  Since the bottom horizontal arrow is an isomorphism, the top horizontal arrow is injective.  It is surjective by Proposition~\ref{prop:kerz-comparison}(1).
\end{proof}

Theorem~\ref{thm:uniform-finite-milnor-comparison} establishes \cite[Conjecture~12]{Ker10} for henselian local rings of odd prime characteristic with finite residue field.  That conjecture asserts that the kernel of the comparison is generated by its degree-two part, which is zero here by Proposition~\ref{prop:local-degree-two-comparison} and \cite[Proposition~10(3)]{Ker10}.

It is worth comparing the argument with Kerz's proof of surjectivity.  His calculations with symbols in quadratic and cubic extensions show that transfers on improved Milnor $K$-theory preserve the image of ordinary Milnor $K$-theory \cite[\S2.2, Lemma~17 and Sublemmas~18--19]{Ker10}.  Here we need to control the kernel of restriction on ordinary Milnor $K$-theory.  Henselianity allows us to work with principal units, and even the calculation in degree three concerns a quadratic extension.

\subsubsection*{Two applications to Milnor--Witt $K$-theory}
We first record the generation statement used in Section~\ref{sec:whitehead-central}.  For this assertion, surjectivity of the comparison with improved Milnor $K$-theory suffices.  For the corresponding assertion in characteristic two see Lemma~\ref{lem:char-two-local-units} and Proposition~\ref{prop:arbitrary-field}.

\begin{lemma}\label{lem:units}
If $\operatorname{char}k\ne2$, $m\geq1$ and $R$ is a henselian local ring of a smooth $k$-scheme, then the unramified group $\KMW_m(R)$ is generated by pure symbols $[u_1]\cdots[u_m]$ with $u_i\in R^\times$.  Equivalently, the canonical map from the Nisnevich sheafification of the naive presheaf $R\mapsto K^{\mathrm{MW}}_m(R)$ to $\KMW_m$ is an epimorphism; in particular, the homomorphism $\FNis(\Gm[\wedge 2])\to\KMW_2$ sending $x(a,b)$ to $[a][b]$ is an epimorphism.
\end{lemma}
\begin{proof}
If $R$ contains an infinite field, the local presentation and comparison of \cite[Definition~5.1 and Theorem~6.3]{GSZ16} apply.  The relation $\eta[a][b]=[ab]-[a]-[b]$ reduces the generators to pure symbols.  This deals with the case where $k$ is infinite.  If $k$ is finite but the residue field of $R$ is infinite, lift an element transcendental over $k$.  Every nonzero polynomial over $k$ in this lift is a unit, so $R$ again contains an infinite field.

If the residue field $\kappa$ is finite, Hensel lifting embeds $\kappa$ in $R$ and makes every principal unit a square.  Diagonalization therefore identifies $W(R)$ with $W(\kappa)$.  Witt purity \cite[Theorems~A--C]{OP99} identifies the unramified Witt classes over $R$ with $W(R)$, and compatibility with the fundamental ideal filtration \cite[Proposition~16(1)]{Ker10} gives $\I^{m+1}(R)=I^{m+1}(R)$.  This group vanishes for $m\geq1$ since the fundamental ideal of the Witt ring of a finite field has square zero.  Evaluating the fundamental exact sequence
\[
 0\longrightarrow\I^{m+1}\longrightarrow\KMW_m\longrightarrow\KM_m\longrightarrow0
\]
at $R$ thus identifies $\KMW_m(R)$ with $\KM_m(R)$.  By Proposition~\ref{prop:kerz-comparison}(1) and (3), the latter group is generated by symbols in units of $R$.
\end{proof}

In odd degree the central extension in Lemma~\ref{lem:milnor-witt-central-extension} detects commutators after multiplication by the hyperbolic plane $\mathfrak h=1+\langle-1\rangle=2+\eta\rho$.  To apply Gersten injectivity we need to know what happens to the kernel of this multiplication, which we call the \emph{hyperbolic kernel}, on passing to the residue field.  Here we will use injectivity of the comparison in Theorem~\ref{thm:uniform-finite-milnor-comparison} as well.

\begin{lemma}\label{lem:hyperbolic-kernel-rigidity}
If $k$ is perfect of characteristic different from two and $R$ is the henselization of a smooth local $k$-algebra with residue field $\kappa$, then for every integer $m$, reduction induces an isomorphism \[ \ker(\mathfrak{h}:\KMW_m(R)\to\KMW_m(R)) \longxrightarrow{\ \sim\ } \ker(\mathfrak{h}:K_m^{\mathrm{MW}}(\kappa) \to K_m^{\mathrm{MW}}(\kappa)), \qquad \mathfrak{h}=2+\eta[-1]. \]
\end{lemma}
\begin{proof}
Choose a coefficient field $\kappa\subset R$ by Lemma~\ref{lem:coefficient-field}.

Reduction induces $W(R)\cong W(\kappa)$. Indeed, every unimodular symmetric form over the local ring is diagonalizable when two is invertible. Each diagonal unit is its coefficient-field lift times a principal unit, and the latter is a square by Hensel's lemma. Thus every such form is isometric to the lift of its reduction.

Witt purity \cite[Theorem A]{OP99} represents every unramified Witt class over $R$ by a form over $R$. The map to the fraction field is injective as well \cite[Theorems B and C]{OP99}. Consequently the unramified Witt sheaf has value $W(R)$ at this henselian local ring. The identification is the natural map from forms to their unramified classes, so it is compatible with reduction to $\kappa$.

For $m\geq1$, parts (2) and (3) of Proposition~\ref{prop:kerz-comparison} identify $K_m^{\mathrm M}(R)$ with $\KM_m(R)$ when the residue field is infinite.  For finite residue fields the same identification follows from Theorem~\ref{thm:uniform-finite-milnor-comparison} and Proposition~\ref{prop:kerz-comparison}(3).  The Milnor--Witt pullback square over the fraction field of $R$ \cite[Remark~3.12]{Mor12}, together with unramifiedness and the preceding comparisons, gives an injection
\[
 \KMW_m(R)\lhook\joinrel\longrightarrow K_m^{\mathrm M}(R)\times W(R).
\]
Both components commute with reduction.  Multiplication by $\mathfrak h$ acts as multiplication by two on the Milnor component and as zero on the Witt component.

Let $\alpha$ belong to the hyperbolic kernel and reduce to zero. Its Witt component is zero because $W(R)\to W(\kappa)$ is an isomorphism. Its Milnor component belongs to the relative Milnor group and is killed by two. Lemma~\ref{lem:relative-milnor-divisible}(1) makes it zero as well. The pullback injection gives $\alpha=0$. Surjectivity follows by lifting along the coefficient field, which commutes with multiplication by $\mathfrak{h}$.

For $m<0$, Milnor--Witt $K$-theory is Witt theory and $\mathfrak{h}$ acts as zero. For $m=0$, it is Grothendieck--Witt theory; its rank and Witt-class description reduces the assertion to the same rigidity of forms. This proves every case.
\end{proof}

\begin{remark}
Compare the rigidity theorems of Ananyevskiy and Druzhinin \cite[Theorems~6.3 and 7.10]{AD18} for closed points with separable residue field.  In our case the element $\mathfrak h$ annihilating the kernel has rank two, which is invertible in $k$.
\end{remark}

\section{Invention of the presentation}\label{app:discovery}
In this appendix, we record how the presentation and the proof of its correctness were found, including several approaches that we abandoned along the way.  We have tried to record intellectual lineage rather than to say who did what; the latter is frequently impossible to trace and, as we hope this appendix shows, frequently not the interesting question.\footnote{It was not always judged impossible.  Alexander Merkurjev and Andrei Suslin open their paper on the norm residue homomorphism with an explicit division of credit, section by section \cite[p.~308 of the translation]{MS82}.}  The paper was not produced autonomously.  It is the product of several months of exchange with language models, in which proposals, objections, failed arguments and revisions passed back and forth, and the ``we'' of this appendix refers to that exchange rather than to any division of it.  For the same reason the systems used are not named.\footnote{So much of the work went into shaping the paper for a prospective reader that it is no longer clear what the models supplied in the end, and a name would suggest an attribution that cannot be made.  Nor would a name help a reader assess the arguments: none of them depends on access to the systems, whose behavior varies with the prompt, the version and the moment, so that the same name records rather different tools at different times.  What a name does reliably convey is an association: laboratories borrow authority for their models from mathematics, and once a system is named, the attention a reader gives the paper is prejudiced by that association, in one direction or the other.  Disclosure that helps a reader check or reconstruct an argument is already demanded by ordinary standards of scholarship, which this appendix and the record of costs are meant to meet.}  The computational resources are recorded in a footnote to Appendix~\ref{app:essay}.

Our starting point was the desire to retain the nonabelian information carried by symbols whose abelian images lie in Milnor--Witt $K$-theory.  Two sources were an important inspiration here: Morel's discussion of sheaf-theoretic analogues of the constructions of free Lie algebras \cite[\S\S3.1--3.2]{Mor11}, and Curtis's use of Lie powers in the study of the lower central series of free simplicial groups \cite{Cur63}, \cite[\S7, proof of Theorem~7.3(2)]{Cur71}.  There was also a geometric heuristic, suggested by the work of John Igieobo, Stephen McKean, Steven Sanchez, Dae'Shawn Taylor and Wickelgren on motivic configurations on the line \cite{IMSTW25}.  Suspending a punctured affine line yields a wedge of copies of $\mathbb P^1$, and different orderings of the punctures give different descriptions of the resulting space.  Comparing these descriptions led us to ask which conjugation and commutator terms survive in the corresponding products of loops.  We use nothing from \cite{IMSTW25} here, but the questions it raised pushed the argument forward.

We began with generators indexed by tuples of units.  Since $\FA(2)=\KMW_2$, pointed words in two variables were accessible from the outset.  The values of any one such word commute, and its multiplication defects represent successive applications of $\eta$.  The Hopf and Steinberg relations then allowed us to control repeated entries and permutations of the coordinates.  At first, this gave only a nilpotence bound for each finitely generated subgroup, depending on the number of distinct entries of the generators; passing to the associated graded Lie ring turned these into the uniform bounds of Section~\ref{sec:whitehead-central}.  Later, we reorganized the generators around degree one, retaining copies of $\FA(1)$ and using the two-variable relations to describe how they interact.  We eventually observed that the two-variable relations already imply the degree-one relations for any pointed word in one variable (see Lemma~\ref{lem:one-variable-from-two}).  Thus, in Definition~\ref{def:intro-presentation} we could return to generators indexed by tuples of units.

\subsubsection*{From fields to smooth schemes}
Once the calculations over fields were in hand, the question was how to pass to sheaves.  Our first attempt went through Morel's axioms for unramified sheaves \cite[Definitions 2.6 and 2.9, Theorems 2.11 and 2.27]{Mor12}.  To use them, one needs compatible valuation subgroups, extension across divisors, and specialization on local surfaces, and the relations and nilpotence bounds over fields do not by themselves supply these compatibilities.  Part of the difficulty is already visible for Milnor--Witt $K$-theory itself: its residues depend on the choice of a uniformizer, so their use cannot be reduced to an untwisted residue calculation.  The specialization formulas of Section~\ref{sec:specialization-affine-line} retain this dependence.

At this stage, we introduced an auxiliary sheaf $Q_n$: the quotient of the free sheaf $\FNis(\Gm[\wedge n])$ obtained by imposing the two-variable relations on all pointed maps into successive quotients, as in the construction preceding Proposition~\ref{prop:char-two-substitution-counterexample}.  In characteristic different from two, this construction encodes right orthogonality to the symbol map.  However, it does not give what we were after, namely a description in terms of specified formal substitutions over a field.  The presentation $P_n$ replaces these arbitrary maps by words.  The price is that the comparison for this smaller collection of relations does not follow merely from the universal property of $Q_n$, and establishing it required a new local argument.

The eventual proof separates Gersten injectivity from the analysis of the affine line.  For Gersten injectivity, the parity of $n$ matters.  In even degree, the commutator subgroup is controlled by symbols with entries in a coefficient field, taken modulo two.  In odd degree, the central extension with cocycle $ab$ detects a commutator after multiplication by $\mathfrak{h}$, and rigidity of the kernel of $\mathfrak h$ reduces the problem to the third lower central subgroup.  For the affine line, we first treated words whose polynomial entries split into linear factors, but that argument does not suffice for general residue fields.  Induction on the degrees of the polynomials, including control of conjugates and of lifts that become pointed only after reduction, removed the splitting hypothesis.  With these calculations in hand, we could prove $\aone$-invariance of $a_{\Nis}P_n$ directly, and then strong $\aone$-invariance by descending through its finite lower central series.  This approach superseded the reconstruction through the axioms for unramified sheaves.

\subsubsection*{Local comparisons and small characteristics}
Several provisional restrictions disappeared along the way.  For henselian local rings with finite residue field, our argument initially required bounds on the size of the residue field in order to compare ordinary Milnor $K$-theory with Kerz's improved Milnor $K$-theory.  A calculation with Dennis--Stein symbols in degree two, together with descent along quadratic extensions, removed those bounds, and we subsequently replaced that calculation by a short deduction from Kolster's presentation \cite[Corollary 3.3]{Kol85}.  Likewise, the argument in odd degree initially appealed to the rigidity theorem of Alexey Ananyevskiy and Andrei Druzhinin \cite{AD18}.  We replaced that input by Lemma~\ref{lem:hyperbolic-kernel-rigidity}: Gabber rigidity and the comparison in degree two give unique two-divisibility of relative Milnor $K$-groups, their tensor presentation propagates this to higher degrees, and Witt purity provides the other component of the Milnor--Witt calculation.  Checking these dependencies led us to separate the local $K$-theoretic arguments, now collected in Appendix~\ref{sec:local-milnor}, from the identification of the presented sheaf.

The failures in small characteristic were of a different nature.  In characteristic three, rigidity for the residue field cannot detect all of the third lower central subgroup, because nonzero logarithmic symbols can reduce to zero; Remark~\ref{rem:characteristic-three-rigidity} records this obstruction.  Our replacement was a group built from differential forms, with a cubic term ensuring associativity.  Its triple commutators allow the Bloch--Gabber--Kato theorem to detect Milnor symbols directly (see Section~\ref{sec:characteristic-three}).

In characteristic two, the simplification $-1=1$ initially suggested that the same sheafification should suffice.  The rational-point obstruction of Proposition~\ref{prop:char-two-formal-counterexample} shows otherwise: a nonzero local word can vanish over the fraction field.  Moreover, enlarging the substitutions to all pointed maps of sheaves does not repair this failure, as Proposition~\ref{prop:char-two-substitution-counterexample} shows using points valued in the dual numbers.  Instead, the quotient by the relations detected over fraction fields supplies the missing local relations.  In other words, the revision required in characteristic two concerns the passage from fields to smooth schemes; the presentation over fields and the nilpotence bounds are unchanged.

\section{On the precipice of completion}\label{app:essay}
\begin{flushright}
\begin{minipage}{0.72\textwidth}
\small The god who has appeared malleable and complaisant, a willing servant of mankind, always manages to slip away at the last moment, leaving destruction in his wake.  Then the men who sought to bend him to their uses turn on one another with murderous intent.

\hfill---Ren\'e Girard, \emph{Violence and the Sacred} \cite[p.~143]{Gir77}
\end{minipage}
\end{flushright}
\medskip

How do we know when we are done?  I am not at all sure that we do.  For that matter, who are ``we''?  In recent discussions of the use of large language models in mathematics, I have been struck by how frequently mathematicians insist that what we are after is, of course, mathematical ``understanding''.  Rather less frequently does one encounter any discussion of who is supposed to understand what, by what standards and, importantly, who decides those standards.\footnote{Lisa Messeri and Molly Crockett observe that who is in a position to know or understand something depends on factors including ``background, training and career stage'' \cite[Box~1, p.~49]{MC24}; compare Donna Haraway's critique of the ``god trick'' of seeing from nowhere \cite{Har88}.  Among practicing mathematicians, the conversation about mathematical understanding, to the extent that it has been conducted openly at all, has been dominated by a single source, which I pointedly choose not to name.}

Consider, for example, the assertion that we have computed $\FA(n)$.  Having asked for a presentation by generators and relations, we should presumably have been quite happy to stop upon obtaining one.  Would we have been equally happy had we been unable to decide, say, whether the group so presented was abelian?  Once we knew that the lower central series terminated, would we have been satisfied with a description of the successive quotients without knowing how they compared with the Lie powers of the abelianization?  What I would have been prepared to accept as evidence that I understood these groups changed considerably in the course of trying to compute them (compare the footnote on surjectivity of the motivic Hurewicz map in the introduction).  Part of what changed was my sense of which cases were exceptional: what had at first looked like special features of characteristic two or three, or of the octonions, turned out to be either systematic or invisible.  A reader interested in the extent to which a self-map of a motivic sphere is determined by its degree might reasonably view almost the entirety of this paper as preliminary to the proof of Theorem~\ref{thm:intro-endomorphisms}.

There has been a veritable flood of short, declarative mathematical papers of late,\footnote{Across all fields, monthly submissions to the arXiv roughly doubled between September 2024 and September 2026 \cite{ArXblog26}.  The arXiv, which has always moderated submissions, now limits each author to two new submissions per calendar month \cite{ArX26}.  Hexagon \cite{Hex26}, a repository established in response to the proliferation of mathematical work occasioned by the use of artificial intelligence, instead explicitly distinguishes the decision to disseminate and preserve a work from a judgment about its correctness, quality or novelty.  It is fitting that its description opens with a quotation from Jorge Luis Borges's {\em The Library of Babel}, in which the completeness of the library is of no help in finding anything worth reading.} each constituting, so to speak, a complete mathematical sentence.  Such sentences have become considerably easier to produce.  The decision to put a full stop at a particular point has something to do with the negotiation of status within the mathematical community (see \cite[\S3.5]{ADWW26}).  There are also narrative constraints: one must decide when a story is finished, and how much of the work of figuring out what a collection of such sentences has to do with anything else can reasonably be left to one's readers.  Indeed, it may only be in the course of someone else's attempt to tell a different story that we come to understand the significance of a result.  If mathematical understanding is itself negotiated, so too are our standards of completeness.  We are renegotiating the latter in real time.  The full stop is one such signal, and much of what follows concerns others: ways of judging mathematical work that were reliable in part because the work was expensive to produce, and that become harder to read as it becomes cheap; the shared formation that shapes how we judge at all; and the question of who is to read such work.

One suggestion is that we should simply get on with the business of producing mathematical ``facts'' and making them generally available.  What, precisely, are we proposing to accumulate?  How many facts are contained in the assertion that $\FA(n)$ is nilpotent of class three for every odd $n\geq3$?  Had we established this assertion successively for $n=3,5,7,\ldots$, we should certainly have wanted to know why we kept getting the same answer: our training teaches us to look first for the uniform statement.  It is the exceptions that suffer, excluded by hypothesis or relegated to a remark, and they are the first to drop out of any accumulated stock of facts; in this paper, characteristics two and three each required a construction of their own.  There is, moreover, some distance between saying that an argument establishing an assertion is available somewhere and saying that the assertion is a known fact.\footnote{Two questions are run together here.  One is how an assertion comes to be accepted: how readily it can be located and accessed, and how it becomes common.  The other is by what standards its truth is adjudicated.  Formalization addresses the second.  A formal proof certifies that a formal statement follows from formal definitions; what the certification tells us about a mathematical assertion depends on the translation between the two, and when a large claim arrives with a certification attached, as now often happens, that translation, or the reverse informalization, is itself increasingly carried out by a machine.  Formalization does not address the first.  Asked about the prospect that papers must be formalized, I suggested instead that ``we just take a step back and stop writing so much'' \cite{Slo26}; the concern was less the length of papers than writing without judgment.  Outside mathematics the designation of something as a fact has long been understood to be problematic; see, e.g., \cite{SS85,Poo98}.  Ludwik Fleck, whose book is in part a history of the Wassermann reaction and to whom I return below, puts it more sharply: ``A fact always occurs in the context of the history of thought and is always the result of a definite thought style'' \cite[p.~95]{Fle79}.}  Who is to traverse that distance?

It is instructive in this connection to revisit discussions of the ``fruitfulness'' of a piece of mathematics.  In a short note dedicated to Guy Hirsch, Saunders Mac~Lane proposed criteria by which one might judge whether developments in a part of mathematics were poor, good or excellent: inevitability, illumination, depth, relevance, responsiveness and timeliness, each paired with its opposite \cite{Mac86a}.  He deliberately left fruitfulness off the list.  Like originality, he observed, it is difficult to recognize in a new case, since one can hardly declare something fruitful without waiting to see how things develop.  Some twenty years later, in the course of asking what constitutes good mathematics, Terence Tao \cite[\S\S1 and 3]{Tao07} suggested that the very best mathematics formed part of a larger story giving rise to further {\em good} mathematics.  The last occurrence of the word ``good'' is evidently doing quite a bit of work here.

Fruitfulness, in Tao's sense or any other, can only be judged after the fact, and Mac~Lane's caution presumes that waiting will eventually tell.  At comparatively little expense, one can now supply, along with a theorem, a whole collection of papers applying it.  Ordinarily, that someone else had thought it worth the trouble to work out an application might itself have counted as some evidence of the interest of the theorem.  One had, at the very least, acquired an audience.  Fruitfulness has always been, in this sense, a measure of imitation: an idea is fruitful when others take it up.  Once applications are cheap to produce, the imitation can be had without anyone imitating: the development one waits for can be manufactured along with the theorem, and fruitfulness, already difficult to judge, becomes even more suspect.  It may take rather longer to decide whether, among a good many applications, there are any good ones.  One might turn the question on its head.  How much mathematics would a particularly fruitful idea now allow us to dispense with?

Conversely, suppose that a result around which a whole domain had been built could be reached by a short direct computation.  G.~H.~Hardy predicted that an elementary proof of the prime number theorem would show that the subject did not hang together in the way it was supposed to, and that the books would have to be cast aside and the theory rewritten \cite[p.~181]{Gol04}; when Atle Selberg and Paul Erd\H{o}s found one, the analytic theory was not discarded, nor was the shortcut itself obviously fruitful.  Ernst Straus suggested that the elementary proof might in time come to seem brilliant but somewhat incidental, a view with which Selberg agreed; Dorian Goldfeld observed that, at the time of his writing, nothing obtained from the elementary proof could not be obtained in stronger form by other methods, while other elementary methods of Selberg and Erd\H{o}s, notably Selberg's sieve, had led to results attainable by no other technique \cite[p.~190]{Gol04}.  Whatever recognition it brought at the time, the elementary proof has come to look mathematically incidental; but it came half a century late.  The harder question is counterfactual: had the short proof come first, would anyone have built the analytic theory of the zeta function to reach a theorem already known?  Some of it, surely: the goals of the theory evolved with its questions, and the prime number theorem was only one of them.  But it was for a long time the most visible, and it is not obvious how much of the theory would have grown had that goal been met in advance.  A cheap shortcut now raises that question beforehand: not whether a theory already built will be demoted, but whether it will be built at all.

The connection between production and good mathematics was never simple.  In a lecture at CERN in January 1972, Alexander Grothendieck complained that scientific production, like any other kind of production in the ambient civilization, had come to be regarded as an imperative in itself, so that the content of research became secondary to producing a certain number of papers \cite{Gro72}.  Yet many of the mathematicians we most admire, Jean-Pierre Serre and Tao among them, have been extraordinarily productive, as was Grothendieck himself.  Volume was at best a symptom of good mathematics, never its measure, and an unreliable symptom at that: there have always been prolific mathematicians much of whose work left little trace.  Once production becomes cheap, the symptom can be had without the condition far more easily.\footnote{Nor are such concerns particularly new.  Andr\'e Weil recalls Max Dehn worrying in 1926 that ``mathematics was in danger of drowning in the endless streams of publications'', at a time when ``the attitude reflected in the American motto `Publish or perish' had invaded German universities and increasingly filled Siegel and others like him with disgust'' \cite{Wei92}.  Dehn's remedy was characteristically austere: the flood ``had its source in a small number of original ideas, each of which could be exploited only up to a certain point.  If the originators of such ideas stopped publishing them, the streams would run dry; then a fresh start could be made''.  The implicit target was Richard Courant's G\"ottingen.  David Rowe traces Dehn and Carl Ludwig Siegel's decision to publish less to ``a shared understanding that `more was not better' -- real progress would take place outside `mathematical factories'\,'' \cite[p.~141]{Row24}.  I discuss this episode further in \cite{Aso24}.}  If fruitfulness is a matter of engagement rather than production, one might ask, with Ren\'e Girard, how much of what we produce is an imitation of what we imagine others want us to produce \cite[pp.~145--146]{Gir77}, and what becomes of that imitation when the model we consult is trained on what everyone else has already wanted.\footnote{Girard later extended this beyond ritual and myth.  Desire, he says, ``is the acute mimetic rivalry with the other that occurs in all the circumstances we call `private', ranging from eroticism to professional or intellectual ambition'', and in such circumstances it ``always lacks the resources of catharsis and expulsion'' \cite[p.~288]{GOL87}.}

To return to the question of when we are done: there is a difficulty with taking our sense of having understood something as the signal to stop.  In {\em The Seductions of Clarity} \cite{Ngu21}, C.~Thi Nguyen suggests that the sense of clarity we associate with understanding something is one of the signals we use to decide when to terminate an inquiry.  Our perfectly reasonable reliance on such signals, given the severe limitations on our cognitive resources, renders us vulnerable to their exploitation.  An environment can, in Nguyen's terminology, be {\em epistemically hostile} independently of any hostile intent.  Style compounds the difficulty.  Fleck observed that ``Good work done according to style, instantly awakens a corresponding mood of solidarity in the reader.  It is this mood which, after a few sentences, compels him to regard the book highly and makes the book effective.  Only later does one examine the details'' \cite[p.~145]{Fle79}.  A language model trained on what we have written produces work according to style with remarkable ease; the solidarity it awakens is no evidence that anyone has examined the details.  That said, considerable effort has gone into making the arguments in this paper clearer, but we must ask: clearer by whose measure?  My own sense of clarity was learned by imitation, and it is not exempt from Fleck's observation.

Nor is it possible to check everything oneself: it was never the case that any one of us could, on a whim, reproduce from scratch all the mathematics on which we routinely rely.  We are constantly exercising judgment about which arguments to go through in detail, whose judgment to defer to and on what matters.  Such judgments seem to me more consequential than ever (compare \cite[\S3.6]{ADWW26}).  Even the appeal to history, as a guide to such judgments, is suspect.  The large number of historical footnotes in this paper is a case in point.  In retrospect, there appears to be a direct route from the work of Magnus and Witt, via Curtis and Morel, to the questions considered here.  It is worth bearing in mind who chose the destination.\footnote{In distinguishing the history of mathematics from what he calls our ``heritage'', Grattan-Guinness \cite[p.~165]{GG04} observes that the answer to the question ``how did we get here?'' frequently reads like ``the royal road to me''.}  A language model will obligingly supply such an itinerary.  The fact that following it might lead to some good mathematics gives one very little reason to believe that one has written good history.

It would be a pity, however, to dispense with the footnotes.  In attributing the Hall--Witt identity to Philip Hall, Michel Lazard took the trouble to mention that he had learned it from L\'eo Kaloujnine \cite[pp.~101, 107]{Laz54}.  Hall had not published the identity, and Lazard's aside is the only record of how it reached him.  Kaloujnine (Lev Arkad'evich Kalu\v{z}nin) had returned to mathematics only a few years earlier, after internment and a concentration camp \cite[pp.~5--6]{Sus98}; nothing in the name of the identity records him.  Much of what any one of us knows about the history of our subject is conveyed by such locutions as ``I learned this from so-and-so''.  An idea may be so thoroughly assimilated that one ceases to cite its source, an instance of what Robert~K. Merton called ``obliteration by incorporation'' \cite[p.~35]{Mer68}.  As Merton observed, one's colleagues may nevertheless be perfectly well aware of the debt \cite[pp.~622--623 and n.~42]{Mer88}.\footnote{Merton also studied ``multiples'', in which several people arrive at the same result at about the same time \cite{Mer61}, and they have been much theorized in the sociology of science since.  However they are explained, they say less about the inevitability of an answer than about how much those asking it share: teachers, questions and, increasingly, tools (see the discussion of convergence below).}  With the use of large language models, I wonder how often the source of an idea will be obliterated before any of us has had occasion to learn what it was.  Nor would the ability of a language model to recover a source reverse such an obliteration.  A source so recovered may record only a statistical average of what has been said about where an idea came from, and the model is itself stochastic: asked the same question again, it need not name the same source.  We are returned to the problematic notion of fact discussed above.\footnote{There is a further irony here.  Kaloujnine, whose part in this story survives only in Lazard's aside, later wrote in Kiev on an information language for mathematics, on the principles of machine dictionaries and on the use of computers in algebraic research, and in 1978 he spoke at a symposium on artificial intelligence and the automation of research in mathematics \cite[p.~9 and items 36, 41, 42, 85, 87]{Sus98}.}

Long mathematical papers are hardly a novelty, nor is unease about them.  Grothendieck turned the complaint against his own work.  In December 1971, beneath the Riemann--Roch diagram in a drawing headed ``Hexenk\"uche'', he wrote: ``To give this statement about $f\colon X\longrightarrow Y$ an approximate meaning, I had to abuse the patience of the audience for nearly two hours.  In black and white (in Springer's Lecture Notes) it takes up some 400, 500 pages.  A gripping example of how our drive for knowledge and discovery increasingly plays itself out in an illogical delirium remote from life, while life itself is going to the devil in a thousand ways---and is threatened with final annihilation'' \cite{Gro71}.\footnote{``Um dieser Aussage \"uber $f\colon X\longrightarrow Y$ einen approximativen Sinn zu geben, musste ich nahezu zwei Stunden lang die Geduld der Zuh\"orer missbrauchen. Schwartz auf weiss (in Springer's Lecture Notes) nimmt's wohl an die 400, 500 Seiten. Ein packendes Beispiel daf\"ur, wie unser Wissens- und Entdeckungsdrang sich immer mehr in einem lebensentr\"uckten ilogischen Delirium auslebt, w\"ahrend das Leben selbst auf tausendfache Art zum Teufel geht --- und mit endg\"ultiger Vernichtung bedroht ist.''\par Nor is the unease evenly distributed.  Levent Alp\"oge's remark that a prose rendering of his Lean proof of the Riemann hypothesis had, to his amusement, run to more than 250,000 pages \cite[p.~2, footnote~2]{Alp26} occasioned a good deal of collective hand-wringing.  Grothendieck's misgivings notwithstanding, many algebraic geometers assume familiarity with all of EGA and SGA; Jacob Lurie's books are read in much the same spirit; and the Stacks project, which now runs to more than 7,500 pages, is regarded as a service to the community \cite{Sta26}.\par The Burnside problem suggests that length can also carry information that shorter arguments lose.  Pyotr Novikov and Sergei Adian showed that free Burnside groups of large odd exponent are infinite by an induction of several hundred pages, and Adian's book-length reworking lowered the exponent from $4381$ to $665$ \cite{NA68,Adi75}.  Alexander Ol'shanski\u{\i}'s geometric argument with van Kampen diagrams ran to some thirty pages \cite{Ols82}, and Thomas Delzant and Mikhael Gromov have since given a proof by curvature methods \cite{DG08}; these arguments are more transparent, but they apply only to far larger exponents and do not recover Adian's bounds.  If to understand the theorem is to understand why it holds for some exponent, the short proofs suffice; if it is to understand where it begins to hold, we have for the moment only the long one.}

Length by itself may not be the difficulty.  When the classification of finite simple groups was declared complete in 1981, its proof occupied somewhere between five and ten thousand journal pages.  Alma Steingart's account suggests that what matters is less the length of a proof than the existence of a community able to find, piece together and teach it.  As that community dwindled, the proof faced the threat of what she calls ``uninvention'' \cite{Ste12}.

It may have occurred to the reader that, while worrying about the facility with which large language models allow us to produce short papers, I have used them to produce a paper of nearly 200 pages.\footnote{As of mid-December 2026 the cost at standard API rates was approximately US\$1,100, including abandoned approaches, revisions and roughly US\$100 for editing.  Of some 930 million tokens recorded, about 900 million were cached inputs.  I incurred no API charges: I have received complimentary access to premium models from OpenAI, and I pay for access to another commercial system.  The accounting in \cite[\S3.3]{ADWW26} is more detailed; that I give less here is deliberate (see Appendix~\ref{app:discovery}).  Short Python and JavaScript programs assisted invention.  None is needed to verify the proofs.}  What I find more disconcerting is that I could give a good account of why I thought it necessary to write each of those pages.  Such an account is a start, but what I would have counted as a good account changed repeatedly in the course of shaping this paper, and I expect it to change again; a year from now I may well be embarrassed by some of the choices made here.  I have left it to the reader to determine, very largely at their own expense, whether I should have made them.

It might be suggested that the reader could be spared a good deal of this expense by having the paper ``read by an agent'' and the results incorporated into a ``workflow''.\footnote{Messeri and Crockett cite a computer scientist at an artificial intelligence research laboratory who predicts a ``tireless'' Oracle in a world in which ``scientific research is mostly read by machines'' \cite[p.~50]{MC24}, \cite{Ahm23}.}  I can hardly begrudge a reader the saving; a summary may be exactly what that reader needs.  There is nevertheless a good deal of ideology implicit in the very choice of terminology.  The reader, it would seem, has a job to do and someone has already decided what it is.  It would be rather dispiriting to have written a novel only to discover that nothing was lost in the preparation of the CliffsNotes.  I can only hope that something is lost in the ``preprocessing'' of this paper.  Writing a mathematical paper at all is an act of optimism.  I suspect that, particularly when we are young, we substantially overestimate the size of the prospective audience for our work, and that a certain sense of entitlement to one does not always go away with age.  In any case, one writes also in the hope of acquiring an audience at some future date.

We have been much exercised of late about maintaining standards of mathematical exposition.  Our paragons, Serre and Milnor among them, are admired for a style that can read as coming from nowhere: systematic and impersonal, it seldom shows the route by which its author arrived, and it takes much of its authority from that apparent independence of who is writing, and for whom.  That the names that come to mind are usually the same few suggests that our exposition, like much else in the subject, is less diverse than we might expect.  Calls to value exposition more highly that do not attend to where readers actually stand, and to what they have been trained to see, seem to me unlikely to succeed.  At the same time, we are increasingly encouraged, and under pressures real or perceived increasingly inclined, to delegate to large language models the reading and digestion of other people's mathematics, as well as the production of our own.  Where do we imagine our readers are to come from?  We will have to try different things and see what resonates; this paper, which records the route as well as the destination, is deliberately an experiment in a different style.

These tools are not simply handed to us.  There is a feedback loop between the companies that build them and the mathematicians who use them.  Few of us build them in any engineering sense, but simply by using them, as I have here, we contribute to their development: our use, the problems we choose to test them on, and what we decide to count as success all feed into it.  Their use has already led to what has come to be called the {\em certification} of results, often by way of very large formalizations, among them results on questions that few would have openly admitted to trying to settle, the Riemann hypothesis for instance, largely because such questions had been dismissed as beyond the reach of current mathematics.\footnote{The term is meant to distinguish such results from those in the usual mathematical commons.  The distinction is less sharp than it appears: results have always entered the commons in stages of digestion, and certification is one such stage rather than a different kind of status.}  What we ask of the tools shapes what they become, and what they can do shapes what we ask.

None of this is to say that what these tools have changed is for the worse.  This paper is itself an instance of a shift in the scale of what is possible.  Not long ago, perhaps I would have been content with a computation for a few values of $n$, or a statement wholly in characteristic zero, and left the rest as a question.  As generalization has become cheaper, the scale on which questions can reasonably be posed has changed.  We are renegotiating not only our standards of completeness but also the size of the questions we are prepared to ask.\footnote{Larger questions are not free: resolving them costs more, in computation, in verification and in the attention of readers.  Nor does the fact that a question can now be asked mean that it should be.  There is a large literature on the ethics of inquiry, on whether some questions ought not to be pursued even when they can be (see, e.g., \cite[Chapter~8, especially p.~105]{Kit01}), and Grothendieck's lecture at CERN put a version of this question to an entire discipline \cite{Gro72}.  My impression is that mathematicians are largely unaware of this literature.  There is also a more recent subject of ``ethics in mathematics'', which concerns itself with the social consequences of the mathematics we produce and teach, and with what we owe to those affected by it; surveying it, Dennis M\"uller, Maurice Chiodo and James Franklin write that ``ethical reflection on mathematics has remained primitive'' \cite{MCF22} (see also \cite{Ern18}).  Questions of algorithmic fairness, for example, have a substantial literature of their own \cite{BHN23}; for a more popular discussion, see Virginia Eubanks's {\em Automating Inequality} \cite{Eub18}.  Some mathematicians have taken part, prominently among them Chiodo, who previously worked on decision problems in group theory (see \cite{CM18} and the Ethics in Mathematics Project \cite{EiM}, which he runs with Piers Bursill-Hall), but much of the discussion has been conducted by others: philosophers, educators, computer scientists, lawyers and social scientists.}  One consequence is that we can more often ask whether a case is exceptional for a reason or merely for lack of investigation.  A uniform statement is not yet a uniform explanation, but it is a better place from which to look for one.

Cheaper generalization does not by itself widen the range of questions we ask.  The most visible results of the past months have arrived in near-simultaneous pairs, and have received, by the standards of mathematics, a tremendous airing in the popular press.  Tristan Buckmaster and Alp\"oge announced blowup with smooth forcing for the Euler and Boussinesq equations some twelve hours before OpenAI announced a solution of the Navier--Stokes problem in its version with smooth forcing \cite{AB26,Ope26a}, and the same pattern recurred within weeks for the abc conjecture and the Riemann hypothesis \cite{Alp26c,Ope26b,Alp26,Ope26c}.  Examples lie close to this paper as well.\footnote{Surjectivity of the motivic Hurewicz map was proved independently by Wittich and by Du \cite{Wit26,Du26}, and my work with Adrien Dubouloz, Wendt and Wittich on biregular cancellation \cite{ADWW26} appeared shortly after, and entirely independently of, that of Michael Chitayat \cite{Chi26}.}  The example closest at hand is this paper itself.  I thought the computation undertaken here worth pursuing and, with the usual reservations I have about such assessments of my own work, felt that I was moving in a somewhat original direction.  Curiously, the appearance of Du's paper \cite{Du26b}, overlapping substantially with this one, has given me some confidence in the former judgment while making me considerably more skeptical of the latter.  That two of us should have thought the question worth asking tells me very little about how many people will be interested in the answer.

There has been little discussion of the mechanism behind convergence of this kind.  In the well-known cases it stems from a confluence of two things: the ethos of production that Grothendieck complained of and the legibility of the questions themselves.  When the results overlap, the professional apparatus of priority remains, and those who used the tools are left to quarrel over what the tools helped them produce; this has long happened among those who learned from the same teachers, but it now happens at scale.

That headline questions attract a great deal of attention, and that many people want to solve them, should surprise no one.  But the phenomenon persists at every scale: the questions we find interesting, and which a community can support, must be, almost tautologically, legible to that community.  One response is to say that what we should now aim for is not to solve problems but to ask good questions.\footnote{One might worry that a question, once public, will simply be fed to a model and its answer extracted.  Perhaps it will.  But if the answer can be had so easily, then having it first is no great distinction, and if it cannot, there is little to fear.  What is fed to the model is, moreover, only the question, and not whatever tacit knowledge underlies it (compare Michael Polanyi on what it is to recognize a good problem \cite[pp.~21--23]{Pol66}): what would count as a good reason for the answer, why one wanted to know, and what might lead one to ask something else instead.  In either case the answer will not mean much until someone is willing to read it.}  The word ``good'' is again doing a great deal of work.  A good question is, among other things, one that a community can recognize as good, and so a legible one.  If we are trained to ask legible questions, then what looks like an abundance of results may reflect a certain poverty in the questions we pose.

Questions are not neutral, any more than the use of tools is (compare \cite[\S3.1]{ADWW26}): the choice of which ones to pose shapes what counts as progress and who is in a position to make it.  A community needs enough diversity among its questions that its members are not all tilling the same ground.  Our training already draws us toward the same legible questions, and the tools may well increase the scale of the resulting convergence: a language model is trained to produce likely continuations, and so tends to return its users to the same neighborhood of questions and methods.\footnote{This is a scientific counterpart of the ``filter bubbles'' of recommendation systems \cite{Par11}.  Kevin Jablonka makes a similar case for the erosion of epistemic diversity in AI-led science, warning that AI scientists trained on the existing literature ``might end up being just sophisticated normal science machines'' \cite{Jab25}, in Thomas Kuhn's sense of normal science \cite{Kuh62}.  Mathematics has always been a boundary case for Kuhn's account, and whether it undergoes revolutions at all is itself disputed (see the essays collected in \cite{Gil92}).}  Left to itself, such a process comes to an end only when the known questions are exhausted.  Messeri and Crockett warn of the formation of scientific monocultures, among them a ``monoculture of knowers'' that ``influences the research questions that are asked and the way evidence is interpreted'' \cite[Box~1, p.~49]{MC24}.\footnote{They add that visions of artificial intelligence for science reinforce the idea of ``a singular, authoritative, objective knower with an unbiased `view from nowhere'\,'' \cite[Box~1, p.~49]{MC24}, a phrase that recalls the title of Thomas Nagel's {\em The View from Nowhere} \cite{Nag86}.  Nagel himself offers ``a defense and also a critique of objectivity'', which he finds ``both underrated and overrated, sometimes by the same persons'': overrated, that is, by those who believe that it can provide a complete view of the world on its own \cite[p.~5]{Nag86}.  Haraway's critique of the ``god trick'' is aimed at the pretense of having attained it (compare also the discussion of exposition above).}

The risk of a monoculture may be more pressing in mathematics than it appears.  Mathematicians may imagine their subject as intellectually diverse, a federation of subjects with their own problems, methods and styles, but fragmentation is not the same as diversity.  Within a given subject there is often real commonality about which problems are the ``important'' ones, and about what it would mean to understand them; across subjects, the standards of proof, the genres in which results are written up and the routes by which mathematicians are trained vary far less than the subject matter.  The discussion that followed OpenAI's release in October of several hundred manuscripts produced by its models \cite{Ope26d} makes this apparent.  Much of it asked whether particular results lay within the ``convex hull'' of existing mathematics, which is to say whether they were legible as recombinations of known techniques, and discounted those that did: to apply a technique from one area to a problem in another was, from this perspective, unsurprising.  That judgment implicitly concedes how much is shared across subjects, and it ignores the fact that precisely such a transfer was, until recently, sufficient to mark human work as ingenious.

Part of the reason lies in how mathematicians are formed.  We learn by imitation, taking up the questions and methods of our teachers, and the imitation that is encouraged in a student is discouraged in a colleague; Girard describes this as the ``inextricable double bind of imitation, which turns back against the imitator even though the model and the whole culture specifically encourage him to imitate'' \cite[pp.~290--291]{GOL87}.\footnote{Girard observes that modern education ``does not warn the child that the same type of imitative behaviour will be applauded and encouraged on one occasion, and discouraged on another'' \cite[p.~291]{GOL87}.}  We learn in the same way what it is to have understood something: which explanations satisfy, and which questions are worth asking next.  One might speak of {\em mimetic understanding}: the desire to understand, like any other desire in Girard's account, is borrowed from a model, and understanding is no more neutral than the questions it prompts.  How we ask questions is learned, and for those of us who use these tools it is increasingly learned in conversation with a language model, a teacher whose questions are, in a sense, everyone's and who does not tell us when to stop imitating.  Many mathematicians have chosen not to use them at all, and I have considerable sympathy with that choice; the argument here gives some support to it.  Abstention does not by itself restore heterogeneity, however: those who abstain were trained in much the same way as those who do not.

In his account of how scientific facts arise and develop, Fleck described such a shared disposition as a {\em thought style}, held in common by a {\em thought collective}, and defined it as ``the readiness for directed perception and appropriate assimilation of what has been perceived'' \cite[p.~142]{Fle79}.  To a research worker, he observed, an alien thought style ``appears like a free flight of fancy'', while his own ``appears imperative to him'' and becomes ``natural and, like breathing, almost unconscious, as a result of education and training as well as through his participation in the communication of thoughts within his collective'' \cite[p.~141]{Fle79}.\footnote{Of an earlier author, L\"ow, whose scientific thinking seems to us ``fanciful and mystical'', Fleck writes that this is ``his own particular thought constraint, which becomes intensified until he directly perceives the appropriate gestalts.  At the same time, he considers himself to be a rational researcher, because after all he is only describing what he sees'' \cite[p.~133]{Fle79}.}  Fleck's account applies to itself, and so does this essay: both are the products of a thought style, and I use Fleck as a frame rather than as a verdict.

My accounting of costs omits what I suspect is the most costly part of the enterprise, and certainly the one whose cost I have the least idea how to estimate, viz., building a community around a collection of ideas.  This has always been difficult, and if understanding is mimetic, the community must also be a {\em critical} one: its members cannot all have learned what counts as understanding from the same models.  We have been heterogeneous in our judgments, if less so in our training, and our impulse toward systematization pulls in the opposite direction.  One measure of the importance we actually attach to such work is the extent to which we enable people to spend their professional lives doing it, and to pursue questions the rest of us were not trained to value.\footnote{Questions are sometimes kept alive by people whom we did not so enable.  Dimitri Kanevsky, who had written on groups attached to cubic surfaces in the 1970s \cite{Kan77}, answered Yuri Manin's question whether the loops of point classes on a cubic surface can fail to be associative nearly half a century later, from Google Research \cite{Kan23}.  Whether such episodes will be buried by the present flood of papers or resurfaced by the tools that produce it remains to be seen; here the search was easy once one knew to ask, and the asking was the hard part.}  The difficulty is that legibility is conferred by a community, while a community forms around what is already legible.  Making ideas from outside a perceived mainstream legible to others takes sustained work: reading, explaining, teaching and waiting, little of it quick and little of it rewarded.  Some of this work is within reach of any one of us: one might begin by reading someone else's paper, critically and with care, which is how anything becomes legible in the first place.

\begin{footnotesize}
\bibliographystyle{alpha}
\bibliography{free-strongly-a1-invariant-sheaves}
\end{footnotesize}
\end{document}